\pdfoutput=1
\documentclass[11pt,a4paper]{article}
\usepackage[T1]{fontenc}
\usepackage[utf8]{inputenc}
\usepackage{lmodern}
\usepackage[margin=25mm,headheight=14pt]{geometry}
\usepackage{amsmath,amssymb,amsthm,amscd,mathtools}
\usepackage{microtype}
\usepackage{booktabs,longtable,array,multirow}
\usepackage{pdflscape}
\usepackage{enumitem}
\usepackage{fvextra}
\usepackage{xcolor}
\usepackage{xurl}
\usepackage{tikz}
\usetikzlibrary{arrows.meta,calc,intersections}
\usepackage[unicode,colorlinks=true,linkcolor=blue!45!black,urlcolor=blue!55!black,citecolor=blue!45!black]{hyperref}
\usepackage{bookmark}
\usepackage{fancyhdr}
\setlist{nosep,leftmargin=1.8em}
\renewcommand{\arraystretch}{1.12}
\newcommand{\tightlist}{\setlength{\itemsep}{0pt}\setlength{\parskip}{0pt}}

\DeclareUnicodeCharacter{2070}{\ensuremath{^0}}
\DeclareUnicodeCharacter{00B9}{\ensuremath{^1}}
\DeclareUnicodeCharacter{00B2}{\ensuremath{^2}}
\DeclareUnicodeCharacter{00B3}{\ensuremath{^3}}
\DeclareUnicodeCharacter{2074}{\ensuremath{^4}}
\DeclareUnicodeCharacter{2075}{\ensuremath{^5}}
\DeclareUnicodeCharacter{2076}{\ensuremath{^6}}
\DeclareUnicodeCharacter{2078}{\ensuremath{^8}}
\DeclareUnicodeCharacter{2212}{\ensuremath{-}}
\DeclareUnicodeCharacter{2192}{\ensuremath{\to}}
\DeclareUnicodeCharacter{21A6}{\ensuremath{\mapsto}}
\DeclareUnicodeCharacter{2208}{\ensuremath{\in}}
\DeclareUnicodeCharacter{220E}{\ensuremath{\square}}
\DeclareUnicodeCharacter{25A1}{\ensuremath{\square}}
\DeclareUnicodeCharacter{2218}{\ensuremath{\circ}}
\DeclareUnicodeCharacter{2224}{\ensuremath{\nmid}}
\DeclareUnicodeCharacter{2227}{\ensuremath{\wedge}}
\DeclareUnicodeCharacter{2229}{\ensuremath{\cap}}
\DeclareUnicodeCharacter{2245}{\ensuremath{\cong}}
\DeclareUnicodeCharacter{2260}{\ensuremath{\ne}}
\DeclareUnicodeCharacter{2264}{\ensuremath{\le}}
\DeclareUnicodeCharacter{2265}{\ensuremath{\ge}}
\DeclareUnicodeCharacter{2282}{\ensuremath{\subset}}
\DeclareUnicodeCharacter{2295}{\ensuremath{\oplus}}
\DeclareUnicodeCharacter{2297}{\ensuremath{\otimes}}
\DeclareUnicodeCharacter{2032}{\ensuremath{\prime}}
\DeclareUnicodeCharacter{00D7}{\ensuremath{\times}}
\DeclareUnicodeCharacter{00B1}{\ensuremath{\pm}}
\DeclareUnicodeCharacter{00B7}{\ensuremath{\cdot}}

\newif\ifDummiganIdentification
\newif\ifFuApplication
\DummiganIdentificationtrue
\FuApplicationtrue
\ifDummiganIdentification\else
  \ifFuApplication\PackageError{minus17}{The Fu application requires the Dummigan identification}{Set both switches in comparison-state.tex consistently.}\fi
\fi

\newcounter{result}[subsection]
\counterwithin*{result}{section}

\theoremstyle{plain}
\newtheorem{theorem}[result]{Theorem}
\newtheorem{proposition}[result]{Proposition}
\newtheorem{lemma}[result]{Lemma}

\theoremstyle{remark}
\newtheorem{remark}[result]{Remark}
\theoremstyle{plain}
\numberwithin{equation}{section}

\newcommand{\resultref}[2]{%
  \ifcsname r@#1\endcsname#2~\ref{#1}%
  \else\ifcsname r@I-#1\endcsname#2~\ref{I-#1} of Part~I%
  \else#2~\ref{#1}\fi\fi}
\newcommand{\resultnum}[1]{%
  \ifcsname r@#1\endcsname\ref{#1}%
  \else\ifcsname r@I-#1\endcsname\ref{I-#1}%
  \else\ref{#1}\fi\fi}
\newcommand{\resref}[2]{%
  \ifcsname r@#1\endcsname\hyperref[#1]{#2}%
  \else\ifcsname r@I-#1\endcsname\hyperref[I-#1]{#2}%
  \else#2\fi\fi}
\newcommand{\ImportPreComparisonReference}{in Part I
  (Section~\resultnum{sec:A1} for the planes and
  Section~\resultnum{sec:A2}
  for strictness and the cup determinant), without the filtered relative comparison of Diao--Lan--Liu--Zhu~[\ref{bib:diao23}]}

\makeatletter
\newcount\mxvii@bib@start %
\newcount\mxvii@bib@now   %
\newcount\mxvii@bib@new   %
\newcommand*{\BibCited}[1]{%
  \ifcsname mxvii@bib@start@#1\endcsname\else
    \global\expandafter\let\csname mxvii@bib@start@#1\endcsname\@empty
    \global\advance\mxvii@bib@start\@ne
  \fi}
\newcommand*{\BibEntry}[1]{%
  \ifnum\ifnum\mxvii@bib@start=\z@ 1\else
    \ifcsname mxvii@bib@start@#1\endcsname 1\else 0\fi\fi=1 }
\let\EndBibEntry\fi
\def\mxvii@bib@note#1{%
  \ifcsname mxvii@bib@now@#1\endcsname\else
    \global\expandafter\let\csname mxvii@bib@now@#1\endcsname\@empty
    \global\advance\mxvii@bib@now\@ne
    \ifcsname mxvii@bib@start@#1\endcsname\else
      \global\advance\mxvii@bib@new\@ne
    \fi
    \if@filesw\immediate\write\@auxout{\string\BibCited{#1}}\fi
  \fi}
\def\mxvii@bib@test#1{\mxvii@bib@split#1\mxvii@bib@sep bib:\mxvii@bib@sep\@nil}
\def\mxvii@bib@split#1bib:#2\mxvii@bib@sep#3\@nil{%
  \if\relax\detokenize{#1}\relax\mxvii@bib@note{#2}\fi}
\def\mxvii@bib@ref#1{\mxvii@bib@test{#1}\mxvii@bib@origref{#1}}
\def\mxvii@bib@refstar#1{\mxvii@bib@test{#1}\mxvii@bib@origref*{#1}}
\AddToHook{begindocument/end}{%
  \NewCommandCopy\mxvii@bib@origref\ref
  \DeclareRobustCommand*{\ref}{\@ifstar\mxvii@bib@refstar\mxvii@bib@ref}}
\AddToHook{enddocument/afterlastpage}{%
  \global\let\BibCited\@gobble
  \ifnum\mxvii@bib@new>\z@
    \PackageWarningNoLine{minus17}{Cited references changed.
      Rerun to get the bibliography right}%
  \else\ifnum\mxvii@bib@now=\mxvii@bib@start\else
    \PackageWarningNoLine{minus17}{Cited references changed.
      Rerun to get the bibliography right}%
  \fi\fi}
\makeatother

\makeatletter
\def\mxvii@eq@ifplaced{\ifmeasuring@\expandafter\@gobble\else\expandafter\@firstofone\fi}
\let\mxvii@eq@hyperstep\hyper@refstepcounter
\def\hyper@refstepcounter#1{%
  \edef\mxvii@eq@name{#1}%
  \ifx\mxvii@eq@name\name@of@eq
    \hyper@makecurrent{#1}%
    \ifcsname mxvii@eq@dest@\@currentHref\endcsname
    \else
      \mxvii@eq@hyperstep{#1}%
      \mxvii@eq@ifplaced{\global\expandafter\let
        \csname mxvii@eq@dest@\@currentHref\endcsname\@empty}%
    \fi
  \else
    \mxvii@eq@hyperstep{#1}%
  \fi}
\makeatother
\title{Rational Hodge splitting and Galois uniqueness\\
for a Hulek--Verrill threefold}
\author{Yan Xiao\thanks{Email: \href{mailto:steven1025xiao@gmail.com}{\texttt{steven1025xiao@gmail.com}}}
\and
Zongai Wu\thanks{Email: \href{mailto:3997046513@qq.com}{\texttt{3997046513@qq.com}}}}
\date{}
\begin{document}
\maketitle
\begin{abstract}
Calabi--Yau threefolds with \((3,0)\) and \((0,3)\) parts of the middle cohomology spanning a plane over \(\mathbb Q\) are special.
In string theory they give rank-two attractor points~[\ref{bib:moore1998}, \ref{bib:moore2004}], which are expected to be rare~[\ref{bib:moore2004}, \ref{bib:candelas1912}, \ref{bib:candelas2104a}] and to be governed by modular forms~[\ref{bib:candelas1912}, \ref{bib:candelas2104b}, \ref{bib:kachru}, \ref{bib:candelas2302}, \ref{bib:candelas2410}].
In a quotient of the Hulek--Verrill family~[\ref{bib:hulek}, \ref{bib:candelas2111}, \ref{bib:candelas2405}], numerical evidence~[\ref{bib:meyerthesis}, \ref{bib:candelas1912}, \ref{bib:candelas2410}] singles out the fiber at \(\varphi=-1/7\), and Dummigan conjectured \ifDummiganIdentification its modularity\else modularity at this parameter for his quotient\fi~[\ref{bib:dummigan}].

We prove that for complex modulus \(\varphi=-1/7\) the middle cohomology splits over \(\mathbb Q\) into two orthogonal Hodge planes.
Their Galois representations are those of the level-\(14\) newforms of weights four and two (14.4.a.a and 14.2.a.a in L-functions and modular forms database (LMFDB), the latter with a Tate twist).
The splitting has a geometric origin: it comes from a transverse crossing of two curves in a larger family of Hulek--Verrill threefolds.
\ifDummiganIdentification This proves Dummigan's conjecture~[\ref{bib:dummigan}] for this model\ifFuApplication, and it removes the modularity assumption from a theorem of Fu~[\ref{bib:fu}]\fi.\fi

We then show that the splitting is isolated at the prime \(31\).
At most one smooth \(31\)-adic parameter carries a Galois-stable splitting of this kind, so \(-1/7\) is the only one.
At every other smooth rational parameter, the \(31\)-adic cohomology is absolutely irreducible.
\end{abstract}
\tableofcontents
\clearpage
\section{Introduction}\label{sec:I}

\subsection{The question}\label{sec:rw-question}

The middle cohomology of a Calabi--Yau threefold carries a rational Hodge structure.
For the smooth quotients studied here it has rank four, with one dimension of each Hodge type.
Sometimes it splits over \(\mathbb Q\) into two planes, one of type \((3,0)+(0,3)\) and one of type \((2,1)+(1,2)\).
In string theory such a threefold gives a rank-two attractor point~[\ref{bib:moore1998}, \ref{bib:moore2004}].
These points are expected to be rare~[\ref{bib:moore2004}, \ref{bib:candelas1912}, \ref{bib:candelas2104a}] and to be governed by modular forms~[\ref{bib:candelas1912}, \ref{bib:candelas2104b}, \ref{bib:kachru}, \ref{bib:candelas2302}, \ref{bib:candelas2410}], so we see that the intersection of arithmetic and physics is at the heart of the problem studied here.

The example is a quotient of the Hulek--Verrill family~[\ref{bib:hulek}, \ref{bib:candelas2111}, \ref{bib:candelas2405}], which is a set of compact threefolds \(Y_\varphi\) depending on one complex modulus \(\varphi\).
Numerical period calculations~[\ref{bib:candelas1912}, \ref{bib:candelas2410}] and finite-field point counts~[\ref{bib:meyerthesis}] suggest that the fiber at \(\varphi=-1/7\) is special: its middle cohomology seems to break into two pieces, each carrying a modular form.
Dummigan conjectured this modular decomposition, up to semisimplification, for the quotient introduced in the paper~[\ref{bib:dummigan}].
Fu showed that, if this semisimplified modularity is assumed, polarization upgrades it to a direct sum on a birational toric quotient (Proposition~6.3 of Fu~[\ref{bib:fu}]).

Evidence of this kind leaves two questions open.
The first is whether the splitting exists over \(\mathbb Q\), compatibly with the Galois action, and why.
Candelas et al.~[\ref{bib:candelas1912}] sought a geometric explanation, and questioned whether the proposed self-correspondence of the family fixing \(-1/7\) could induce the required self-map.
Blesse et al.~[\ref{bib:blesse}] draw attention to the Hulek--Verrill family among rank-two attractor candidates lacking an evident fiberwise symmetry, and McGovern~[\ref{bib:mcgovern}] asks for a geometric mechanism behind such splittings.
The second question is whether \(-1/7\) is the only smooth rational parameter at which the cohomology splits in a way compatible with the Galois action.
For one-parameter Calabi--Yau families that are not identically rank-two attractors, Candelas et al.~[\ref{bib:candelas1912}] suggested that rank-two attractor points are finite in number.

We answer the first question, and the second at the prime \(31\).
At \(\varphi=-1/7\) the middle cohomology splits over \(\mathbb Q\) into two orthogonal Hodge planes, and their Galois representations are those of the level-\(14\) newforms of weights $4$ and $2$, the second with a Tate twist (\resultref{thm:A}{Theorem}).
\ifDummiganIdentification This proves Dummigan's Conjecture~1.1~[\ref{bib:dummigan}] for this model.\fi{} \ifFuApplication It removes the conjectural modularity hypothesis in Fu's Theorem~1.2~[\ref{bib:fu}].\fi{} The splitting has a geometric origin: the proof transports a Hodge subvariation between distinct fibers and uses a transverse crossing of two curves in a two-parameter family of Hulek--Verrill threefolds (\resultref{prop:C}{Proposition}).
Relative to the three exact computations on which the rational splitting rests, the fibers at \(\varphi=33\pm8\sqrt{17}\) also split rationally into Hodge planes.
We then show that the splitting at \(-1/7\) is isolated at the prime \(31\) (\resultref{thm:B}{Theorem}).
At most one smooth \(31\)-adic parameter carries a Galois-stable splitting of this kind, so \(-1/7\) is the only one, and at every other smooth rational parameter the \(31\)-adic cohomology is absolutely irreducible under the absolute Galois group of \(\mathbb Q\).

\subsection{Conventions}\label{sec:rw-conventions}

We fix and clarify the conventions that follow in later texts: Galois groups and the realizations of the cohomology, the maps that compare the realizations, the normalization of traces, Tate twists and Hodge--Tate weights.

For a field \(K\) we write \(G_K\) for its absolute Galois group, so that \(G_{\mathbb Q}\) and \(G_{\mathbb Q_{31}}\) are the absolute Galois groups of \(\mathbb Q\) and \(\mathbb Q_{31}\).
All cohomology has rational coefficients unless a scalar extension is indicated.
For a variety \(Y\) over \(\mathbb Q\) we write \(H^3_B(Y)=H^3(Y(\mathbb C),\mathbb Q)\) for its Betti cohomology and \(H^3_\ell=H^3_{\mathrm{\acute et}}(Y_{\overline{\mathbb Q}},\mathbb Q_\ell)\) for its \(\ell\)-adic étale cohomology, with its action of \(G_{\mathbb Q}\).

Fix an embedding \(\overline{\mathbb Q}\hookrightarrow\mathbb C\), and let \(Z\) be a smooth proper variety over \(\mathbb Q\).
The comparison isomorphisms \(\mathrm{comp}_{\mathrm{dR},Z}:H^3_{\mathrm{dR}}(Z/\mathbb Q)\otimes\mathbb C\to H^3_B(Z(\mathbb C),\mathbb Q)\otimes\mathbb C\) and \(\mathrm{comp}_{\ell,Z}:H^3_{\mathrm{\acute et}}(Z_{\overline{\mathbb Q}},\mathbb Q_\ell)\to H^3_B(Z(\mathbb C),\mathbb Q)\otimes\mathbb Q_\ell\) are oriented into Betti cohomology.
We fix them here, along with the ordered residue form and the compact cup product in Section~\ref{sec:F2}, so that same compact cohomology and polarization are used throughout.

Trace maps in all realizations are normalized so that the fundamental class of a point has trace \(1\), compatibly with the Tate twist.
No scalar enters the pairing without being written out.
On a smooth proper complex \(n\)-fold, the degree-normalized de Rham trace equals \((2\pi i)^{-n}\) times topological integration, and a positive divisor class integrates to \(2\pi i\) over \(\mathbb P^1\).
Tate twists are kept through all residue and Gysin morphisms.

We use geometric Frobenius \(\operatorname{Frob}_p\), so that \(\chi_\ell(\operatorname{Frob}_p)=p^{-1}\) for the \(\ell\)-adic cyclotomic character \(\chi_\ell\), and normalize Hodge--Tate weights by \(\operatorname{HT}(\chi_\ell)=-1\).
With these conventions, the cohomological representation attached to a weight-\(k\) modular form has Hodge--Tate weights \(\{0,k-1\}\), and a Tate twist \((-1)\) increases each weight by \(1\).
The cup product on \(H^3_{\mathrm{\acute et}}\) takes values in \(\mathbb Q_\ell(-3)\).
For a newform \(h\) of weight \(k\), the \(\ell\)-adic representation \(\rho_{h,\ell}\) has good geometric Frobenius polynomial \(X^2-a_p(h)X+\epsilon_h(p)p^{k-1}\),
where \(\epsilon_h\) is the nebentypus of \(h\) (Section~\ref{sec:A5}), and newforms are named by their LMFDB labels~[\ref{bib:lmfdb}].

Throughout Part~I, \(\varphi\) denotes the fiber parameter and \(\ell\) specifies the \(\ell\)-adic coefficient field \(\mathbb Q_\ell\).
At the fixed fiber \(\varphi=-1/7\), the modular comparison is carried out at \(\ell=2\) across good Frobenius primes \(p\); for instance, the prime \(p=31\) appears there as a Frobenius prime at \(\ell=2\).

\phantomsection\label{sec:Lstatus-and-fixed-statements}In Part~II the prime \(31\) plays two roles.
We use \(\mathbb Q_{31}\)-coefficients for the étale cohomology, so the coefficient prime is \(\ell=31\).
In the local argument, \(\varphi\) ranges over the smooth parameters in \(\mathbb Q_{31}\), and \(G_{\mathbb Q_{31}}\) acts on \(H^3_{\mathrm{\acute et}}(Y_{\varphi,\overline{\mathbb Q}_{31}},\mathbb Q_{31})\).
The coefficient prime equals the residue characteristic \(p=31\), so we use \(p\)-adic Hodge theory for these local representations.
At smooth rational parameters we also use the action of \(G_{\mathbb Q}\) on \(H^3_{\mathrm{\acute et}}(Y_{\varphi,\overline{\mathbb Q}},\mathbb Q_{31})\).
Let \(P\) be the permutohedral fourfold of the \(A_4\) Weyl fan, with homogeneous torus coordinates \([x_1:\cdots:x_5]\) modulo common scaling.
For \(\varphi\in\mathbb Q_{31}\setminus\{0,1,1/9,1/25\}\), \(X_\varphi\) is the small resolution of Section~\ref{sec:F} of the closure in \(P\) of the hypersurface

\begin{equation}\label{eq:Ld1}
\begin{gathered}
g=(x_1+\cdots+x_5)(x_1^{-1}+\cdots+x_5^{-1})=1/\varphi.
\end{gathered}
\end{equation}

The Laurent polynomial \(g\) in~\eqref{eq:Ld1} is the polynomial \(g_0\) of Section~\ref{sec:F2}.
Let \(G\) be generated by the five-cycle of the coordinates and simultaneous inversion, and let \(q:X_\varphi\to Y_\varphi=X_\varphi/G\) be the quotient map of~\eqref{eq:Fd3}.
The marking of \(Y_\varphi\) is fixed in Section~\ref{sec:F2}; the parameter \(\varphi=-1/7\) corresponds to the coefficient vector \((1:1:1:1:1:-7)\).

For Part~II we fix, in the chart \(x_5=1\), the following forms and the derivation \(\theta\):

\begin{equation}\label{eq:L1}
\begin{gathered}
\eta=d\log x_1\wedge\cdots\wedge d\log x_4,\quad
f_\varphi=1-\varphi g,\quad \omega_X=\operatorname{Res}(\eta/f_\varphi),\quad
q^*\omega_Y=\omega_X,\quad\theta=\varphi\partial_\varphi.
\end{gathered}
\end{equation}

Thus the equation~\eqref{eq:Ld1} reads \(f_\varphi=0\), the form \(\omega_X\) is the local residue on \(X_\varphi\), and \(\omega_Y\) is the form on \(Y_\varphi\) that pulls back to \(\omega_X\) along \(q\).
We write \(\nabla\) for the Gauss--Manin connection and \(\nabla_\theta\) for its covariant derivative along \(\theta\); Section~\ref{sec:L2.2} constructs \(\nabla\) integrally.
Let \(Q\) denote the compact cup-product pairing (\(Q_X\) on \(X_\varphi\) and \(Q_Y\) on \(Y_\varphi\), as in~\eqref{eq:Fd6}).
The family of Section~\ref{sec:F1} has coefficient vector \((1,1,1,1,M,-s)\) on its smooth base \(S\) of~\eqref{eq:Gd2}.
Its special curve is \(\Gamma=S\cap\{(s+M)^2+64s=0\}\).
Here we use the same residue normalization on the symmetric line \(M=1\).
With \(s=-1/\varphi\), the residue form \(\Omega=\operatorname{Res}(\eta/(g+s))\) of Section~\ref{sec:F2} satisfies \(\Omega=-\varphi\omega_X\), as in~\eqref{eq:Md9}.

Throughout Part~II we put \(\Delta(\varphi)=(\varphi-1)(9\varphi-1)(25\varphi-1)\).
On a good residue disc (Section~\ref{sec:rw-discs}) both \(\varphi\) and \(\Delta(\varphi)\) are \(31\)-adic units (Section~\ref{sec:L2}).
The polynomial \(\Delta\) enters through the cup product: Section~\ref{sec:L1} computes \(Q_Y(\omega_Y,\nabla_\theta^3\omega_Y)=12/\Delta(\varphi)\).

The computations \resref{comp:C0}{C0}--\resref{comp:C11}{C11}, including \resref{comp:C1b}{C1b}, \resref{comp:C5a}{C5a} and \resref{comp:C10s}{C10s}, are exact finite calculations, which are presented with selected details in Appendices~\ref{sec:rw-appC} and~\ref{sec:V}.
Code and data too long to print are intended for release on GitHub repository.
An inference from matching Frobenius traces also requires the hypotheses of the comparison theorem used (the two Livn\'e comparisons~[\ref{bib:livne87}], whose hypotheses are checked in Sections~\ref{sec:A8} and~\ref{sec:A9}).%
\subsection{Proof outline}\label{sec:rw-proofs}

Part~I proves \resultref{thm:A}{Theorem} and \resultref{prop:C}{Proposition}, stated in Section~\ref{sec:F3}, and Part~II proves \resultref{thm:B}{Theorem}.

Section~\ref{sec:F} constructs the threefolds, fixes the marking and proves the bridge \resultref{lem:M1}{Lemma}, which relates the cohomology of \(Y_\varphi\) to that of its cover \(X_\varphi\).
We need this lemma because the decompositions are constructed on the cover and then descended to \(Y_\varphi\); Section~\ref{sec:G3} also proves that the Kodaira--Spencer map of the family is injective.

Part~I works on a two-parameter family of Hulek--Verrill threefolds \(X_{s,M}\) over a base \(S\) with coordinates \((s,M)\), defined in~\eqref{eq:Fd5}; the threefolds \(X_\varphi\) are its members over the symmetric line \(L=S\cap\{M=1\}\), with \(s=-1/\varphi\).
In this base, with \(u=s+M\), the special curve is \(\Gamma=S\cap\{u^2+64s=0\}\), the coordinate swap is \(\tau(s,M)=(-M,-s)\), and \(\Psi(s,M)=(64s/u^2,64M/u^2)\) is a rational map, which \resultref{prop:C}{Proposition} shows to be an involution of \(S\).

Write \(\Omega\) for the marked residue three-form of Section~\ref{sec:F2} and \(\nabla_m\) for Gauss--Manin covariant differentiation along \(d/dm\) on the special curve \(\Gamma\) of~\eqref{eq:Fd5}, parametrized by \(m=-M/s\).
Section~\ref{sec:G} supplies two tools that connect exact identities on a torus with compact cohomology: a criterion, in terms of the poles of its primitive, for lifting such an identity to compact cohomology (Section~\ref{sec:G2}),
and the expression of the cup product of \(\Omega\) with \(\nabla_m^3\Omega\) as a homogeneous toric residue, sign and scalar included (Section~\ref{sec:G4}), which Appendix~\ref{sec:rw-appA-cup} proves in Sections~\ref{sec:G4.2}--\ref{sec:G4.5}.

Section~\ref{sec:rw-variation} states three exact computations along the special curve \(\Gamma\) (Section~\ref{sec:G5}).
Computation \resref{comp:C1}{C1} gives a rational primitive for the six-form obtained by applying a fourth-order differential operator to the Cayley six-form.
Computation \resref{comp:C1b}{C1b} gives a gauge equivalence between that operator and the pullback of the Picard--Fuchs operator AESZ34 (entry~34 in the \emph{Tables of Calabi--Yau equations} of Almkvist et al., written out in~\eqref{eq:Gd63}).
Computation \resref{comp:C2}{C2} gives the toric residue that determines the compact cup pairing.
From these three computations, with Deligne's semisimplicity theorem~[\ref{bib:deligne71}] and the single Jordan block of the monodromy (Section~\ref{sec:rw-jordan}), the section builds the rational rank-four subvariation \(W\) spanned by \(\Omega\) and its first three covariant derivatives, and its orthogonal complement \(K\) (Sections~\ref{sec:G6}--\ref{sec:G7}).

The parameter \(\varphi=-1/7\) corresponds to the point \(b=(7,1)\) of the symmetric line \(L\).
The swap \(\tau\) sends \(b\) to the rational point \(\tau b=(-1,-7)\) of \(\Gamma\) (Section~\ref{sec:F3}).
Section~\ref{sec:rw-splitting} transports \((W,K)\) from \(\tau b\) to \(b\) with the graph correspondence \(J_b\) of \(\tau\) (Section~\ref{sec:G8}).
This proves the Betti splitting of \resultref{thm:A}{Theorem} relative to the three computations.
This existence proof works with the curve \(\tau(\Gamma)\) and we keep it separate from the crossing statement, to show what each input contributes.
The section then proves \resultref{prop:C}{Proposition} (Section~\ref{sec:G9}), by a direct computation on the base, with three inputs proved in Sections~\ref{sec:G3}, \ref{sec:G6}--\ref{sec:G7} and~\ref{sec:G8}.
It then proves the separate rational Betti Hodge splitting at the two quadratic fibers (Section~\ref{sec:G10}).

Section~\ref{sec:A} passes to \(\ell\)-adic cohomology.
Here \(U_\ell\) and \(E_\ell\) are the \(\ell\)-adic images of the Betti planes \(U_B\) of type \((3,0)+(0,3)\) and \(E_B\) of type \((2,1)+(1,2)\) in \resultref{thm:A}{Theorem}: the singular--étale comparison of Section~\ref{sec:rw-conventions} identifies them with \(U_B\otimes\mathbb Q_\ell\) and \(E_B\otimes\mathbb Q_\ell\).
They are nondegenerate \(G_{\mathbb Q}\)-stable planes at every prime \(\ell\) (Section~\ref{sec:A1}).
Strictness and the cup determinant give their Hodge--Tate weight pairs (Section~\ref{sec:A2}), and Section~\ref{sec:A4} applies the filtered relative comparison of Diao--Lan--Liu--Zhu~[\ref{bib:diao23}] to decide which plane carries which pair~\eqref{eq:A8prime}.

As specified in Section~\ref{sec:F3}, \(f_4\) and \(f_2\) are the newforms of level \(14\) and weights \(4\) and \(2\), with LMFDB labels \texttt{14.4.a.a} and \texttt{14.2.a.a}.
Section~\ref{sec:rw-modular} identifies the two planes with the representation of \(f_4\) and that of \(f_2\) twisted by \((-1)\), at every prime \(\ell\).
Pan's modularity theorem~[\ref{bib:pan22}], Beilinson's derived de Rham comparison~[\ref{bib:beilinson12}] and strong multiplicity one work together to attach newforms with rational Fourier coefficients to the planes (Section~\ref{sec:A5}).
The section then uses two comparisons by Livn\'e's criterion~[\ref{bib:livne87}] (Sections~\ref{sec:A6}--\ref{sec:A9}), one of them through the elliptic curve \(E_0\) of Section~\ref{sec:A7}.
It also uses finite computations such as \resref{comp:C7}{C7} to give modular Fourier coefficients.
The point counts of \resref{comp:C0}{C0} and \resref{comp:C3}{C3} give geometric Frobenius traces through \resultref{lem:M2}{Lemma}.

Appendix~\ref{sec:rw-appC} gives the details of computations \resref{comp:C0}{C0}, \resref{comp:C1}{C1}, \resref{comp:C3}{C3}, \resref{comp:C4}{C4} and \resref{comp:C5a}{C5a}.

\phantomsection\label{sec:rw-strategy}\label{sec:rw-discs}Part~II proves \resultref{thm:B}{Theorem}.
The idea of its local bound in part~(i), is to cover the \(31\)-adic parameter line by its \(32\) residue discs and to rule out a splitting on each disc, except possibly at one point of one disc.
The census of Section~\ref{sec:L6} goes through all \(32\) discs in this way (\resultref{res:rw-local-bound}{Proposition}).
The \(31\) finite residue classes and the class at infinity of \(\mathbb P^1(\mathbb F_{31})\) partition \(\mathbb P^1(\mathbb Q_{31})\) into these discs.
The disc of a finite class \(a\) consists of the parameters \(\varphi=a+31z\) with \(z\in\mathbb Z_{31}\), and the disc at infinity consists of those with \(1/\varphi\in 31\mathbb Z_{31}\).

The five boundary discs are the classes \(0\), \(1\), \(5\), \(7\) and \(\infty\).
They are the discs around the singular fibers, at \(\varphi\in\{0,1,1/9,1/25,\infty\}\), because the classes \(5\) and \(7\) are \(25^{-1}\) and \(9^{-1}\bmod 31\).
Each boundary disc, punctured at its singular fiber, still contains smooth \(\mathbb Q_{31}\)-fibers arbitrarily close to that fiber.
The other \(27\) classes are the good residue discs \(\varphi\in a+31\mathbb Z_{31}\) with \(a\notin\{0,1,5,7\}\bmod 31\).
Two of them, the classes \(20\) and \(28\), are nonordinary, and the remaining \(25\) are ordinary.
Ordinarity is read from the exact Newton polygon (Section~\ref{sec:L6}).

Each kind of disc has its own argument, and Section~\ref{sec:L4} proves four lemmas that say what a split would force on each kind.
On the five discs around the singular fibers, monodromy, the Hodge filtration and Frobenius slopes rule out a splitting outright (\resultref{lem:L4}{Lemma}).
On the two nonordinary discs, the characteristic polynomial of Frobenius leaves at most two candidate planes, and each is tested against the Hodge line (Lemmas~\resultnum{lem:L2} and~\resultnum{lem:L3}).
On an ordinary disc, the Hodge line, written in a frame of Frobenius eigenvectors, gives two power series \(\mathcal F\) and \(\mathcal G\) that a split forces to vanish: one fixes the candidate point and the other tests it (\resultref{lem:L1}{Lemma}).

The sections after the lemmas supply what the lemmas need on each disc.
We normalize the compact cup product by localization on the smooth Cayley sixfold (Section~\ref{sec:L1}, computation \resref{comp:C11}{C11}).
We then establish the integral crystalline and log-crystalline comparisons across good and boundary residue discs (Sections~\ref{sec:L2} and~\ref{sec:L5}).
Between these two, Section~\ref{sec:L3} determines how many \(31\)-adic digits of the computed quantities are correct on a good disc.
We combine these with the exact finite computations \resref{comp:C8}{C8}, \resref{comp:C9}{C9}, \resref{comp:C10}{C10}, \resref{comp:C10s}{C10s} and \resref{comp:C11}{C11} described in Appendix~\ref{sec:V}; \resref{comp:C10s}{C10s} checks the fourth-order scalar rational primitive used in Section~\ref{sec:L3}.
Each computation verifies its stated defining equalities, and the exclusion argument also needs the whole-disc estimates and the geometric comparison hypotheses in Sections~\ref{sec:L4}--\ref{sec:L5}.

Section~\ref{sec:L5} excludes all five boundary discs, with integral models near \(\varphi=0\) and \(\varphi=\infty\) and at the three conifolds \(\varphi\in\{1,1/9,1/25\}\) (Section~\ref{sec:rw-split-boundary}) that supply the data for the boundary criteria of \resultref{lem:L4}{Lemma}.

We write \(v_{31}\) for the \(31\)-adic valuation, and \(\mathcal G_Q\) for the second obstruction \(\mathcal G\) in the normalization of the compact cup product \(Q\) (Section~\ref{sec:rw-census-proof}).
The census of Section~\ref{sec:L6}, with computations \resref{comp:C8}{C8}, \resref{comp:C9}{C9} and \resref{comp:C10}{C10}, leaves only residue class \(22\), where the unique zero \(z_*\) of \(\mathcal F\) gives the necessary congruence \(\varphi=22+31z_*\equiv-1/7\pmod{31^4}\) for a splitting parameter.
In the compact cup normalization the second obstruction satisfies \(v_{31}(\mathcal G_Q(z_*))\ge4\), so it does not exclude this disc; this proves part~(i) of \resultref{thm:B}{Theorem}.

Let \(S_{\mathrm{loc}}(31)\) denote the smooth \(\varphi\in\mathbb Q_{31}\) for which the third \(31\)-adic étale cohomology of \(Y_\varphi\) splits into nondegenerate cup-orthogonal \(G_{\mathbb Q_{31}}\)-stable planes of Hodge--Tate weights \(\{0,3\}\) and \(\{1,2\}\). The local bound \(|S_{\mathrm{loc}}(31)|\le 1\) is proved in Section~\ref{sec:L6}, before global membership at \(\varphi=-1/7\) is invoked in Section~\ref{sec:L7}.
This order matters.
The census uses no membership input: it does not assume that \(S_{\mathrm{loc}}(31)\) is nonempty.
Finite \(31\)-adic precision supplies only the necessary congruence \(\varphi\equiv -1/7\pmod{31^4}\), not existence, so the census alone cannot place \(-1/7\) in \(S_{\mathrm{loc}}(31)\).
That step uses Part~I.
Section~\ref{sec:rw-membership} completes the proof.
Only now do we use the fact that the fiber at \(-1/7\) splits: \resultref{prop:L5}{Proposition} imports the \(G_{\mathbb Q}\)-stable \(31\)-adic splitting at \(\varphi=-1/7\) from \resultref{thm:A}{Theorem}, without the filtered relative comparison of Diao--Lan--Liu--Zhu~[\ref{bib:diao23}] used in Part~I or modular-form labels;
restricting it to \(G_{\mathbb Q_{31}}\) places \(-1/7\) in \(S_{\mathrm{loc}}(31)\), and this proves (ii) (Section~\ref{sec:L7}).
\resultref{prop:L6}{Proposition} then proves (iii) by combining the global exclusion of (ii) with purity of weight \(3\) and the classification of de Rham characters of \(G_{\mathbb Q}\) (Section~\ref{sec:L8}).

Section~\ref{sec:rw-conclusion} discusses the questions that the results leave open, and Appendix~\ref{sec:rw-comparison} discusses the choice of model.

\section{Main results}\label{sec:rw-main}

We now state the main results of the paper, which are proved in Parts~I and~II.

\subsection{The splitting at \texorpdfstring{\(-1/7\)}{-1/7}}\label{sec:F3}\label{sec:rw-crossing}

This subsection states the first main result, \resultref{thm:A}{Theorem}, and the crossing result, \resultref{prop:C}{Proposition}, which shows where the splitting comes from.
Part~I proves them.

Let \(P\) be the permutohedral fourfold, the smooth projective toric fourfold over \(\mathbb Q\) of the Weyl fan of \(A_4\), with homogeneous torus coordinates \([x_1:\cdots:x_5]\) modulo common scaling.
For \(\varphi\in\mathbb P^1\setminus\{0,1,1/9,1/25,\infty\}\), the closure in \(P\) of the symmetric Hulek--Verrill hypersurface \(\varphi(\sum_{i=1}^5 x_i)(\sum_{i=1}^5 x_i^{-1})=1\) has nodes on the toric boundary, which Hulek and Verrill~[\ref{bib:hulek}] resolve by blowing up ten surfaces through them; we write \(X_\varphi\) for this small resolution.
The group \(G\cong C_5\times C_2\) generated by the five-cycle \(c=(12345)\) of the coordinates and the simultaneous inversion \(\iota\) acts on \(X_\varphi\).
This group acts freely, and the quotient \(Y_\varphi=X_\varphi/G\) is smooth and projective; we call these \(\varphi\) the smooth parameters.
These are the Hulek--Verrill quotients.
Their middle cohomology \(H^3(Y_\varphi)\) has rank four, with Hodge numbers \((1,1,1,1)\).
We regard \(Y_\varphi\) as marked by three data: the parameter \(\varphi\), a holomorphic three-form defined as an ordered residue, and the compact cup product.
Section~\ref{sec:F} gives the construction in full, and Section~\ref{sec:F2} fixes the marking.

The statement uses the conventions of Section~\ref{sec:rw-conventions} and the following notation.
For a newform \(h\), \(\rho_{h,\ell}\) is its \(\ell\)-adic Galois representation, and \(f_4\) and \(f_2\) are the newforms of level \(14\) and weights \(4\) and \(2\) with labels \texttt{14.4.a.a} and \texttt{14.2.a.a} in the L-functions and modular forms database (LMFDB)~[\ref{bib:lmfdb}].
The graph correspondence comes from the coordinate transposition between fibers that induces \(\tau(s,M)=(-M,-s)\) on the two-parameter base (Section~\ref{sec:G8}).

\begin{theorem}\label{thm:A} At \(\varphi=-1/7\), \(H^3_B(Y_{-1/7})=U_B \perp E_B\) over \(\mathbb Q\), where \(U_B\) and \(E_B\) have Hodge types \((3,0)+(0,3)\) and \((2,1)+(1,2)\).
For every prime \(\ell\), the étale representation \(H^3_{\mathrm{\acute et}}(Y_{-1/7,\overline{\mathbb Q}},\mathbb Q_\ell)\) decomposes into nondegenerate \(G_{\mathbb Q}\)-stable planes of Hodge--Tate weights \(\{0,3\}\) and \(\{1,2\}\).
The graph and singular--étale comparison give \(U_\ell\) and \(E_\ell\) as the images of \(U_B\) and \(E_B\).
Their Hodge--Tate weights are \(\{0,3\}\) and \(\{1,2\}\), respectively, and there are modular isomorphisms

\begin{equation}\label{eq:Fd4}
\begin{gathered}
U_\ell\cong\rho_{f_4,\ell},\\
E_\ell\cong\rho_{f_2,\ell}(-1),\qquad H^3_\ell=U_\ell\perp E_\ell.
\end{gathered}
\end{equation}
\end{theorem}

Section~\ref{sec:A4} assigns these weights to \(U_\ell\) and \(E_\ell\) using the filtered relative comparison of Diao--Lan--Liu--Zhu~[\ref{bib:diao23}].

The middle cohomology of \(Y_{-1/7}\) thus splits over \(\mathbb Q\) into two orthogonal planes, and the holomorphic three-form lies in the complexification of the first.
Their \(\ell\)-adic realizations are Galois stable and carry the level-\(14\) newforms of weights four and two, the second after a Tate twist.

\resultref{thm:A}{Theorem} specifies no integral lattice, canonical intertwiner or algebraic correspondence realizing the modular isomorphisms.
Nor does this paper make any claim regarding a physical compactification, or about good reduction at \(3\) or \(5\) (Section~\ref{sec:Aintegral-good-model-and-ramification} gives a smooth proper model away from \(2,3,5,7\)).

The splitting at \(-1/7\) has a geometric origin.
To describe it, we place the covers \(X_\varphi\) in a two-parameter family of Hulek--Verrill threefolds and name the curves of its base that matter.

Put \(a=(1,1,1,1,M,-s)\), and let \(X_{s,M}\) be the small resolution \(X_a\) of the closure of \((\sum_{i=1}^5x_i)(\sum_{i=1}^5a_i/x_i)=a_6\) (Section~\ref{sec:F1}).
On the line \(M=1\) the equation is symmetric in the five coordinates, and \(X_{s,1}\) is the cover \(X_\varphi\) of \(Y_\varphi\) with \(\varphi=-1/s\).
So the parameter \(\varphi=-1/7\) is the point \((s,M)=(7,1)\) of the base.
We use the coordinates \((s,M)\) and set

\begin{equation}\label{eq:Fd5}
\begin{gathered}
u=s+M,\quad D_2=(u+4)^2-16M,\quad D_4=(u+16)^2-64M,\\
S=\{sMuD_2D_4\ne0\},\quad\Psi(s,M)=(64s/u^2,64M/u^2),\\
L=S\cap\{M=1\},\qquad\Gamma=S\cap\{u^2+64s=0\}.
\end{gathered}
\end{equation}

\begin{figure}[ht]
\centering
\begin{tikzpicture}[>=Stealth,line cap=round]
\draw[->,gray] (-2.8,0) -- (5.6,0) node[right,black] {\(s\)};
\draw[->,gray] (0,-4.5) -- (0,2.5) node[above,black] {\(M\)};
\draw[thick] (2.1,1) -- (5.2,1) node[right] {\(L\)};
\draw[thick,blue!60!black] plot[smooth] coordinates {(1.0,0.32) (2.1,0.62) (3.2,1) (4.2,1.42) (4.9,1.82)} node[right] {\(\Psi(L)\)};
\draw[thick,red!60!black] plot[smooth] coordinates {(-0.25,-1.15) (-0.45,-1.95) (-0.8,-3) (-1.25,-3.95)} node[left] {\(\Gamma\)};
\fill (3.2,1) circle (2pt);
\node[above left] at (3.2,1) {\(b=(7,1)\)};
\fill (-0.8,-3) circle (2pt);
\node[left] at (-0.85,-3) {\(\tau b=(-1,-7)\)};
\draw[->,dashed] (-0.6,-3.05) to[bend right=30] node[pos=0.55,below right] {\(\tau\)} (3.15,0.85);
\end{tikzpicture}
\caption{The two-parameter base \(S\) in the coordinates \((s,M)\), schematic, not to scale; only short arcs of the curves are drawn. The symmetric line \(L\) and its image \(\Psi(L)\) cross transversely at \(b=(7,1)\), the point \(\varphi=-1/7\); the swap \(\tau\) carries \(\Gamma\) to \(\Psi(L)\) and \(\tau b=(-1,-7)\) to \(b\).}
\label{fig:rw-base}
\end{figure}
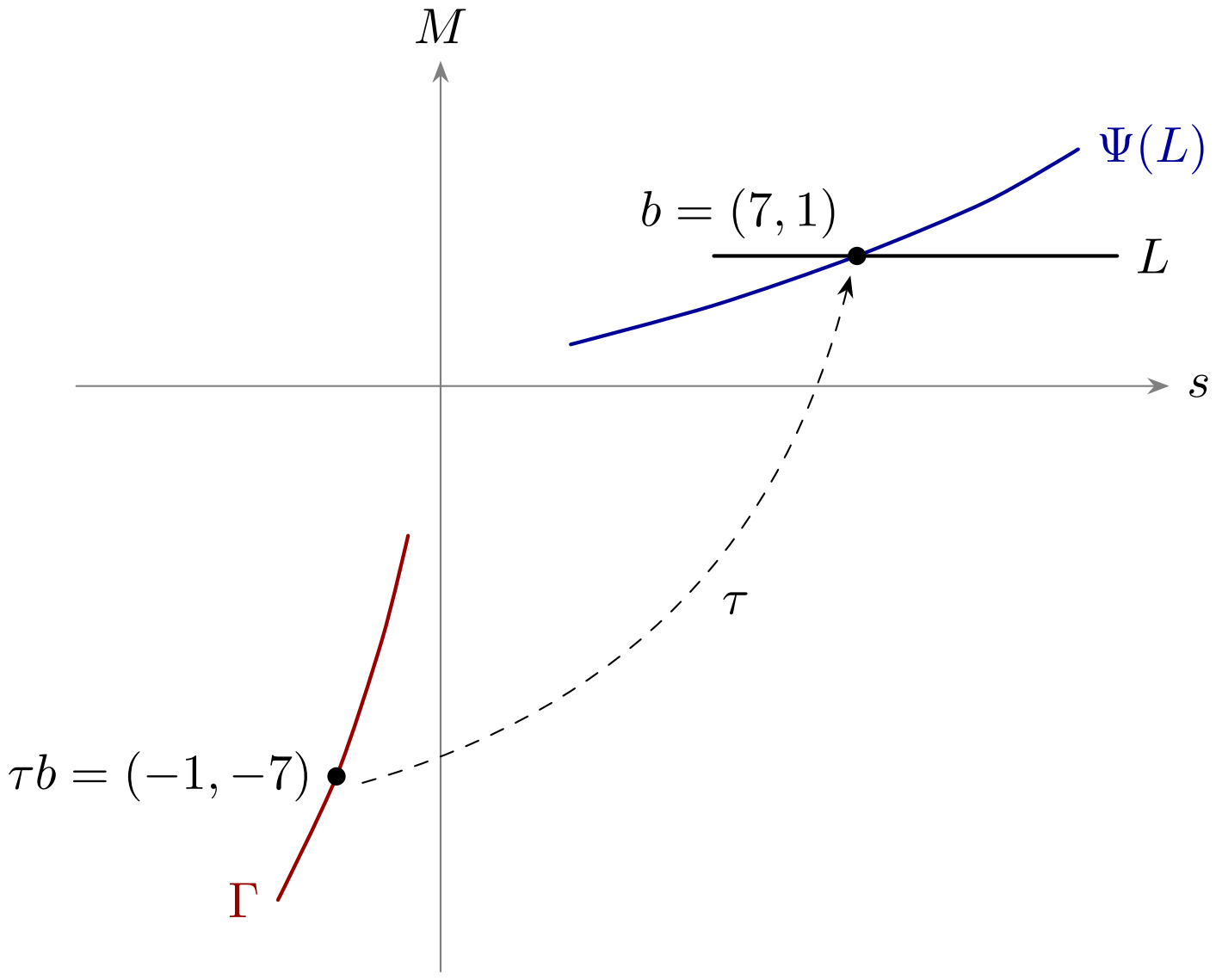

The open set \(S\) is the locus where all six coefficients are nonzero and no torus node appears, so it is a smooth base for the compact family of the \(X_{s,M}\).
The curve \(L\) is the symmetric line, and \(\Gamma\) is the special curve along which we construct a rank-four piece of the cohomology; it is parametrized by \(m=-M/s\) as \(\gamma(m)\) (Section~\ref{sec:G5}).
One more map of the base enters: the coordinate swap \(\tau(s,M)=(-M,-s)\), which carries \(\Gamma\) to \(\Psi(L)\).
We write \(b=(7,1)\) for the point of \(L\) at \(\varphi=-1/7\), and \(\tau b\) for its image \(\tau(b)\); then \(\tau b=(-1,-7)=\gamma(-7)\in\Gamma(\mathbb Q)\) is a rational point of \(\Gamma\).
Figure~\ref{fig:rw-base} shows these objects.

In the statement below, \(u'\), \(D_2'\) and \(D_4'\) are \(u\), \(D_2\) and \(D_4\) evaluated at \(\Psi(s,M)\).

\begin{proposition}[crossing and rational Hodge consequence]\label{prop:C} In the notation of~\eqref{eq:Fd5}, the rational map \(\Psi\) is an involution of \(S\), with \(u'=64/u\), \(D_2'=16D_4/u^2\) and \(D_4'=256D_2/u^2\), and \(\Psi(L)=S\cap \{u^2-64M=0\}\).
The point \((7,1)\) is the only point of \(S\) where \(L\) meets \(\Psi(L)\), and \(L\) and \(\Psi(L)\) meet there transversely.
The crossing yields the rational Betti Hodge decomposition at \((7,1)\) once three inputs are added: the compact rank-four subvariation along \(\Gamma\), with its rational descent and polarization; the graph isometry over \(\tau(\Gamma)=\Psi(L)\); and injectivity of the Kodaira--Spencer map on \(S\).
\end{proposition}

The point of \resultref{prop:C}{Proposition} is that the parameter \(\varphi=-1/7\) sits where two curves in the base cross.
The separate rational Betti Hodge splitting at the two quadratic fibers \(\varphi=33\pm 8\sqrt{17}\) on the smooth open holds relative to the exact computations \resref{comp:C1}{C1}, \resref{comp:C1b}{C1b} and \resref{comp:C2}{C2}, as explained in Section~\ref{sec:G10}, without Galois-stability or modular-form assertions.
\subsection{Uniqueness at the prime \texorpdfstring{\(31\)}{31}}\label{sec:Lmain}\label{sec:L}

We now turn to the second question.
Part~II addresses the converse question over \(\mathbb Q_{31}\) and \(\mathbb Q\): which other smooth fibers have such a Galois-stable splitting?
Its answer is \resultref{thm:B}{Theorem}, which this subsection states and explains, with the conventions of Section~\ref{sec:rw-conventions}.
The proof occupies Part~II.
Part (i) concerns all smooth parameters in \(\mathbb Q_{31}\) together, and the splitting theorem of Part~I, \resultref{thm:A}{Theorem}, enters only from part (ii) on.

For a smooth parameter \(\varphi\in\mathbb Q_{31}\), we write
\(H^3_{\mathrm{\acute et}}(Y_{\varphi,\overline{\mathbb Q}_{31}},\mathbb Q_{31})\)
for the third étale cohomology of
\(Y_\varphi\times_{\mathbb Q_{31}}\overline{\mathbb Q}_{31}\)
with \(\mathbb Q_{31}\)-coefficients and its natural \(G_{\mathbb Q_{31}}\)-action.
Two planes are cup-orthogonal if their mutual cup products vanish,
and a plane is nondegenerate if its restricted cup pairing has zero radical.

\begin{theorem}\label{thm:B} Let \(S_{\mathrm{loc}}(31)\) denote the set of smooth parameters \(\varphi\in\mathbb Q_{31}\) for which \(H^3_{\mathrm{\acute et}}(Y_{\varphi,\overline{\mathbb Q}_{31}},\mathbb Q_{31})\) admits a \(G_{\mathbb Q_{31}}\)-stable cup-orthogonal decomposition into nondegenerate planes of Hodge--Tate weights \(\{0,3\}\) and \(\{1,2\}\).
\begin{enumerate}[label=(\roman*)]
\item Without assuming that \(S_{\mathrm{loc}}(31)\) is nonempty, \(S_{\mathrm{loc}}(31)\) contains at most one element, and any \(\varphi\in S_{\mathrm{loc}}(31)\) satisfies \(\varphi\equiv -1/7\pmod{31^4}\).
\item Under the global splitting of \resultref{thm:A}{Theorem} at \(\ell=31\), \(S_{\mathrm{loc}}(31)=\{-1/7\}\), and no smooth rational parameter \(\varphi\in\mathbb Q\setminus\{-1/7\}\) of any height admits the corresponding \(G_{\mathbb Q}\)-stable splitting.
\item \(H^3_{\mathrm{\acute et}}(Y_{\varphi,\overline{\mathbb Q}},\mathbb Q_{31})\) is absolutely irreducible as a \(G_{\mathbb Q}\)-representation at every smooth rational parameter \(\varphi\ne -1/7\) (without asserting local \(G_{\mathbb Q_{31}}\)-irreducibility).
\end{enumerate}
\end{theorem}

The local bound (i), proved without the global splitting at \(-1/7\), leaves room for at most one parameter.
The splitting imported from Part~I fills that room, so no other smooth rational parameter has a \(G_{\mathbb Q}\)-stable splitting of this kind.
A geometric rank-one character here is a continuous character \(G_{\mathbb Q}\to\mathbb E^\times\), for a finite extension \(\mathbb E/\mathbb Q_{31}\), that is unramified outside finitely many primes and de Rham at \(31\).
The classification of geometric rank-one characters then turns this exclusion into (iii).

The local bound rests on exact finite computer calculations, described in Appendix~\ref{sec:V} and where they are used.

These statements say nothing about nonarithmetic Hodge splittings in complex fibers, including rational Betti splittings without Galois stability.
Part (iii) concerns the global \(G_{\mathbb Q}\)-representation at the coefficient prime \(31\).
It is neither a local \(G_{\mathbb Q_{31}}\)-statement nor an assertion for all \(\ell\).
\part{Rational splitting and the crossing}
\section{The threefolds}\label{sec:F}

In this section we construct the threefolds that the rest of the paper studies and fix how they are marked.
Following Hulek and Verrill~[\ref{bib:hulek}], we build threefolds \(X_a\) by blowing up hypersurfaces in a toric fourfold, the permutohedral fourfold of the \(A_4\) Weyl fan, and we let the coefficients \(a\) vary over a two-parameter base \(S\).
On the line \(L\subset S\) where the equation is symmetric in the five coordinates, a group \(G=\langle(12345),\iota\rangle\cong C_5\times C_2\) of order ten, generated by the cyclic permutation of the coordinates and simultaneous inversion \(\iota\), acts, and we take the quotients \(Y_\varphi\) of these symmetric members by \(G\).
The two-parameter family is there because the splitting at \(\varphi=-1/7\) sits where two curves in the base cross (\resultref{prop:C}{Proposition}); the quotients \(Y_\varphi\) are the threefolds of the main results.

Section~\ref{sec:F1} constructs the smooth projective family over \(S\).
Section~\ref{sec:F2} defines \(Y_\varphi\), states how the cohomology of \(Y_\varphi\) sits inside that of its cover \(X\) (the transfer formulas~\eqref{eq:Gd5} of \resultref{lem:M1}{Lemma}), and fixes the marked holomorphic three-form.
Section~\ref{sec:M} proves \resultref{lem:M1}{Lemma}, and Section~\ref{sec:G3} proves that the Kodaira--Spencer map of the family is injective and computes the Hodge numbers of the invariant cohomology.
We work on the cover and descend to \(Y_\varphi\) through \resultref{lem:M1}{Lemma}.
Section~\ref{sec:G8} uses~\eqref{eq:Gd5} to descend the rational splitting to \(Y_{-1/7}\), and Sections~\ref{sec:L1} and~\ref{sec:L5} use it to pass from computations on the cover \(X_\varphi\) to \(Y_\varphi\).
The finite-field point counts of computations \resref{comp:C0}{C0} and \resref{comp:C3}{C3} are attached to the cohomology of \(Y_\varphi\) later, by the Lefschetz trace formula in \resultref{lem:M2}{Lemma}, which Section~\ref{sec:A7} uses.

\subsection{The toric fourfold and the two-parameter family}\label{sec:F1}

We first build the threefold \(X_a\) for a general vector \(a\) of six coefficients, and then restrict \(a\) to a two-parameter family.

Let \(P\) be the permutohedral fourfold: the split smooth projective toric fourfold over \(\mathbb Q\) whose fan is the \(A_4\) Weyl fan, with torus cocharacter lattice \(\mathbb Z^5/\mathbb Z(1,1,1,1,1)\).
We use homogeneous torus coordinates \([x_1:\cdots:x_5]\) on \(P\), taken modulo simultaneous scaling.
Its rays correspond to nonempty proper subsets of \(\{1,2,3,4,5\}\), and its cones to strict chains of such subsets.
For \(a=(a_1,\ldots,a_6)\), let \(Z_a\) denote the closure in \(P\) of

\begin{equation}\label{eq:Fd1}
\begin{gathered}
\left(\sum_{i=1}^5x_i\right)\left(\sum_{i=1}^5\frac{a_i}{x_i}\right)=a_6.
\end{gathered}
\end{equation}

\addtocounter{equation}{-1}\refstepcounter{equation}\label{eq:Gd1}%
Common nonzero scaling of the six coefficients multiplies both sides of~\eqref{eq:Fd1} by the same scalar, so we also write the parameter as \((a_1:\cdots:a_6)\).
A permutation \(\sigma\) of \(\{1,\ldots,5\}\) gives an affine chart of \(P\), the permutation chart \(\sigma\), with coordinates \(x_{\sigma(j)}/x_{\sigma(j+1)}\) for \(1\le j\le4\), which we write \(x_\sigma,y_\sigma,z_\sigma,w_\sigma\) in this order; the toric divisor of the subset \(\{\sigma(1),\ldots,\sigma(j)\}\) is the vanishing of the \(j\)-th of them.
The closure \(Z_a\) has nodes on the toric boundary, which we resolve by blowing up ten surfaces through them.
For each two-element subset \(ij\in\{12,13,14,15,23,24,25,34,35,45\}\), take the negative surface \(\mathcal S^-_{a,ij}\) of Hulek--Verrill's Definition~3.15~[\ref{bib:hulek}]: in any permutation chart \(\sigma\) in which the corresponding ray divisor is \(y_\sigma=0\), that is, \(\{\sigma(1),\sigma(2)\}=\{i,j\}\), it is cut out by

\begin{equation}\label{eq:Fd2}
\begin{gathered}
a_{\sigma(1)}+a_{\sigma(2)}x_\sigma=y_\sigma=0.
\end{gathered}
\end{equation}

In such a chart, with ray divisor \(y_\sigma=0\), its ideal is \((a_{\sigma(1)}+a_{\sigma(2)}x_\sigma,y_\sigma)\).
By Lemma~3.16 of Hulek--Verrill~[\ref{bib:hulek}], this subscheme does not depend on the choice among the six charts for each fixed ordering of \(i,j\); the ten surfaces are smooth, pairwise disjoint and defined over \(\mathbb Q\); and each contains three of the thirty boundary nodes.
Write \(I\) for the product of their ideal sheaves and set \(X_a=\operatorname{Bl}_I Z_a\) (Definition~3.18 of Hulek--Verrill~[\ref{bib:hulek}]).
No further choice is involved, either of small resolution or of ruling.
Thus \(X_a\) is the small resolution of the thirty boundary nodes along the ten negative surfaces.

By Proposition~3.19 of Hulek--Verrill~[\ref{bib:hulek}], \(X_a\) is smooth and projective whenever all six coefficients are nonzero and \(Z_a\) has no torus node, that is, no node in the torus of \(P\).
By Lemma~3.7 of Hulek--Verrill~[\ref{bib:hulek}], the condition on torus nodes excludes \(a_6=(\sum_{i=1}^5 \varepsilon_i \sqrt{a_i})^2\) for \(\varepsilon_i\in\{\pm 1\}\).

The blowup \(X_a=\operatorname{Bl}_I Z_a\) works relatively over the coefficient base, and not just fiber by fiber.
At each boundary node, choose étale coordinates \(U,V,y,R\) in which the equation is \(UV=yR\) and the center ideal is \((U,y)\).
The blowup charts \(y=U\xi,V=\xi R\) and \(U=yt,R=tV\) remain smooth across the open base, so they define a smooth projective morphism rather than isolated fibers.
The proof of \resultref{lem:M1}{Lemma} in Section~\ref{sec:M} writes these coordinates down to check that inversion lifts,
and Section~\ref{sec:Aintegral-good-model-and-ramification} uses the same charts over \(\mathbb Z[1/210]\).

We now restrict to a two-parameter family of coefficients.
From here on we often leave the range \(i=1,\ldots,5\) of the sums implicit.
Put \(a=(1,1,1,1,M,-s)\) and \(u=s+M\), and set

\begin{equation}\label{eq:Gd2}
\begin{gathered}
D_2=(u+4)^2-16M,\qquad D_4=(u+16)^2-64M,\\
S=\{sMuD_2D_4\ne0\},\qquad L=S\cap\{M=1\}.
\end{gathered}
\end{equation}

\addtocounter{equation}{-1}\refstepcounter{equation}\label{eq:Ad3}%
For \((s,M)\in S\) we write \(X_{s,M}\) for \(X_a\) with \(a=(1,1,1,1,M,-s)\).
Put \(k=\varepsilon_1+\cdots+\varepsilon_4\), where each \(\varepsilon_i\in\{-1,1\}\).
Since the signed sums of the first four square roots take the values \(0,\pm 2,\pm 4\), the torus-node equations \(-s=(k\pm \sqrt{M})^2\) are given by \(u=0\), \(D_2=0\) or \(D_4=0\).
So \(S\) is the locus where all six coefficients are nonzero and no torus node appears, and hence a smooth coefficient open base for the compact family \(X_S\to S\).

On the line \(M=1\) the equation is symmetric in the five coordinates.
We call \(L\) the symmetric smooth open locus, and on it we use the fiber parameter \(\varphi=-1/s\).
Along \(M=1\), the points \(s=0,-1,-9,-25\) are excluded, so in terms of \(\varphi\) the locus \(L\) is \(\mathbb P^1\setminus\{0,1,1/9,1/25,\infty\}\).
For \(\varphi\) in this locus we put \(X=X_\varphi\), the symmetric member \(X_{s,1}\) with \(s=-1/\varphi\).
At \(s=7\), that is \(\varphi=-1/7\), \(X\) is the small resolution at \(a=(1:1:1:1:1:-7)\).

\subsection{The quotient \texorpdfstring{\(Y_\varphi\)}{Y}, its marking and the bridge to the cover}\label{sec:F2}\label{sec:G1}\label{sec:Mbridge}

On the symmetric line a group of order ten acts on \(X\).
We now divide by it, state how the cohomology of the quotient sits inside that of its cover, and fix the data that mark the quotient: the parameter, a holomorphic three-form, and the cup product.

Let \(c=(12345)\) be the cyclic permutation of the five coordinates, and let \(\iota:[x_i]\mapsto [1/x_i]\) be simultaneous inversion.
Coordinate permutations permute the ten blowup centers and therefore lift to \(X\), and inversion lifts as well (Section~\ref{sec:M}).
On the symmetric smooth open locus define

\begin{equation}\label{eq:Fd3}
\begin{gathered}
Y_\varphi:=X_\varphi/G,\qquad G=\langle c,\iota\rangle\cong C_5\times C_2.
\end{gathered}
\end{equation}

\addtocounter{equation}{-1}\refstepcounter{equation}\label{eq:Gd3}%
We write \(q:X\to Y_\varphi\) for the quotient map.
\resultref{lem:M1}{Lemma} below shows that \(G\) acts freely on \(X\), so that the quotient \(Y_\varphi=X_\varphi/G\) exists and is smooth and projective.

To compare the cohomology of \(Y_\varphi\) with that of \(X\), we use the symmetric group \(\mathfrak S_5\), which acts on \(X\) by permuting the coordinates.
Let \(e_5=\frac{1}{120}\sum_{\sigma \in \mathfrak S_5}\operatorname{sign}_5(\sigma)\sigma^*\).
Thus \(e_5\) projects onto the part of \(H^3(X)\) on which \(\mathfrak S_5\) acts by the sign character.
We write \(Q_X\) and \(Q_Y\) for the compact cup pairings on \(H^3(X)\) and \(H^3(Y_\varphi)\), and \(q_*\) for pushforward along \(q\).

\begin{lemma}[bridge]\label{lem:M1} Let \(K\) be a field containing \(\mathbb Q\), let \(\varphi\in L(K)\) be a \(K\)-point of the symmetric smooth open locus, and put \(Y=Y_\varphi\).
Then \(G\) acts freely on \(X\), the quotient \(Y_\varphi=X/G\) exists as a scheme and is smooth and projective over \(K\), and \(q:X\to Y_\varphi\) is finite étale of degree ten.
Quotient pullback gives

\begin{equation}\label{eq:Fd6}
\begin{gathered}
q^*:H^3(Y)\xrightarrow{\sim}H^3(X)^G=e_5H^3(X),\\
q_*q^*=10\,\mathrm{id},\qquad q^*q_*=\sum_{h\in G}h^*,\\
Q_X(q^*\alpha,q^*\beta)=10Q_Y(\alpha,\beta).
\end{gathered}
\end{equation}

\addtocounter{equation}{-1}\refstepcounter{equation}\label{eq:Md1}\label{eq:Gd5}%
On a complex realization of the fiber over \(\mathbb Q(\varphi)\), these morphisms commute with the comparison isomorphisms.
On geometric étale cohomology over \(K\), they commute with the action of \(G_K\); for \(\varphi\in L(\mathbb Q)\) this is the action of \(G_{\mathbb Q}\).\end{lemma}

We prove \resultref{lem:M1}{Lemma} in Section~\ref{sec:M}.
The quotient family and its degree-ten finite étale cover are defined over the base \(L\), which is defined over \(\mathbb Q\); so for \(\varphi\in L(K)\) the fiber \(X_\varphi\), the quotient \(Y_\varphi\) and \(q\) are defined over \(K\).
By the lemma, a class in \(H^3(X)\) is \(G\)-invariant exactly when \(\mathfrak S_5\) acts on it by the sign character, and pullback identifies \(H^3(Y_\varphi)\) with these classes.
On \(e_5 H^3(X)\), the inverse of \(q^*\) is \(\frac{1}{10}q_*\), and the same factor \(10\) relates the compact cup pairings on \(X\) and \(Y_\varphi\).
So we may work on the cover \(X\) throughout.

The marking of \(Y_\varphi\) consists of three data: the parameter \(\varphi=-1/s\), the ordered residue gauge fixed below (the choice of a particular generator of the holomorphic three-form line), and the compact cup product.
Write \(H^3\) for \(H^3(Y_\varphi)\), identified via pullback with \(e_5 H^3(X)\).

Next we fix the holomorphic three-form of the marking.
It is a residue, and the order of the factors below determines its sign.
Set \(g_0=(\sum_{i=1}^5 x_i)(\sum_{i=1}^5 1/x_i)\).
On the chart \(x_5=1\), fix the ordered logarithmic four-form

\begin{equation}\label{eq:Md8}
\begin{gathered}
\eta=d\log(x_1/x_5)\wedge d\log(x_2/x_5)\wedge\\
d\log(x_3/x_5)\wedge d\log(x_4/x_5).
\end{gathered}
\end{equation}

We define \(\Omega=\operatorname{Res}(\eta/(g_0+s))\), using the residue convention transported through the Cayley hypersurface (a smooth auxiliary fivefold built in Section~\ref{sec:rw-cayley}) in Sections~\ref{sec:G2} and~\ref{sec:G4.5}.
When the five coordinates are written \(\xi_0,\ldots,\xi_4\) (the same five homogeneous coordinates numbered from zero), we use the order-preserving relabeling \(x_i=\xi_{i-1}\), which introduces no permutation sign.
Then

\begin{equation}\label{eq:Md9}
\begin{gathered}
g_0+s=s(1-\varphi g_0),\qquad\Omega=s^{-1}\operatorname{Res}\frac{\eta}{1-\varphi g_0}=-\varphi\omega_X.
\end{gathered}
\end{equation}

Here \(\omega_X=\operatorname{Res}(\eta/(1-\varphi g_0))\).
Both generators fix \(g_0\).
On the rank-four character lattice the five-cycle has determinant \(+1\), and inversion acts as minus the identity, also of determinant \(+1\).
Thus both preserve the ordered form \(\eta\) and its residue.
The form \(\Omega\) is \(G\)-invariant and descends to \(Y_\varphi\) (Section~\ref{sec:M}); we write \(\omega_Y\) for the descent of \(\omega_X\), so that \(q^*\omega_Y=\omega_X\).

We also mark the holomorphic three-form of the whole family \(X_S\to S\); on \(L\) it is the form \(\Omega\) just defined, by the second identity in~\eqref{eq:Gd4}.
In the chart \(x_5=1\), set \(\eta_4=\mathrm d\log x_1\wedge\cdots\wedge\mathrm d\log x_4\) and \(g_a=(\sum x_i)(\sum a_i/x_i)\), with \(a=(1,1,1,1,M,-s)\).
The marked holomorphic three-form is

\begin{equation}\label{eq:Gd4}
\begin{gathered}
\Omega=\operatorname{Res}\frac{\eta_4}{g_a+s},\qquad\Omega\big|_L=-\varphi\omega_X.
\end{gathered}
\end{equation}

Indeed, \(g_a+s=s(1-\varphi g_a)\).
On \(L\), \(g_a=g_0\) and \(\eta_4=\eta\), so the second identity follows from~\eqref{eq:Md9}.
Fixing the coordinate ordering and the complex orientation pins down \(\Omega\) itself rather than merely its complex line.

\ifDummiganIdentification Since our results are compared with Dummigan's, we note how his variety relates to ours.
Dummigan's conjecture~[\ref{bib:dummigan}] concerns a variety that he calls \(X_\varphi\); it is not our cover \(X_\varphi\).
Dummigan's variety \(X_\varphi\) is identified with \(Y_\varphi\) by a separate comparison with his definition~[\ref{bib:dummigan}] (his Lemma~2.2, read together with Hulek--Verrill~[\ref{bib:hulek}]), made in Appendix~\ref{sec:rw-comparison}.
Any discrepancy in this comparison would affect only how our results relate to his statement, not the definition of \(Y_\varphi\) in~\eqref{eq:Fd3}.\else Dummigan's Conjecture~1.1~[\ref{bib:dummigan}] is stated for the quotient defined in his introduction;
here \resultref{thm:A}{Theorem}{} is stated for the marked quotient \(Y_{-1/7}\).\fi%
\subsection{Proof of the bridge lemma}\label{sec:M}

We now prove \resultref{lem:M1}{Lemma}.
Throughout, \(K\) is a field containing \(\mathbb Q\), \(\varphi\in L(K)\) is a point of the symmetric smooth open locus \(L\) of Section~\ref{sec:F1}, \(X=X_\varphi\) is the symmetric member there, \(Z\) is its nodal closure \(Z_a\), so that \(X=\operatorname{Bl}_I Z\), and \(G=\langle c,\iota\rangle\) is the group of Section~\ref{sec:F2}.
The constructions are made for the family over \(L\), which is defined over \(\mathbb Q\), and specialize to the fiber over \(K\).
For the Betti calculation and comparison maps, put \(\mathbb E=\mathbb Q(\varphi)\) and choose \(\overline{\mathbb E}\hookrightarrow\mathbb C\) compatibly with the fixed embedding of \(\overline{\mathbb Q}\).
The de Rham and geometric étale identities pass from \(\mathbb E\) to \(K\) by base change.
The proof has five steps.
Step~1 shows that \(G\) acts on \(X\).
Step~2 shows that blowing up the product of \(I\) with its image under inversion gives the same resolution, compatibly with \(G\).
Step~3 proves that the action is free, so that the quotient \(Y_\varphi\) is smooth and projective.
Step~4 identifies \(H^3(X)^G\) with \(e_5 H^3(X)\) by counting sign characters, and Step~5 derives the transfer identities and their compatibility with the comparison maps.

\begin{proof}[Proof of \resultref{lem:M1}{Lemma}] \emph{Step~1: the action.} Coordinate permutations permute the ten blowup centers and therefore lift to \(X\); it remains to lift inversion, which we do in a chart around a boundary node.
On a permutation chart, \(Z_a\) is cut out by

\begin{equation}\label{eq:Md2}
\begin{gathered}
AB=a_6xyzw,\\
A=a_1+a_2x+a_3xy+a_4xyz+a_5xyzw,\\
B=1+w+wz+wzy+wzyx.
\end{gathered}
\end{equation}

At the boundary node \(x=-a_1/a_2\), \(w=-1\), \(y=z=0\), the functions \(A\), \(B\), \(y\) and \(R=a_6xwz\) form étale ambient coordinates because the partial derivatives with respect to \(x\) and \(w\) are units.
Write \(U=A\) and \(V=B\); these are the coordinates \(U,V,y,R\) of Section~\ref{sec:F1}.
Then the node has equation \(UV=yR\), and the selected negative surface (Definition~3.15 of Hulek--Verrill~[\ref{bib:hulek}]) has ideal \((U,y)\).
Blowing up \((U,y)\) produces two affine charts, \(y=U\xi,V=\xi R\) and \(U=yt,R=tV\), each smooth of dimension three.
This blowup replaces the node by \(\mathbb P^1\) and is an isomorphism where \((U,y)\) is Cartier.
Inversion reverses the permutation chart and pulls the target center ideal back to \((V,R)\).
This ideal becomes \((R)\) on the first chart and \((V)\) on the second, hence is invertible on both.
By the universal property of blowing up, inversion lifts to \(X\).
Since \(\mathfrak S_5\) permutes the ten centers and the group relations hold on the dense torus, they hold on the separated scheme \(X\).

\emph{Step~2: a second presentation of \(X\).} \ifDummiganIdentification Appendix~\ref{sec:rw-comparison} uses this presentation to identify Dummigan's small-resolution quotient.\fi{} We check that blowing up the product ideal \(IJ\) with \(J=\iota(I)\) produces the same resolution \(X\) over the smooth coefficient open.
Indeed, both \(I\) and \(J\) become invertible on \(X\) by the chart calculation above.
Conversely, \(\operatorname{Bl}_{IJ}Z\) is integral, and wherever \(IJ=(\pi)\) locally we have \(I(\pi^{-1}J)=\mathcal O\).
Over a local ring, if a finite sum of pairwise products equals \(1\), then at least one summand is a unit, so its \(I\)-factor generates \(I\) and both \(I\) and \(J\) are invertible.
The universal properties of the two blowups therefore give inverse morphisms over \(Z\).
These restrict to the identity on the torus and commute with \(G\), and they give the commutative diagram

\begin{equation}\label{eq:Md3}
\begin{CD}
\operatorname{Bl}_{IJ}Z @>{\sim}>{\mathrm{canonical}}> X=\operatorname{Bl}_I Z\\
@V{\mathrm{quotient}}VV @VV{q,\ \deg q=10}V\\
(\operatorname{Bl}_{IJ}Z)/G @>{\sim}>{\mathrm{canonical}}>Y_\varphi=X/G .
\end{CD}
\end{equation}

All morphisms in~\eqref{eq:Md3} come by specialization from morphisms over \(L\).
Degenerate fibers and integral semistable models are treated separately in Part~II.

\emph{Step~3: freeness and the quotient.} A nontrivial five-cycle preserves no nonempty chain cone, since the subsets in a chain have distinct cardinalities.
Inversion maps every cone to its negative and so preserves no nonzero strongly convex cone.
Any mixed element with nontrivial five-cycle part squares to a nontrivial five-cycle.
On the torus, a projective eigenline fixed by a five-cycle forces \(a_6\in\{0,25\}\), and a point fixed by inversion forces \(a_6\in\{1,9,25\}\).
All of these values lie outside the symmetric smooth open locus \(L\).
Any fixed point on \(X\) above the toric boundary would map to a fixed point on \(Z\), which has just been ruled out.
Hence \(G\) acts freely on \(X\).
By the finite free quotient lemma, Lemma~66.14.2 of the Stacks Project~[\ref{bib:stacks}], the quotient \(Y_\varphi=X/G\) exists as a scheme and \(q:X\to Y_\varphi\) is a \(G\)-torsor.
Because the constant group scheme \(G\) is finite étale, \(q\) is finite étale of degree ten, and smoothness descends étale-locally.
Descending a \(G\)-linearized tensor-averaged ample line bundle and properness along the finite surjection makes \(Y_\varphi\) smooth and projective over \(K\) (over \(\mathbb Q\) when \(\varphi\in L(\mathbb Q)\)).
This proves the assertions of \resultref{lem:M1}{Lemma} about freeness and the quotient.

\emph{Step~4: the invariant classes.} We compute the multiplicities of the sign characters of \(\mathfrak S_5\) and \(\mathfrak S_4\) in \(H^3(X)\) from equivariant Euler characteristics.
Here \(\mathfrak S_4\subset\mathfrak S_5\) fixes the fifth label, \(\operatorname{sign}_5\) and \(\operatorname{sign}_4\) are the two sign characters, and \(\operatorname{Std}_4\) is the standard four-dimensional representation of \(\mathfrak S_5\).
The \(\mathfrak S_4\)-sign multiplicity is needed because, through induction to \(\mathfrak S_5\), it gives the multiplicity of the constituent \(\operatorname{sign}_5\otimes\operatorname{Std}_4\); together with \(\operatorname{sign}_5\), this constituent exhausts \(H^3(X)\), and on these two constituents the action of a five-cycle can be read off.
The step has three parts.
First we compute the low-degree cohomology of the torus part and \(H^2(X)\), and see that only \(H^3(X)\) can contain the sign characters.
Then we compute the two sign multiplicities from Euler characteristics of fixed loci, on the torus and on the boundary.
Finally we show that \(\iota\) acts trivially on \(H^3(X)\).

Passing from the torus to \(X\) uses compact cohomology.
We write the torus part with six complete-intersection coordinates \(X_1,\ldots,X_6\).
In the six-coordinate gauge \(X_6=1\) (from Section~\ref{sec:G4.1} on this auxiliary label is written \(0\), with \(X_0=1\)), the open complete intersection is

\begin{equation}\label{eq:Md4}
\begin{gathered}
T=\mathbb G_m^5,\quad U_T=\left\{f=1+\sum_{i=1}^5 X_i=0,\quad f'=a_6+\sum_{i=1}^5\frac{a_i}{X_i}=0\right\}.
\end{gathered}
\end{equation}

Setting \(X_6=-\sum_{i=1}^5 X_i\) identifies the original four-torus locus with \(U_T\) whenever \(a_6\ne 0\).
In the six-coordinate presentation at \(M=1\), \(\iota\) acts by \(X_i\mapsto -1/(sX_i)\).
Scaling by a nonzero constant acts trivially on torus \(H^1\), where \(\iota\) induces \(-1\).
For any nonconstant weight vector, the face supports of \(f\) and \(f'\) lie in disjoint extreme subsets, so wherever both face equations vanish their logarithmic differentials are linearly independent.
For the zero weight vector, smoothness is the torus-node exclusion.
Consequently, the Cayley hypersurface \(\mathcal H=\{\mu f+f'=0\}\subset T\times\mathbb G_m\) has a full-dimensional Newton polytope and is nondegenerate along every face, as are the endpoint hyperplanes \(F=\{f=0\}\) and \(F'=\{f'=0\}\) (Section~\ref{sec:rw-cayley} identifies \(\mathcal H\) on the two-parameter slice with the torus part of \(\mathcal W\)).
Batyrev's Theorem~3.3.1~[\ref{bib:batyrev94}] therefore supplies low-degree Gysin/restriction comparison for \(\mathcal H\), \(F\) and \(F'\) in their ambient tori.

Concretely, \(\widetilde T=\{\mu f+\nu f'=0\}\subset T\times\mathbb P^1\) is \(\operatorname{Bl}_{U_T} T\), and \(\widetilde T\setminus \mathcal H\) is the disjoint union of the strict transforms of \(F\) and \(F'\).
The blowup formula gives \(H^i(\widetilde T)=H^i(T)\oplus H^{i-2}(U_T)(-1)\).
The endpoint residues of \(d\log(\mu/\nu)\wedge\eta\) are \((\eta,-\eta)\), and each endpoint divisor has class minus the exceptional divisor because its total pullback is principal.
Modulo this antidiagonal, the Gysin map therefore coincides on the exceptional summand with restriction \(H^j(T)\to H^j(U_T)\).
By the localization sequence and Batyrev's restriction theorem~[\ref{bib:batyrev94}], this restriction is an isomorphism for \(j\le 2\).
In particular, \(H^1(U_T)\) is the five-label permutation module \(\mathcal P_1\) with \(\iota=-1\), and \(H^2(U_T)\) is pure of weight \(4\).

Next we compute \(H^2(X)\).
The toric boundary of \(X\) consists of ten endpoint and forty middle-ray rational divisors obtained by specializing the boundary divisors over \(L\).
As an \(\mathfrak S_5\)-module their span is \(2\mathcal P_1\oplus 4\mathcal P_2\), where \(\mathcal P_2\) is the two-subset permutation module.
By Poincaré--Borel--Moore duality and dimension count, removing codimension-two boundary strata does not change cohomology with supports in degrees below \(4\): duality identifies those support groups with Borel--Moore homology above the real dimension of the removed locus.
The smooth open divisor strata contribute their degree-two Thom classes.
By Proposition~3.2 of Hulek--Verrill~[\ref{bib:hulek}], \(H^1(X)=0\). By Theorems~2.3.5 and~3.2.5 of Deligne~[\ref{bib:deligne71}], \(H^2(X)\) is pure of weight \(2\), \(H^2(U_T)\) carries a functorial mixed Hodge structure of weight \(4\), and restriction \(H^2(X)\to H^2(U_T)\) is strict and hence zero.
The localization sequence therefore yields

\begin{equation}\label{eq:Md5}
\begin{gathered}
0\longrightarrow \mathcal P_1(-1)\longrightarrow\mathbb Q(-1)^{50}\longrightarrow H^2(X)\longrightarrow0,\\
H^2(X)(1)=\mathcal P_1\oplus4\mathcal P_2.
\end{gathered}
\end{equation}

\addtocounter{equation}{-1}\refstepcounter{equation}\label{eq:Gd18}%
Inversion swaps opposite boundary divisors, so \(\operatorname{tr}(\iota\mid H^2(X))=0-(-5)=5\).
Neither \(\operatorname{sign}_5\) nor \(\operatorname{sign}_4\) occurs in \(H^0,H^2,H^4,H^6\), while \(H^1(X)=H^5(X)=0\).
So only \(H^3(X)\) can contain \(\operatorname{sign}_5\) or \(\operatorname{sign}_4\).

To determine the \(\mathfrak S_5\)- and \(\mathfrak S_4\)-sign multiplicities in \(H^3(X)\), let \(\sigma\in \mathfrak S_5\) have \(k\) cycles of lengths \(m_1,\ldots,m_k\).
Inside the fixed torus \(T^\sigma\), the locus \(U_T^\sigma\) is cut out by \(\sum_j m_j t_j=-1\) and \(\sum_j m_j/t_j=-a_6\).
Rescaling replaces the coefficients by \(m_j^2\), whose critical signed sums belong to the already excluded locus.
The associated Cayley polytope \(\operatorname{conv}((\Delta,1),(-\Delta,0))\) with \(\Delta=\operatorname{conv}(0,\mathbf e_1,\ldots,\mathbf e_k)\) is a cross-polytope of normalized volume \(2^k\).
Batyrev's Theorem~3.3.4~[\ref{bib:batyrev94}] gives \(\chi(\mathcal H^\sigma)=(-1)^k 2^k\) and \(\chi(F^\sigma)=\chi((F')^\sigma)=(-1)^{k-1}\).
Since \(\chi(\operatorname{Bl}_{U_T^\sigma} T^\sigma)=\chi(T^\sigma)+\chi(U_T^\sigma)\) and \(\chi(T^\sigma)=0\), we obtain

\begin{equation}\label{eq:Md6}
\begin{gathered}
\chi(U_T^\sigma)=(-1)^{k-2}(2^k-2),
\end{gathered}
\end{equation}

which also gives \(0\) at \(k=1\), where the two equations have no common solution.
Applying \(\sum_{\sigma\in \mathfrak S_n}\zeta^{\#\mathrm{cycles}(\sigma)}=\zeta(\zeta+1)\cdots(\zeta+n-1)\) yields sign-averaged torus Euler characteristics \(-4\) for \(\mathfrak S_5\) and \(-8\) for \(\mathfrak S_4\) (fixing the fifth label).

Boundary strata are indexed by ordered partitions into \(k\ge 2\) blocks.
An unconstrained block of size \(r\) contributes a projective torus \(T_{r-1}\), while an endpoint equation cuts out \(\Pi_r=\{\sum X_i=0\}\subset T_{r-1}\).
Taking exterior powers of the logarithmic-ratio representation shows that the \(\mathfrak S_r\)-sign Euler characteristics are \(\kappa_r=(-1)^{r-1}\) on \(T_{r-1}\) and \(\lambda_r=0\) on \(\Pi_r\) (whose cohomology vanishes above degree \(r-2\)).
When one label in the block is fixed and \(\mathfrak S_{r-1}\) acts, the corresponding sign Euler characteristics are \(\kappa_1^*=1\), \(\kappa_r^*=0\) (\(r\ge 2\)), \(\lambda_1^*=0\) and \(\lambda_r^*=(-1)^r\) (\(r\ge 2\)).
By inclusion--exclusion across the two endpoint equations, the \(\mathfrak S_5\)-sign Euler characteristic of the boundary vanishes, while for \(\mathfrak S_4\) only partitions placing the fifth label in an endpoint hyperplane contribute.
For \(k\) blocks there are \(2\binom{3}{k-1}\) choices, each of sign \((-1)^k\), and the sum over \(k=2,3,4\) is \(6-6+2=2\).
At each resolved node, the stabilizer in \(\mathfrak S_4\) contains a transposition of an undistinguished pair acting trivially on the even cohomology of the exceptional \(\mathbb P^1\), contributing \(0\) to the sign average.

We combine the torus and boundary strata via the finite-order Lefschetz--Euler trace identity.
For a \(\sigma\)-invariant triangulation, barycentric subdivision makes every setwise-fixed simplex pointwise-fixed, and this identifies the alternating cohomological trace with the Euler characteristic of the fixed locus.
With the torus values \(-4\) and \(-8\) and the boundary values \(0\) and \(2\), the result is that \(\operatorname{sign}_5\) has multiplicity \(4\) in \(H^3(X)\) and \(\operatorname{sign}_4\) has multiplicity \(6\).
Since \(\operatorname{Ind}_{\mathfrak S_4}^{\mathfrak S_5}(\operatorname{sign}_4)=\operatorname{sign}_5\oplus (\operatorname{sign}_5\otimes \operatorname{Std}_4)\), the constituent \(\operatorname{sign}_5\otimes\operatorname{Std}_4\) appears with multiplicity \(2\).
On the nonzero-coefficient locus with no torus node, Propositions~3.2 and~4.8 of Hulek--Verrill~[\ref{bib:hulek}] give \(h^{3,0}=1\), \(h^{2,1}=5\) and \(b_3(X)=12\).
So these two isotypic components have total dimension \(4+2\cdot 4=12\) and exhaust \(H^3(X)\).

It remains to see how \(G\) acts on these constituents.
Applying the Lefschetz fixed-point theorem, Theorem~25.1 of Milne~[\ref{bib:milne13}], to the fixed-point-free involution \(\iota\) on the smooth projective threefold \(X\) gives Lefschetz number \(0\).
By Poincaré duality, \(\iota\) has the same trace \(5\) on \(H^4(X)\) as on \(H^2(X)\).
Hence \(\operatorname{tr}(\iota\mid H^3(X))=2+2\cdot 5=12\), so \(\iota\) acts as the identity on \(H^3(X)\).
Finally, a five-cycle is even and has no nonzero invariants in \(\operatorname{Std}_4\), proving \(H^3(X)^G=e_5 H^3(X)\).

\emph{Step~5: transfer, realizations and the marking.} Because \(q:X\to Y\) is a finite étale cover of degree ten, summing over local sheets defines \(q_*\) with \(q_*q^*=10\,\mathrm{id}\) and \(q^*q_*=\sum_{g\in G} g^*\).
Over \(\mathbb Q\), this identifies \(q^*H^3(Y)\) with \(H^3(X)^G\), and the same sheetwise trace realizes pushforward in algebraic de Rham cohomology.
The projection formula and degree ten yield \(Q_X(q^*\alpha,q^*\beta)=10Q_Y(\alpha,\beta)\).

For the comparison maps we fix \(\overline{\mathbb Q}\hookrightarrow\mathbb C\) as in Section~\ref{sec:rw-conventions}.
Grothendieck's comparison theorem, Theorem~\(1'\) of~[\ref{bib:grothendieck66}], supplies \(\mathrm{comp}_{\mathrm{dR},X}\) and \(\mathrm{comp}_{\mathrm{dR},Y}\), since \(X\) and \(Y\) are smooth.
Artin's comparison theorem, Theorem~4.1 of SGA~4, Exposé~XVI~[\ref{bib:artin73}], compares classical and étale cohomology for proper morphisms and finite constant sheaves \(\mathbb Z/\ell^n\mathbb Z\).
For \(\varphi\in L(\mathbb Q)\), passing to the inverse limit, tensoring with \(\mathbb Q_\ell\), and using invariance under \(\overline{\mathbb Q}\hookrightarrow\mathbb C\) gives, by naturality and \(\mathbb Q\)-rationality of \(q\),

\begin{equation}\label{eq:Md7}
\begin{gathered}
\mathrm{comp}_{\mathrm{dR},X}\circ(q^*_{\mathrm{dR}}\otimes1)=(q^*_B\otimes1)\circ \mathrm{comp}_{\mathrm{dR},Y},\\
\mathrm{comp}_{\ell,X}\circ q^*_\ell=(q^*_B\otimes1)\circ \mathrm{comp}_{\ell,Y},\\
q^*_\ell\rho_Y(\gamma)=\rho_X(\gamma)q^*_\ell\qquad(\gamma\in G_{\mathbb Q}).
\end{gathered}
\end{equation}

Here \(\rho_X\) and \(\rho_Y\) denote the actions of \(G_{\mathbb Q}\) on the étale cohomology of \(X\) and \(Y\).
For \(\varphi\in L(K)\), the same naturality, with \(q\) defined over \(K\), makes étale transfer \(G_K\)-equivariant.
Multiplicativity of the comparison maps and local sheet summation preserve the cup product, point-trace normalization, finite-group actions and rational group projectors.

For the marking we use the ordered logarithmic form in~\eqref{eq:Md8} and the residue gauge in~\eqref{eq:Md9}.
Since \(\Omega\) is \(G\)-invariant (Section~\ref{sec:F2}), it descends uniquely to \(Y_\varphi\) with the indicated pullback.
\end{proof}

\subsection{Deformations and Hodge numbers}\label{sec:G3}

This subsection proves that the Kodaira--Spencer map of the family is injective and computes the Hodge numbers of the invariant cohomology.
Injectivity ensures that distinct tangent directions on the two-parameter base \(S\) map to distinct lines in \(H^{2,1}(X_a)\) on the small resolution \(X_a\), so transverse parameter curves at a crossing contribute distinct \((2,1)\) Hodge lines in compact cohomology.
The value \(h^{2,1}=5\) of Hulek--Verrill~[\ref{bib:hulek}] then turns injectivity into an isomorphism onto \(H^{2,1}\).
Sections~\ref{sec:G7}, \ref{sec:G8} and~\ref{sec:G10} use injectivity.
The subsection ends with the second argument for \(H^3(X)^G=e_5 H^3(X)\), which uses the same representation theory.

We verify injectivity of the Kodaira--Spencer map, from the projective coefficient tangent space into first-order deformations of \(X_a\), directly on the small resolution \(X_a\), in two steps.
First, a trivial deformation of \(X_a\) induces a trivial deformation of its nodal contraction \(Z_a\).
Second, the coefficients of a trivial deformation of \(Z_a\) differ from those of \(Z_a\) only by scaling.

For the first step, suppose a first-order deformation of \(X_a\) is trivial, and pull back an ample line bundle from \(Z_a\).
In this paragraph \(X\) stands for \(X_a\), \(Z\) for \(Z_a\), and \(\pi:X_a\to Z_a\) is the contraction.
Since \(H^1(\mathcal O_X)=0\) by Proposition~3.2 of Hulek--Verrill~[\ref{bib:hulek}], that line bundle extends uniquely across the trivial deformation, with constant graded section ring.
We have \(\pi_*\mathcal O_X=\mathcal O_Z\) by properness, normality and birationality.
Each exceptional \(\mathbb P^1\) has conormal bundle \(\mathcal O(1)\oplus\mathcal O(1)\), so the contraction persists relatively.
Taking relative \(\operatorname{Proj}\) of the constant section algebra therefore yields a trivial first-order deformation of \(Z_a\).

For a fan ray \(\rho\), write \(n_\rho\) for its primitive cocharacter and \(D_\rho\) for the corresponding toric divisor.
For the second step, we use that the permutohedral fourfold \(P\) of the \(A_4\) Weyl fan has no Demazure root vector fields.
Indeed, a torus-weight vector field \(\chi^m v\) extends across a ray divisor \(D_\rho\) only when \(\langle m,n_\rho\rangle\ge 0\), or when \(\langle m,n_\rho\rangle=-1\) and \(v\) is parallel to \(n_\rho\).
So a nonzero weight \(m\) can pair negatively with at most one ray.
Opposite singleton rays then force every coordinate of \(m\) to vanish except possibly at the distinguished singleton ray, and \(\sum m_i=0\) rules out that coordinate as well.
Thus \(H^0(T_P)\) reduces to the four-dimensional Lie algebra of the torus, whose cocharacter lattice is \(\mathbb Z^5/\mathbb Z(1,\ldots,1)\).
Write \(\Lambda=\{m\in\mathbb Z^5:\sum_i m_i=0\}\) for the character lattice of this torus.
From the logarithmic cotangent exact sequence

\begin{equation}\label{eq:Gd14}
\begin{gathered}
0\longrightarrow\Omega_P^1\longrightarrow \Lambda\otimes\mathcal O_P
\longrightarrow\bigoplus_\rho\mathcal O_{D_\rho}\longrightarrow0
\end{gathered}
\end{equation}

together with vanishing of higher structure-sheaf cohomology on smooth complete toric varieties (or the Bia\l ynicki-Birula affine paving of \(P\) and each \(D_\rho\), whose algebraic cells generate cohomology purely of \((p,p)\) type), we obtain \(H^3(\Omega_P^1)=0\).
Four-dimensional Serre duality gives \(H^1(T_P\otimes K_P)=0\).
The anticanonical restriction sequence then makes \(H^0(T_P)\to H^0(T_P|_{Z_a})\) surjective.
For a six-tuple \(w\), put \(F_w=(\sum_{i=1}^5x_i)(\sum_{j=1}^5w_j/x_j)-w_6\).
A coefficient tangent represented by \(\dot a=(\dot a_1,\ldots,\dot a_6)\) gives \(F_{a+\epsilon\dot a}=F_a+\epsilon F_{\dot a}\) with \(\epsilon^2=0\).
By the local-complete-intersection conormal sequence, any trivial first-order coefficient deformation \(F_{\dot a}\) satisfies

\begin{equation}\label{eq:Gd15}
\begin{gathered}
F_{\dot a}=\lambda F_a+v(F_a)
\end{gathered}
\end{equation}

for a scalar \(\lambda\) and a torus derivation \(v\).
Comparing coefficients of \(x_i/x_j\) (\(i\ne j\)) gives \(\dot a_j=a_j(\lambda+v_i-v_j)\).
Holding \(j\) fixed shows that all \(v_i\) (\(i\ne j\)) are equal, and varying \(j\) forces all five \(v_i\) to coincide.
So \(v=0\) and \(\dot a_j=\lambda a_j\), and comparing constant terms gives \(\dot a_6=\lambda a_6\).
Thus the kernel modulo projective scaling is zero, which proves that the Kodaira--Spencer map into first-order deformations of \(X_a\) is injective.

We turn to the Hodge numbers.
By Proposition~4.8 of Hulek--Verrill~[\ref{bib:hulek}], \(h^{2,1}(X_a)=5\) whenever all six coefficients are nonzero and \(Z_a\) has no torus node, in particular at every point of \(S\).
The five-dimensional projective coefficient tangent space therefore maps isomorphically onto \(H^{2,1}(X_a)\) by contraction with \(\Omega\).
Since \(\Omega\) transforms by \(\operatorname{sign}_5\) under \(\mathfrak S_5\), at each point of the two-parameter base \(S\) the \(\mathfrak S_4\)-invariant tangent plane maps to a two-dimensional \((2,1)\) subspace.
With \(f:X_S\to S\) the family of Section~\ref{sec:F1}, this gives

\begin{equation}\label{eq:Gd16}
\begin{gathered}
V=e_4R^3f_*\mathbb Q,\qquad h(V)=(1,2,2,1),\\
e_4=\frac1{24}\sum_{\sigma\in \mathfrak S_4}\operatorname{sign}_4(\sigma)\sigma^*.
\end{gathered}
\end{equation}

So \(V\) is a rank-six local system on \(S\), and \(e_4\) is the sign projector of \(\mathfrak S_4\), as \(e_5\) is that of \(\mathfrak S_5\).
Along \(L=\{M=1\}\), the \(\mathfrak S_5\)-invariant tangent line has dimension one, so \(H=e_5 H^3(X)\) has Hodge numbers \((1,1,1,1)\); this is the space written \(H^3\) in Section~\ref{sec:F2}.
The two coordinate tangent directions on \(S\) remain linearly independent in \(H^{2,1}\) at every point of \(S\).

\begin{remark}[a second argument for \(H^3(X)^G=e_5 H^3(X)\)]\label{res:rw-second-invariants} The tangent-space calculation also locates the two representation types in the individual Hodge summands.
The same representation theory recovers the \(G\)-invariant identification of Section~\ref{sec:G1}.
At a symmetric fiber, the five-dimensional coefficient tangent space is \(\mathcal P_1=\mathbf 1\oplus\operatorname{Std}_4\).
It follows that \(H^{2,1}\cong\operatorname{sign}_5\otimes \mathcal P_1\), and similarly for \(H^{1,2}\), while \(H^{3,0}\cong H^{0,3}\cong\operatorname{sign}_5\).
This gives

\begin{equation}\label{eq:Gd17}
\begin{gathered}
H^3(X)=\operatorname{sign}_5^{\oplus4}\oplus(\operatorname{sign}_5\otimes\operatorname{Std}_4)^{\oplus2}
\end{gathered}
\end{equation}

as \(\mathbb Q[\mathfrak S_5]\)-modules.
As in Step~4 of Section~\ref{sec:M}, the Lefschetz trace formula and Poincaré duality, with \(H^2(X)\) from~\eqref{eq:Md5}, show that \(\iota\) acts as the identity on \(H^3(X)\).
A five-cycle is even and has no invariants in \(\operatorname{Std}_4\), so we conclude \(H^3(X)^G=e_5 H^3(X)\).\end{remark}
\section{From the torus to the compact threefold}\label{sec:G}\label{sec:rw-compact}

This section and Sections~\ref{sec:rw-variation} and~\ref{sec:rw-splitting} prove the rational Betti Hodge splitting of the compact quotient \(Y_\varphi\) at \(\varphi=-1/7\), relative to the three exact symbolic computations \resref{comp:C1}{C1}, \resref{comp:C1b}{C1b} and \resref{comp:C2}{C2} specified in Section~\ref{sec:G5}.
We then prove \resultref{prop:C}{Proposition} at the crossing \((7,1)\) and the separate rational Betti Hodge splitting at the two quadratic parameters.
Throughout, all geometric morphisms, residues and polarizations live on the smooth projective families constructed in Section~\ref{sec:F1} and below.
Sections~\ref{sec:A} and~\ref{sec:rw-modular} derive the arithmetic statements of \resultref{thm:A}{Theorem} from these results.

The argument has three steps.
First, along the special curve \(\Gamma\), an explicit identity of rational forms produces a rank-four differential system on the torus.
Second, compact boundary and residue-trace arguments lift that system to compact cohomology, together with its normalized cup product; monodromy and Hodge theory then make it a rational Hodge subvariation.
Third, the correspondence induced by swapping two coordinates carries the fiber of this subvariation at a rational point of \(\Gamma\) to the symmetric fiber at \(\varphi=-1/7\), where an intersection and its orthogonal complement give the rational Hodge planes.
Computations \resref{comp:C1}{C1}, \resref{comp:C1b}{C1b} and \resref{comp:C2}{C2} verify the underlying algebraic identities.
Section~\ref{sec:rw-variation} builds the subvariation along \(\Gamma\), and Section~\ref{sec:rw-splitting} carries out the third step.

This section supplies the two tools of the second step.
Both connect exact computations on a torus with the compact cohomology of the small resolution \(X=X_{s,M}\) of Section~\ref{sec:F1}, for \((s,M)\in S\).
The first, \resultref{res:rw-compact-detection}{Proposition}, shows that a differential relation proved on the torus lifts to compact cohomology when its primitive has spatial poles only along coordinate hyperplanes and the Cayley hypersurface.
Section~\ref{sec:G5.1} applies it to computation \resref{comp:C1}{C1}.
The second, \resultref{res:rw-cup-residue}{Proposition}, writes the cup product of the marked three-form \(\Omega\) of Section~\ref{sec:F2} with its third covariant derivative as minus a single value of a toric residue functional, with its exact scalar and sign.
Section~\ref{sec:G5.3} applies it along \(\Gamma\), together with computation \resref{comp:C2}{C2}, and Section~\ref{sec:L1} applies it on the symmetric line.

Both tools pass through a second model of the threefold, because the relation of computation \resref{comp:C1}{C1} is an identity of six-forms on the complement of a Cayley hypersurface, and because the cup product is evaluated by residues on a smooth projective sixfold.
Section~\ref{sec:G4.1} sets up this model and analyzes it orbit by orbit; both propositions use this analysis.
Section~\ref{sec:G2} relates the cohomology of the model to that of \(X\) and proves the first tool, and Section~\ref{sec:G4} states the second, whose proof is in Appendix~\ref{sec:rw-appA-cup}.

We keep the conventions of Section~\ref{sec:rw-conventions}.
Since this section tracks scalars, signs and twists, we recall three of them: all cohomology has rational coefficients unless a scalar extension is written;
on a smooth proper complex \(n\)-fold, the degree-normalized de Rham trace is \((2\pi i)^{-n}\) times topological integration, and a positive divisor class integrates to \(2\pi i\) over \(\mathbb P^1\); and we keep Tate twists through all residue and Gysin maps.

\subsection{The Cayley model}\label{sec:G4.1}\label{sec:rw-cayley}

We first present the threefold, up to birational equivalence, as a complete intersection of two Laurent polynomials in a smooth toric fivefold.
We then trade this complete intersection for a single hypersurface in a projective bundle over the fivefold.
The reason is that the relation we want to lift is an identity of six-forms on the complement of such a hypersurface, and one of the main inputs to the computation of the cup product is Mavlyutov's residue theory for semiample hypersurfaces~[\ref{bib:mavlyutov00}].
Finally we check, orbit by orbit, that this hypersurface is regular.
We need a smooth compact ambient on which the residue theorems compute the pairing, so its boundary must be checked as carefully as its dense torus.

Using labels \(0,1,\ldots,5\) and the \(A_5\) braid fan on \(N_B=\mathbb Z^6/\mathbb Z(1,\ldots,1)\), let \(B\) be the smooth projective toric fivefold of this fan, which we call the smooth \(A_5\) braid toric fivefold.
We write \(T_B\) for its dense torus.
Introduce \(X_0=1\), fix the ordered character basis \(X_1,\ldots,X_5\) of \(T_B\), and set

\begin{equation}\label{eq:Gd19}
\begin{gathered}
P_1=1+\sum_{i=1}^5X_i,\qquad P_2=-s+\sum_{i=1}^4X_i^{-1}+MX_5^{-1}.
\end{gathered}
\end{equation}

Here \(s\) and \(M\) are the coordinates of the base \(S\) of Section~\ref{sec:F1}.

On \(B\), the globally generated line bundles \(L_1\) and \(L_2\) are pulled back from \(\mathcal O_{\mathbb P^5}(1)\) via the six homogeneous coordinates and their inverses, respectively.
We call \(L_1,L_2\) the simplex line bundles of \(B\).
For each nonempty proper subset \(I\subset\{0,\ldots,5\}\), write \(D_I\) for the divisor of the ray generated in \(N_B\) by the class of \(\sum_{i\in I}e_i\), where the \(e_i\) are the coordinate vectors.
Along each ray divisor \(D_I\), the divisor multiplicities of their constant monomial sections are \((1,0)\) if \(0\in I\) and \((0,1)\) if \(0\notin I\).
Hence \(L_1+L_2=-K_B\) as torus-invariant divisors.
Write \(Z=\{P_1=P_2=0\}\subset B\) for the complete intersection; it is birational to \(X\) (Section~\ref{sec:G2}) but is not the nodal closure \(Z_a\) of Section~\ref{sec:F1}.

We now build the hypersurface.
Set \(A=\mathbb P(L_1 \oplus L_2)\), with \(\pi_*\mathcal O_A(1)=L_1\oplus L_2\) for the bundle projection \(\pi\colon A\to B\), and \(\beta=\mathcal O_A(1)\).
Let \(U\) and \(V\) be the two degree-one sections that enter \(F\) below.
In the homogeneous coordinates of the toric variety \(A\), its Cox variables, they are \(U=u_0\prod_{0\in I}z_I\) and \(V=v_0\prod_{0\notin I}z_I\), where \(u_0,v_0\) are the two fiber Cox variables and \(z_I\) the ray variables of \(B\) (Section~\ref{sec:G4.2}).
Set \(F=UP_1+VP_2\) and \(\mathcal W=\{F=0\}\subset A\).
We call the sixfold \(A\) the Cayley ambient, \(\mathcal W\) the Cayley hypersurface, and the dense torus of \(A\), with ordered character basis \(X_1,\ldots,X_5,t=V/U\), the Cayley torus.
Passing from the complete intersection \(Z\) to the hypersurface \(\mathcal W\) is the Cayley trick; Section~\ref{sec:G2} relates their cohomology.
In the notation of Step~4 of Section~\ref{sec:M}, on \(a=(1,1,1,1,M,-s)\) we have \(f=P_1\), \(f'=P_2\) and \(\mu=U/V=t^{-1}\).
Thus the hypersurface \(\mathcal H\) of that step is the intersection of \(\mathcal W\) with the dense torus of \(A\) on this slice.
By the relative canonical bundle formula,

\begin{equation}\label{eq:G1}
\begin{gathered}
-K_A=2\beta.
\end{gathered}
\end{equation}

Next we compute the top self-intersection number \(\beta^6=32\), by decomposing the Cayley polytope into unimodular simplices.
Its value normalizes the toric trace, and so it fixes the scalar in the cup product of Section~\ref{sec:G4}.
Here \(x\in\mathbb R^5\) and \(y\in\mathbb R\) are exponent coordinates on the real span of the Cayley character lattice, and \(e_1,\ldots,e_5\) are the standard basis vectors of its \(\mathbb Z^5\) summand.
In coordinates \((x,y)\), the globally generated class \(\beta\) has the six-dimensional Cayley polytope

\begin{equation}\label{eq:Gd21}
\begin{gathered}
C=\operatorname{conv}((\Delta_0,0),(-\Delta_0,1)),\qquad\Delta_0=\operatorname{conv}(0,e_1,\ldots,e_5).
\end{gathered}
\end{equation}

For each subset \(I\subset\{1,\ldots,5\}\), intersecting \(C\) with the orthant where \(x_i\ge 0\) for \(i\in I\) and \(x_j\le 0\) for \(j\notin I\) cuts out the simplex with vertices

\begin{equation}\label{eq:Gd22}
\begin{gathered}
(0,0),\quad(0,1),\quad(e_i,0)\ (i\in I),\quad(-e_j,1)\ (j\notin I),
\end{gathered}
\end{equation}

defined by \(\sum_{i\in I} x_i\le 1-y\) and \(\sum_{j\notin I}(-x_j)\le y\).
These \(32\) simplices have pairwise disjoint interiors, cover \(C\), and each has volume \(1/6!\) in \(\mathbb Z^5\oplus\mathbb Z\), giving

\begin{equation}\label{eq:G2}
\begin{gathered}
6!\operatorname{vol}(C)=32,\qquad\beta^6=32,
\end{gathered}
\end{equation}

which verifies that \(\beta\) is semiample with \(\beta^6>0\) in the sense of Mavlyutov~[\ref{bib:mavlyutov00}].

We now check that \(\mathcal W\) is regular on \(A\), that is, that its intersection with every torus orbit of \(A\) is empty or smooth of codimension one.
Checking transversality on every torus orbit of the smooth sixfold \(A\) verifies smoothness of the Cayley hypersurface \(\mathcal W\) globally over \(S\).
We take the boundary orbits first and the dense torus second.
Each boundary orbit of \(B\) corresponds to an ordered partition \(\Pi_1|\cdots|\Pi_k\) (\(k\ge 2\)) of \(\{0,\ldots,5\}\), on which, with \(X_0=1\), \(P_1\) and \(P_2\) restrict (up to monomial units) to

\begin{equation}\label{eq:Gd24}
\begin{gathered}
\bar P_1=\sum_{i\in \Pi_1}X_i,\quad \bar P_2=\sum_{j\in \Pi_k}\tilde a_j/X_j,\quad \tilde a=(-s,1,1,1,1,M).
\end{gathered}
\end{equation}

Because \(\Pi_1\) and \(\Pi_k\) are disjoint, \(\bar P_1\) and \(\bar P_2\) depend on independent sets of torus coordinates.
A singleton block gives a nonvanishing monomial.
A block of size at least two defines a smooth hyperplane whose differential is independent of the other endpoint's differential wherever both vanish.
In local frames over this stratum, let \(t\) be the fiber ratio away from the two endpoints.
There the Cayley equation is \(\bar P_1+t\bar P_2=0\).
Its singular locus would require \(\bar P_1=\bar P_2=0\) and \(d\bar P_1+t\,d\bar P_2=0\), which linear independence rules out; this locus is already empty when \(|\Pi_1|=1\) or \(|\Pi_k|=1\).
Along the two fiber endpoints \(u_0=0\) and \(v_0=0\), the equation reduces to \(\bar P_2=0\) or \(\bar P_1=0\), which is again smooth or empty.
This covers all boundary orbits of \(A\) down to torus fixed points.

Over the dense torus of \(B\), a singular point of \(\mathcal W\) can occur only at a non-transverse point of \(P_1=P_2=0\).
Substituting \(X_i=c\,\varepsilon_i\sqrt{\tilde a_i}\) (\(\varepsilon_i\in\{\pm 1\}\)) into the critical-point equations shows that, when \(sM\ne 0\), such a point exists if and only if a signed sum of the six square roots vanishes, namely when

\begin{equation}\label{eq:Gd25}
\begin{gathered}
sM(s+M)\bigl((s+M+4)^2-16M\bigr)\bigl((s+M+16)^2-64M\bigr)=0.
\end{gathered}
\end{equation}

Thus no singular point occurs over \(S\), and the fiber endpoints over the dense base torus remain smooth hyperplanes.
Consequently, \(\mathcal W\) is regular on \(A\) in the sense of Definition~2.1 of Mavlyutov~[\ref{bib:mavlyutov00}]: its intersection with every torus orbit of the smooth projective variety \(A\) is empty or smooth of codimension one.
Hence \(\mathcal W\) satisfies the quasismoothness hypothesis of Mavlyutov's Theorems~3.3 and~3.5~[\ref{bib:mavlyutov00}] across the entire family over \(S\).
Indeed, by the homogeneous Euler relation, a common zero of all Cox partial derivatives would lie on \(\mathcal W\) and be a singular point there.
Regularity in Mavlyutov's sense is the hypothesis of the residue theorems used in Sections~\ref{sec:G4.2}--\ref{sec:G4.4}.

\subsection{Lifting torus identities to compact cohomology}\label{sec:G2}

We now determine when a differential relation proved on the torus also holds in compact cohomology.
An exact differential identity on the torus vanishes in open cohomology, but passing to compact cohomology requires checking the kernel of restriction, which comes from Gysin maps out of the deleted boundary.
Two weight-spectral-sequence calculations, one for \(Z\) and one for \(\mathcal W\), show that the relevant incoming Gysin terms vanish.
Hence the relation lifts to compact cohomology when its primitive has spatial poles only along coordinate hyperplanes and the Cayley hypersurface.
\resultref{res:rw-compact-detection}{Proposition} below states the criterion, and Section~\ref{sec:G5.1} applies it to computation \resref{comp:C1}{C1}.
Before stating it, we connect \(Z\) with the marking and with the Cayley hypersurface.

We work with the complete intersection \(Z=\{P_1=P_2=0\}\subset B\) and the Cayley ambient \(A=\mathbb P(L_1 \oplus L_2)\) of Section~\ref{sec:G4.1}.
The orbitwise analysis in Section~\ref{sec:G4.1} shows that \(Z\) is a smooth transverse complete intersection over \(S\) and meets the toric boundary of \(B\) in a simple normal crossing divisor.
Since \(L_1+L_2=-K_B\), adjunction gives \(K_Z=\mathcal O_Z\).

The marked three-form \(\Omega\) of Section~\ref{sec:F2} coincides with the ordered double residue on \(Z\), with no parameter-dependent factor.
This is the double residue of \(\eta_5/(P_1P_2)\), taken first along \(P_1=0\) and then along \(P_2=0\), where we recall \(P_1\) and \(P_2\) from~\eqref{eq:Gd19} and introduce the logarithmic five-form \(\eta_5\) of the torus \(T_B\):

\begin{equation}\label{eq:Gd6}
\begin{gathered}
P_1=1+\sum_{i=1}^5X_i,\quad P_2=-s+\sum_{i=1}^4X_i^{-1}+MX_5^{-1},\\
\eta_5=d\log X_1\wedge\cdots\wedge d\log X_5.
\end{gathered}
\end{equation}

To see this, write \(X_i=\mu x_i\) (\(1\le i\le 4\)), \(X_5=\mu\) and \(\sigma=\sum_{i=1}^5 x_i\).
Then \(\eta_5=\eta_4\wedge\mathrm d\log \mu\) and \(P_1=1+\mu \sigma\).
Taking the first residue at \(\mu=-1/\sigma\) gives \(-\eta_4/P_2=\eta_4/(s+g_a)\), and its second residue is \(\Omega\).
This calculation is the reason why the traces computed on the Cayley model are attached to the marking of Section~\ref{sec:F2}.
We write \(\Omega_Z\) for this double residue on \(Z\) and \(\Omega_X\) for \(\Omega\) on \(X\).

The relations we lift are written on the complement of the Cayley hypersurface \(\mathcal W=\{F=UP_1+VP_2=0\}\subset A\), so we next relate \(H^3(Z)\) to the cohomology of that hypersurface.
The incidence equation identifies \(\mathcal W\) with \(\operatorname{Bl}_Z B\).
In the next two displays \(\psi\) denotes the exceptional Gysin map and \(\alpha,\beta\) are degree-three classes on \(Z\), with the source twist shown in~\eqref{eq:Gd9}.
Let \(j:E\to \mathcal W\) be the exceptional divisor and \(r:E\to Z\) its \(\mathbb P^1\)-bundle projection, and define

\begin{equation}\label{eq:Gd9}
\begin{gathered}
\psi=j_*r^*:H^3(Z)(-1)\longrightarrow H^5(\mathcal W),\qquad \psi^{-1}=-r_*j^*.
\end{gathered}
\end{equation}

The smooth toric fivefold \(B\) has no odd cohomology, so the blowup decomposition makes \(\psi\) an isomorphism in degree five.
Write \(Q_{\mathcal W}\) and \(Q_Z\) for the compact cup pairings on \(H^5(\mathcal W)\) and \(H^3(Z)\).
The class \(c_1(\mathcal O_E(-1))\) yields

\begin{equation}\label{eq:Gd10}
\begin{gathered}
Q_{\mathcal W}(\psi(\alpha),\psi(\beta))=-Q_Z(\alpha,\beta).
\end{gathered}
\end{equation}

The residue carries forms on the complement of \(\mathcal W\) to classes on \(\mathcal W\).
Since \(H^5(A)=H^7(A)=0\), the localization sequence on \(A\) gives

\begin{equation}\label{eq:Gd11}
\begin{gathered}
H^6(A-\mathcal W)/\operatorname{im}H^6(A)\xrightarrow{\operatorname{Res}}H^5(\mathcal W)(-1)=H^3(Z)(-2),
\end{gathered}
\end{equation}

with signs and Tate twists calibrated by the local primitives in Section~\ref{sec:G4.5}.
The last identification comes from the isomorphism~\eqref{eq:Gd9}, twisted by \((-1)\).

To lift a differential relation from the Cayley torus, delete from \(\mathcal W\) the pullbacks of the toric boundary of \(B\) and the fiber endpoints \(u_0=0\) and \(v_0=0\).
Call the resulting open complement \(\mathcal W^\circ\).

\begin{proposition}[lifting torus identities]\label{res:rw-compact-detection} An exact six-form identity on the Cayley torus complement of \(\{F=0\}\) maps, via the hypersurface residue~\eqref{eq:Gd11} and the injection \(H^5(\mathcal W)\to H^5(\mathcal W^\circ)\), to zero in \(H^5(\mathcal W)\) and hence in \(H^3(Z)\), provided the rational five-form primitive has spatial denominators consisting only of monomials and powers of \(F\).
Relations among \(\Omega\) and its derivatives, and their cup products, may be computed on \(Z\) and read off on \(X\).\end{proposition}

\begin{proof} The proof has three steps.
Steps~1 and~2 are the two weight calculations: restriction to the open part is injective in the degree we need, first on \(Z\) and then on \(\mathcal W\).
Step~3 transfers relations from \(Z\) to \(X\).

\emph{Step~1: the boundary of \(Z\).} For each boundary stratum of \(Z\) indexed by a subset \(I\) with \(2\le |I|\le 4\), the open stratum is the product of the two endpoint hyperplane complements in the associated two-block ordered partition.
Its closure \(\mathcal S_I\) is a smooth rational surface.
Pairwise intersections of these divisors are smooth rational curves, triple intersections are points, and longer chains or singleton-endpoint strata are empty or of lower dimension by the endpoint equations.
In particular, \(H^1(\mathcal S_I)=0\) for every boundary component \(\mathcal S_I\).
For a simple normal crossing divisor \(D=\bigcup_jD_j\) on \(Z\), set \(D^{[0]}=Z\) and \(D^{[p]}=\coprod_{j_1<\cdots<j_p}(D_{j_1}\cap\cdots\cap D_{j_p})\) for \(p\ge1\).
The letter \(D\) has this meaning in this step only.
The subscripts and superscripts in \(E_1^{-p,q}\) give the page and its bidegree.
For a smooth variety \(Z\) with simple normal crossing divisor \(D\), Deligne's weight spectral sequence~[\ref{bib:deligne71}]

\begin{equation}\label{eq:Gd7}
\begin{gathered}
E_1^{-p,q}=H^{q-2p}(D^{[p]})(-p)\ \Longrightarrow\ H^{q-p}(Z-D)
\end{gathered}
\end{equation}

has incoming differential into \(H^3(Z)\) given by

\begin{equation}\label{eq:Gd8}
\begin{gathered}
\bigoplus_I H^1(\mathcal S_I)(-1)\xrightarrow{\sum\mathrm{Gysin}}H^3(Z),
\end{gathered}
\end{equation}

whose source vanishes.
The spectral sequence degenerates at \(E_2\), so there is no higher incoming differential.
Hence restriction \(H^3(Z)\to H^3(Z\cap T_B)\) is injective, by Theorem~3.2.5, Lemmas~3.2.8--3.2.10 and Corollary~3.2.13 of Deligne~[\ref{bib:deligne71}].

\emph{Step~2: the boundary of \(\mathcal W^\circ\).} Here \(B_I=D_I\) is the ray divisor of \(B\) indexed by \(I\), and its blowup center is \(Z\cap D_I\).
The boundary divisor of \(\mathcal W^\circ\) in \(\mathcal W\) consists of the blown-up base divisors \(\operatorname{Bl}_{\mathcal S_I} B_I\) and the two disjoint endpoint divisors \(\{P_1=0\}\) and \(\{P_2=0\}\).
Standard blowup charts for the regular intersection \(\{P_1=P_2=0\}\) preserve the base boundary coordinates and show that \(\mathcal W\setminus \mathcal W^\circ\) is a simple normal crossing divisor.
For each transformed base divisor,

\begin{equation}\label{eq:Gd12}
\begin{gathered}
H^3(\operatorname{Bl}_{\mathcal S_I}B_I)=H^3(B_I)\oplus H^1(\mathcal S_I)(-1)=0.
\end{gathered}
\end{equation}

The endpoint \(P_1=0\) is the strict transform of a hyperplane \(\mathcal H\simeq\mathbb P^4\) in \(\mathbb P^5\) under the iterated coordinate blowups defining \(B\).
Its centers and their transforms are iterated blowups of projective linear spaces along the induced linear arrangements.
Induction with the blowup formula therefore gives vanishing odd cohomology for them and for the endpoint divisor.
Inversion and coordinate scaling identify the other endpoint \(P_2=0\) with this one.
Consequently, the incoming weight-five differential

\begin{equation}\label{eq:Gd13}
\begin{gathered}
\left[\bigoplus_I H^3(\operatorname{Bl}_{\mathcal S_I}B_I)(-1)\right]\\
\oplus H^3(\{P_1=0\})(-1)\oplus H^3(\{P_2=0\})(-1)\xrightarrow{\sum\mathrm{Gysin}}H^5(\mathcal W)
\end{gathered}
\end{equation}

has zero source, so restriction \(H^5(\mathcal W)\to H^5(\mathcal W^\circ)\) is likewise injective, by Deligne's weight spectral sequence~[\ref{bib:deligne71}].
Through the residue~\eqref{eq:Gd11} and this injection, an exact six-form identity whose primitive satisfies the pole condition on spatial denominators therefore maps to zero in \(H^5(\mathcal W)\), and hence in \(H^3(Z)\).
This proves the first sentence of the proposition.

\emph{Step~3: from \(Z\) to \(X\).} To pass between \(Z\) and the small resolution \(X\) over \(S\), take the closure of the graph of their dense-torus birational equivalence inside \(Z\times_S X\).
By Theorem~1.0.2 of W\l odarczyk~[\ref{bib:wlodarczyk05}], smooth-center blowups over the characteristic-zero base resolve this graph to a variety \(\mathcal R\) and leave the dense isomorphism locus untouched.
This yields proper birational projections \(\pi_Z:\mathcal R\to Z\) and \(\pi_X:\mathcal R\to X\) of degree one.
Write \(f_Z\) and \(f_X\) for the two families over \(S\), so that \(R^3f_{Z,*}\mathbb Q\) and \(R^3f_{X,*}\mathbb Q\) are the local systems of their degree-three cohomology.
By generic smoothness, \(\mathcal R\) is smooth over a nonempty open subset of \(S\), and there \(\mathcal R_*={\pi_X}_*\pi_Z^*:R^3f_{Z,*}\mathbb Q\to R^3f_{X,*}\mathbb Q\) is horizontal.
On any small analytic ball in \(S\), both local systems \(R^3f_{Z,*}\mathbb Q\) and \(R^3f_{X,*}\mathbb Q\) are trivial, and the complement of the proper analytic locus where \(\mathcal R\) degenerates is connected.
So \(\mathcal R_*\) is given by a constant rational matrix, which extends uniquely across all of \(S\).

The forms \(\pi_Z^*\Omega_Z\) and \(\pi_X^*\Omega_X\) agree on the shared dense torus, so they coincide as global holomorphic three-forms on each smooth fiber of \(\mathcal R\).
Horizontality extends this equality to all covariant derivatives for the Gauss--Manin connection, and pushing forward gives \(\mathcal R_*(\Omega_Z)=\Omega_X\).
Since \(\pi_Z\) and \(\pi_X\) have degree one, the projection formula identifies the compact cup pairings on the cyclic spans of \(\Omega_Z\) and \(\Omega_X\).
Analytic continuation carries both the form identity and the pairing equality across all of \(S\).
Thus relations among \(\Omega\) and its derivatives, and their cup products, may be computed on \(Z\) and read off on \(X\).
\end{proof}

Computation \resref{comp:C1}{C1} verifies the denominator condition of \resultref{res:rw-compact-detection}{Proposition} explicitly for the primitive used in Section~\ref{sec:G5.1}.

\subsection{The cup product as a toric residue}\label{sec:G4}

Along the special curve \(\Gamma\) of Section~\ref{sec:rw-crossing} we need the cup product of \(\Omega\) with its third covariant derivative as an explicit rational function, since the Gram determinant of \(\Omega\) and its first three covariant derivatives is its fourth power.
This subsection states the compact cup formula, which the appendix proves as~\eqref{eq:G18}.
It expresses the topological cup product on \(X\) through a toric residue functional, with its exact scalar and sign fixed before any numerical trace evaluation.
Section~\ref{sec:G5.3} applies~\eqref{eq:G18} to compute the Gram pairing along the special curve.
This matters because a residue functional can resemble the cup product while differing by a sign or a constant.

The formula uses four objects on the Cayley ambient \(A\) of Section~\ref{sec:G4.1}.
Section~\ref{sec:G4.2} of the appendix constructs the first three.
Section~\ref{sec:G4.4} uses the chosen derivation \(D\).
First, \(h=UV\) is the interior monomial; it is exactly the product of all Cox variables of \(A\), with coefficient one.
Second, \(H_F\) denotes the determinant of the \(7\times 7\) logarithmic Hessian of \(F\) in \((X_1,\ldots,X_5,U,V)\).
Third, \(R_F\) is the degree-seven interior residue in \(\mathbb Z^5\oplus\mathbb Z^2\), normalized by \(R_F(H_F)=32\), and the residue functional is \(r_F=R_F(h\cdot-)\).
Section~\ref{sec:G4.2} identifies \(r_F\) with a toric residue of Mavlyutov's theory, defined there, which fixes \(r_F\) completely, including its scale.
Fourth, \(D\) is any ordinary parameter derivation holding \((X_1,\ldots,X_5,U,V)\) fixed, and \(\nabla_D\) is the covariant derivative along \(D\) for the Gauss--Manin connection.

\begin{proposition}[the cup product as a toric residue]\label{res:rw-cup-residue} The compact cup product on \(X\) of \(\Omega\) with its third covariant derivative along \(D\) satisfies

\begin{equation*}
\begin{gathered}
Q_X(\Omega,\nabla_D^3\Omega)=-r_F(h(DF)^3),
\end{gathered}
\end{equation*}

where \(D\) differentiates at fixed spatial coordinates \((X_1,\ldots,X_5,U,V)\).
On the symmetric line \(L\), where \(\varphi=-1/s\), \(\Omega\) satisfies \(\Omega=-\varphi\omega_X\), and passage to the degree-ten quotient \(Y_\varphi\) retains \(Q_X(q^*\alpha,q^*\beta)=10 Q_Y(\alpha,\beta)\).\end{proposition}

The two parts of the paper use different features of this formula.
Part~I needs only that the cup product, evaluated along \(\Gamma\) with computation \resref{comp:C2}{C2}, has no zeros there: then the Gram determinant of \(\Omega\) and its first three covariant derivatives has no zeros on \(\Gamma\), so these four classes are linearly independent everywhere on \(\Gamma\) (Section~\ref{sec:G6}).
Part~II needs the exact sign and scale, which fix the relative normalization of its \(31\)-adic obstruction functions (Section~\ref{sec:L1}).

\emph{Idea of the proof.} The proof, in Appendix~\ref{sec:rw-appA-cup}, is a trace calculation on the smooth projective sixfold \(A\), which avoids relying on singular toric compactifications; its main inputs are Mavlyutov's residue theory for semiample hypersurfaces~[\ref{bib:mavlyutov00}] and Cox's trace normalization~[\ref{bib:cox96}].
It tracks every scalar and sign, which the opening of the appendix lists; the exceptional divisor of the Cayley blowup contributes the sign \(-1\) through~\eqref{eq:Gd10}.
The chain of identities begins with~\eqref{eq:G1} and~\eqref{eq:G2} of Section~\ref{sec:G4.1} and ends with~\eqref{eq:G18}.
It has four stages, one in each of the first four subsections of the appendix: a Serre-trace identity on \(A\), in which the lattice and the toric volume fix the scale of \(r_F\); a trace identity relating the de Rham trace in dimension five to the Serre trace on \(A\); a pairing identity on the fivefold \(\mathcal W\); and the return from \(\mathcal W\) to \(X\).
\section{A rank-four variation over the special curve \texorpdfstring{\(\Gamma\)}{Gamma}}\label{sec:rw-variation}

In this section we build, along the special curve \(\Gamma\) of Section~\ref{sec:rw-crossing}, the rank-four piece of the cohomology from which Section~\ref{sec:G8} obtains the splitting at \(\varphi=-1/7\).
We show that \(\Omega\) and its first three covariant derivatives along \(\Gamma\) span a flat, nondegenerate rank-four subbundle \(W\) of the rank-six variation \(V\) of Section~\ref{sec:G3}, pulled back to \(\Gamma\).
We then show that \(W\) is absolutely irreducible and descends to a rational subvariation of Hodge numbers \((1,1,1,1)\), and that its orthogonal complement \(K\) is a rank-two rational subvariation of types \((2,1)+(1,2)\), cut out by horizontal projectors with entries in \(\mathbb Q(m)\).
\resultref{res:rw-descent}{Proposition} collects these statements.

We use three earlier results and three exact computations.
From Section~\ref{sec:G3} we use the Hodge numbers of \(V\) and the injectivity of the Kodaira--Spencer map.
From Section~\ref{sec:G2} we use the criterion that carries an exact identity on the Cayley torus into compact cohomology, and from~\eqref{eq:G18} the expression of the cup product of \(\Omega\) with its third derivative as minus a value of a toric residue functional.
The computations \resref{comp:C1}{C1}, \resref{comp:C1b}{C1b} and \resref{comp:C2}{C2} are described in Section~\ref{sec:G5}, where they are defined.
Like the splitting at \(\varphi=-1/7\), the results of this section hold relative to these three computations.

\subsection{The curve \texorpdfstring{\(\Gamma\)}{Gamma} and the computations C1, C1b and C2}\label{sec:G5}

This subsection parametrizes the special curve \(\Gamma\) and states the three exact symbolic computations along it.
The three computations do separate jobs.
The first, with Section~\ref{sec:G2}, gives an exact differential relation satisfied by \(\Omega\).
The second identifies the operator of that relation with AESZ34, so that Section~\ref{sec:rw-jordan} can use the local solutions of AESZ34 at \(1/m=0\).
The third evaluates the normalized compact pairing.
Section~\ref{sec:G6} uses \resref{comp:C1}{C1} and \resref{comp:C2}{C2} to prove flatness and rank four.
Section~\ref{sec:rw-jordan} then uses \resref{comp:C1b}{C1b} to identify the local monodromy.

The special curve \(\Gamma=S\cap\{u^2+64s=0\}\) is parametrized by

\begin{equation}\label{eq:Gd58}
\begin{gathered}
\gamma(m)=\left(-\frac{64}{(m-1)^2},\frac{64m}{(m-1)^2}\right),\quad m=-M/s,\\
m\in\mathbb A^1\setminus\{0,1,9,25\}.
\end{gathered}
\end{equation}

Recall from~\eqref{eq:Gd2} that \(S\) is the locus where \(sMuD_2D_4\ne0\).
Along \(\gamma(m)\) we have \(u=64/(m-1)\), \(D_2=16(m-9)(m-25)/(m-1)^2\) and \(D_4=256(m-9)/(m-1)\), while \(m=\infty\) lies on the boundary \(s=0\).
The curve \(\Gamma\) is therefore the affine \(m\)-line with the four points \(0,1,9,25\) removed.
We write \(s(m)\) and \(M(m)\) for the two coordinates of \(\gamma(m)\), and a prime for the derivative in \(m\).
In \resref{comp:C1}{C1}, \resref{comp:C1b}{C1b} and \resref{comp:C2}{C2} below, differentiations with respect to \(m\) hold the spatial coordinates fixed.

\subsubsection{Computation C1: the fourth-order relation}\label{sec:G5.1}\label{comp:C1}

We need a fourth-order differential relation satisfied by \(\Omega\) along \(\Gamma\).
Computation \resref{comp:C1}{C1} produces it as an exact identity of rational forms on the Cayley torus, and the criterion of Section~\ref{sec:G2} then carries it into compact cohomology.
We first fix the forms involved.
Recall the Laurent polynomials \(P_1,P_2\) in the Cayley torus characters \(X_1,\ldots,X_5\) of~\eqref{eq:Gd19}, and the Cayley form \(F=UP_1+VP_2\) of Section~\ref{sec:rw-cayley}.
Over \(\mathbb Q(m)\), set \(f=P_1+tP_2\) in the chart \(U=1,V=t\), together with the logarithmic volume form, the six-form \(\chi\) and the Euler vector fields

\begin{equation}\label{eq:Gd59}
\begin{gathered}
\mathrm{vol}=d\log X_1\wedge\cdots\wedge d\log X_5\wedge d\log t,\\
\chi=(t/f^2)\mathrm{vol},\quad D_m=d/dm,\\
E_i=X_i\partial_{X_i}\ (i\le5),\qquad E_6=t\partial_t,
\end{gathered}
\end{equation}

and the fourth-order differential operator

\begin{equation}\label{eq:Gd60}
\begin{gathered}
\mathcal L_\Gamma=-m^2(m-1)^4(m-9)(m-25)D_m^4\\
{}-6m(m-1)^3(m^3-24m^2+109m-150)D_m^3\\
{}-(m-1)^2(7m^4-111m^3+395m^2+411m+450)D_m^2\\
{}-(m-1)(m^4-4m^3-98m^2-1588m-615)D_m\\
{}+4(m^3-29m^2-393m-155).
\end{gathered}
\end{equation}

Computation \resref{comp:C1}{C1} provides an explicit rational primitive \(\beta\) with \(\mathcal L_\Gamma\chi=d\beta\) over \(\mathbb Q(m)\): it specifies six rational functions \(b_1,\ldots,b_6\) satisfying

\begin{equation}\label{eq:Gd61}
\begin{gathered}
\mathcal L_\Gamma(t/f^2)=\sum_{i=1}^6E_ib_i,\qquad
\beta=\sum_{i=1}^6b_i\,\mathrm{i}_{E_i}(\mathrm{vol}),\quad d\beta=\mathcal L_\Gamma\chi.
\end{gathered}
\end{equation}

Here \(\mathrm{i}_{E_i}\) is the interior product (contraction) with \(E_i\).
To verify this relation algebraically over \(\mathbb Q(m)\), one expands both sides in the Laurent ring and checks that every coefficient vanishes.

Two kinds of denominator occur in \(\beta\), and they play different roles.
Spatial denominators determine the open variety on which \(\beta\) is regular, whereas the parameter denominators restrict the domain of this particular primitive.
The only nonmonomial spatial denominator of the primitive \(\beta\) is \(f\), so the pole condition of Section~\ref{sec:G2} holds.
The irreducible factors of the parameter denominators in \(\mathbb Q[m]\) are

\begin{equation}\label{eq:Gd62}
\begin{gathered}
m,\qquad m-1,\qquad17m-41,\qquad5m^2-74m+453.
\end{gathered}
\end{equation}

The last two factors vanish only at isolated points of \(\Gamma\) where the fiber remains smooth.
Apply Section~\ref{sec:G2} on the dense open complement of those points.
It shows that the regular global section \(\mathcal L_\Gamma(\nabla_m)\Omega\) of the Gauss--Manin bundle (the algebraic de Rham bundle of the family over \(\Gamma\), with its connection \(\nabla\)) vanishes on a dense open subset of \(\Gamma\), and hence identically on \(\Gamma\); here \(\nabla_m\) is Gauss--Manin covariant differentiation along \(D_m=d/dm\) (Section~\ref{sec:rw-proofs}).
With Section~\ref{sec:G2}, \resref{comp:C1}{C1} (Appendix~\ref{sec:rw-appC}) thus gives the relation \(\mathcal L_\Gamma(\nabla_m)\Omega=0\) used in Section~\ref{sec:G6}.

\subsubsection{Computation C1b: comparison with AESZ34}\label{sec:G5.2}\label{comp:C1b}

To compute the monodromy of \(\mathcal L_\Gamma\) in Section~\ref{sec:rw-jordan}, we compare it with an operator whose local solutions we can write down.
Computation \resref{comp:C1b}{C1b} shows that the operator \(\mathcal L_\Gamma\) of Section~\ref{sec:G5.1} agrees with the Picard--Fuchs operator AESZ34 (see Section~\ref{sec:rw-proofs}) up to a rational factor and conjugation by a rational function.
Its inputs are \(\mathcal L_\Gamma\), the pullback of AESZ34 to the \(m\)-line written in \(D_m\), and the gauge function \(g\) below.

Set \(z=1/m\), \(\theta=z\,d/dz\) and \(g=(1-z)/8\), and let \(L_{34}\) be the Picard--Fuchs operator AESZ34:

\begin{equation}\label{eq:Gd63}
\begin{gathered}
L_{34}=\theta^4-zp_1(\theta)+z^2p_2(\theta)-z^3p_3(\theta),\\
p_1(y)=35y^4+70y^3+63y^2+28y+5,\\
p_2(y)=(y+1)^2(259y^2+518y+285),\quad p_3(y)=225(y+1)^2(y+2)^2.
\end{gathered}
\end{equation}

Using \(\theta=-mD_m\), the five rational coefficient identities verified in computation \resref{comp:C1b}{C1b} establish the exact operator identity in \(\mathbb Q(m)[D_m]\):

\begin{equation}\label{eq:Gd64}
\begin{gathered}
\mathcal L_\Gamma=-m(m-1)^3g\,[L_{34}|_{z=1/m}]\,g^{-1}.
\end{gathered}
\end{equation}

So \(\mathcal L_\Gamma\) is the operator AESZ34, written in the coordinate \(m=1/z\), multiplied by \(-m(m-1)^3\) and conjugated by the function \(g\).
The identity holds for the whole operator, including its lower-order terms.

\subsubsection{Computation C2: the cup product along \texorpdfstring{\(\Gamma\)}{Gamma}}\label{sec:G5.3}\label{comp:C2}

The Gram matrix of Section~\ref{sec:G6} needs the cup product of \(\Omega\) with its third derivative along \(\Gamma\) as an explicit rational function of \(m\).
By~\eqref{eq:G18}, this cup product is minus a value of the residue functional \(r_F\), so we evaluate \(r_F\).
In the degree-five quotient of the Cayley coordinate ring modulo its logarithmic Jacobian ideal, thirty-one linear relations among the thirty-two squarefree monomials leave a one-dimensional quotient, normalized by \(r_F(H_F/h)=32\), where \(H_F\) is the determinant of the \(7\times 7\) logarithmic Hessian of \(F\) (Section~\ref{sec:G4.2}).
Here \(F_m\) is the derivative of \(F\) along \(\gamma(m)\) at fixed Cayley coordinates, given explicitly in~\eqref{eq:Gd68}.
Evaluating \(r_F\) on \(h(F_m)^3\) gives the compact pairing \(a(m)=-r_F(h(F_m)^3)\) over \(\mathbb Q(m)\).
Computation \resref{comp:C2}{C2} carries out this calculation exactly over \(\mathbb Q(m)\); its inputs are the primitive Cayley lattice and cone and the Jacobian relations set up below.

In the primitive cone lattice with ordered coordinates \((X_1,\ldots,X_5,U,V)\), present the Cayley ring as

\begin{equation}\label{eq:Gd65}
\begin{gathered}
\mathcal S_C=\mathbb Q(m)[U,V,T_1,\ldots,T_5,N_1,\ldots,N_5]/(T_iN_i-UV),\\
T_i=UX_i,\quad N_i=V/X_i,\quad h=UV,\\
F=U+\sum_iT_i-sV+\sum_i a_iN_i,\quad(a_1,\ldots,a_5)=(1,1,1,1,M),
\end{gathered}
\end{equation}

and reducing each pair \(T_iN_i\) to \(UV\) gives the unique normal monomial for each integral cone exponent.
By Step~3 of Section~\ref{sec:G4.2} in Appendix~\ref{sec:rw-appA-cup}, the strict-interior module is \(h\mathcal S_C\).
Quotienting by the logarithmic Jacobian ideal \(J\), generated by the seven logarithmic derivatives of \(F\), gives

\begin{equation}\label{eq:Gd66}
\begin{gathered}
\mathcal S_C/J=\mathbb Q(m)[V,T_1,\ldots,T_5]/\left(T_i^2+sa_iV^2,\ \sum_iT_i-sV\right).
\end{gathered}
\end{equation}

For \(I\subseteq\{1,\ldots,5\}\) put \(T_I=\prod_{i\in I}T_i\), with \(T_\varnothing=1\).
In degree five, reducing modulo \(T_i^2+sa_i V^2\) leaves the \(32\) squarefree monomials \(V^{5-|I|}T_I\).
Multiplying \(\sum_{i=1}^5 T_i-sV\) by each of the \(31\) degree-four squarefree monomials \(V^{4-|I|}T_I\) produces \(31\) relation columns, which span the full degree-five relation space.
The column for \(I\) has entries \(-s\) at \(I\), \(+1\) at \(I\cup\{i\}\) for \(i\notin I\), and \(-s a_i\) at \(I\setminus\{i\}\) for \(i\in I\).

Computation \resref{comp:C2}{C2} computes this \(32\times 31\) relation matrix, the \(7\times 7\) logarithmic Hessian, all \(792\) seven-element support subsets (of which \(192\) have nonzero minors) and the \(32\) unimodular simplex determinants of Section~\ref{sec:G4.1}.
Row \(I\) has index \(\sum_{i\in I}2^{i-1}\), so row \(0\) records the coefficient of \(V^5\).
Specializing to \(m=2\) and deleting row \(0\) gives the \(31\times 31\) minor

\begin{equation}\label{eq:Gd67}
\begin{gathered}
-14970630278648160014932519782006552466447203827712\ne 0,
\end{gathered}
\end{equation}

which confirms that the relations have generic rank \(31\).
The minor at \(m=2\) is used only for this generic rank.
The rational linear functional \(r_F\) on all \(32\) monomials is verified identically over \(\mathbb Q(m)\) against all \(31\) relation columns.

It remains to evaluate \(r_F\) on the polynomial that enters~\eqref{eq:G18}.
Differentiating \(F\) with respect to \(m\) along \(\gamma(m)\) gives

\begin{equation}\label{eq:Gd68}
\begin{gathered}
F_m=V\left(-s'(m)+M'(m)/X_5\right),\\
h(F_m)^3=UV^4\sum_{j=0}^3\binom3j(-s')^{3-j}(M')^jX_5^{-j},
\end{gathered}
\end{equation}

whose image in the \(32\)-monomial basis evaluates under \(r_F\) over \(\mathbb Q(m)\) to

\begin{equation}\label{eq:GC2}
\begin{gathered}
\mathcal T(m)=r_F(h(F_m)^3)=\frac{15(1-m)}{8m^2(m-9)(m-25)},
\end{gathered}
\end{equation}

equivalently \(R_F(h^2(F_m)^3)\) since \(R_F(hA)=r_F(A)\), where \(R_F\) is the degree-seven interior residue of Section~\ref{sec:G4.2}.
The function \(\mathcal T(m)\) has neither zeros nor poles on \(\Gamma=\mathbb A^1\setminus\{0,1,9,25\}\).
By~\eqref{eq:G18}, \(a(m)=Q_X(\Omega,\nabla_m^3\Omega)=-\mathcal T(m)\).

\subsection{Rank four, flatness and the Gram matrix}\label{sec:G6}

We now show that \(\Omega\) and its first three covariant derivatives form a basis of a nondegenerate rank-four flat subbundle \(W\) along \(\Gamma\).
Two facts do this.
The fourth-order relation from \resref{comp:C1}{C1} makes \(W\) flat, because its leading coefficient is nowhere zero on \(\Gamma\).
The compact Gram determinant, computed from \resref{comp:C2}{C2}, shows that the four classes are independent at every point of \(\Gamma\).

Write \(v_i=\nabla_m^i\Omega\in H^3(X_{\gamma(m)})\) for \(0\le i\le 3\).
By \resref{comp:C1}{C1} and the compact Gysin injections of Section~\ref{sec:G2}, \(\mathcal L_\Gamma v_0=0\).
The leading coefficient of \(\mathcal L_\Gamma\) in~\eqref{eq:Gd60} is \(-m^2(m-1)^4(m-9)(m-25)\).
Because it is nowhere zero on \(\Gamma\), the span \(W\) of \(v_0,\ldots,v_3\) is closed under \(\nabla_m\) and has rank at most \(4\).
Here \(Q_X\) is the compact cup pairing on \(H^3(X_{\gamma(m)})\).
By~\eqref{eq:G18} and~\eqref{eq:GC2},

\begin{equation}\label{eq:Gd71}
\begin{gathered}
a(m)=Q_X(v_0,v_3)=-\frac{15(1-m)}{8m^2(m-9)(m-25)}.
\end{gathered}
\end{equation}

\addtocounter{equation}{-1}\refstepcounter{equation}\label{eq:A3}%
Griffiths transversality gives \(Q_X(v_i,v_j)=0\) for \(i+j<3\).
Differentiating \(Q_X(v_0,v_2)=0\) then gives \(Q_X(v_1,v_2)=-a(m)\).
So in the ordered tuple \((v_0,v_1,v_2,v_3)\) the alternating Gram matrix has the form

\begin{equation}\label{eq:Gd72}
\begin{gathered}
\begin{pmatrix}0&0&0&a\\0&0&-a&b\\0&a&0&c\\-a&-b&-c&0\end{pmatrix},
\end{gathered}
\end{equation}

for some \(b\) and \(c\), with Pfaffian \(-a(m)^2\) and determinant \(a(m)^4\).
Since \(a(m)\) has no zeros on \(\Gamma\), \(v_0,\ldots,v_3\) are linearly independent everywhere on \(\Gamma\).
Hence \(W\) has rank four at every point and is nondegenerate under the compact cup product.
Since \(W\) is also closed under \(\nabla_m\), it is a rank-four flat algebraic vector subbundle over \(\Gamma\).

\subsection{One Jordan block at \texorpdfstring{\(1/m=0\)}{1/m=0}}\label{sec:rw-jordan}

Next we compute the local monodromy of \(W\) around the point \(m=\infty\), that is \(z=1/m=0\), which lies on the boundary \(s=0\).
The four convergent logarithmic solutions of \(L_{34}\) at \(z=1/m=0\) give a single \(4\times 4\) unipotent monodromy Jordan block there, and \resref{comp:C1b}{C1b} transfers it to \(\mathcal L_\Gamma\) and hence to \(W\).
Section~\ref{sec:G7} uses this Jordan block to prove that \(W\) is irreducible.

We first compute the local monodromy of \(L_{34}\) at \(z=0\) by the Frobenius method, with \(z\), \(\theta\) and \(p_1,p_2,p_3\) as in~\eqref{eq:Gd63}.
At the boundary point \(z=1/m=0\), set \(c_0(\rho)=1\), \(c_n(\rho)=0\) for \(n<0\), and for \(n\ge 1\) define recursively

\begin{equation}\label{eq:Gd73}
\begin{gathered}
c_n(\rho)=\frac{p_1(n-1+\rho)c_{n-1}(\rho)-p_2(n-2+\rho)c_{n-2}(\rho)}{(n+\rho)^4}\\
{}+\frac{p_3(n-3+\rho)c_{n-3}(\rho)}{(n+\rho)^4}.
\end{gathered}
\end{equation}

We first prove that the resulting series converge.
On the closed disc \(|\rho|\le 1/4\), \((n+\rho)^4\ne 0\) for all \(n\ge 1\).
Since the \(p_i\) have degree four, the three rational coefficients in~\eqref{eq:Gd73} are uniformly bounded on this disc by a constant \(C\).
Taking \(R\ge 3C+1\) gives \(|c_n(\rho)|\le R^n\) by induction.
Hence the Frobenius series

\begin{equation}\label{eq:Gd74}
\begin{gathered}
H(z,\rho)=\sum_{n\ge0}c_n(\rho)z^{n+\rho}
\end{gathered}
\end{equation}

converges normally on \(0<|z|<1/R\), for a chosen branch of \(\log z\).
It satisfies \(L_{34} H=\rho^4 z^\rho\) term by term, and Cauchy's integral formula justifies the \(\rho\)-derivatives.

Consequently, the functions \(y_j=\frac{1}{j!}\partial_\rho^j H|_{\rho=0}\) (\(j=0,1,2,3\)) solve \(L_{34} y=0\), with leading logarithmic asymptotics \((\log z)^j/j!\).
These asymptotics make \(y_0,y_1,y_2,y_3\) linearly independent as \(z\to 0^+\).
Analytic continuation around \(z=0\) sends

\begin{equation}\label{eq:Gd75}
\begin{gathered}
y_j\longmapsto\sum_{k=0}^j\frac{(2\pi i)^{j-k}}{(j-k)!}y_k,
\end{gathered}
\end{equation}

so local monodromy of \(L_{34}\) at \(z=0\) consists of a single \(4\times 4\) unipotent Jordan block.

Since \(g(z)=(1-z)/8\) is holomorphic and nonvanishing at \(z=0\), the operator identity~\eqref{eq:Gd64} from \resref{comp:C1b}{C1b} transfers this monodromy to \(\mathcal L_\Gamma\).
It remains to pass from \(\mathcal L_\Gamma\) to \(W\).
Write \(W^\nabla\) for the local system of horizontal sections of \(W\).
Evaluating horizontal sections \(\lambda\in (W^\nabla)^\vee\) on \(v_0=\Omega\) maps the four-dimensional dual local system \((W^\nabla)^\vee\) into \(\ker(\mathcal L_\Gamma)\).
This map is injective: if \(\lambda(v_0)=0\), differentiating gives \(\lambda(v_i)=\partial_m^i(\lambda(v_0))=0\) for \(0\le i\le 3\), so \(\lambda=0\) because \(v_0,\ldots,v_3\) span \(W\).
Hence \((W^\nabla)^\vee\xrightarrow{\sim}\ker(\mathcal L_\Gamma)\), and \(W\) itself has a single \(4\times 4\) unipotent Jordan block at \(z=0\).

\subsection{Rational descent, Hodge types and projectors}\label{sec:G7}

Using the Jordan block of Section~\ref{sec:rw-jordan} and Deligne's semisimplicity theorem~[\ref{bib:deligne71}], we now show that \(W\) is defined over \(\mathbb Q\).
Because the embedded complex local system \(W_{\mathbb C}\) of \(W\) is irreducible of dimension \(4\) inside the six-dimensional rational variation \(V\) on \(\Gamma\), it equals each of its \(\operatorname{Aut}(\mathbb C/\mathbb Q)\)-conjugates and so descends to \(\mathbb Q\).
Its Hodge types and the nondegenerate compact Gram pairing then give the Hodge subvariation and the horizontal orthogonal projectors.

Pull the smooth projective family over \(S\) back to the smooth connected curve \(\Gamma/\mathbb Q\), write \(f_\Gamma:X_\Gamma\to\Gamma\) for the pulled-back family, and apply the rational group idempotent \(e_4\).
This defines the rank-six polarizable variation of Hodge structure \(V=e_4 R^3 f_{\Gamma,*}\mathbb Q\), the construction of~\eqref{eq:Gd16} carried out over \(\Gamma\).
We write \(V_B\) for its rational Betti local system, \(V_{\mathbb C}\) for its complexification, \((V_{\mathrm{dR}},\nabla)\) for its algebraic Gauss--Manin bundle on \(\Gamma\), and \(\mathrm{comp}_{\mathrm{dR}}\) for the de Rham--Betti comparison.
The flat subbundle \(W\) of Section~\ref{sec:G6} lies in \(V_{\mathrm{dR}}\), and \(W_{\mathbb C}\subset V_{\mathbb C}\) denotes its embedded local system.
We also write \(W_{\mathrm{dR}}\) for this flat subbundle \(W\subset V_{\mathrm{dR}}\).

To write down the projectors, take any rational algebraic frame of \(V_{\mathrm{dR}}\) over \(\mathbb Q(m)\), let \(T\) have columns \(v_0,\ldots,v_3\), and let \(Q\) be the matrix of the compact cup pairing.
Set

\begin{equation}\label{eq:Gd76}
\begin{gathered}
P_W=T(T^{\mathsf t}QT)^{-1}T^{\mathsf t}Q,\qquad P_K=1-P_W
\end{gathered}
\end{equation}

\begin{proposition}[rational descent, Hodge types and projectors]\label{res:rw-descent} Let \(V\), \(W\) and \(W_{\mathbb C}\) be as above.
\begin{enumerate}
\item[(i)] \(W_{\mathbb C}\) is irreducible, and \(W_{\mathbb C}\) descends as an embedded subspace to a rational Betti local subsystem \(W_B\subset V_B\).
\item[(ii)] \(W_B\) is a rational subvariation of Hodge numbers \((1,1,1,1)\), and its orthogonal complement \(K=W_B^\perp\subset V_B\) is a rank-two rational subvariation of types \((2,1)+(1,2)\).
\item[(iii)] In any rational algebraic frame of \(V_{\mathrm{dR}}\) over \(\mathbb Q(m)\), the matrices \(P_W\) and \(P_K\) of~\eqref{eq:Gd76} have entries in \(\mathbb Q(m)\), and \(\nabla(P_W)=0\).
Any apparent coordinate poles are removable: the projectors that these matrices represent extend regularly across \(\Gamma\), matching \(W_B\) and \(K\) under \(\mathrm{comp}_{\mathrm{dR}}\).
\item[(iv)] \(W\) and \(K\) remain the unique differential submodules of ranks \(4\) and \(2\) after extension of scalars from \(\mathbb Q\) to any characteristic-zero field \(\mathbb E\), and \(W_{\mathrm{dR}}\) is absolutely irreducible.
\end{enumerate}\end{proposition}

\begin{proof} We prove the four parts in order.

\emph{Part (i).} By Proposition~4.2.5(iii) and Theorem~4.2.6 of Deligne~[\ref{bib:deligne71}], applied directly on \(\Gamma\), the global rational monodromy representation of \(V\) is semisimple.
Hence its complexification \(V_{\mathbb C}\) is semisimple over \(\mathbb C\), since a finite-dimensional semisimple algebra in characteristic zero is separable.
If \(W_{\mathbb C}\) decomposed into two nonzero \(\pi_1(\Gamma(\mathbb C))\)-summands, its local monodromy around \(z=0\) would have at least two Jordan blocks, contradicting Section~\ref{sec:rw-jordan}.
Hence \(W_{\mathbb C}\) is irreducible.

Fix a rational Betti basis of \(V\) at a basepoint of \(\Gamma(\mathbb C)\).
For any \(\sigma\in\operatorname{Aut}(\mathbb C/\mathbb Q)\), applying \(\sigma\) to the coordinates of \(W_{\mathbb C}\) produces another four-dimensional \(\pi_1(\Gamma(\mathbb C))\)-submodule \(\sigma(W_{\mathbb C})\subset V_{\mathbb C}\).
It meets \(W_{\mathbb C}\) in dimension at least \(4+4-6=2>0\).
Irreducibility forces \(\sigma(W_{\mathbb C})=W_{\mathbb C}\) for all \(\sigma\in\operatorname{Aut}(\mathbb C/\mathbb Q)\).
So the reduced row-echelon Pl\"ucker coordinates of \(W_{\mathbb C}\) lie in \(\mathbb C^{\operatorname{Aut}(\mathbb C/\mathbb Q)}=\mathbb Q\), and \(W_{\mathbb C}\) descends as an embedded subspace to a rational Betti local subsystem \(W_B\subset V_B\).
This proves (i).

\emph{Part (ii).} To see that \(W_B\) is a subvariation of Hodge structure, let \(\xi\) be the \(H^{2,1}\) projection of \(\nabla_m\Omega\in F^2 V_{\mathbb C}=H^{3,0}(V)\oplus H^{2,1}(V)\).
Because \(H^{3,0}(V)=\mathbb C\Omega\subset W_{\mathbb C}\), subtracting the \(H^{3,0}\) component of \(\nabla_m\Omega\in W_{\mathbb C}\) shows that \(\xi\in W_{\mathbb C}\).
We have \(\xi\ne 0\) by Section~\ref{sec:G3} and the linear independence of \(v_0,v_1\).
Since \(W_B\) is rational, complex conjugation gives \(\overline\xi,\overline\Omega\in W_{\mathbb C}\).
The four nonzero classes \(\Omega,\xi,\overline\xi,\overline\Omega\) lie in distinct \((p,q)\) components and therefore span \(W_{\mathbb C}\).
This proves that \(W_B\) is a rational subvariation of Hodge numbers \((1,1,1,1)\), and that its orthogonal complement is a rank-two rational subvariation of types \((2,1)+(1,2)\), which is (ii).

\emph{Part (iii).} The matrix \(T^{\mathsf t}QT\) is the Gram matrix~\eqref{eq:Gd72} of \(v_0,\ldots,v_3\).
So \(P_W\) and \(P_K\) have entries in \(\mathbb Q(m)\), since \(\det(T^{\mathsf t}QT)=a(m)^4\ne 0\).
They satisfy \(\nabla(P_W)=0\) because both the image \(W\) and the kernel \(K\) are flat.
In a local horizontal frame around any point of \(\Gamma\), \(P_W\) is a constant matrix.
Any apparent coordinate poles are therefore removable, and \(P_W,P_K\) extend regularly across \(\Gamma\), matching \(W_B\) and \(K\) under \(\mathrm{comp}_{\mathrm{dR}}\).
This proves (iii).

\emph{Part (iv).} First work over \(\mathbb C(m)\).
Any rank-two differential submodule \(A\subset V_{\mathbb C(m)}\) projects trivially to the irreducible module \(W\), hence equals \(K\).
Any rank-four submodule projects isomorphically onto \(W\), so it is the graph of a horizontal morphism \(W\to K\).
This morphism vanishes by irreducibility, which forces equality with \(W\); any extra poles on \(\Gamma\) are removable in a local horizontal frame.
Over a general characteristic-zero field \(\mathbb E\), the defining coefficients of any putative distinct submodule generate a finitely generated subfield \(\mathbb E_0/\mathbb Q\), which admits an embedding \(\mathbb E_0\hookrightarrow\mathbb C\).
This reduces the question to \(\mathbb C(m)\) and establishes absolute irreducibility of \(W_{\mathrm{dR}}\) as well.
\end{proof}

Thus the piece \(W\) spanned by \(\Omega\) and its first three derivatives along \(\Gamma\) is defined over \(\mathbb Q\) and has one Hodge line of each type, its cup-orthogonal complement \(K\) is a rational plane of types \((2,1)+(1,2)\), and both are cut out by flat projectors that are rational in \(m\).
Sections~\ref{sec:G8} and~\ref{sec:A1} use these objects.
Section~\ref{sec:G8} transports the fiber \(W_{\tau b}\) at the rational point \(\tau b=\gamma(-7)\) to the symmetric fiber at \(b=(7,1)\), and Section~\ref{sec:A1} passes to the \(\ell\)-adic summands \(W_\ell\) and \(K_\ell\) by identifying the geometric étale and Betti monodromy representations.
\section{The splitting at \texorpdfstring{\(-1/7\)}{-1/7} and the crossing}\label{sec:rw-splitting}

This section proves the rational Betti part of \resultref{thm:A}{Theorem}: at \(\varphi=-1/7\), the rational cohomology \(H^3(Y_{-1/7})\) is the orthogonal sum of two nondegenerate rational Hodge planes, of types \((3,0)+(0,3)\) and \((2,1)+(1,2)\).
It then proves \resultref{prop:C}{Proposition}, which places this splitting at a transverse crossing of two curves in the base \(S\), and it proves a rational Betti Hodge splitting in the two complex fibers \(\varphi=33\pm 8\sqrt{17}\).

We use three earlier results.
The first is the rank-four subvariation \(W\) along the special curve \(\Gamma\): it is rational and polarized, of Hodge numbers \((1,1,1,1)\), and its orthogonal complement \(K\) has types \((2,1)+(1,2)\) (Sections~\ref{sec:G6} and~\ref{sec:G7}).
It rests on the exact computations \resref{comp:C1}{C1}, \resref{comp:C1b}{C1b} and \resref{comp:C2}{C2} of Section~\ref{sec:G5}, so the splittings proved in this section hold relative to them.
The second is the injectivity of the Kodaira--Spencer map on \(S\) (Section~\ref{sec:G3}), which sends distinct tangent directions on \(S\) to distinct lines in \(H^{2,1}\).
The third is \resultref{lem:M1}{Lemma}, which descends a decomposition of \(e_5H^3\) of the cover to \(Y_{-1/7}\).
The results of this section are used in Section~\ref{sec:A1}, which carries \(W\) and \(K\) to étale local systems and uses the decomposition at \(b=(7,1)\).

\subsection{Transport along the swap and the splitting at \texorpdfstring{\(-1/7\)}{-1/7}}\label{sec:G8}

This subsection proves the rational Hodge splitting at \(\varphi=-1/7\), which is the rational Betti part of \resultref{thm:A}{Theorem}.
The difficulty is one of location: \(W\) is defined over \(\Gamma\), while the quotient \(Y_\varphi\) is defined over the symmetric line \(L\).
So we carry the fiber of \(W\) at a point \(\tau b\) of \(\Gamma\) to a point \(b\) of \(L\).
Refined Gysin specialization of the graph closure of the coordinate swap \(\tau(s,M)=(-M,-s)\) defines, at each point \(p\) of \(S\), a rational Hodge isometry \(J_p:V_{\tau p}\to V_p\) that varies horizontally with \(p\).
Its value at \(b\) is the isometry \(J_b:V_{\tau b}\to V_b\).
It transports \(W_{\tau b}\) from \(\tau b=(-1,-7)=\gamma(-7)\) to \(b=(7,1)\), where its intersection with \(H_b=e_5 H^3(X_b)\) cuts out \(H^{3,0}\oplus H^{0,3}\).
The transverse base tangents give distinct \(H^{2,1}\) lines by Kodaira--Spencer injectivity.

We first construct \(J_p\).
Here \(p\) is any point of \(S\), \(V\) is the rank-six local system on \(S\) of~\eqref{eq:Gd16}, and \(V_p\) is its fiber at \(p\).
The involution \(\tau(s,M)=(-M,-s)\) is induced on coordinates by swapping \(X_0\leftrightarrow X_5\), the homogeneous coordinates with labels \(0\) and \(5\) in the six-coordinate presentation \(X_0,\ldots,X_5\) of Section~\ref{sec:G4.1}.
The involution \(\tau\) preserves \(S\).
The transposition of the two labels supplies the graph correspondence between the two fibers.
Take the closure of its graph, a cycle of relative codimension \(3\) in \(X_S\times_S\tau^*X_S\).
Apply \(e_4\) on both factors and form the refined Gysin pullback \(i_p^![\overline{\mathrm{Graph}}]\) along a fiber inclusion \(i_p\).
This defines a linear map \(J_p:V_{\tau p}\to V_p\).
The refined pullback specifies which cycle acts when a fiber of the graph closure acquires extra components.
The specialized class retains any excess components of a special fiber.
The cycle class of \(i_p^![\overline{\mathrm{Graph}}]\) equals the restriction of the global cycle class along \(i_p\), since locally the refined pullback intersects with the oriented normal discs of the base parameters.
Hence \(J_p\) is a morphism of rational Hodge structures.
A global class in the smooth proper relative product restricts to a flat class under local differentiable trivializations, so \(J_p\) varies horizontally with \(p\in S\).

Next we compute the action of \(J_p\) on the marked three-form \(\Omega\) of Section~\ref{sec:F2}.
To determine \(J_p(\Omega_{\tau p})\) on the dense torus open, write \(\alpha=x_1+\cdots+x_4\), \(\beta=\sigma_3(x_1,\ldots,x_4)\) (the third elementary symmetric polynomial), \(d=x_1x_2x_3x_4\) and \(z=x_5\), so the defining polynomial becomes

\begin{equation}\label{eq:Gd77}
\begin{gathered}
R_{s,M}=\beta z^2+(\alpha\beta+ud)z+M\alpha d.
\end{gathered}
\end{equation}

The coordinate involution \(z'=-\alpha-z\) has Jacobian \(-1\) and satisfies

\begin{equation}\label{eq:Gd78}
\begin{gathered}
R_{-M,-s}(x,z')=R_{s,M}(x,z),
\end{gathered}
\end{equation}

giving \(J_p(\Omega_{\tau p})=-\Omega_p\) on a dense open subset of \(S\), and hence across all of \(S\) by horizontality.

Next we show that \(J_p\) is an isometry, using a rigidity statement: any two horizontal rational Hodge morphisms on \(V\) that agree on \(\Omega\) coincide identically.
Indeed, by Section~\ref{sec:G3}, differentiating along the two independent base directions shows that their difference annihilates \(F^2 V\).
By rationality it also annihilates \(\overline{F^2 V}\), and \(F^2 V\oplus\overline{F^2 V}=V_{\mathbb C}\).
Applied to \(J_p J_{\tau p}\) and \(\mathrm{id}_V\), this gives \(J_p J_{\tau p}=\mathrm{id}\).
Transposing the graph swaps the two factors, and \(e_4\) is self-adjoint for \(Q_X\), so we also have \(J_p^\dagger=J_{\tau p}\).
Hence \(J_p\) is a polarized Hodge isometry, and the proof does not assume a regular \(\mathfrak S_6\)-action on \(X\).

We now specialize to the crossing point of Section~\ref{sec:rw-crossing}.
Take \(b=(7,1)\), so that \(\tau b=\tau(b)=(-1,-7)=\gamma(-7)\).
The tangent to \(\Gamma\) at \(\tau b\) is \(\operatorname{span}(1,3)\).
Its image under \(\mathrm d\tau_{\tau b}:T_{\tau b}S\to T_bS\) is \(\operatorname{span}(3,1)\), which is distinct from the tangent \(\operatorname{span}(1,0)\) to \(L\).
Both polarized rational weight-three Hodge four-spaces \(J_b(W_{\tau b})\) and \(H_b=e_5 H^3(X_b)\) contain \(H^{3,0}\oplus H^{0,3}\).
Their \(H^{2,1}\) lines are the Kodaira--Spencer images of these two distinct tangent lines.
By injectivity of the Kodaira--Spencer map (Section~\ref{sec:G3}), these \(H^{2,1}\) lines are distinct, and so are their conjugate \(H^{1,2}\) lines.
Write \(Q_{H_b}\) for the restriction of \(Q_X\) to \(H_b\times H_b\).
Consequently,

\begin{equation}\label{eq:Gd79}
\begin{gathered}
U=H_b\cap J_b(W_{\tau b}),\qquad U_{\mathbb C}=H^{3,0}\oplus H^{0,3},\\
E=U^{\perp_{H_b}},\qquad H_b=U\perp E
\end{gathered}
\end{equation}

decomposes \(H_b\) orthogonally into nondegenerate rational Hodge planes of types \((3,0)+(0,3)\) and \((2,1)+(1,2)\), and quotient pushforward descends this splitting to \(Y_{-1/7}\) through the transfer formulas~\eqref{eq:Gd5} of \resultref{lem:M1}{Lemma}:

\begin{equation}\label{eq:Gd80}
\begin{gathered}
U_B=\tfrac1{10}q_*U,\quad E_B=\tfrac1{10}q_*E,\quad
H^3(Y_{-1/7})=U_B\perp E_B,
\end{gathered}
\end{equation}

with \(q^*U_B=U\), \(q^*E_B=E\) and induced pairing \(Q_{H_b}/10\).
This establishes the rational Betti Hodge splitting of \resultref{thm:A}{Theorem}, relative to \resref{comp:C1}{C1}, \resref{comp:C1b}{C1b} and \resref{comp:C2}{C2}: the planes \(U_B\) and \(E_B\) are those of the theorem.

\subsection{The crossing and its precise Hodge consequence}\label{sec:G9}

This subsection proves \resultref{prop:C}{Proposition}.
Section~\ref{sec:G8} proved the splitting without \(\Psi\); as Section~\ref{sec:rw-crossing} says, the point of the proposition is that the parameter \(\varphi=-1/7\) sits where two curves in the base cross.
On the two-parameter base \(S\), the involution \(\Psi\) sends the symmetric line \(L\) to \(\tau(\Gamma)\), which meets \(L\) transversely at the single point \((7,1)\in S\).
A transverse crossing of two arbitrary curves would say nothing by itself about cohomology.
Here the second curve \(\Psi(L)\) is the curve \(\tau(\Gamma)\) over which the graph isometry of Section~\ref{sec:G8} carries \(W\), and this equality is the link between the two subsections.

\begin{proof}[Proof of \resultref{prop:C}{Proposition}] For \(\Psi(s,M)=(64s/u^2,64M/u^2)\), with \(u'\), \(D_2'\) and \(D_4'\) the values of \(u\), \(D_2\) and \(D_4\) at \(\Psi(s,M)\) as in Section~\ref{sec:rw-crossing}, direct substitution gives

\begin{equation}\label{eq:Gd81}
\begin{gathered}
u'=64/u,\quad D_2'=16D_4/u^2,\quad D_4'=256D_2/u^2,\quad\Psi^2=1,
\end{gathered}
\end{equation}

so \(\Psi\) preserves \(S\) and maps \(L=S\cap\{M=1\}\) to \(S\cap\{u^2-64M=0\}\).
Along \(M=1\) we have \(u=s+1\), so the equation \((s+1)^2=64\) has roots \(s=7\) and \(s=-9\).
Since \((-9,1)\) satisfies \(D_2=0\), we have \(L\cap\Psi(L)=\{(7,1)\}\).
There the gradients \((0,1)\) and \((16,-48)\) of \(M-1\) and \(u^2-64M\) are linearly independent, so the crossing is transverse.

It remains to derive the Hodge consequence.
Because \(\tau(\Gamma)=\Psi(L)\), the tangent \(\operatorname{span}(3,1)\) to \(\Psi(L)\) at \((7,1)\) is precisely \(\mathrm d\tau(T_{\tau b}\Gamma)\).
Now combine the rational polarized subvariation \(W\) on \(\Gamma\) (Section~\ref{sec:G7}), the graph isometry \(J_b\) of Section~\ref{sec:G8} and Kodaira--Spencer injectivity on \(S\).
With these, transversality of \(L\) and \(\Psi(L)\) at \((7,1)\) separates the two \(H^{2,1}\) lines and cuts out \(H^{3,0}\oplus H^{0,3}\) as a rational Hodge plane.
This proves \resultref{prop:C}{Proposition}.
\end{proof}

Here \(\Psi\) acts only on the parameter space \(S\).
No lift of \(\Psi\) to a correspondence on \(X_S\) is proved or needed.

\subsection{The fibers at \texorpdfstring{\(\varphi=33\pm 8\sqrt{17}\)}{phi = 33 +- 8 sqrt(17)}}\label{sec:G10}

This subsection proves a rational Betti Hodge splitting at two further fibers, \(\varphi=33\pm 8\sqrt{17}\).
At these two quadratic intersection points, the special curve \(\Gamma\) meets the symmetric line \(L\) directly on \(S\), so no graph correspondence is needed to compare their cohomology; the proof uses transversality and Kodaira--Spencer injectivity (Section~\ref{sec:G3}).

Write \(p\) for either of these two intersection points.
At \(p\) we decompose \(H_p=e_5 H^3(X_p)\) orthogonally into a rational Hodge plane \(U_p\) with complexification \(H^{3,0}\oplus H^{0,3}\) and its orthogonal complement \(E_p\), of types \((2,1)+(1,2)\), and we descend \(H_p=U_p\perp E_p\) to \(H^3(Y_\varphi(\mathbb C),\mathbb Q)\).
This is the rational Betti Hodge decomposition referred to in the following statement.

\begin{proposition}[quadratic-point rational Hodge statement]\label{res:rw-quadratic-fibers} The rational Betti Hodge decomposition of Section~\ref{sec:G10} holds in each complex fiber \(\varphi=33\pm 8\sqrt{17}\) on the smooth open \(S\), relative to computations \resref{comp:C1}{C1}, \resref{comp:C1b}{C1b} and \resref{comp:C2}{C2}.\end{proposition}

Here rationality refers to the Betti cohomology \(H^3(Y_\varphi(\mathbb C),\mathbb Q)\) of each individual complex fiber.
Neither Galois stability over \(\mathbb Q(\sqrt{17})\) nor modularity is asserted, and we make no assertion about number-field descent of a motive.

\begin{proof} We first locate the two points.
Along \(L=\{M=1\}\), the defining equation of \(\Gamma\) becomes \(s^2+66s+1=0\), whose roots \(s=-33\pm 8\sqrt{17}\) correspond to \(\varphi=-1/s=33\pm 8\sqrt{17}\).
At both points \(s\), \(M\) and \(u=s+1\) are nonzero.
Along \(L\), the locus \(D_2=0\) is \(s\in\{-1,-9\}\) and the locus \(D_4=0\) is \(s\in\{-9,-25\}\), and no value in either set satisfies \(s^2+66s+1=0\).
Both points therefore lie in \(S\cap\Gamma\), so the fiber \(W_p\) of the subvariation \(W\) of Section~\ref{sec:G7} is defined at \(p\).

Next we compare two Hodge structures at each of these points.
At either root, the tangent to \(\Gamma\) is \(\operatorname{span}(s+1,-(s+33))\).
It is transverse to the tangent \(\operatorname{span}(1,0)\) of \(L\), since \(s+33=\pm 8\sqrt{17}\ne 0\).
By injectivity of the Kodaira--Spencer map on \(S\) (Section~\ref{sec:G3}), the rational polarized weight-three Hodge structures \(W_p\) and \(H_p=e_5 H^3(X_p)\) have distinct \(H^{2,1}\) lines while sharing \(H^{3,0}\oplus H^{0,3}\).
Their intersection \(U_p=H_p\cap W_p\) is therefore a two-dimensional rational Hodge structure with complexification \(H^{3,0}\oplus H^{0,3}\).
Its orthogonal complement \(E_p=U_p^{\perp_{H_p}}\) has types \((2,1)+(1,2)\).
Finally, \(\frac{1}{10}q_*\) descends \(H_p=U_p\perp E_p\) to \(H^3(Y_\varphi(\mathbb C),\mathbb Q)\).

This establishes the rational Betti Hodge decomposition in each of the two complex fibers \(\varphi=33\pm 8\sqrt{17}\).
\end{proof}
\section{Galois-stable planes and their Hodge--Tate weights}\label{sec:A}

Section~\ref{sec:G8} split the degree-three rational Betti cohomology of the compact fiber at \(\varphi=-1/7\) into two rational Hodge planes.
In this section we pass to \(\ell\)-adic cohomology.
This section and the next together prove the arithmetic statements of \resultref{thm:A}{Theorem}: at every prime \(\ell\) the two planes give \(G_{\mathbb Q}\)-stable \(\ell\)-adic planes, and these are modular of level \(14\) in the sense of~\eqref{eq:A2} below.
This section constructs the planes and finds their Hodge--Tate weights; the modular identification comes after it.

We first fix the objects.
The arithmetic conclusions concern the fiber at \(\varphi=-1/7\).
Let \(X\) be the cover \(X_\varphi\) of Section~\ref{sec:F1} at \(\varphi=-1/7\), which is also the fiber \(X_b\) of the two-parameter family at \(b=(7,1)\), and let \(q:X\to Y=X/G\) be the degree-ten étale quotient by the group \(G\) of Section~\ref{sec:F2}, so that \(Y=Y_{-1/7}\).
In~\eqref{eq:A1}, \(H\) denotes \(H^3(Y)\) in either the Betti or the \(\ell\)-adic realization, with the same realization understood on \(X\).
We mark \(Y\) by \(\varphi=-1/s\) and \(\Omega=-\varphi\omega_X\), with compact cup pairing \(Q_X\) on \(X\) and \(Q_Y\) on \(Y\), as in Section~\ref{sec:F2}.
Put

\begin{equation}\label{eq:A1}
\begin{gathered}
H_B=H^3(Y(\mathbb C),\mathbb Q),\qquad H_\ell=H^3_{\mathrm{\acute et}}(Y_{\overline{\mathbb Q}},\mathbb Q_\ell),\\
q^*H=e_5H^3(X),\qquad(q^*)^{-1}=\tfrac1{10}q_*,\\
Q_X(q^*\alpha,q^*\beta)=10Q_Y(\alpha,\beta).
\end{gathered}
\end{equation}

So \(H_B\) and \(H_\ell\) are the Betti and \(\ell\)-adic realizations \(H^3_B\) and \(H^3_\ell\) of Section~\ref{sec:rw-conventions} for \(Y=Y_{-1/7}\), and the last two lines restate the bridge of \resultref{lem:M1}{Lemma} in this notation.

Building on the rational Betti Hodge splitting \(H_B=U_B\perp E_B\) of types \((3,0)+(0,3)\) and \((2,1)+(1,2)\), we prove for every prime \(\ell\) a \(G_{\mathbb Q}\)-equivariant orthogonal decomposition into nondegenerate two-dimensional subspaces

\begin{equation}\label{eq:A2}
\begin{gathered}
H_\ell=U_\ell\perp E_\ell,\qquad U_\ell\cong\rho_{f_4,\ell},\\
E_\ell\cong\rho_{f_2,\ell}(-1).
\end{gathered}
\end{equation}

Part~II imports the planes of Section~\ref{sec:A1} and their weight partition from Section~\ref{sec:A2}.
Neither subsection uses the filtered relative comparison of Diao--Lan--Liu--Zhu~[\ref{bib:diao23}], which enters in Section~\ref{sec:A4}, or any modular-form identification.

The arguments of this section use the compact geometric inputs proved in Sections~\ref{sec:G2}--\ref{sec:G8}, which Section~\ref{sec:G11} recalls.
The modular identification adds the point-count formula of \resultref{lem:M2}{Lemma} (Section~\ref{sec:Mcounts-and-the-fixed-compact-trace}) and the finite computations \resref{comp:C0}{C0} and \resref{comp:C3}{C3}--\resref{comp:C7}{C7}.

\subsection{Good reduction outside \texorpdfstring{\(210\)}{210}}\label{sec:Aintegral-good-model-and-ramification}

We first show that \(Y_{-1/7}\) has a smooth proper model away from \(2,3,5,7\), that is, over \(\mathbb Z[1/210]\).
This bounds the ramification of \(H_\ell\) for the irreducibility argument of Section~\ref{sec:A2}, for the Serre--Tate argument of Section~\ref{sec:Athe-complete-elliptic-population} and for the parity argument of Section~\ref{sec:A8}.
We check in turn the toric ambient, the boundary charts, the torus and the group action.

Over \(\mathbb Z[1/(2\cdot 3\cdot 5\cdot 7)]\), the split permutohedral fourfold \(P\) of the \(A_4\) Weyl fan is smooth and projective, and the ten negative-surface ideals and their product are defined over \(\mathbb Z[1/(2\cdot 3\cdot 5\cdot 7)]\).
At a boundary node we use the étale coordinates of Section~\ref{sec:M}, writing \(R_0\) for the coordinate \(R=a_6xwz\) there; the equation is \(UV=yR_0\) and the center ideal is \((U,y)\).
The boundary node blowup charts \(y=U\xi,V=\xi R_0\) and \(U=yt,R_0=tV\) for \(UV=yR_0\) are smooth over \(\mathbb Z[1/(2\cdot 3\cdot 5\cdot 7)]\) and glue with the ambient toric charts.
On the torus at \((1,1,1,1,1,-7)\) in residue characteristic \(p\ne 2\), any critical point has coordinates proportional to five signs.
This gives \((\sum x_i)(\sum x_i^{-1})\in\{1,9,25\}\), whose difference from \(-7\) is \(\{8,16,32\}\subset \mathbb Z[1/(2\cdot 3\cdot 5\cdot 7)]^\times\).
Thus \(X\) is smooth and projective over \(\mathbb Z[1/(2\cdot 3\cdot 5\cdot 7)]\).

The group \(G\) also acts freely over \(\mathbb Z[1/(2\cdot 3\cdot 5\cdot 7)]\).
On boundary strata, nonidentity elements preserve no chain cone.
On the torus, a five-cycle eigenline forces either \(0=-7\) (for a nontrivial fifth root) or \(25=-7\) (for eigenvalue \(1\)), while inversion forces \(-7\in\{1,9,25\}\); all these differences are invertible in \(\mathbb Z[1/(2\cdot 3\cdot 5\cdot 7)]\).
Since \(10\in \mathbb Z[1/(2\cdot 3\cdot 5\cdot 7)]^\times\), the quotient \(Y_{-1/7}=X/G\) is smooth and proper over \(\mathbb Z[1/(2\cdot 3\cdot 5\cdot 7)]\).
By smooth proper base change, for any prime \(\ell\), \(H_\ell\) (and each of its \(G_{\mathbb Q}\)-stable summands) is unramified outside \(\{2,3,5,7,\ell\}\).
In particular, at \(\ell\in\{2,5\}\) it is unramified outside \(\Sigma=\{2,3,5,7\}\) (without asserting good reduction at \(3\) or \(5\)).

\subsection{The \texorpdfstring{\(\ell\)}{l}-adic planes}\label{sec:A1}\label{sec:G11}

This subsection turns the rational Hodge planes of Section~\ref{sec:G8} into \(G_{\mathbb Q}\)-stable nondegenerate planes \(U_\ell\) and \(E_\ell\) at \(\varphi=-1/7\), before any modular identification.
The idea is this.
Higher-direct-image comparison carries \(W\) and \(K\) to étale local systems on \(\Gamma_{\overline{\mathbb Q}}\).
For the family over the curve \(\Gamma\), the irreducible rank-four subsheaf \(W\) and its rank-two orthogonal complement \(K\) are the only subsheaves of their ranks stable under the geometric fundamental group \(\pi_1^{\mathrm{\acute et}}(\Gamma_{\overline{\mathbb Q}})\).
Because that group is normal in the arithmetic fundamental group \(\pi_1^{\mathrm{\acute et}}(\Gamma)\) of \(\Gamma\), the arithmetic group maps each of them to a stable subsheaf of the same rank, so it fixes both (\resultref{lem:Ar1}{Lemma}).
Specializing at \(\tau b\) and applying the \(\mathbb Q\)-rational maps \(J_b\) and \(e_5\) then produces the planes, which Sections~\ref{sec:A2} and~\ref{sec:A4} study.

The family over \(\Gamma\) is the family \(f_\Gamma:X_\Gamma\to\Gamma\) of Section~\ref{sec:G7}: the smooth projective family of small resolutions with coefficients \((1,1,1,1,M,-s)\) over the base \(S\) of~\eqref{eq:Gd2}, pulled back along

\begin{equation}\label{eq:Ad4}
\begin{gathered}
\gamma(m)=\left(-\frac{64}{(m-1)^2},\frac{64m}{(m-1)^2}\right),\\
\Gamma=\operatorname{Spec}\mathbb Q[m,1/(m(m-1)(m-9)(m-25))].
\end{gathered}
\end{equation}

Here \(\gamma\) parametrizes the special curve \(\Gamma\) of~\eqref{eq:Fd5} by \(m=-M/s\), as in~\eqref{eq:Gd58}, and the second line of~\eqref{eq:Ad4} presents \(\Gamma\) as a curve over \(\mathbb Q\).
The \(\mathfrak S_4\)-sign projector \(e_4\) cuts out the rank-six rational variation \(V=e_4 R^3 f_*\mathbb Q\) of Hodge numbers \((1,2,2,1)\) of Section~\ref{sec:G3}, here restricted to \(\Gamma\).
On it we use \(W\), \(K\) and their horizontal projectors from \resultref{res:rw-descent}{Proposition} (Section~\ref{sec:G7}), which rest on computations \resref{comp:C1}{C1}, \resref{comp:C1b}{C1b} and \resref{comp:C2}{C2}.
To pass from \(\tau b\in\Gamma\) to \(b\in L\), we use the \(\mathbb Q\)-defined Hodge isometry \(J_b:V_{\tau b}\to V_b\) with \(J_b(\Omega_{\tau b})=-\Omega_b\) (Section~\ref{sec:G8}).

We now write the decomposition at \(b=(7,1)\) in the form used below.
Write \(V_b=e_4 H^3(X_b)\), \(H_b=e_5 H^3(X_b)\), \(W'=J_b(W_{\tau b})\) and \(K'=J_b(K_{\tau b})\).
Self-adjointness of \(e_5\) yields

\begin{equation}\label{eq:Gd82}
\begin{gathered}
U=H_b\cap W',\quad E=e_5(K'),\quad\dim U=\dim E=2,\\
E=U^{\perp_{H_b}},\qquad H_b=U\perp E.
\end{gathered}
\end{equation}

\addtocounter{equation}{-1}\refstepcounter{equation}\label{eq:A4}%
Indeed, the annihilator of \(e_5(K')\) in \(H_b\) under \(Q_{H_b}\) is \(H_b\cap (K')^\perp=H_b\cap W'=U\).
So \(\dim e_5(K')=4-2=2\), \(e_5(K')=U^{\perp_{H_b}}\), and \(e_5:K'\xrightarrow{\sim} E\) is an isomorphism.
By Section~\ref{sec:G8}, \(U\) and \(E\) are rational Hodge planes of types \((3,0)+(0,3)\) and \((2,1)+(1,2)\), with fiber Hodge filtration determined by the compact Hodge intersection.
Nondegeneracy of \(U\) and \(E\) follows from the Hodge types and the polarization in Section~\ref{sec:G8}, with orthogonal projectors

\begin{equation}\label{eq:Gd83}
\begin{gathered}
P_E=T(T^{\mathsf t}Q_{H_b}T)^{-1}T^{\mathsf t}Q_{H_b},\qquad P_U=1_{H_b}-P_E
\end{gathered}
\end{equation}

for any basis matrix \(T\) of \(E\subset H_b\).

Because \(J_b\) and \(e_5\) are defined over \(\mathbb Q\), \(G_{\mathbb Q}\)-stability of \(W_{\tau b}\) and \(K_{\tau b}\) implies \(G_{\mathbb Q}\)-stability of \(W'\), \(K'\), \(E\) and \(U\), descending via \(\frac{1}{10}q_*\) with cup pairing \(Q_{H_b}/10\) to \(Y_{-1/7}\).
So the Galois stability of the planes reduces to that of the two fibers at \(\tau b\), and this rests on the following elementary lemma.

\begin{lemma}[normality preserves unique embedded summands]\label{lem:Ar1} Let \(V\) be a representation of a group \(\Pi\) over a field, and let \(N\triangleleft\Pi\) be a normal subgroup such that \(V=W\oplus K\) as \(N\)-modules with \(\dim W=4\), \(\dim K=2\) and \(W\) absolutely irreducible.
Then \(W\) and \(K\) are the unique \(N\)-submodules of \(V\) of dimensions \(4\) and \(2\), respectively, and both are \(\Pi\)-stable.\end{lemma}

\begin{proof} For any two-dimensional \(N\)-submodule \(\mathcal A\subset V\), projection \(\mathcal A\to W\) vanishes by irreducibility of \(W\) and \(\dim \mathcal A<\dim W\), forcing \(\mathcal A=K\).
For any four-dimensional \(N\)-submodule \(\mathcal A\subset V\), projection \(\mathcal A\to W\) is nonzero (since \(\dim K=2\)) and hence an isomorphism by irreducibility and dimension.
This exhibits \(\mathcal A\) as the graph of an \(N\)-homomorphism \(W\to K\).
Any nonzero map from the irreducible module \(W\) would be injective, which is impossible since \(\dim W>\dim K\), so \(\mathcal A=W\).
Finally, for any \(g\in\Pi\), normality of \(N\) makes \(gW\) and \(gK\) \(N\)-submodules of dimensions \(4\) and \(2\), so uniqueness gives \(gW=W\) and \(gK=K\).
\end{proof}

The lemma says that if a normal subgroup has only one invariant subspace of a given dimension, the whole group preserves that subspace.

We apply \resultref{lem:Ar1}{Lemma} to the étale fundamental group of \(\Gamma\).
Théorème~6.1 of SGA~1, Exposé~IX~[\ref{bib:grothendieck71}], applied to the geometrically connected curve \(\Gamma/\mathbb Q\), gives the homotopy exact sequence of étale fundamental groups (written \(\pi_1\) from now on)

\begin{equation}\label{eq:Ad7}
\begin{gathered}
\pi_1(\Gamma_{\overline{\mathbb Q}})\longrightarrow\pi_1(\Gamma)\longrightarrow G_{\mathbb Q}\longrightarrow1,
\end{gathered}
\end{equation}

in which the image of the geometric fundamental group is normal.
To apply \resultref{lem:Ar1}{Lemma} we need \(\ell\)-adic summands \(W_\ell\) and \(K_\ell\), and we get them by identifying the geometric étale and Betti monodromy representations.
For this we need two comparisons between the topological and the étale side, one for covers and one for higher direct images of proper morphisms with finite constant torsion sheaves.
We then pass to inverse limits and tensor with \(\mathbb Q_\ell\), compatibly with pullbacks, cup products and \(e_4\).
We take the comparison of covers from Théorème~5.1 and Corollaire~5.2 of SGA~1, Exposé~XII~[\ref{bib:grothendieck71}], and that of higher direct images from Théorème~4.1 of SGA~4, Exposé~XVI~[\ref{bib:artin73}].
For \(f:X_S\to S\), write \(V_\ell=e_4R^3f_*\mathbb Q_\ell\) in étale cohomology, using the same notation for its restriction to \(\Gamma\).
This yields embedded \(\pi_1(\Gamma_{\overline{\mathbb Q}})\)-summands \(W_\ell\oplus K_\ell=V_\ell\).

Absolute irreducibility of \(W_\ell\) and uniqueness of \((W_\ell,K_\ell)\) persist over \(\mathbb Q_\ell\).
Indeed, any additional \(\pi_1(\Gamma_{\overline{\mathbb Q}})\)-submodule over \(\overline{\mathbb Q}_\ell\) would be defined over a finitely generated subfield of \(\overline{\mathbb Q}_\ell\) over \(\mathbb Q\), since the monodromy matrices of \(V_B\) are rational.
That subfield embeds into \(\mathbb C\), and the submodule would then contradict Section~\ref{sec:G7}.
\resultref{lem:Ar1}{Lemma} therefore makes \(W_\ell\) and \(K_\ell\) \(\pi_1(\Gamma)\)-stable for every prime \(\ell\).
We write \(P_{K,\ell}\) for the resulting \(\pi_1(\Gamma)\)-equivariant projector of \(V_\ell\) onto \(K_\ell\) along \(W_\ell\).
Pulling back along \(\tau b\in\Gamma(\mathbb Q)\) produces \(G_{\mathbb Q}\)-subrepresentations \(W_{\ell,\tau b}\oplus K_{\ell,\tau b}=V_{\ell,\tau b}\).

In the next display we identify \(H_\ell\) with its pullback \(q^*H_\ell=e_5H^3_{\mathrm{\acute et}}(X_{b,\overline{\mathbb Q}},\mathbb Q_\ell)\).
Let \(i_H\) and \(i_{JW}\) be the inclusions of \(q^*H_\ell\) and \(J_b(W_{\ell,\tau b})\), respectively, into the fiber \(V_{\ell,b}\) of \(V_\ell\) at \(b\).
Applying the \(\mathbb Q\)-rational morphisms \(J_b\) and \(e_5\) expresses~\eqref{eq:A4} as the kernel and image of \(G_{\mathbb Q}\)-equivariant maps:

\begin{equation}\label{eq:A5}
\begin{gathered}
U_\ell=\ker[(i_H,-i_{JW}):H_\ell\oplus J_b(W_{\ell,\tau b})\longrightarrow V_{\ell,b}],\\
E_\ell=\operatorname{im}[e_5J_b:K_{\ell,\tau b}\longrightarrow H_\ell],
\end{gathered}
\end{equation}

where \(U_\ell\) is embedded into \(H_\ell\) via the first projection.
Singular--étale comparison commutes with the graph maps and identifies \(U_\ell\) and \(E_\ell\) with \(U_B\otimes\mathbb Q_\ell\) and \(E_B\otimes\mathbb Q_\ell\), each of dimension \(2\).
Self-adjointness of \(e_5\) identifies the annihilator of \(e_5 J_b(K_{\ell,\tau b})\) in \(H_\ell\) with \(H_\ell\cap J_b(K_{\ell,\tau b})^\perp=U_\ell\), so \(E_\ell=U_\ell^\perp\) and \(e_5 J_b:K_{\ell,\tau b}\xrightarrow{\sim} E_\ell\) is a \(G_{\mathbb Q}\)-isomorphism.

We now construct the equivariant projector on \(q^*H_\ell\) and transport it to \(H_\ell\) by the inverse of \(q^*\).
In any symplectic representation \(\mathcal L\) with values in \(\mathbb Q_\ell(-3)\), a nondegenerate \(G_{\mathbb Q}\)-stable plane \(\Lambda\subset \mathcal L\) satisfies \(\Lambda\xrightarrow{\sim} \Lambda^\vee(-3)\).
Composing the inverse with restriction \(\mathcal L\to \Lambda^\vee(-3)\) yields a \(G_{\mathbb Q}\)-equivariant projector \(\mathcal L\to \Lambda\) with kernel \(\Lambda^\perp\).
This gives \(\mathcal L=\Lambda\oplus \Lambda^\perp\) directly, without invoking semisimplicity of \(H^3_{\mathrm{\acute et}}\).
Here \(\mathcal L=q^*H_\ell\) and \(\Lambda=e_5J_b(K_{\ell,\tau b})\), so under the identification in~\eqref{eq:A5} the projector has image \(E_\ell\) and kernel \(U_\ell\).
Pushing forward by \(\frac{1}{10}q_*\) with pairing \(Q_{H_b}/10\) transfers this orthogonal decomposition to \(Y_{-1/7}\).

So at every prime \(\ell\) the \(\ell\)-adic images of the Betti planes \(U_B\) and \(E_B\) are \(G_{\mathbb Q}\)-stable, nondegenerate and orthogonal, and they split \(H_\ell=U_\ell\perp E_\ell\) as a representation of \(G_{\mathbb Q}\).

\subsection{Strictness and the weight partition}\label{sec:A2}

This subsection shows that the two planes \(U_\ell\) and \(E_\ell\) of Section~\ref{sec:A1} are de Rham and absolutely irreducible, and that one has Hodge--Tate weights \(\{0,3\}\) and the other \(\{1,2\}\).
For irreducibility, every finitely ramified de Rham character of \(G_{\mathbb Q}\) valued in a finite extension of \(\mathbb Q_\ell\) is a finite-order character times an integer power of the cyclotomic character and therefore has even motivic weight (\resultref{lem:Ar2}{Lemma}).
Purity of odd weight \(3\) then rules out one-dimensional subquotients over \(\overline{\mathbb Q}_\ell\) and implies absolute irreducibility of each two-dimensional plane (\resultref{lem:Ar3}{Lemma}).
Section~\ref{sec:A5} uses both lemmas, and Section~\ref{sec:A9} uses \resultref{lem:Ar3}{Lemma}.

We begin with the weights.
For every \(\ell\), \(H_\ell\) is de Rham at \(\ell\) by smooth proper \(p\)-adic comparison.
By Fontaine~[\ref{bib:fontaine94}], in particular his Théorème~3.8, the category of de Rham representations is closed under subquotients and finite scalar extensions, with strict induced filtrations on Fontaine's de Rham functor \(\mathbf D_{\mathrm{dR}}\).
Each plane \(A\in\{U_\ell,E_\ell\}\) in~\eqref{eq:A5} is therefore de Rham, and its nondegenerate alternating pairing gives

\begin{equation}\label{eq:A6}
\begin{gathered}
\bigwedge^2 A\cong\mathbb Q_\ell(-3),\qquad\det A=\chi_\ell^{-3}.
\end{gathered}
\end{equation}

Since \(H_\ell\) has Hodge--Tate weights \(\{0,1,2,3\}\) with multiplicity one, strictness partitions those four weights between the two planes.
By~\eqref{eq:A6}, the weights of each plane sum to \(3\).
This yields one plane \(V_\ell^{03}\) of weights \(\{0,3\}\) and one plane \(V_\ell^{12}\) of weights \(\{1,2\}\).
So the only freedom left is which of \(U_\ell\) and \(E_\ell\) carries which pair, and Section~\ref{sec:A4} settles it.

We turn to irreducibility.
It rests on two lemmas: a classification of the finitely ramified de Rham characters of \(G_{\mathbb Q}\) valued in a finite extension of \(\mathbb Q_\ell\), and its consequence for finitely ramified de Rham representations pure of odd weight.

\begin{lemma}[finite-coefficient rank-one classification over \(\mathbb Q\)]\label{lem:Ar2} Let \(\mathbb E/\mathbb Q_\ell\) be a finite extension and \(\psi:G_{\mathbb Q}\to \mathbb E^\times\) a continuous character that is unramified outside finitely many primes and de Rham at \(\ell\).
Then \(\psi=\varepsilon\chi_\ell^k\) for some \(k\in\mathbb Z\) and some finite-order character \(\varepsilon\).\end{lemma}

\begin{proof} The plan is to read off \(k\) from inertia at \(\ell\) and then to show that \(\varepsilon=\psi\chi_\ell^{-k}\) is trivial on an open subgroup of every inertia group, so that class field theory makes its image finite.
Compactness of \(G_{\mathbb Q}\) forces \(v_{\mathbb E}(\psi(G_{\mathbb Q}))=\{0\}\), so \(\psi\) takes values in \(\mathcal O_{\mathbb E}^\times\).
Viewed as a \([\mathbb E:\mathbb Q_\ell]\)-dimensional \(\mathbb Q_\ell\)-representation, \(\mathbb E(\psi)\) is abelian, Hodge--Tate, and has semisimple inertia action because multiplication by elements of the separable extension \(\mathbb E/\mathbb Q_\ell\) diagonalizes over \(\overline{\mathbb Q}_\ell\).
By Tate's local-algebraicity theorem, local class field theory identifies \(\psi|_{I_\ell}\) on an open subgroup of \(\mathbb Z_\ell^\times\) with a \(\mathbb Q_\ell\)-algebraic homomorphism \(\mathbb G_{m,\mathbb Q_\ell}\to\operatorname{Res}_{\mathbb E/\mathbb Q_\ell}\mathbb G_{m,\mathbb E}\) (Serre~[\ref{bib:serre89}], in particular Théorème~3 in Appendix~A7 to Chapter~III).
By restriction-of-scalars adjunction, \(\operatorname{Hom}_{\mathbb Q_\ell}(\mathbb G_{m,\mathbb Q_\ell},\operatorname{Res}_{\mathbb E/\mathbb Q_\ell}\mathbb G_{m,\mathbb E})\cong\operatorname{Hom}_{\mathbb E}(\mathbb G_{m,\mathbb E},\mathbb G_{m,\mathbb E})\cong\mathbb Z\), so this algebraic character is \(x\mapsto x^k\) for some \(k\in\mathbb Z\).
After adjusting by the corresponding power of \(\chi_\ell\), the character \(\varepsilon=\psi\chi_\ell^{-k}\) is trivial on an open subgroup of \(I_\ell\).

At each prime \(p\ne\ell\), local reciprocity identifies the image of inertia in the abelianized decomposition group with \(\mathbb Z_p^\times\), whose sufficiently small principal units are pro-\(p\).
On the other hand, \(\mathcal O_{\mathbb E}^\times\) has a torsion-free pro-\(\ell\) open subgroup.
Any continuous homomorphism from a pro-\(p\) group to a pro-\(\ell\) group is trivial.
Hence \(\varepsilon\) is trivial on an open subgroup \(\mathcal U_{p,n_p}\subset\mathbb Z_p^\times\) at each of the finitely many ramified primes, and on \(\mathbb Z_p^\times\) at all unramified primes; here \(\mathcal U_{p,0}=\mathbb Z_p^\times\) and \(\mathcal U_{p,n}=1+p^n\mathbb Z_p\).
By global class field theory, as in Serre~[\ref{bib:serre89}], \(\varepsilon\) factors through the finite ray-class quotient

\begin{equation}\label{eq:A7}
\begin{gathered}
\mathbb A_{\mathbb Q}^{*}/\left(\mathbb Q^{*}\mathbb R_{>0}\prod_p\mathcal U_{p,n_p}\right)
\end{gathered}
\end{equation}

and therefore has finite image.
\end{proof}

\begin{lemma}[odd weight excludes a geometric line]\label{lem:Ar3} A finitely ramified de Rham representation of \(G_{\mathbb Q}\), pure of odd weight \(w\), admits no one-dimensional \(G_{\mathbb Q}\)-subquotient over \(\overline{\mathbb Q}_\ell\).\end{lemma}

\begin{proof} Any line or finite flag over \(\overline{\mathbb Q}_\ell\) is defined over a finite extension \(\mathbb E/\mathbb Q_\ell\) generated by the coordinates of a basis.
The resulting subquotient inherits continuity, finite ramification and (by Fontaine's subquotient theorem~[\ref{bib:fontaine94}]) the de Rham property.
\resultref{lem:Ar2}{Lemma} writes the resulting character as \(\varepsilon\chi_\ell^k\) (\(k\in\mathbb Z\)), whose geometric Frobenius eigenvalue at a good prime \(p\) has complex absolute value \(p^{-k}\).
Purity requires absolute value \(p^{w/2}\), which is impossible for odd \(w\) and integer \(k\).
\end{proof}

We now apply \resultref{lem:Ar3}{Lemma} to the two planes.
They are de Rham by the argument above, and finitely ramified because \(H_\ell\) and each of its \(G_{\mathbb Q}\)-stable summands are unramified outside \(\{2,3,5,7,\ell\}\) (Section~\ref{sec:Aintegral-good-model-and-ramification}).
By Théorème~1.6 of Deligne~[\ref{bib:deligne74}] and smooth proper base change, \(H_\ell\) is pure of odd weight \(3\).
Any subquotient has Frobenius eigenvalues drawn from those of the ambient space, without assuming semisimplicity.
\resultref{lem:Ar3}{Lemma} therefore shows that both two-dimensional planes \(V_\ell^{03}\) and \(V_\ell^{12}\) are absolutely irreducible over \(\overline{\mathbb Q}_\ell\).

\subsection{Which plane carries which weights}\label{sec:A4}

Section~\ref{sec:A2} left open which of \(U_\ell\) and \(E_\ell\) carries the weights \(\{0,3\}\).
We settle this through \(E_\ell\), which \(e_5 J_b\) identifies with the fiber \(K_{\ell,\tau b}\) (Section~\ref{sec:A1}): we compute the Hodge--Tate weights of \(K_{\ell,\tau b}\) inside the family over the whole curve \(\Gamma\), where the projector \(P_{K,\ell}\) is defined.
The comparison theorem we apply is the filtered relative comparison of Diao--Lan--Liu--Zhu~[\ref{bib:diao23}]; the identification of the planes is our own.

The idea is the following.
Suppose an algebraized relative \(p\)-adic Hodge comparison sends the \(\ell\)-adic projector onto \(K_\ell\) to a horizontal idempotent on \((V_{\mathrm{dR}},\nabla)\) over \(\mathbb Q_\ell(m)\).
Then the scalar-extension uniqueness proved in Section~\ref{sec:G7} identifies its image and kernel with \(K_{\mathrm{dR}}\) and \(W_{\mathrm{dR}}\), the de Rham realizations of \(K\) and of the subbundle \(W\subset V_{\mathrm{dR}}\) of Section~\ref{sec:G7}.
This allows filtered specialization at \(\tau b\) to read off the Hodge--Tate weights of \(E_\ell\) and \(U_\ell\).

To match the Betti plane \(U_B\) with \(V_\ell^{03}\), we proceed in three steps.
First, we apply the relative logarithmic Riemann--Hilbert functor of Diao--Lan--Liu--Zhu~[\ref{bib:diao23}] (DLLZ below) to the \(\ell\)-adic projector \(P_{K,\ell}\) on \(\Gamma_{\mathbb Q_\ell}\).
Second, we algebraize the relative comparison via GAGA (\emph{géométrie algébrique et géométrie analytique}) and full faithfulness for regular connections with rational exponents.
Third, we use differential-module uniqueness on \(\Gamma\) to identify the resulting algebraic projector with \(P_K\).

We base-change the smooth projective morphism \(f_\Gamma:X_\Gamma\to\Gamma\) to \(\mathbb Q_\ell\).
Theorem~3.2.7(5) of Diao--Lan--Liu--Zhu~[\ref{bib:diao23}] then applies with empty log boundaries and the constant sheaf \(\mathbb Z_\ell\).
Tensoring with \(\mathbb Q_\ell\) and applying \(e_4\) identifies the relative de Rham realization of the rank-six local system \(V_\ell\) of Section~\ref{sec:A1} with the torsion-free quotient of analytic relative de Rham cohomology, compatibly with the Gauss--Manin connection and Hodge filtration.
That quotient is the whole bundle here by local freeness for the smooth projective family.

The geometric projector \(P_K\) acts on the algebraic Gauss--Manin bundle, so next we return from rigid-analytic to algebraic differential modules over \(\mathbb Q_\ell(m)\).
Recall that the algebraic Gauss--Manin bundle \((V_{\mathrm{dR}},\nabla)\) on \(\Gamma\) is locally free with regular singularities, by II.6.14 and II.7.9 of Deligne~[\ref{bib:deligne70}], and has quasi-unipotent local monodromy, by his III.2.3.
So its canonical logarithmic extension on \(\mathbb P^1\) with exponents in \(\mathbb Q\cap [0,1)\) (Deligne's II.5.4~[\ref{bib:deligne70}]) has rational (hence \(\ell\)-adically non-Liouville) exponents and exponent differences.

On the DLLZ side, \(D_{\mathrm{dR}}^{\mathrm{alg}}\) is defined on \(\Gamma\subset\mathbb P^1\) as in~[\ref{bib:diao23}], via logarithmic extension and GAGA. The proof of DLLZ Lemma~4.1.2 uses full faithfulness of analytification for regular algebraic connections with non-Liouville exponents.
Both \((V_{\mathrm{dR}},\nabla)\) and \(D_{\mathrm{dR}}^{\mathrm{alg}}(V_\ell)\) satisfy these conditions.
Hence both directions of the rigid higher-direct-image comparison lift uniquely to inverse horizontal algebraic isomorphisms over \(\Gamma_{\mathbb Q_\ell}\).
Faithfulness on the induced maps to filtration quotients shows that this algebraic isomorphism is strictly filtered.

Applying \(D_{\mathrm{dR}}^{\mathrm{alg}}\) to the \(\pi_1(\Gamma)\)-equivariant projector \(P_{K,\ell}\) from Section~\ref{sec:A1} and conjugating by this filtered algebraic comparison produces a horizontal algebraic idempotent on \((V_{\mathrm{dR}},\nabla)_{\mathbb Q_\ell}\) whose image and kernel have ranks \(2\) and \(4\).
By the scalar-extension uniqueness proved in Section~\ref{sec:G7}, its image and kernel must be \(K_{\mathrm{dR},\mathbb Q_\ell}\) and \(W_{\mathrm{dR},\mathbb Q_\ell}\), so it equals the geometric projector \(P_K\), carrying the fiber Hodge filtration of \(K\) and \(W\).

It remains to specialize to the fiber at \(\tau b\).
Our log boundaries are empty, and for empty boundaries the boundary multiplicity inequality \(\sum_Z m_{WZ}n_Z\le 1\) of DLLZ Theorem~3.2.3(4)~[\ref{bib:diao23}], written in their notation, is vacuous. Pulling back to \(\tau b\in\Gamma(\mathbb Q_\ell)\) via DLLZ Theorem~3.2.7(4), together with Theorem~3.2.3(4), then gives the filtered fiber identification

\begin{equation}\label{eq:A8}
\begin{gathered}
\operatorname{HT}(K_{\ell,\tau b})=\{1,2\}.
\end{gathered}
\end{equation}

Since the \(G_{\mathbb Q}\)-isomorphism \(e_5 J_b:K_{\ell,\tau b}\xrightarrow{\sim} E_\ell\) in~\eqref{eq:A5} is strict for \(\mathbf D_{\mathrm{dR}}\), it transfers~\eqref{eq:A8} to \(E_\ell\), leaving \(\operatorname{HT}(U_\ell)=\{0,3\}\).
Together with the singular--étale identification of \(E_\ell\) and \(U_\ell\) with \(E_B\) and \(U_B\), this proves

\begin{equation}\label{eq:A8prime}
\begin{gathered}
E_\ell=V_\ell^{12},\qquad U_\ell=V_\ell^{03},
\end{gathered}
\end{equation}

retaining the Betti marking and degree-ten quotient normalization of~\eqref{eq:A1}.
Thus the \(\ell\)-adic image of the Hodge plane of type \((3,0)+(0,3)\) has Hodge--Tate weights \(\{0,3\}\), and the image of the plane of type \((2,1)+(1,2)\) has weights \(\{1,2\}\).

The next section works with \(V_\ell^{03}\) and \(V_\ell^{12}\).
Section~\ref{sec:A9} combines its modular identifications with~\eqref{eq:A8prime} to establish~\eqref{eq:A2} and complete the proof of \resultref{thm:A}{Theorem}.
\section{The modular forms}\label{sec:rw-modular}

Section~\ref{sec:A} produced, at every prime \(\ell\), two nondegenerate \(G_{\mathbb Q}\)-stable planes in \(H_\ell\): the plane \(V_\ell^{03}\) of Hodge--Tate weights \(\{0,3\}\) and the plane \(V_\ell^{12}\) of weights \(\{1,2\}\) (Section~\ref{sec:A2}).
By~\eqref{eq:A8prime} they are the \(\ell\)-adic images \(U_\ell\) and \(E_\ell\) of the Betti planes \(U_B\) and \(E_B\).
In this section we identify their Galois representations with those of modular forms.
We prove that \(V_\ell^{03}\cong\rho_{f_4,\ell}\) and \(V_\ell^{12}\cong\rho_{f_2,\ell}(-1)\) at every prime \(\ell\), where \(f_4\) and \(f_2\) are the newforms of level \(14\) with LMFDB labels \texttt{14.4.a.a} and \texttt{14.2.a.a}.
Together with~\eqref{eq:A8prime}, this establishes~\eqref{eq:A2} and completes the proof of \resultref{thm:A}{Theorem}.

From Section~\ref{sec:A} we use the determinant~\eqref{eq:A6} of each plane, the classification of finitely ramified de Rham characters (\resultref{lem:Ar2}{Lemma}), the absolute irreducibility of the planes (\resultref{lem:Ar3}{Lemma}),
and the smooth proper model of \(Y_{-1/7}\) away from \(2,3,5,7\) (Section~\ref{sec:Aintegral-good-model-and-ramification}), which bounds the ramification of \(H_\ell\).
The arithmetic input consists of the finite computations \resref{comp:C0}{C0} and \resref{comp:C3}{C3}--\resref{comp:C7}{C7}.

We keep the notation of Section~\ref{sec:A}.
For a prime \(p\) of good reduction we write \(t(p)\) for the degree-three Frobenius trace of the special fiber of \(Y_{-1/7}\).

Several finite sets of primes recur in this section.
The set \(\Sigma=\{2,3,5,7\}\) consists of the primes away from which \(Y_{-1/7}\) has the smooth proper model of Section~\ref{sec:Aintegral-good-model-and-ramification}.
The elliptic sieve of Section~\ref{sec:A7} tests curves at the primes of \(\Sigma_{\mathrm{ell}}=\{11,13,17,19,23,29,31,37,41\}\), and the inert witnesses of Section~\ref{sec:A8} are taken from \(\Sigma_{\mathrm{cub}}=\{11,13,17,19,23,29,31,37\}\).
Livn\'e's criterion is applied in Section~\ref{sec:A9} with the set of \(31\) primes

\begin{equation}\label{eq:Ad27}
\begin{gathered}
\Sigma_{\mathrm{Liv}}=\{17,19,23,29,31,37,41,43,47,53,59,61,71,73,79,83,\\
101,103,107,109,113,127,157,173,179,193,211,241,281,283,311\}.
\end{gathered}
\end{equation}

Section~\ref{sec:A9} chooses these primes for Livn\'e's noncubicity hypothesis~[\ref{bib:livne87}] and checks that they satisfy it (computation \resref{comp:C6}{C6}).
The trace comparisons use the \(33\) primes of \(\Sigma_{\mathrm{Liv}}^+=\Sigma_{\mathrm{Liv}}\cup\{11,13\}\).

\subsection{Period comparison for algebraic correspondences}\label{sec:A3}

Section~\ref{sec:A5} will need the Hodge--Tate weights of the conjugates of the newforms it constructs, at every place above the coefficient prime, including primes that divide the level.
This subsection supplies them.
The coefficient prime need not be a prime of good reduction for a comparison in characteristic zero: bad reduction can obstruct crystallinity without obstructing the de Rham property used here.
Beilinson's characteristic-zero derived de Rham comparison~[\ref{bib:beilinson12}] applies to smooth projective \(\mathbb Q\)-varieties and algebraic correspondences at every prime \(\ell\), regardless of whether \(\ell\) divides the discriminant or modular level.
It preserves Hodge--Tate multiplicities across all embeddings of a modular coefficient field.
So the Hodge--Tate weights of a piece cut out by algebraic correspondences can be read from algebraic de Rham cohomology.

By Theorem~3.6 of Beilinson~[\ref{bib:beilinson12}], for smooth proper varieties over \(\mathbb Q_\ell\) there is a natural multiplicative \(G_{\mathbb Q_\ell}\)-equivariant filtered \(B_{\mathrm{dR}}\)-quasi-isomorphism between étale and algebraic de Rham cohomology, where \(B_{\mathrm{dR}}\) is Fontaine's de Rham period ring.
It is compatible with the \(\mathbb G_m\) Tate normalization, divisor Gysin maps and Poincaré duality~[\ref{bib:beilinson12}].

We need this period isomorphism to commute with algebraic correspondences.
A correspondence acts by pulling a class back to a product, multiplying by a cycle class and pushing forward to the other factor, so we check each of these operations.
Define pushforward between smooth proper varieties via Poincaré-duality adjointness to pullback.
Compatibility with pairings and point traces makes the period isomorphism commute with pushforward.
Resolving any integral subvariety of a product in characteristic zero and pushing forward \(1\) shows that the period isomorphism preserves cycle classes.
Hence it commutes with pull-push correspondence actions, including homological projectors, the resolved graph and refined specialization \(J_b\), cup products, finite-group projectors and \(\frac{1}{10}q_*\) in~\eqref{eq:A1}.

This characteristic-zero comparison is used independently of the filtered relative comparison of Diao--Lan--Liu--Zhu~[\ref{bib:diao23}], which enters in Section~\ref{sec:A4}.

We now state the two modular cases that Section~\ref{sec:A5} needs.
For a normalized weight-two newform \(g\) of level \(N\), write \(J_1(N)\) for the Jacobian of \(X_1(N)\) and \(I_g=\{T\in\mathbb T:Tg=0\}\) for the annihilator of \(g\) in the level-\(N\) Hecke algebra acting on \(J_1(N)\).
If \(\mathbb E_g\) is its Hecke field, the modular abelian variety \(A_g=J_1(N)/I_g J_1(N)\) has dimension \([\mathbb E_g:\mathbb Q]\).
Coleman--Edixhoven identify the rank-two coefficient factor in \(H^1\) and its characteristic-zero cotangent eigenspace~[\ref{bib:coleman98}].
The filtered comparison above on the smooth proper modular abelian variety gives jumps \(0,1\) and the de Rham property at every place of \(\mathbb E_g\) above \(\ell\), including \(\ell\mid N\).

Likewise, let \(f\) be a normalized weight-four newform with Hecke field \(\mathbb E_f\).
Scholl realizes parabolic cohomology inside a smooth projective Kuga--Sato threefold and cuts out the Hecke factor by a homological projector; see his Theorems~1.2.1 and~1.2.4~[\ref{bib:scholl90}].
The Hodge degrees of that projector at every embedding of \(\mathbb E_f\) are \(0\) and \(3\), by Coleman--Edixhoven~[\ref{bib:coleman98}].
Applying Beilinson's correspondence-compatible \(B_{\mathrm{dR}}\)-comparison~[\ref{bib:beilinson12}] to that smooth projective Kuga--Sato variety gives Hodge--Tate weights \(\{0,3\}\) at every place of \(\mathbb E_f\) above \(\ell\), including primes dividing \(N\).
Scholl's Theorem~1.2.4(ii) carries prime-to-level and size restrictions, and we do not extend it to such primes.

Thus the Hodge--Tate weights of these modular pieces can be read off at every place of the coefficient field, whether or not the coefficient prime divides the level.

\subsection{Pan's theorem at \texorpdfstring{\(\ell=5\)}{l=5} and rational coefficients}\label{sec:A5}

This subsection shows that the two planes are modular, before the forms are named, and that the forms have rational coefficients.
Pan's modularity theorem~[\ref{bib:pan22}] at \(\ell=5\) attaches cuspidal newforms of weights \(4\) and \(2\) to \(V_5^{03}\) and \(V_5^{12}(1)\).
A rational total trace can be the sum of two irrational terms; here the distinct Hodge--Tate types prevent this, because the rational total Frobenius traces determine the direct sum up to semisimplification, and each Hodge--Tate pair singles out one constituent in that sum.
Section~\ref{sec:A3} shows that the distinct Hodge--Tate pairs are preserved across the \(5\)-adic places, so both newforms have rational Fourier coefficients and define compatible \(\mathbb Q_\ell\)-systems for every \(\ell\).
Section~\ref{sec:A7} attaches an elliptic curve to the weight-two form.

To show that the planes are modular we use Pan's theorem~[\ref{bib:pan22}] at his prime \(p=5\), which is our coefficient prime \(\ell=5\); the extra hypothesis on the representation reduced modulo the maximal ideal of the coefficient ring applies only at \(p=3\).
We apply Theorem~1.0.4 of Pan~[\ref{bib:pan22}], which proves the modularity up to twist formulated in his Conjecture~1.0.1 under the hypotheses checked below, using his Hodge--Tate convention, to each of \(V_5^{03}\) and \(V_5^{12}\), and we check its hypotheses for both.
Each is continuous, finitely ramified (Section~\ref{sec:Aintegral-good-model-and-ramification}), absolutely irreducible by \resultref{lem:Ar3}{Lemma}, and odd by~\eqref{eq:A6} (\(\chi_5(c)=-1\) on complex conjugation \(c\)).
Each is de Rham by Section~\ref{sec:A2}, hence potentially semistable by Theorem~0.6 of Berger~[\ref{bib:berger02}] (also numbered Theorem~5.19 there), and has distinct Hodge--Tate weights.

Pan's theorem therefore makes \(V_5^{03}\) and \(V_5^{12}\) modular up to character twists, and we next remove the twists.
Any intertwining character lies inside the tensor product of the geometric representation and the modular realization, so it is finitely ramified and de Rham at \(5\).
\resultref{lem:Ar2}{Lemma} writes it as a finite-order character times an integer power of \(\chi_5\).
Absorbing the finite-order character into the cuspidal newform, normalizing \(a_1=1\), and matching the Hodge--Tate weight gap and minimal weight yields normalized cuspidal newforms \(f\) and \(g\) satisfying

\begin{equation}\label{eq:A9}
\begin{gathered}
V_5^{03}\cong \rho_{f,5},\quad\operatorname{weight}(f)=4,\\
V_5^{12}\cong \rho_{g,5}(-1),\quad\operatorname{weight}(g)=2,
\end{gathered}
\end{equation}

where, as in Section~\ref{sec:rw-conventions}, for a newform \(h\) of weight \(k\) and nebentypus \(\epsilon_h\) the representation \(\rho_{h,\ell}\) has good geometric Frobenius polynomial \(X^2-a_p(h)X+\epsilon_h(p)p^{k-1}\).
Comparing determinants with~\eqref{eq:A6} forces trivial nebentypus \(\epsilon_f=\epsilon_g=1\).

Next we show that \(f\) and \(g\) have rational coefficients.
Let \(\mathbb E\subset\overline{\mathbb Q}\) contain all Fourier coefficients of \(f\) and \(g\).
By smooth proper base change, for every prime \(p\) of good reduction away from \(5\) and the levels of \(f,g\), the trace \(t(p)\) is the degree-three Frobenius trace of the smooth projective special fiber of the compact \(Y_{-1/7}\).
The rational cohomology projector in~\eqref{eq:A1} makes this total trace rational and compatible across \(\ell\).
Thus

\begin{equation}\label{eq:A10}
\begin{gathered}
t(p)=a_p(f)+pa_p(g)\in\mathbb Q.
\end{gathered}
\end{equation}

Now let \(\sigma:\mathbb E\hookrightarrow\overline{\mathbb Q}\) be any field embedding, and choose a place above \(5\).
Section~\ref{sec:A3} shows that the conjugate modular representations \(\rho_{f^\sigma,5}\) and \(\rho_{g^\sigma,5}(-1)\) are de Rham of Hodge--Tate weights \(\{0,3\}\) and \(\{1,2\}\).
By Théorème~1.6 of Deligne~[\ref{bib:deligne74}] and smooth proper base change, the weight-four Kuga--Sato and twisted weight-two Jacobian realizations of modular forms in Section~\ref{sec:A3} are pure of odd weight \(3\), as \(H_\ell\) is (Section~\ref{sec:A2}), so \resultref{lem:Ar3}{Lemma} makes both absolutely irreducible.
By~\eqref{eq:A10}, Chebotarev density and the Brauer--Nesbitt theorem~[\ref{bib:serre89}], \(\rho_{f^\sigma,5}\oplus \rho_{g^\sigma,5}(-1)\cong \rho_{f,5}\oplus \rho_{g,5}(-1)\).
Since their Hodge--Tate pairs \(\{0,3\}\) and \(\{1,2\}\) are distinct, \(\rho_{f^\sigma,5}\cong \rho_{f,5}\) and \(\rho_{g^\sigma,5}\cong \rho_{g,5}\).
Hence \(\sigma\) fixes \(a_p(f)\) and \(a_p(g)\) separately at almost all primes \(p\).
The normalized newforms in each conjugate pair have the same weight and trivial character.
Strong multiplicity one over \(\mathbb Q\), Theorem~3.5 of Shemanske--Walling~[\ref{bib:shemanske93}], then gives \(f^\sigma=f\) and \(g^\sigma=g\) for every \(\sigma\), proving \(a_n(f),a_n(g)\in\mathbb Q\) for all \(n\ge 1\).

Compatibility of the geometric and rational modular \(\ell\)-adic systems now gives, at every prime \(\ell\),

\begin{equation}\label{eq:A11}
\begin{gathered}
H_\ell^{\mathrm{ss}}\cong \rho_{f,\ell}\oplus \rho_{g,\ell}(-1),
\end{gathered}
\end{equation}

with both summands two-dimensional and absolutely irreducible by \resultref{lem:Ar3}{Lemma}.
Hence each two-dimensional subrepresentation \(V_\ell^{03},V_\ell^{12}\subset H_\ell\) is simple and isomorphic to one of the two summands in~\eqref{eq:A11}.
Comparing Hodge--Tate weights via Section~\ref{sec:A3} gives \(V_\ell^{03}\cong \rho_{f,\ell}\) and \(V_\ell^{12}\cong \rho_{g,\ell}(-1)\) for every \(\ell\) (in particular at \(\ell=2\)).

So both planes are modular at every prime, through newforms \(f\) of weight four and \(g\) of weight two with rational coefficients.
The forms are not yet named.
After the point counts of Section~\ref{sec:Mcounts-and-the-fixed-compact-trace}, Sections~\ref{sec:A7}--\ref{sec:A9} identify the two planes with the representations of explicit newforms of level \(14\).

\subsection{Point counts and the Frobenius trace}\label{sec:Mcounts-and-the-fixed-compact-trace}

The comparisons of Sections~\ref{sec:A7}--\ref{sec:A9} need the Frobenius trace on the degree-three cohomology of \(Y_{-1/7}\) at many prime powers.
This subsection proves \resultref{lem:M2}{Lemma}, which obtains the trace from point counts on the small resolution \(X\) by the Lefschetz trace formula, and then rewrites its trace formula through point counts on the torus, using the boundary counts of Hulek--Verrill~[\ref{bib:hulek}].
At the end we name the computations that evaluate these counts.
Throughout this subsection and Section~\ref{sec:A7}, \(q=p^r\) is a prime power, not the quotient map \(q\) of Section~\ref{sec:F2}.

\begin{lemma}[Frobenius trace from point counts]\label{lem:M2} For a prime \(p\ge 11\) and \(q=p^r\) (\(r\in\{1,2\}\)), let \(N_h(q)\) denote the number of fixed points of \(h\circ\operatorname{Frob}_q\) on the small resolution \(X\) over \(\overline{\mathbb F}_p\).
Then the Frobenius trace on \(H^3_{\mathrm{\acute et}}(Y_{\overline{\mathbb F}_p},\mathbb Q_\ell)\) (\(\ell\ne p\)) is

\begin{equation}\label{eq:Md10}
\begin{gathered}
t(q)=1+q^3+5q+5q^2-\frac1{10}\sum_{h\in G}N_h(q).
\end{gathered}
\end{equation}\end{lemma}

\addtocounter{equation}{-1}\refstepcounter{equation}\label{eq:A15}%
The formula expresses the trace on \(H^3\) of the quotient as an explicit polynomial in \(q\) minus the average, over the ten elements \(h\) of \(G\), of the number of points of \(X\) fixed by \(h\) composed with Frobenius.

\begin{proof} We use geometric Frobenius, so \(\operatorname{Frob}_q=q\) on \(\mathbb Q_\ell(-1)\).
The proof has two parts: we first describe the model over \(\mathbb Z[1/210]\) and the \(G\)-invariant even-degree cohomology, and then we apply the Lefschetz trace formula.
Lemma~6.2 of Hulek--Verrill~[\ref{bib:hulek}] gives the discriminant \((a_6-25)(a_6-9)^5(a_6-1)^{10}\), which equals \(2^{55}\) at \(a_6=-7\).
Because the equation coefficients, chart units and group order \(10\) are invertible over \(\mathbb Z[1/210]\), the chart resolution and free \(G\)-quotient extend to smooth proper schemes over \(\mathbb Z[1/210]\), as in Section~\ref{sec:Aintegral-good-model-and-ramification}.
The fifty rational boundary divisors form five free \(G\)-orbits, while the \(\mathcal P_1\) kernel in~\eqref{eq:Md5} has \(\iota=-1\) and thus no \(G\)-invariants.
Hence \(H^2(X)^G=\mathbb Q_\ell(-1)^5\) and, by Poincaré duality, \(H^4(X)^G=\mathbb Q_\ell(-2)^5\), preserved under smooth proper base change.
We apply Milne's Theorem~25.1~[\ref{bib:milne13}] to \(h\circ\operatorname{Frob}_q\).
Its differential vanishes, so its graph meets the diagonal transversely with multiplicity \(1\) at every fixed point.
Averaging over \(h\in G\) then yields~\eqref{eq:Md10}.
\end{proof}

For computation it is convenient to separate the torus from the boundary.
Let \(T_h(q)\) be the number of fixed points of \(h\circ\operatorname{Frob}_q\) on the intersection of the nodal closure \(Z=Z_a\), \(a=(1:1:1:1:1:-7)\), with the dense torus.
In the identity sector \(h=1\), the six boundary-stratum point counts (Lemma~6.4 and Tables~3--4 of Hulek--Verrill~[\ref{bib:hulek}]) are

\begin{equation}\label{eq:Md11}
\begin{gathered}
10(q^2-3q+3),\quad20(2q^2-6q+5),\quad40(q-2),\\
60(q-1),\quad30(2q-3),\quad120,
\end{gathered}
\end{equation}

summing to \(50q^2+10q+20\) on the nodal closure \(Z\).
Replacing the thirty \(\mathbb F_q\)-rational boundary nodes by \(\mathbb P^1\) adds \(30q\) on \(X\).
For \(1\ne h\in G\), \(h\circ\operatorname{Frob}_q\) has no boundary fixed points because \(\operatorname{Frob}_q\) preserves every fan cone whereas \(h\) preserves none.
Consequently,

\begin{equation}\label{eq:Md12}
\begin{gathered}
t(q)=q^3+q-1-\frac1{10}\sum_{h\in G}T_h(q).
\end{gathered}
\end{equation}

So the trace on \(H^3(Y_\varphi)\) is determined by the twisted point counts \(T_h(q)\) on the torus.

The original point count in computation \resref{comp:C3}{C3} adds the boundary of the big resolution to the torus count, whereas~\eqref{eq:Md10} uses the small resolution.
The big resolution is the blowup of the thirty exceptional \(\mathbb P^1\) curves on the small resolution.
It adds three \(G\)-invariant Tate classes in each of \(H^2\) and \(H^4\) and shifts the averaged point count by \(3q+3q^2\).
It leaves \(H^3\) unchanged, since \(H^1(\mathbb P^1)(-1)=0\).
Accordingly, point counts on the big blowup cannot be combined with the small-resolution boundary correction in~\eqref{eq:Md10}.

Computations \resref{comp:C0}{C0} and \resref{comp:C3}{C3} evaluate the ten counts \(N_h(q)\) of~\eqref{eq:Md10}, directly from the definitions at \(q=11\) and \(q=13\) and from precomputed tables checked for internal consistency at the other \(40\) prime powers, and \resref{comp:C3}{C3} assembles \(t(q)\) via~\eqref{eq:Md10}--\eqref{eq:Md12} (Appendix~\ref{sec:rw-appC}).

\subsection{The elliptic curve of the weight-two form}\label{sec:A7}\label{sec:Athe-complete-elliptic-population}

The weight-two form \(g\) of Section~\ref{sec:A5} has rational coefficients, so its modular abelian variety is an elliptic curve.
This subsection identifies that curve up to \(\mathbb Q\)-isogeny.
The curve has good reduction outside \(\Sigma\), and the elliptic curves over \(\mathbb Q\) with this property have been classified completely.
We test every curve of that classification against the Frobenius polynomials of \(Y_{-1/7}\) at the primes of \(\Sigma_{\mathrm{ell}}\), using the point counts of Section~\ref{sec:Mcounts-and-the-fixed-compact-trace}.
Six curves survive, and explicit isogenies connect them.
The resulting curve \(E_0\) is used in Sections~\ref{sec:A8} and~\ref{sec:A9}.

Since the weight-two newform \(g\) in~\eqref{eq:A9} has rational coefficients, its modular abelian variety \(A_g/\mathbb Q\) of Section~\ref{sec:A3} is an elliptic curve with \(H^1_{\mathrm{\acute et}}({A_g}_{\overline{\mathbb Q}},\mathbb Q_5)\cong V_5^{12}(1)\), unramified at every prime \(p\notin \Sigma=\{2,3,5,7\}\) by Section~\ref{sec:Aintegral-good-model-and-ramification}.
We show that \(A_g\) has good reduction outside \(\Sigma\).
A \(G_{\mathbb Q}\)-stable \(\mathbb Z_5\)-lattice injects into its rationalization, and \(H^1\) is dual to the \(5\)-adic Tate module \(T_5(A_g)\).
Hence inertia at \(p\notin \Sigma\) (so \(p\ne 5\)) acts trivially on \(T_5(A_g)\), and the Serre--Tate theorem, Theorem~1 of Serre and Tate~[\ref{bib:serre68}], implies that \(A_g\) has good reduction outside \(\Sigma\).

Next we need every candidate.
The complete set \(\mathcal M(\Sigma)\) of \(\mathbb Q\)-isomorphism classes of elliptic curves over \(\mathbb Q\) with good reduction outside \(\Sigma\) is supplied by two published classifications.
For finite sets \(\Sigma'\) of primes, von K\"anel and Matschke~[\ref{bib:vonkanel23}] verify the required Mordell--Weil bases for \(N_{\Sigma'}=\prod_{p\in \Sigma'}p\le1000\) and carry out the enumeration in that range,
which includes \(N_{\Sigma}=210\); see their Algorithm~4.6~[\ref{bib:vonkanel23}]. Bennett, Gherga and Rechnitzer treat \(j\ne0\) in their Theorem~1; their paper also includes the \(j=0\) sextic twists and gives the enumeration for \(\Sigma\cup\{11\}\)~[\ref{bib:bennett19}].
Restricting that enumeration to curves with good reduction at \(11\) gives precisely the population for \(\Sigma\).

Computation \resref{comp:C4}{C4} tests this population against the Frobenius traces of \(Y_{-1/7}\) in three separate steps, so that completeness, trace filtering and isogeny equivalence can each be verified on its own (Appendix~\ref{sec:rw-appC}).

The test uses the Frobenius traces of \(Y_{-1/7}\).
For \(q=p\) or \(p^2\) (\(p\ge 11\)), these traces are given by~\eqref{eq:A15} of \resultref{lem:M2}{Lemma}, with the counts \(N_h(q)\) described in Section~\ref{sec:Mcounts-and-the-fixed-compact-trace}.
On \(X\) the boundary count for \(h=1\) is \(50q^2+40q+20\), and for \(h\ne 1\) there are no boundary fixed points.
Computation \resref{comp:C0}{C0} evaluates all ten counts \(N_h(q)\) directly at \(q=11,13\), and so checks~\eqref{eq:A15} there; at the \(40\) prime powers other than \(q=11,13\) the counts are the precomputed ones of computation \resref{comp:C3}{C3}.

For \(p\in\Sigma_{\mathrm{ell}}\), put \(\lambda_p=t(p)\) and \(\mu_p=(t(p)^2-t(p^2))/2\).
Poincaré duality and the determinant~\eqref{eq:A6} give the Frobenius reciprocal polynomial

\begin{equation}\label{eq:A16}
\begin{gathered}
L_p(T)=1-\lambda_pT+\mu_pT^2-p^3\lambda_pT^3+p^6T^4.
\end{gathered}
\end{equation}

Since \(H^1_{\mathrm{\acute et}}({A_g}_{\overline{\mathbb Q}},\mathbb Q_5)\cong V_5^{12}(1)\) and \(V_5^{12}\) is a \(G_{\mathbb Q}\)-stable plane in \(H_5\), each \(L_p(T)\) has a quadratic factor coming from \(A_g\), and this constrains the trace of \(A_g\) at \(p\).
Any elliptic trace \(\alpha\) must be an integer satisfying the Hasse bound \(\alpha^2\le 4p\) such that \(1-p\alpha T+p^3T^2\) divides~\eqref{eq:A16}.
Equivalently, \(w=p\alpha\) must satisfy \(w^2-\lambda_p w+\mu_p-2p^3=0\).
Both roots of this quadratic are tested before imposing the integrality and Hasse bounds, giving:

{\def\LTcaptype{table} %
\begingroup\footnotesize
\begin{longtable}[]{@{}rrrrr@{}}
\toprule\noalign{}
\(p\) & \(t(p)\) & \(t(p^2)\) & \(\mu_p\) & eligible \(\alpha\) \\
\midrule\noalign{}
\endhead
\bottomrule\noalign{}
\endlastfoot
11 & -28 & -4540 & 2662 & 0 \\
13 & -34 & -5760 & 3458 & -4 \\
17 & 176 & -3772 & 17374 & 6 \\
19 & 118 & -19592 & 16758 & 2 \\
23 & -112 & -36124 & 24334 & 0 \\
29 & 16 & -31180 & 15718 & -6 \\
31 & -52 & -98604 & 50654 & -4 \\
37 & -272 & -77420 & 75702 & 2 \\
41 & 408 & -188924 & 177694 & 6 \\
\end{longtable}
\endgroup
}

So each of these primes allows exactly one elliptic trace.
Across the primes \(11,13,17,19,23,29,31,37\), the numbers of models eliminated are successively \(55{,}552\), \(14{,}544\), \(1{,}232\), \(124\), \(36\), \(8\), \(12\) and \(6\), leaving six surviving models, all of which also agree at \(p=41\).
All six have Weierstrass coefficients \((a_1,a_2,a_3)=(1,0,1)\), with \((a_4,a_6)\) and their reference labels in the LMFDB~[\ref{bib:lmfdb}] and in Cremona's tables of elliptic curves:

{\def\LTcaptype{table} %
\begingroup\footnotesize
\begin{longtable}[]{@{}lll@{}}
\toprule\noalign{}
\((a_4,a_6)\) & LMFDB label & Cremona label \\
\midrule\noalign{}
\endhead
\bottomrule\noalign{}
\endlastfoot
(-2731,-55146) & 14.a1 & 14a5 \\
(-171,-874) & 14.a2 & 14a3 \\
(-36,-70) & 14.a3 & 14a2 \\
(-11,12) & 14.a4 & 14a6 \\
(-1,0) & 14.a5 & 14a4 \\
(4,-6) & 14.a6 & 14a1 \\
\end{longtable}
\endgroup
}

Computation \resref{comp:C4}{C4} exhibits fourteen directed rational maps of degrees \(2\) and \(3\) strongly connecting these six curves.
For each map it verifies the Weierstrass equation, nonconstancy and degree, and preservation of the origin \(\mathcal O\mapsto\mathcal O\).
These maps are isogenies, for the following reason.
Any nonconstant rational map between smooth projective curves over \(\mathbb Q\) extends to a finite morphism.
Fixing \(\mathcal O\) makes such a map \(\phi\) a homomorphism of group schemes: pulling back the invariant differential to a constant multiple shows that \(P\mapsto\phi(P+Q)-\phi(P)\) has zero differential and hence equals \(\phi(Q)\).
So these maps are \(\mathbb Q\)-isogenies.
They identify the rational étale \(H^1\) of all six survivors, independently of database class labels.

Since the six survivors have the same rational étale \(H^1\), any of them can be used, and we select the fifth model \(E_0:y^2+xy+y=x^3-x\).
Completeness of \(\mathcal M(\Sigma)\) and the exhaustive trace sieve place \(A_g\) in the \(\mathbb Q\)-isogeny class of \(E_0\).
This gives \(V_\ell^{12}\cong H^1_{\mathrm{\acute et}}(E_{0,\overline{\mathbb Q}},\mathbb Q_\ell)(-1)\) for every prime \(\ell\).
We write \(H^1(E_0)_\ell=H^1_{\mathrm{\acute et}}(E_{0,\overline{\mathbb Q}},\mathbb Q_\ell)\).
Section~\ref{sec:A9} then proves \(H^1(E_0)_2\cong \rho_{f_2,2}\) directly via Livn\'e's criterion~[\ref{bib:livne87}], rather than relying on conductor tables.

\subsection{The newforms \texorpdfstring{\(f_2\) and \(f_4\)}{f2 and f4} of level \texorpdfstring{\(14\)}{14}}\label{sec:A6}

This subsection writes down the candidate newforms \(f_2\) of weight \(2\) and \(f_4\) of weight \(4\) on \(\Gamma_0(14)\).
Before comparing with database labels, we construct the full spaces \(S_2(\Gamma_0(14))\) and \(S_4(\Gamma_0(14))\) explicitly from \(\eta\)-quotients and Eisenstein series.
We then isolate their rational newforms via Sturm's bound and the old/new Hecke decomposition, and computation \resref{comp:C7}{C7} matches them with their labels in the L-functions and modular forms database (LMFDB)~[\ref{bib:lmfdb}].
Section~\ref{sec:A9} uses them in the two Livn\'e comparisons~[\ref{bib:livne87}].

Write \(q=e^{2\pi iz}\) for \(z\) in the upper half-plane; in this subsection \(q\) is the nome, not the quotient map \(q\) of Section~\ref{sec:F2}.
Let \(E_2(z)=1-24\sum_{n\ge 1}\sigma_1(n)q^n\) be the Eisenstein series of weight two, let \(\eta\) be the Dedekind eta function, and define

\begin{equation}\label{eq:Ad16}
\begin{gathered}
f_2=\eta(z)\eta(2z)\eta(7z)\eta(14z).
\end{gathered}
\end{equation}

Both weighted divisor sums equal \(24\) and the divisor product is \(196=14^2\).
By the \(\eta\)-quotient criterion and cusp-order formula of Rouse--Webb~[\ref{bib:rouse15}], \(f_2\) is therefore a holomorphic modular form of weight \(2\) and trivial character on \(\Gamma_0(14)\), vanishing to order \(1\) at each of the four cusps \(1,2,7,14\).
Since \(\eta\) has no zero on the upper half-plane, \(f_2\) is nonvanishing there, and its product expansion shows that it is normalized with \(q^1\)-coefficient \(1\).

Next we compute the dimensions of the spaces involved.
By Theorem~5.8 of Stein~[\ref{bib:stein07}], \(E_2(z)-dE_2(dz)\in M_2(\Gamma_0(d))\) for \(d>1\) (our \(E_2\) is \(-24\) times Stein's). Stein's Proposition~6.1 gives index \(24\), four cusps and no elliptic points on \(\Gamma_0(14)\).
Hence \(\dim S_2(\Gamma_0(14))=1\), \(\dim M_2(\Gamma_0(14))=4\) and \(\dim S_4(\Gamma_0(14))=4\).
The same dimension formula, now with its elliptic-point terms, gives \(\dim S_2(\Gamma_0(d))=0\) for \(d\in\{1,2,7\}\), \(\dim S_4(\Gamma_0(1))=\dim S_4(\Gamma_0(2))=0\) and \(\dim S_4(\Gamma_0(7))=1\).
In particular, \(f_2\) is the unique normalized newform in \(S_2(\Gamma_0(14))\).

For weight four we build a basis from \(f_2\).
Define four elements of \(S_4(\Gamma_0(14))\) by

\begin{equation}\label{eq:Ad17}
\begin{gathered}
b_1=f_2(E_2-2E_2(2z)),\quad b_2=f_2(E_2-7E_2(7z)),\\
b_3=f_2(E_2-14E_2(14z)),\qquad b_4=f_2^2.
\end{gathered}
\end{equation}

Dividing by \(f_2\) maps \(S_4(\Gamma_0(14))\) isomorphically onto \(M_2(\Gamma_0(14))\) because \(f_2\) has simple zeros at the four cusps and no others.
\phantomsection\label{comp:C7}Computation C7 is the exact \(q\)-expansion computation used here and in Section~\ref{sec:A9}.
From the \(\eta\)-quotient and \(E_2\) formulas above it generates Fourier coefficients, and it compares them with reference \(q\)-expansions (through \(q^{311}\)) and with the traces from computations \resref{comp:C3}{C3} and \resref{comp:C4}{C4} (at the \(33\) primes of the set \(\Sigma_{\mathrm{Liv}}^+\) of Section~\ref{sec:rw-modular}).
Independently of the division argument, computation \resref{comp:C7}{C7} verifies that the \(q^1,\ldots,q^8\) Fourier matrix of \(b_1,\ldots,b_4\) has rank \(4\), so these four forms are a \(\mathbb Q\)-basis of \(S_4(\Gamma_0(14))\).
By Sturm's bound (Theorem~9.18 of Stein~[\ref{bib:stein07}], applied modulo infinitely many primes after clearing denominators), weight-four modular forms on \(\Gamma_0(14)\) (index \(24\)) are uniquely determined by their coefficients through \(q^8\).

To isolate the newforms in weight four we diagonalize Hecke operators.
In computation \resref{comp:C7}{C7}, the operators \(T_3\) (\(a_n\mapsto a_{3n}+27a_{n/3}\)), \(U_2\) (\(a_n\mapsto a_{2n}\)) and \(U_7\) (\(a_n\mapsto a_{7n}\)) on \(S_4(\Gamma_0(14))\) commute and satisfy

\begin{equation}\label{eq:A12}
\begin{gathered}
\operatorname{char}(T_3)=(X-8)(X+2)^3,\\
\operatorname{char}(U_2|_{\ker(T_3+2)})=(X-2)(X^2+X+8),
\end{gathered}
\end{equation}

where \(X^2+X+8\) has discriminant \(-31\).
The two rational common eigenlines normalize to

\begin{equation}\label{eq:A13}
\begin{gathered}
F_- =(-b_1+b_2-b_3)/8,\\
F_+=(b_1-b_2-b_3)/18-(7/3)b_4,
\end{gathered}
\end{equation}

with \((T_3,U_2,U_7)\)-eigenvalues \((-2,2,7)\) and \((8,-2,-7)\).
These two lines are new, because \(U_2\) has irrational eigenvalues on the oldforms.
Indeed, by Atkin--Lehner--Li theory (Theorem~9.4 of Stein~[\ref{bib:stein07}], for \(\Gamma_0(14)\)), the oldspace has dimension \(2\) (spanned by the two degeneracy images of \(S_4(\Gamma_0(7))\)), and \(T_3\) acts on it as a scalar.
Hence the oldspace lies inside the three-dimensional \(\ker(T_3+2)\), is \(\mathbb Q\)-rational and \(U_2\)-stable, and by~\eqref{eq:A12} must be the two-dimensional subspace where \(U_2^2+U_2+8=0\).
Both one-dimensional eigenspaces \(F_-\) and \(F_+\) are therefore newlines, preserved by the full commuting Hecke algebra and normalized by \(a_1=1\).

We choose \(F_+\) for the trace comparison because computation \resref{comp:C7}{C7} gives \(a_p(F_+)=t(p)-p\,a_p(E_0)\) for every \(p\in\Sigma_{\mathrm{Liv}}^+\).
Section~\ref{sec:A9} uses Livn\'e's criterion to identify its representation with \(V_2^{03}\).
Setting \(f_4=F_+\) gives explicitly

\begin{equation}\label{eq:A14}
\begin{gathered}
f_4=\frac{f_2(-E_2-2E_2(2z)+7E_2(7z)+14E_2(14z))}{18}\\
{}-\frac73f_2^2,
\end{gathered}
\end{equation}

whose \(q^0,\ldots,q^8\) Fourier coefficients are

\begin{equation}\label{eq:Ad21}
\begin{gathered}
f_2:\quad0,1,-1,-2,1,0,2,1,-1;\\
f_4:\quad0,1,-2,8,4,-14,-16,-7,-8.
\end{gathered}
\end{equation}

Computation \resref{comp:C7}{C7} then matches the determining \(q^1,\ldots,q^8\) coefficients (and checks all coefficients through \(q^{311}\)) against the LMFDB~[\ref{bib:lmfdb}] labels \texttt{14.4.a.a} for \(f_4\) and \texttt{14.2.a.a} for \(f_2\).

\subsection{Residual parity through cubic fields}\label{sec:A8}

The identification at \(\ell=2\) uses Livn\'e's criterion, Theorem~4.3 of Livn\'e~[\ref{bib:livne87}].
It compares two \(2\)-adic representations through their traces and determinants at finitely many primes, and its conclusion is that their semisimplifications are isomorphic.
Section~\ref{sec:A9} applies it to the two pairs \((V_2^{03},\rho_{f_4,2})\) and \((H^1(E_0)_2,\rho_{f_2,2})\).
One of its hypotheses is that the residual traces are even on all of \(G_{\mathbb Q}\).
Another, which Section~\ref{sec:A9} states and checks, is that the chosen primes are spread out in the sense of Livn\'e's Definition~4.1.
This subsection proves the first hypothesis, global residual parity, for the four \(2\)-adic representations in the two Livn\'e pairs; together with Section~\ref{sec:A9}, it checks the hypotheses of both Livn\'e comparisons.

The idea is as follows.
Any odd residual trace in a continuous two-dimensional \(\mathbb Q_2\)-representation unramified outside \(\Sigma=\{2,3,5,7\}\) cuts out a cubic number field unramified outside \(\Sigma\).
The discriminant bound and the reduced-form enumeration of computation \resref{comp:C5a}{C5a} give all \(108\) such cubic fields, and computation \resref{comp:C5}{C5} supplies an inert witness for each.
The finite comparisons below give even traces at those primes for all four representations.
The global conclusion comes from the completeness of the list of cubic fields, not from the number of even traces observed.

We first reduce residual parity to a statement about cubic fields.
Every continuous \(\mathbb Q_2\)-representation of a profinite group preserves a \(\mathbb Z_2\)-lattice (the sum of the finitely many distinct translates of any initial lattice).
Reducing a rank-two \(\mathbb Z_2\)-lattice modulo \(2\) gives a homomorphism into \(\operatorname{GL}_2(\mathbb F_2)\cong \mathfrak S_3\).
In this group, elements of order \(3\) have characteristic polynomial \(X^2+X+1\) (trace \(1\)), whereas the identity and transpositions have characteristic polynomial \((X+1)^2\) (trace \(0\)).

Suppose a residual trace equals \(1\) somewhere on \(G_{\mathbb Q}\).
Then the mod-\(2\) image contains an element of order \(3\), so it is \(C_3\) or \(\mathfrak S_3\), and it cuts out a Galois extension unramified outside \(\Sigma\).
Taking that field in the \(C_3\) case, or the fixed field of a transposition in the \(\mathfrak S_3\) case, produces a cubic field \(K/\mathbb Q\) unramified outside \(\Sigma\).
At any prime \(p\notin \Sigma\) inert in \(K\), \(\operatorname{Frob}_p\) acts as a \(3\)-cycle and has odd trace.
So it suffices to find, for each such cubic field, one inert prime outside \(\Sigma\) at which the traces are even.

For this we need the complete list of cubic fields unramified outside \(\Sigma\), and a local bound on the discriminant makes the list finite.
Every cubic field \(K/\mathbb Q\) unramified outside \(\Sigma=\{2,3,5,7\}\) satisfies

\begin{equation}\label{eq:A17}
\begin{gathered}
|D_K|\le2^3 3^5 5^2 7^2=2381400.
\end{gathered}
\end{equation}

To see this, let \(p\in \Sigma\) be a ramified prime.
In the Eisenstein polynomial below, \(e\) is the ramification index, \(T\) is an indeterminate, and \(\alpha_i\in p\mathbb Z_p\) with \(v_p(\alpha_0)=1\).
A ramified local factor of \(K\otimes\mathbb Q_p\) has degree \(e\in\{2,3\}\) and is totally ramified, with uniformizer satisfying an Eisenstein polynomial \(T^e+\sum_{i<e} \alpha_i T^i\).
Its ring of integers is monogenic, and the nonzero terms of the derivative have valuations in distinct residue classes \(i-1\pmod e\).
This bounds the local different valuation by \(e-1+e v_p(e)\).
Across the ramification partitions \(3\), \(2+1\) and \(1+1+1\), the maximal discriminant exponents are \(3\) at \(p=2\), \(5\) at \(p=3\), and \(2\) at \(p=5,7\), proving~\eqref{eq:A17} for the field discriminant \(D_K\) of the maximal order \(\mathcal O_K\) in both signatures.

We now list the fields.
By the Davenport--Heilbronn correspondence, we can find cubic fields by listing reduced binary cubic forms that are irreducible and satisfy local maximality conditions.
\phantomsection\label{comp:C5a}Computation C5a enumerates in this way all cubic fields of both discriminant signs with \(|D_K|\le 2{,}381{,}400\), following Belabas~[\ref{bib:belabas97}], and compares the fields whose discriminants are supported on \(\Sigma\) with the historical LMFDB cubic-field table~[\ref{bib:lmfdb}].
Completeness comes from the reduced-form enumeration (Appendix~\ref{sec:rw-appC}).

Across \(|D_K|\le 2{,}381{,}400\), the enumeration produces \(134{,}830\) totally real and \(442{,}574\) complex cubic fields.
Restricting prime support of \(D_K\) to \(\Sigma=\{2,3,5,7\}\) leaves \(23\) totally real and \(85\) complex fields (\(4\) cyclic \(C_3\) fields and \(104\) non-Galois \(\mathfrak S_3\) fields, \(108\) in total).
Computation \resref{comp:C5a}{C5a} constructs mutually inverse field isomorphisms (with zero polynomial remainders and transported maximal orders) matching these \(108\) fields bijectively with the entries of a reference table of cubic fields.
In \resref{comp:C5a}{C5a}, termination depends only on the discriminant bound \(2{,}381{,}400\) and the reduction and maximality conditions.
The defining polynomials, inverse field maps, discriminants and maximal orders are verified directly.

It remains to find the inert witnesses and to check the traces there.
\phantomsection\label{comp:C5}Computation C5 exhibits, for each of the \(108\) fields, a prime \(p\in \Sigma_{\mathrm{cub}}=\{11,13,17,19,23,29,31,37\}\) at which \(\mathcal O_K/p\mathcal O_K\cong\mathbb F_{p^3}\), that is, a prime inert in \(K\), directly from the multiplication table~\eqref{eq:A18} of Appendix~\ref{sec:rw-appC}.
Its inputs are the maximal-order multiplication tables produced by \resref{comp:C5a}{C5a}, the set \(\Sigma_{\mathrm{cub}}\) and the Frobenius traces at the primes of \(\Sigma_{\mathrm{cub}}\) listed below.
The selected witness primes avoid the corresponding index divisors.
Across \(\Sigma_{\mathrm{cub}}\), the elliptic and weight-four Frobenius traces are all even:

{\def\LTcaptype{table} %
\begingroup\footnotesize
\begin{longtable}[]{@{}rrr@{}}
\toprule\noalign{}
\(p\) & \(a_p(E_0)=a_p(f_2)\) & \(t(p)-p\,a_p(E_0)=a_p(f_4)\) \\
\midrule\noalign{}
\endhead
\bottomrule\noalign{}
\endlastfoot
11 & 0 & -28 \\
13 & -4 & 18 \\
17 & 6 & 74 \\
19 & 2 & 80 \\
23 & 0 & -112 \\
29 & -6 & 190 \\
31 & -4 & 72 \\
37 & 2 & -346 \\
\end{longtable}
\endgroup
}

The two equalities in the column heads are verified by computation \resref{comp:C7}{C7}, at all the primes of \(\Sigma_{\mathrm{Liv}}^+\) (Section~\ref{sec:A9}).
Applying this cubic-field argument separately to each of the four \(\Sigma\)-unramified \(\mathbb Q_2\)-representations \(V_2^{03}\), \(\rho_{f_4,2}\), \(H^1(E_0)_2\) and \(\rho_{f_2,2}\) rules out odd residual traces on all of \(G_{\mathbb Q}\).
The determinants \(\chi_2^{-3}\) and \(\chi_2^{-1}\) both reduce to \(1\) modulo \(2\).
This verifies congruence of the determinants modulo \(2\) on all of \(G_{\mathbb Q}\) within each of the two pairs in Livn\'e's criterion.

Thus for each of the four representations the reduction modulo \(2\) has even trace on every element of \(G_{\mathbb Q}\), which is the parity hypothesis of Livn\'e's criterion.
The parity result is used in Section~\ref{sec:A9}.

\subsection{The Livn\'e comparisons and the conclusion at every prime}\label{sec:A9}

This subsection names the two planes and completes the proof of \resultref{thm:A}{Theorem}.
Applying Livn\'e's \(2\)-adic comparison criterion~[\ref{bib:livne87}] separately to \((V_2^{03},\rho_{f_4,2})\) and \((H^1(E_0)_2,\rho_{f_2,2})\) identifies their semisimplifications.
Absolute irreducibility upgrades both identifications to isomorphisms of \(G_{\mathbb Q}\)-representations at \(\ell=2\), and compatibility extends them to every prime \(\ell\).
Combined with~\eqref{eq:A8prime} and the forms of Section~\ref{sec:A6}, this gives~\eqref{eq:A2}.
The two comparisons are kept separate because \(V_2^{03}\) and \(H^1(E_0)_2\) need their own parity and trace hypotheses.

We first choose the primes for Livn\'e's noncubicity hypothesis~[\ref{bib:livne87}].
The hypothesis lives on a Galois group that we describe first.
With \(\Sigma=\{2,3,5,7\}\), the compositum of all quadratic extensions of \(\mathbb Q\) unramified outside \(\Sigma\cup\{\infty\}\) is

\begin{equation}\label{eq:Ad26}
\begin{gathered}
K_\Sigma=\mathbb Q(\sqrt{-1},\sqrt2,\sqrt3,\sqrt5,\sqrt7),\\
\operatorname{Gal}(K_\Sigma/\mathbb Q)=\mathbb F_2^5,
\end{gathered}
\end{equation}

since the indicated classes of \(-1,2,3,5,7\) form an \(\mathbb F_2\)-basis of the square-class subgroup of \(\mathbb Q^\times/\mathbb Q^{\times2}\) supported on \(\Sigma\).
Livn\'e's criterion~[\ref{bib:livne87}] needs the chosen primes to be spread out: every homogeneous cubic polynomial on \(\operatorname{Gal}(K_\Sigma/\mathbb Q)=\mathbb F_2^5\) that vanishes at all their Frobenius classes must vanish on all of \(\mathbb F_2^5\).

To check this we describe the Frobenius class of a prime \(p\) by its Legendre symbols.
We encode the Legendre symbols \(\bigl(\frac{d}{p}\bigr)\) along \((-1,2,3,5,7)\) by \(1\) for \(-1\) and \(0\) for \(+1\), which gives a vector \(\beta_1,\ldots,\beta_5\) of zeros and ones and the integer \(\beta_1+2\beta_2+4\beta_3+8\beta_4+16\beta_5\) (the mask in the table below), and we use the set \(\Sigma_{\mathrm{Liv}}\) of \(31\) primes in~\eqref{eq:Ad27}.
\phantomsection\label{comp:C6}Computation C6 evaluates the five Legendre symbols along the basis \((-1,2,3,5,7)\) at each \(p\in \Sigma_{\mathrm{Liv}}\).
The resulting vectors realize every nonzero vector of \(\mathbb F_2^5\) once.
Any homogeneous cubic polynomial on \(\mathbb F_2^5\) vanishes at \(0\), so vanishing on \(\mathbb F_2^5\setminus\{0\}\) forces it to vanish identically.
This verifies the noncubicity hypothesis of Livn\'e's Definition~4.1~[\ref{bib:livne87}].

It remains to compare traces and determinants.
Computation \resref{comp:C7}{C7} verifies \(a_p(E_0)=a_p(f_2)\) (denoted \(e\)) and \(t(p)-p\,a_p(E_0)=a_p(f_4)\) (denoted \(a\)), together with determinants \(p\) and \(p^3\), across all \(33\) primes of \(\Sigma_{\mathrm{Liv}}^+\).
The table lists the primes of \(\Sigma_{\mathrm{Liv}}\) with their Legendre vectors and masks:

{\def\LTcaptype{table} %
\begingroup\footnotesize
\begin{longtable}[]{@{}rcrrrrr@{}}
\toprule\noalign{}
\(p\) & vector & mask & \(t(p)\) & \(e\) & \(a\) & \(p^3\) \\
\midrule\noalign{}
\endhead
\bottomrule\noalign{}
\endlastfoot
17 & 00111 & 28 & 176 & 6 & 74 & 4913 \\
19 & 11100 & 7 & 118 & 2 & 80 & 6859 \\
23 & 10011 & 25 & -112 & 0 & -112 & 12167 \\
29 & 01100 & 6 & 16 & -6 & 190 & 24389 \\
31 & 10100 & 5 & -52 & -4 & 72 & 29791 \\
37 & 01010 & 10 & -272 & 2 & -346 & 50653 \\
41 & 00101 & 20 & 408 & 6 & 162 & 68921 \\
43 & 11111 & 31 & -68 & 8 & -412 & 79507 \\
47 & 10010 & 9 & -540 & -12 & 24 & 103823 \\
53 & 01110 & 14 & 636 & 6 & 318 & 148877 \\
59 & 11000 & 3 & -554 & -6 & -200 & 205379 \\
61 & 01001 & 18 & 290 & 8 & -198 & 226981 \\
71 & 10001 & 17 & 392 & 0 & 392 & 357911 \\
73 & 00011 & 24 & 684 & 2 & 538 & 389017 \\
79 & 10101 & 21 & 872 & 8 & 240 & 493039 \\
83 & 11010 & 11 & -1570 & -6 & -1072 & 571787 \\
101 & 01101 & 22 & -1358 & 0 & -1358 & 1030301 \\
103 & 10110 & 13 & -1244 & -4 & -832 & 1092727 \\
107 & 11011 & 27 & 1728 & 12 & 444 & 1225043 \\
109 & 01000 & 2 & 2088 & 2 & 1870 & 1295029 \\
113 & 00110 & 12 & 2056 & 6 & 1378 & 1442897 \\
127 & 10111 & 29 & -88 & -16 & 1944 & 2048383 \\
157 & 01011 & 26 & -3314 & -4 & -2686 & 3869893 \\
173 & 01111 & 30 & -218 & -12 & 1858 & 5177717 \\
179 & 11001 & 19 & -2448 & -12 & -300 & 5735339 \\
193 & 00010 & 8 & 4480 & 14 & 1778 & 7189057 \\
211 & 11101 & 23 & -4712 & -4 & -3868 & 9393931 \\
241 & 00001 & 16 & -368 & -10 & 2042 & 13997521 \\
281 & 00100 & 4 & 1556 & -6 & 3242 & 22188041 \\
283 & 11110 & 15 & -7818 & -22 & -1592 & 22665187 \\
311 & 10000 & 1 & -8432 & -24 & -968 & 30080231 \\
\end{longtable}
\endgroup
}

The primes \(p=11,13\), with \((p,t,e,a,p^3)=(11,-28,0,-28,1331)\) and \((13,-34,-4,18,2197)\), enter the elliptic sieve and cubic parity checks and provide additional trace checks outside \(\Sigma_{\mathrm{Liv}}\).

With parity from Section~\ref{sec:A8}, noncubicity from computation \resref{comp:C6}{C6}, and the traces and determinants from computation \resref{comp:C7}{C7}, we apply Livn\'e's Theorem~4.3~[\ref{bib:livne87}] to each pair

\begin{equation}\label{eq:A19}
\begin{gathered}
(V_2^{03},\rho_{f_4,2}),\qquad(H^1(E_0)_2,\rho_{f_2,2})
\end{gathered}
\end{equation}

This gives

\begin{equation}\label{eq:A20}
\begin{gathered}
(V_2^{03})^{\mathrm{ss}}\cong(\rho_{f_4,2})^{\mathrm{ss}},\\
H^1(E_0)_2^{\mathrm{ss}}\cong(\rho_{f_2,2})^{\mathrm{ss}},
\end{gathered}
\end{equation}

and absolute irreducibility (\resultref{lem:Ar3}{Lemma}) turns~\eqref{eq:A20} into isomorphisms \(V_2^{03}\cong \rho_{f_4,2}\) and \(H^1(E_0)_2\cong \rho_{f_2,2}\) (hence \(V_2^{12}\cong \rho_{f_2,2}(-1)\)).
Compatibility of the rational \(\ell\)-adic systems then equates Frobenius traces at all good primes \(p\notin\{2,3,5,7,\ell\}\), so Chebotarev density and Brauer--Nesbitt yield for every prime \(\ell\)

\begin{equation}\label{eq:A21}
\begin{gathered}
H_\ell^{\mathrm{ss}}\cong \rho_{f_4,\ell}\oplus \rho_{f_2,\ell}(-1).
\end{gathered}
\end{equation}

As in Section~\ref{sec:A5}, absolute irreducibility of both summands and comparison of Hodge--Tate weights give the orthogonal decomposition

\begin{equation}\label{eq:A22}
\begin{gathered}
H_\ell=V_\ell^{03}\perp V_\ell^{12},\\
V_\ell^{03}\cong \rho_{f_4,\ell},\quad V_\ell^{12}\cong \rho_{f_2,\ell}(-1)\quad(\text{every }\ell).
\end{gathered}
\end{equation}

Combining~\eqref{eq:A22} with~\eqref{eq:A8prime} and the LMFDB~[\ref{bib:lmfdb}] identifications \texttt{14.4.a.a} and \texttt{14.2.a.a} from Section~\ref{sec:A6} establishes~\eqref{eq:A2} and completes the proof of \resultref{thm:A}{Theorem}.
Thus, at every prime \(\ell\), the image of the Betti plane of type \((3,0)+(0,3)\) is isomorphic to the representation of \(f_4\), and the image of the other plane to the representation of \(f_2\) twisted by \((-1)\).
\clearpage
\part{Local exclusion and global irreducibility}
Part~II, which consists of Sections~\ref{sec:L4}--\ref{sec:rw-membership} and Appendix~\ref{sec:V}, proves \resultref{thm:B}{Theorem}.
It follows the plan set out in Section~\ref{sec:rw-discs} and uses the notation of Section~\ref{sec:Lstatus-and-fixed-statements}.

\section{Split on a residue disc}\label{sec:L4}

This section proves four lemmas about filtered \(\Phi\)-modules, that is, modules with a Hodge filtration and a Frobenius \(\Phi\).
On a good disc \(\Phi\) denotes crystalline Frobenius, and Section~\ref{sec:L2} supplies an integral basis in which its matrix is computed, through the Cartier matrix.
At the boundary it denotes Frobenius on the filtered \((\Phi,N)\)-module of Section~\ref{sec:rw-split-boundary}, and Section~\ref{sec:L5} keeps the original-field Frobenius (the Frobenius for the fiber over \(\mathbb Q_{31}\), with descent from the model field when required) through log-crystalline comparison.

Each lemma says what a split would force on one kind of residue disc.
By a split we mean an orthogonal decomposition of the module into two nondegenerate planes that are weakly admissible filtered \(\Phi\)-submodules, stable also under the monodromy at the boundary, of Hodge--Tate weights \(\{0,3\}\) and \(\{1,2\}\), written \(\{0,3\}\perp\{1,2\}\).
The lemmas are implications about such modules and use nothing proved later, so we prove them first.
The later sections establish their hypotheses where each lemma is applied.

Once Section~\ref{sec:L3} has supplied the finite-precision data, Section~\ref{sec:L6} applies \resultref{lem:L1}{Lemma} to every ordinary disc, and Lemmas~\resultnum{lem:L2} and~\resultnum{lem:L3} to the two nonordinary classes.
Section~\ref{sec:L5} verifies the criteria of \resultref{lem:L4}{Lemma} on the five boundary discs.

\subsection{Ordinary discs}\label{sec:rw-split-ordinary}

On an ordinary disc a split gives two equations.
The lemma below writes the transported Hodge line in a frame of Frobenius eigenvectors.
Two of its coordinate ratios, divided by \(p\) and \(p^2\), are power series \(\mathcal F\) and \(\mathcal G\), and a split forces both to vanish.
The first equation fixes the candidate point and the second tests it.

Recall that \(p=31\).
The hypotheses of the lemma use three devices that Section~\ref{sec:L3} supplies on the ordinary discs.
The first is horizontal Taylor transport identifying the ambient cohomology fibers across the disc.
In this common frame the Hodge line varies with \(z\).
The second is the ring \(\mathbb Z_p\langle z\rangle\) of restricted power series in \(z\) over \(\mathbb Z_p\), with its two-variable analogue.
Write \(\mathbb Z_p\langle z,z'\rangle\) for the ring of restricted power series in two variables over \(\mathbb Z_p\).
For a restricted series \(H\), integrality of its divided differences means that \((H(z)-H(z'))/(z-z')\) extends to an element of \(\mathbb Z_p\langle z,z'\rangle\), with diagonal value \(H'(z)\).
Dividing the transported coordinate ratios by \(31\) and \(31^2\), Section~\ref{sec:L3} obtains \(\mathcal F\) and \(\mathcal G\) as integral restricted power series with integral divided differences.
The third is the precision cap.
We say that a quantity has precision cap \(\kappa\) if it is known modulo \(31^\kappa\mathbb Z_{31}\); Section~\ref{sec:L3} shows that on the ordinary discs the value of \(\mathcal G\) at the unique zero of \(\mathcal F\) in the lemma below is known to cap \(4\).
We call a parameter on the disc at which the module splits as \(\{0,3\}\perp\{1,2\}\) a splitting parameter.

\begin{lemma}[ordinary disc]\label{lem:L1} Suppose integral horizontal Taylor transport identifies a good residue disc \(\varphi=a+pz\) with an ordinary polarized rank-four crystalline module of \(\Phi\)-slopes \(0,1,2,3\).
In a \(\Phi\)-slope-ordered horizontal frame \((e_0,e_1,e_2,e_3)\), write the transported top Hodge line as \((h_0,h_1,h_2,h_3)\) with \(h_3\in\mathbb Z_p\langle z\rangle^\times\), and suppose \(\mathcal F=(h_2/h_3)/p\) and \(\mathcal G=(h_1/h_3)/p^2\) lie in \(\mathbb Z_p\langle z\rangle\) with integral divided differences and

\begin{equation}\label{eq:L9}
\begin{gathered}
\mathcal F(z)=\alpha+\beta z+pH(z),\qquad \beta\in\mathbb Z_p^\times,
\end{gathered}
\end{equation}
where \(\alpha\in\mathbb Z_p\) and \(H\in\mathbb Z_p\langle z\rangle\).
Then \(\mathcal F\) has a unique zero \(z_*\in\mathbb Z_p\), every splitting parameter on the disc equals \(a+pz_*\), and if \(\mathcal G(z_*)\) is nonzero modulo its effective precision cap, no splitting parameter exists on the disc.\end{lemma}

\begin{proof} The idea is that the slope-\(0\) line has only one place to go.
By weak admissibility, a rank-two filtered \(\Phi\)-submodule of filtration jumps \(\{1,2\}\) cannot contain the \(\Phi\)-slope-\(0\) line \(\mathbb Q_p e_0\) (which has \(t_H\ge 1>0=t_N\), where \(t_H\) is its induced Hodge number and \(t_N\) its Newton number).
Hence the \(\{0,3\}\) plane must contain \(e_0\).
By nondegeneracy of the alternating pairing \(Q(\Phi x,\Phi y)=p^3 Q(x,y)\), it then equals \(\operatorname{span}(e_0,e_3)\), the slope-\(0\) line together with its reciprocal slope-\(3\) partner.
The top Hodge line lies in the \(\{0,3\}\) plane, so this forces \(h_1(z)=h_2(z)=0\), that is, \(\mathcal F(z)=\mathcal G(z)=0\).
Since \(z\mapsto -\alpha/\beta-pH(z)/\beta\) is a strict contraction on \(\mathbb Z_p\), \(\mathcal F\) has a unique root \(z_*\in\mathbb Z_p\).
A nonzero digit of \(\mathcal G(z_*)\) strictly below the precision cap implies \(\mathcal G(z_*)\ne 0\) and excludes the disc.
\end{proof}

The first equation selects one candidate point on the disc, because its linear coefficient \(\beta\) is a unit, and the second is used only to exclude it.
The test is one-sided: if \(\mathcal G(z_*)\) vanishes modulo the cap, the disc is not excluded.
Section~\ref{sec:L6} uses the lemma in this form to bound the points of \(S_{\mathrm{loc}}(31)\) of \resultref{thm:B}{Theorem} on the ordinary discs.

\subsection{Nonordinary discs}\label{sec:rw-split-nonordinary}

On a nonordinary good disc we argue differently.
There, excluding a split requires a list containing every possible nondegenerate Frobenius-stable plane, followed by a test of each candidate against the transported Hodge line.
Section~\ref{sec:L6} applies the first lemma below to the two nonordinary classes, \(20\) and \(28\), and the second to the two candidate planes of class \(20\); on class \(28\) the first lemma already rules out every plane.
The first lemma makes the list from the pairing and the characteristic polynomial: the pairing fixes the determinant of a candidate plane and hence constrains its quadratic factor.

\begin{lemma}[nonordinary candidate planes]\label{lem:L2} Let \(T\) preserve a unimodular alternating pairing with multiplier \(q=31^3\) and have characteristic polynomial

\begin{equation}\label{eq:L10}
\begin{gathered}
P(X)=X^4-AX^3+BX^2-qAX+q^2.
\end{gathered}
\end{equation}

Every nondegenerate \(T\)-stable plane has determinant \(q\) and quadratic characteristic factor \(X^2-uX+q\) with

\begin{equation}\label{eq:L11}
\begin{gathered}
u^2-Au+(B-2q)=0.
\end{gathered}
\end{equation}

If \(A^2-4(B-2q)\) is not a square in \(\mathbb Q_{31}\), no such plane exists.
If it is a nonzero square, the two quadratic factors \(X^2-u_\pm X+q\) are coprime (their difference is \((u_--u_+)X\) and \(q\ne 0\)) and separable (\(u^2=4q\) is impossible since \(v_{31}(q)=3\) is odd), so their kernels are the only possible nondegenerate \(T\)-stable planes.
\end{lemma}\begin{proof} On a nondegenerate stable plane and on its orthogonal complement, the determinant of \(T\) equals the multiplier \(q\) of the alternating form.
Multiplying their quadratic characteristic polynomials and comparing coefficients in~\eqref{eq:L10} gives~\eqref{eq:L11}.
In the nonzero-square case, coprimality gives the direct sum of the two kernels.
The eigenvalues in either factor pair reciprocally with product \(q\), making each plane nondegenerate.
\end{proof}

The second lemma tests one candidate plane \(\ker f(T)\); in the application, \(f\) is one of the two quadratic factors above.
A kernel computed modulo a power of \(31\) does not by itself identify the saturated \(\mathbb Z_{31}\)-annihilator of the exact kernel.
The test multiplies \(f(T)\) by a rational multiplier \(w\), which Section~\ref{sec:L6} calls a witness, and pairs the resulting annihilator rows with the transported Hodge vector.
The denominators of \(w\) cost digits of precision.
In the application, the Cartier matrix is known modulo \(31^9\), so the starting precision cap is \(9\) (Section~\ref{sec:L3}).

\begin{lemma}[annihilator test]\label{lem:L3} Suppose \(f(T)\) has rank \(2\) and the exact rows of \(wf(T)\) for a rational multiplier \(w\) are integral with a \(2\times 2\) unit minor.
They generate the saturated rank-two annihilator of \(\ker f(T)\).
If the entries of \(w\) have minimum valuation \(-d\), computing from \(f(T)\) modulo \(31^9\) gives the row coordinates modulo \(31^{9-d}\).
If a primitive annihilator pairs with the transported Hodge vector to a value that is nonzero modulo \(31\) throughout \(\mathbb Z_{31}\), then the Hodge vector lies outside \(\ker f(T)\) at every point of the disc, which excludes the kernel across the disc.
\end{lemma}\begin{proof} The rows of \(wf(T)\) vanish on \(\ker f(T)\).
The unit minor makes two of them a basis of a direct summand of the dual lattice.
Its rational span is the full annihilator by the rank hypothesis, so this summand is the full integral annihilator.
Multiplication by \(w\) sends an error in \(31^9\) into \(31^{9-d}\).
A nonzero reduced pairing at a point precludes membership in the kernel there.
\end{proof}

\subsection{Boundary discs}\label{sec:rw-split-boundary}

The five boundary discs lie around \(\varphi\in\{0,1,1/9,1/25,\infty\}\); we call the three points \(c\in\{1,1/9,1/25\}\) the conifolds.
Near a boundary point the fibers approach a singular fiber.
The filtered module that Section~\ref{sec:L5} builds there from an integral semistable or quadratic-node model carries one more structure, the log-crystalline monodromy operator \(N\).
We write \(D\) for the filtered \((\Phi,N)\)-module over \(\mathbb Q_{31}\) in question, that is, the module with its Frobenius \(\Phi\), its monodromy \(N\) and its Hodge filtration, and \(F^3\) for the top step of its Hodge filtration.

The lemma proves implications only.
Establishing its hypotheses on the family, on each whole punctured disc, is the work of Section~\ref{sec:L5}: at \(\varphi=0\) in Section~\ref{sec:L5.2}, at the three conifolds in Section~\ref{sec:L5.1a}, and at \(\varphi=\infty\) in Section~\ref{sec:L5.3}.

\begin{lemma}[boundary criteria]\label{lem:L4} Each of the following filtered \((\Phi,N)\)-module conditions over \(\mathbb Q_{31}\) rules out an orthogonal decomposition into two nondegenerate planes of determinant \(p^3\) and Hodge--Tate weights \(\{0,3\}\) and \(\{1,2\}\):

\begin{enumerate}[label=(\roman*)]
\tightlist
\item
  At \(\varphi=0\), \(N^3\ne 0\).
\item
  At a conifold (\(c\in\{1,1/9,1/25\}\)), \(\operatorname{rank} N=1\), \(N(F^3)\ne 0\), and \(\ker N/\operatorname{im} N\) has \(\Phi\)-slopes \(0,3\).
\item
  At \(\varphi=\infty\), \(N^2=0\), \(\operatorname{rank} N=2\), and the upper quotient \(D/\ker N\) has \(\Phi\)-slopes \(1,3\).
\end{enumerate}\end{lemma}

\begin{proof}
\begin{enumerate}[label=(\roman*)]
\tightlist
\item
  On any direct sum of two two-dimensional nilpotent modules, \(N^2=0\).
\item
  The \(\{0,3\}\) plane contains \(F^3\) and therefore carries \(N\), so its orthogonal \(\{1,2\}\) complement has \(N=0\) and identifies with \(\ker N/\operatorname{im} N\), which contains a \(\Phi\)-slope-\(0\) line violating weak admissibility (\(t_H\ge 1>0=t_N\)).
\item
  Each two-dimensional summand must have \(\operatorname{rank} N=1\), and \(N\Phi=p\Phi N\) with determinant \(p^3\) forces each summand to have slopes \(1,2\) and upper slope \(2\), giving upper slopes \(2,2\), a contradiction.
\qedhere
\end{enumerate}\end{proof}

Thus at \(\varphi=0\) the monodromy is nilpotent of too high an order for a sum of two planes, at a conifold the plane without monodromy would contain a slope-\(0\) line, and at \(\varphi=\infty\) two summands would give upper slopes \(2,2\) instead of \(1,3\).
\section{The cup product and the integral structure on good discs}\label{sec:rw-cup-integral}\label{sec:L2}

This section proves two facts about the quotients \(Y_\varphi\) that the census of Section~\ref{sec:L6} needs.
The census works modulo powers of \(31\), so it needs the matrix of Frobenius in an integral basis that we can compute with.
This section supplies that basis.
We work on the good residue discs of Section~\ref{sec:rw-discs}.
On any good residue disc \(\varphi\in a+31\mathbb Z_{31}\) with \(a\notin\{0,1,5,7\}\bmod 31\), both \(\varphi\) and \(\Delta(\varphi)\) are \(31\)-adic units.

The first fact is a number.
The compact cup product of the three-form \(\omega_Y\) of~\eqref{eq:L1} with its third covariant derivative is the rational function \(12/\Delta(\varphi)\), and in particular it is a unit on every good disc.
Section~\ref{sec:L1} computes it.

The second fact is a lattice.
In special-fiber cohomology over \(\mathbb Z_{31}\) we put \(k=\mathbb F_{31}\), its residue field.
Here \(Y_k\) denotes the smooth proper special fiber of the integral model of Section~\ref{sec:L2.1}.
On each good \(31\)-adic residue disc, \(H^3_{\mathrm{cris}}(Y_k/\mathbb Z_{31})\) is torsion-free and its alternating cup pairing is unimodular (Section~\ref{sec:L2.2}).
By~\eqref{eq:L4} of Section~\ref{sec:L1}, the four \(\theta\)-derivatives of \(\omega_Y\) have unit Gram determinant \((12/\Delta)^4\) and so form a \(\mathbb Z_{31}\)-basis.\par Section~\ref{sec:L2.3} computes Frobenius in this basis, through two notions that we fix now.
For a form \(\mathcal A\eta/f_\varphi^m\) on the four-torus, strict interior means that every exponent in \(\mathcal A\) lies in the relative interior of \(m\,\operatorname{Newt}(f_\varphi)\), where \(\operatorname{Newt}\) is the convex hull of the exponent support.
On top logarithmic forms, coefficient extraction sends \(x^{31v}\eta\) to \(x^v\eta\) and discards exponents outside \(31\mathbb Z^4\) (Section~\ref{sec:L2.3}).
In this basis, Monsky--Washnitzer coefficient extraction on strict-interior rational forms computes the Cartier matrix \(C=31^3\Phi^{-1}\).
Section~\ref{sec:L3} applies these results as the crystalline input for its scalar relation and its precision bounds, and Section~\ref{sec:L8} uses the characteristic-zero Hodge ranks.

\subsection{The constant \texorpdfstring{\(Q_Y(\omega_Y,\nabla_\theta^3\omega_Y)=12/\Delta(\varphi)\)}{Q\_Y = 12/Delta}}\label{sec:L1}

This subsection computes the compact cup product \(Q_Y(\omega_Y,\nabla_\theta^3\omega_Y)=12/\Delta(\varphi)\) of \(\omega_Y\) with its third covariant derivative.
The residue formula~\eqref{eq:L3a} on the smooth Cayley sixfold writes the corresponding pairing on the cover as a toric residue, which we evaluate by torus localization.
Passing from the residue form \(\Omega\) of~\eqref{eq:Md9} to the local residue \(\omega_X=-\varphi^{-1}\Omega\) then rescales the pairing with third derivatives by \(s^2=\varphi^{-2}\), and descending from \(X_\varphi\) to \(Y_\varphi\) divides by the cover degree \(10\).
The resulting value~\eqref{eq:L4} fixes the relative normalization of the \(31\)-adic obstruction functions, and Section~\ref{sec:L2.2} uses it to show that the derivatives of \(\omega_Y\) form an integral basis.

For a spatial coordinate \(y\), write \(\theta_y=y\partial_y\) with the other coordinates in that chart fixed.
The unsubscripted \(\theta=\varphi\partial_\varphi\) differentiates the parameter.
We take these steps in order: the comparison of \(\Omega\) with \(\omega_X\), the residue formula together with the inputs of its derivation, the evaluation on the symmetric line,
and the descent to \(Y_\varphi\).

We first identify the residue form \(\Omega\) with a multiple of \(\omega_X\).
Let \(B\) be the \(A_5\) permutohedral fivefold (the smooth \(A_5\) braid toric fivefold of Part~I, Section~\resultnum{sec:G4.1}), \(L_1,L_2\) its two simplex bundles, and \(A=\mathbb P(L_1\oplus L_2)\) the smooth Cayley ambient, a sixfold.
In the full primitive lattice \(\mathbb Z^5\oplus\mathbb Z^2\), take ordered residues first along \(P_1=0\) and then along \(P_2=0\), where

\begin{equation}\label{eq:Ld3}
\begin{gathered}
P_1=1+\sum X_i,\quad P_2=-s+\sum X_i^{-1},\quad F=UP_1+VP_2.
\end{gathered}
\end{equation}

We also write \(B_5=B\).
Its ray divisor indexed by a nonempty proper subset \(I\subset\{0,\ldots,5\}\) is denoted by \(E_I\) below and by \(D_I\) in the Cayley construction of Part~I.
In this section, an \(E\) without index denotes an exceptional divisor.
The auxiliary homogeneous label is \(0\), with \(X_0=1\) on the torus chart.
The ordinary labels \(1,\ldots,5\) are permuted by \(\mathfrak S_5\).
The letters \(U\) and \(V\) in~\eqref{eq:Ld3} denote the degree-one monomials of \(A\) given by the constant monomials of the two simplex sections.
We write \(Z=\{P_1=P_2=0\}\subset B\) for the complete intersection of the two Laurent polynomials.

Set \(X_i=yx_i\) (\(i\le 4\)), \(X_5=y\) and \(\sigma=1+\sum_{i\le 4} x_i\).
Then \(P_1=1+y\sigma\), and \(P_2=-(s+g)\) along \(P_1=0\).
The ordered volume is \(\eta\wedge d\log y\), whose first residue is \(-\eta/P_2\).
Hence

\begin{equation}\label{eq:L2}
\begin{gathered}
\Omega=\operatorname{Res}_{P_1,P_2}
\frac{d\log X_1\wedge\cdots\wedge d\log X_5}{P_1P_2}
=\operatorname{Res}\frac{\eta}{s+g}=-\varphi\omega_X.
\end{gathered}
\end{equation}

On the smooth Cayley ambient, the compact cup pairing of~\eqref{eq:L2} satisfies

\begin{equation}\label{eq:L3a}
\begin{gathered}
Q_X(\Omega,\nabla_D^3\Omega)
       =-R_F\bigl((UV)^2(DF)^3\bigr),\qquad D=-s\partial_s,
\end{gathered}
\end{equation}

where \(R_F\) is the degree-seven interior residue in \(\mathbb Z^5\oplus\mathbb Z^2\), normalized by \(R_F(H_F)=32\) on the \(7\times 7\) logarithmic Hessian.

Part~I derives~\eqref{eq:L3a} on the smooth projective sixfold \(A\): it is \resultref{res:rw-cup-residue}{Proposition}, the compact cup formula~\eqref{eq:G18} with \(r_F=R_F(h\cdot-)\) and \(h=UV\), in the direction \(D=-s\partial_s\), and Appendix~\ref{sec:rw-appA-cup} proves it (Sections~\ref{sec:G4.2}--\ref{sec:G4.5}).
We do not repeat the derivation here.
In it, the seven cone logarithmic derivatives and \((F,\theta_{X_i}F,\theta_V F)\) differ by an ordered change of basis of determinant \(+1\).

The derivation of~\eqref{eq:L3a} ends by passing from the Cayley hypersurface to \(X\), and there it uses two inputs: the graph resolution comparing \(Z\) with \(X\), and the blowup decomposition behind the sign \(-1\) in~\eqref{eq:L3a}.
We supply them here.

The characteristic-zero graph resolution is constructed over \(k_0=\mathbb Q(\varphi)\) (or the residue field of a smooth characteristic-zero fiber) as follows.
Both \(X_\varphi\) and the complete intersection \(Z_\varphi=\{P_1=P_2=0\}\subset B\) of~\eqref{eq:Ld3} are smooth projective threefolds over \(k_0\): their smoothness is the orbit and node calculation, of Section~\ref{sec:F1} for \(X_\varphi\) and of the orbitwise analysis in Part~I, Section~\resultnum{sec:G4.1}, for \(Z_\varphi\).
They are birational on their dense tori via \(y=-1/(1+\sum_{i\le 4} x_i)\), whose denominator is nonvanishing on \(g=1/\varphi\ne 0\).
Applying Theorem~1.0.2 of W\l odarczyk~[\ref{bib:wlodarczyk05}], including its equivariance clause~(d), to the reduced graph closure \(\overline{\mathrm{Graph}}\subset X_\varphi\times_{k_0} Z_\varphi\) produces a smooth projective resolution \(\widetilde{\mathrm{Graph}}\) by smooth-center blowups disjoint from the dense isomorphism locus.
The two projections of the graph closure restrict to isomorphisms there, and their composites with the resolution are proper of degree one.
The graph is preserved by the prescribed common symmetries, and clause~(d) supplies an equivariant resolution when that action is used.
The construction spreads out over an open subset of the \(\mathbb Q\)-parameter line.
No positive-characteristic or integral graph resolution is used.

The sign comes from the cohomology of a blowup.
For any smooth proper variety \(\mathcal M\) and smooth closed subvariety \(\mathcal Z\) of codimension \(\nu\), Lemma~50.17.2 and Proposition~50.17.3 (Tag~0FUC) of the Stacks Project~[\ref{bib:stacks}] give the de Rham blowup triangle and split injection of the ambient cohomology.
Write \(\pi\) for the blowup map, \(E\) for the exceptional divisor, \(j\) for its inclusion and \(\pi_E\) for its projection to \(\mathcal Z\).
The projective-bundle powers \(1,\xi,\ldots,\xi^{\nu-1}\), together with the exceptional Gysin map, give the decomposition

\begin{equation}\label{eq:Ld12}
\begin{gathered}
H^n({\rm Bl}_{\mathcal Z}\mathcal M)=\pi^*H^n(\mathcal M)\ \oplus\
\bigoplus_{t=1}^{\nu-1}j_*\bigl(\xi^{t-1}\pi_E^*H^{n-2t}(\mathcal Z)\bigr),
\end{gathered}
\end{equation}

where \(\xi=c_1(\mathcal O_E(1))\) and \(j^*j_*(\alpha)=c_1(\mathcal O_E(-1))\alpha=-\xi\alpha\).
This formula supplies the codimension-two sign \(-1\) in~\eqref{eq:L3a}.
Defining pushforward as Poincaré-dual adjoint to pullback gives the projection formula and \(f_*f^*=\mathrm{id}\) for degree-one morphisms.

To evaluate~\eqref{eq:L3a} directly on the symmetric line, we use torus localization, which turns the residue into a finite sum over the critical points of \(F_\varphi\).
Set \(v=-sV\), \(u=U\) and \(\varphi=-1/s\), so that

\begin{equation}\label{eq:Ld8}
\begin{gathered}
F_\varphi=u(1+\sum X_i)+v(1+\varphi\sum X_i^{-1}),\quad
 (UV)^2(DF)^3=-u^2v^5/s^2.
\end{gathered}
\end{equation}

The localization formula is Proposition~1.2 of Szenes--Vergne~[\ref{bib:szenes06}], and we check its hypotheses before applying it.
In Proposition~1.2 of Szenes--Vergne~[\ref{bib:szenes06}], take the interior monomial \(\gamma=uv\) of degree \(\ell_\gamma=2\).
The annihilating derivation lattice has basis \(\theta_{X_i}\) and \(\theta_u-\theta_v\), and the twelve vertex exponents generate \(\mathbb Z^7\).
Any boundary critical point satisfies \(uv=0\).
Write \(U_i=uX_i\) and \(V_i=vX_i^{-1}\), and \(U_0=u\), \(V_0=v\) for the terms with \(X_0=1\); the critical-point equations are then \(U_i=\varphi V_i\) and \(U_0=V_0\).
These equations, together with \(U_iV_i=uv=0\) and \(\varphi\ne 0\), would force all twelve vertex monomials to vanish.
This verifies the condition of Szenes--Vergne on boundary critical points.

On the double cover \(uv=1\) with \(r^2=\varphi\), the critical points are

\begin{equation}\label{eq:Ld9}
\begin{gathered}
u=v=\delta\in\{\pm1\},\qquad X_i=\varepsilon_i r/\delta,
 \quad m=\sum_i\varepsilon_i,\quad e=\prod_i\varepsilon_i,
\end{gathered}
\end{equation}

comprising \(64\) lifts of \(32\) torus points.
At each critical point, \(F_\varphi=2(\delta+rm)\) and \(u^2v^5=\delta\).
The \(6\times 6\) logarithmic Hessian (diagonal block \(\operatorname{diag}(2r\varepsilon_i)\), border \(2r\varepsilon_i\), Schur complement \(2\delta\)) has determinant \(H_6=64\delta r^5 e\ne 0\), and \(F_\varphi\ne 0\) away from \(\varphi\in\{1,1/9,1/25\}\).
This verifies the nondegeneracy and nonvanishing conditions of Szenes--Vergne~[\ref{bib:szenes06}] at the critical points.

With lattice index \(2\), pairing \(\varepsilon\) with \(-\varepsilon\) groups the positive sums \(m=5,3,1\) with multiplicities \(1,5,10\) and signs \(e=1,-1,1\), giving

\begin{equation}\label{eq:L3b}
\begin{gathered}
\begin{aligned}
R_{F_\varphi}(u^2v^5)
 &=2\sum_{\delta,\varepsilon}
 \frac{\delta}{2(\delta+rm)\,64\delta r^5e}\\
 &=-\frac1{16\varphi^2}
 \left(\frac5{1-25\varphi}-\frac{15}{1-9\varphi}+\frac{10}{1-\varphi}\right)
 =\frac{120}{\Delta(\varphi)},
\end{aligned}
\end{gathered}
\end{equation}

with common numerator \(1920\varphi^2\).
As a check on the lattice factor, passing from \((\theta_u,\theta_v)\) to grading and difference has determinant \(2\), so at each critical point the \(7\times 7\) Hessian is \(F_\varphi H_6/4\), whose localized sum is \(2\cdot 64/4=32\).
Computation \resref{comp:C11}{C11} checks the evaluation~\eqref{eq:L3b} in exact arithmetic over \(\mathbb Q(r)\), \(r^2=\varphi\): it enumerates all \(64\) critical points and sums over them.
It also checks the identities \(DF=sV\) and \((UV)^2(DF)^3=-u^2v^5/s^2\) for the polynomial \(F=UP_1+VP_2\) of~\eqref{eq:Ld3} and \(D=-s\partial_s\), with \(U=u\), \(V=-v/s\) and \(\varphi=r^2=-1/s\).

It remains to pass from \(\Omega\) to \(\omega_X\) and to descend.
Substituting~\eqref{eq:L3b} into~\eqref{eq:L3a} gives \(Q_X(\Omega,\nabla_D^3\Omega)=120/(s^2\Delta)\).
Because \(\omega_X=s\Omega\) by~\eqref{eq:L2} (recall \(s=-1/\varphi\)) and lower derivatives pair to zero with \(\Omega\) by Hodge orthogonality, the rescaling contributes \(s^2\).
Descending to the degree-ten quotient \(Y_\varphi\) by the cup-product formula \(Q_X(q^*\alpha,q^*\beta)=10Q_Y(\alpha,\beta)\) of the bridge~\eqref{eq:Fd6} (\resultref{lem:M1}{Lemma}; its integral form is proved in Section~\ref{sec:L2.2}) then yields

\begin{equation}\label{eq:L4}
\begin{gathered}
Q_X(\omega_X,\nabla_\theta^3\omega_X)=120/\Delta,\qquad
Q_Y(\omega_Y,\nabla_\theta^3\omega_Y)=12/\Delta
\end{gathered}
\end{equation}

on the cover \(X_\varphi\) and on the quotient \(Y_\varphi\).
In particular, \(12/\Delta\) is a \(31\)-adic unit on every good disc.

\subsection{The integral model, the free action and the Hodge numbers}\label{sec:L2.1}

To work modulo powers of \(31\) we need a model of the quotient over \(\mathbb Z_{31}\) on each good disc.
We begin with a smooth projective model on which \(G\) acts freely, so that the quotient map is finite étale.
Then we compute the middle Hodge numbers of \(X\) and the Hodge ranks of \(Y\) in characteristics \(0\) and \(31\), and show that the relative Hodge and de Rham sheaves are locally free.
Section~\ref{sec:L2.2} uses these ranks to control the torsion of the crystalline cohomology, and Section~\ref{sec:L8} uses the characteristic-zero ranks.
Most of the work is on tangent sheaves, because the isomorphism \(T_X\cong\Omega_X^2\) turns tangent cohomology into Hodge cohomology.

In each permutation chart, with chart coordinates \(x,y,z,w\), the closure \(Z_a\) in \(P\) of~\eqref{eq:Fd1} is defined by

\begin{equation}\label{eq:Ld13}
\begin{gathered}
AB=a_6xyzw,\quad
A=a_1+a_2x+a_3xy+a_4xyz+a_5xyzw,\quad
B=1+w+wz+wzy+wzyx.
\end{gathered}
\end{equation}

For the five-label fan of \(P\), the notation \((2,1,2)\) records the sizes of the successive blocks of the ordered partition at the node.
We first locate the nodes.
On any boundary stratum where both \(A\) and \(B\) vanish, the two end blocks have size at least \(2\).
If only one coordinate vanishes, the product derivative in that coordinate is a unit.
This leaves only the thirty boundary nodes of Section~\ref{sec:F1}, the \((2,1,2)\) nodes.
Along each such boundary node \(x=-a_1/a_2,w=-1,y=z=0\), the functions \(A,B,y\) and \(R=a_6xwz\) form étale coordinates with equation \(AB=yR\).
Blowing up \((A,y)\) gives smooth affine charts \(y=A\xi,B=\xi R\) and \(A=yt,R=tB\).
The ten blowup centers are disjoint away from their Cartier parts.
Over the good coefficient open \(\mathcal U\subset\operatorname{Spec}\mathbb Z_{(31)}[a_i^{\pm 1},\mathfrak d^{-1}]\) (with one coefficient normalized and the signed-square-root discriminant \(\mathfrak d\) an integral polynomial, because the sign changes force even exponents of the square roots), the node blowup charts define a smooth projective relative threefold \(X\to \mathcal U\).

On the symmetric good locus, we now check that \(G\) acts fiberwise and freely.
Inversion reverses the chart and sends \((A,y)\) up to units to \((B,R)\).
This ideal pulls back to \((R)\) and \((B)\) on the two charts, so inversion lifts to \(X\), while \((12345)\) permutes the ten ideals.
A fixed boundary point would require an invariant nonzero fan cone.
A nontrivial five-cycle cannot preserve a proper subset-chain, inversion takes a strongly convex cone to its negative, and the square of a mixed element is a nontrivial five-cycle.
Torus fixed points occur only at \(a_6\in\{0,1,9,25\}\).
Thus \(G\) acts freely on every good geometric fiber of the symmetric family over \(\mathbb Z_{31}\).

By Lemma~66.14.2 (Tag~07S7) of the Stacks Project~[\ref{bib:stacks}], the free action of the finite étale constant group scheme \(G\) of order \(10\) on the projective \(\mathbb Z_{31}\)-scheme \(X\) admits a finite étale torsor quotient \(q:X\to Y\) of degree \(10\).
It remains to show that \(Y\) is projective over an affine noetherian base.
Choose an ample bundle \(\mathcal L\) on \(X\) and pass to a high tensor power of \(\bigotimes_{g\in G} g^*\mathcal L\), linearized by factor permutation, so that \(X=\operatorname{Proj} \mathcal R\).
Every homogeneous \(r\in \mathcal R\) satisfies the monic orbit polynomial \(\prod_{g\in G}(T-gr)\in \mathcal R^G[T]\).
Applied to finitely many algebra generators, these equations make \(\mathcal R\) finite over a finitely generated subring of \(\mathcal R^G\).
Since the base is noetherian, \(\mathcal R^G\) is finitely generated over the base and \(\mathcal R\) is finite over \(\mathcal R^G\).
The same homogeneous equations give \(\sqrt{\mathcal R^G_+ \mathcal R}=\mathcal R_+\), so \(\operatorname{Proj} \mathcal R\to\operatorname{Proj} \mathcal R^G\) is everywhere defined and finite.
On invariant affine charts \(D_+(f)\), degree-zero localization commutes with \(G\)-invariants, which identifies \(Y\) with \(\operatorname{Proj} \mathcal R^G\), projective after a Veronese regrading.

We now turn to the Hodge numbers.
To compute them in both characteristics \(0\) and \(31\), let \(P\) be the \(A_4\) permutohedral fourfold and \(\pi:X\to Z_a\subset P\) the small resolution.
At an ordinary threefold node \(uv-yz=0\), subtracting multiples of the Euler derivation identifies tangent derivations with Koszul syzygies of the four partial derivatives.
These syzygies lift to either small resolution, giving \(\pi_* T_X=T_{Z_a}\).
Along each exceptional \(\mathbb P^1\), \(T_X|_{\mathbb P^1}\cong\mathcal O(2)\oplus\mathcal O(-1)^2\).
Its tensor products with \(\operatorname{Sym}^n(\mathcal O(1)^2)\) (\(n\ge 0\)) have lowest summand degree \(n-1\ge -1\) and hence vanishing \(H^1\).
These twists are the graded pieces of the infinitesimal neighborhoods of the exceptional curve, whose ideal is the pulled-back center ideal in the two node ratio charts.
For the structure sheaf the graded pieces are the twists \(\operatorname{Sym}^n(\mathcal O(1)^2)\) themselves, which also have vanishing \(H^1\).
By the theorem on formal functions over a noetherian local base (Theorem~30.20.5 (Tag~02OC) and Lemma~30.20.7 (Tag~02OD) of the Stacks Project~[\ref{bib:stacks}]) and faithful completion, \(R^i\pi_* T_X=0\) for \(i>0\) and \(R\pi_*\mathcal O_X=\mathcal O_{Z_a}\).

The fourfold \(P\) is obtained from \(\mathbb P^4\) by blowing up coordinate points, lines and planes.
To control its tangent sheaf, we first treat a single blowup.
For any smooth variety \(\mathcal M\) over a field and smooth center \(\mathcal Z\subset \mathcal M\) of codimension \(\nu\ge 2\) with \(\beta:\widetilde{\mathcal M}=\operatorname{Bl}_{\mathcal Z} \mathcal M\to \mathcal M\), derivations preserving \(\mathcal I_{\mathcal Z}\) lift to the Rees algebra.
Write \(i:\mathcal Z\hookrightarrow\mathcal M\) for the center inclusion and \(E=\beta^{-1}(\mathcal Z)\) for the exceptional divisor.
A vector field on \(\widetilde{\mathcal M}\) descends off \(\mathcal Z\) and extends across \(\mathcal Z\) by local freeness of \(T_{\mathcal M}\) and codimension at least two.
Its normal section along each exceptional fiber \(\mathbb P^{\nu-1}\) vanishes because \(H^0(\mathbb P^{\nu-1},\mathcal O(-1))=0\).
It therefore preserves the exceptional ideal, and after pushforward preserves \(\mathcal I_{\mathcal Z}\), giving

\begin{equation}\label{eq:Ld14}
\begin{gathered}
\beta_*T_{\widetilde{\mathcal M}}=
\{\delta\in T_{\mathcal M}:\delta(\mathcal I_{\mathcal Z})\subseteq\mathcal I_{\mathcal Z}\}
=\ker(T_{\mathcal M}\longrightarrow i_*N_{\mathcal Z/\mathcal M}).
\end{gathered}
\end{equation}

Filter the infinitesimal neighborhoods of \(E\) by \(\mathcal O_E(n)\) (\(n\ge 0\)), where \(\mathcal O_E(1)=\mathcal O(-E)|_E\) (Lemma~37.17.3 (Tag~0FUT) of the Stacks Project~[\ref{bib:stacks}], which also gives the smoothness of \(\widetilde{\mathcal M}\) and \(E\cong\mathbb P(N_{\mathcal Z/\mathcal M})\)); here the pulled-back center ideal is the ideal of \(E\).
The relative Euler sequence of \(E=\mathbb P(N_{\mathcal Z/\mathcal M})\) and the normal sequence of \(E\subset\widetilde{\mathcal M}\) have fiberwise graded pieces \(T_{\mathbb P^{\nu-1}}(n)\), \(\mathcal O(n)\otimes T_{\mathcal Z}\) and \(\mathcal O(n-1)\).
All of their higher cohomology vanishes on \(\mathbb P^{\nu-1}\) for \(n\ge 0\), so by induction the higher cohomology vanishes on each infinitesimal neighborhood.
Formal functions (Theorem~30.20.5 and Lemma~30.20.7 of the Stacks Project~[\ref{bib:stacks}]) and faithful completion of the coherent higher direct images give \(R^{i>0}\beta_* T_{\widetilde{\mathcal M}}=0\) in both characteristics \(0\) and \(31\).

For \(P\) we apply this at each of the three blowup stages.
Evaluating at the five coordinate points kills the twenty off-diagonal fields in \(H^0(T_{\mathbb P^4})\), leaving the four diagonal torus derivations.
On \(\operatorname{Bl}_3\mathbb P^2\), \(\mathcal H\) is the pullback of the line class, \(\mathcal E_1,\mathcal E_2,\mathcal E_3\) are the three exceptional curves, and \(H^j(D)\) abbreviates \(H^j(\operatorname{Bl}_3\mathbb P^2,\mathcal O(D))\).
Strict-transform lines have normal bundle \(\mathcal O(-1)^3\), and strict-transform planes are \(\operatorname{Bl}_3\mathbb P^2\) with normal bundle \(\mathcal O(D)^2\) for \(D=-2\mathcal H+\mathcal E_1+\mathcal E_2+\mathcal E_3\), satisfying \(H^0(D)=0\), \(H^2(D)=H^0(-\mathcal H)=0\) and \(\chi(D)=0\).
Hence \(h^0(T_P)=4\) and \(H^{>0}(T_P)=0\).

We now compute \(H^1(T_{Z_a})\).
The nodal tangent sequence computes it from the sections whose values at all nodes vanish, modulo ambient fields.
The logarithmic cotangent sequence and integral spanning of the fan rays give \(H^0(\Omega_P^1)=H^{i\ge 2}(\Omega_P^1)=0\).
Anticanonical restriction with Serre duality gives \(H^0(T_P|_{Z_a})=H^0(T_P)\) and \(H^1(T_P|_{Z_a})=0\).
The subset-ray inequalities bound the total positive part of an integral exponent by one.
The anticanonical global sections of \(P\) consist of the constant and twenty root monomials.
Write a varying anticanonical section on the torus as \(b_0+\sum_{i\ne j}a_j b_{ij}x_i/x_j\).
At the node in question \(\{i,\ell\}\) is the numerator end pair and \(\{j,k\}\) the denominator end pair, with all four labels distinct.
In the nodal tangent sequence, vanishing at the node indexed by a pair of disjoint transpositions imposes the rectangle relation

\begin{equation}\label{eq:Ld15}
\begin{gathered}
b_{\ell j}-b_{ij}-b_{\ell k}+b_{ik}=0.
\end{gathered}
\end{equation}

Across all thirty nodes,~\eqref{eq:Ld15} makes the difference of two columns independent of any row outside those columns.
A row outside any three columns proves the cocycle identity for these differences.
Hence \(b_{ij}=\lambda_i+\mu_j\) (\(i\ne j\)), with one overall translation redundancy.
Adjoining the constant term and quotienting by the defining equation and four diagonal derivations leaves \(\dim H^1(T_{Z_a})=9-4=5\).
In this deformation calculation \(F=(\sum_i x_i)(\sum_j a_j/x_j)-a_6\), with both sums over \(1,\ldots,5\), and \(\delta F\) is its first variation in the coefficients.
Here \(c\) is a scalar and \(D_v(x_i/x_j)=(v_i-v_j)x_i/x_j\) is the diagonal torus derivation, with \(v\) taken modulo the common diagonal.
The five projective coefficient directions realize this space isomorphically, since \(\delta F=cF+D_v F\) forces all \(v_i\) equal and \(\delta a_i=c a_i\).

By adjunction, crepancy and \(R\pi_*\mathcal O_X=\mathcal O_{Z_a}\), we have \(K_X=\mathcal O_X\), \(h^i(\mathcal O_X)=(1,0,0,1)\), and \(T_X\cong\Omega_X^2\) via contraction with \(\omega_X\).
This gives middle Hodge numbers \((1,5,5,1)\) in characteristics \(0\) and \(31\).
The length-one presentation of \(\Omega_{Z_a}^1\) at the isolated nodes gives depth two and reflexivity, so \(\pi_*\Omega_X^1=\Omega_{Z_a}^1\).
The conormal and restriction sequences give \(H^0(\Omega_X^1)=0\) using the toric vanishing of Lin's Theorem~4.1(1)~[\ref{bib:lin03}], which we apply fiberwise, over fields of characteristics \(0\) and \(31\), to the smooth complete toric fourfold \(P\) and its globally generated anticanonical bundle \(-K_P\).
Serre duality gives the remaining vanishings outside the diagonal and middle degree.
Finally, constancy of \(\chi(\Omega_X^1)=5-\rho\) makes \(\rho=h^{1,1}(X)\) locally constant over \(\mathcal U\).

We pass to the quotient.
Along the symmetric locus, \(\omega_X\) transforms by \(\operatorname{sign}_5\) under \(\mathfrak S_5\) and \(H^1(T_X)\cong\mathbf 1\oplus\operatorname{Std}_4\), where \(\operatorname{Std}_4\) is the standard representation of \(\mathfrak S_5\).
In the inversion formula \(X_i\) denotes the homogeneous torus coordinate written \(x_i\) in~\eqref{eq:Fd1}, for \(1\le i\le5\).
We extend \(\iota\) off the symmetric locus by the coefficient-weighted involution \(X_i\mapsto a_i/X_i\), which has logarithmic Jacobian \(+1\) in four coordinates, preserves \(\omega_X\) and restricts to \(\iota\) on \(M=1\).
This extension fixes the base, so it is a family automorphism and acts on the Gauss--Manin system.
The equivariant Kodaira--Spencer isomorphism and duality then make \(\iota\) act trivially on all four graded pieces of \(H^3_{\mathrm{dR}}(X/\mathcal U)\).
Hence \(\iota\) acts trivially on the filtered module, since \(2\in\mathbb Z_{(31)}^\times\): an idempotent that vanishes on the associated graded of a finite filtration is both idempotent and nilpotent, hence zero.
Since \(C_5\) has no nonzero invariants in \(\operatorname{Std}_4\), all four Hodge ranks of \(Y\) equal \(1\), and \(H^3_{\mathrm{dR}}(Y)=e_5 H^3_{\mathrm{dR}}(X)\) integrally along the symmetric locus.

To upgrade fiberwise constancy to locally free relative Hodge and de Rham sheaves over the reduced base \(\mathcal U\), apply Lemma~36.30.4(1) (Tag~0B91) of the Stacks Project~[\ref{bib:stacks}]: for the smooth proper morphism \(f:X\to \mathcal U\), each \(Rf_*\Omega^i_{X/\mathcal U}\) is a perfect complex commuting with base change.
Over a reduced ring, constant fiber cohomology dimensions force constant differential ranks from the top degree down.
Locally inverting maximal minors and canceling contractible blocks then splits the complex into free cohomology modules with zero differentials.
Hence the Hodge spectral sequence has locally free \(E_1\) terms.
Its differentials vanish on the generic characteristic-zero fiber and therefore identically on \(\mathcal U\), and every Hodge and de Rham group is locally free and commutes with base change.
This argument does not depend on pointwise Deligne--Illusie degeneration (their Theorem~2.1 and Corollary~2.4~[\ref{bib:deligne87}]), which also applies at \(p=31>3\), since the fibers lift smoothly and properly to \(W_2\), the Witt vectors of length two.

The six-coordinate smooth complete intersection \(Z\subset B_5\) used in Section~\ref{sec:L2.3}, and whose \(G\)-invariant middle cohomology is compared with that of \(Y\) at the end of Section~\ref{sec:L2.2}, has the same Hodge ranks: \(h^1(T_Z)=5\), and its \(G\)-invariant Hodge ranks are \((1,1,1,1)\), as for \(Y\).
To see this, write \(P_d\) for the \(d\)-dimensional permutohedral variety.
For \(L_+\) use the toric projection \(\gamma:P_d\to\mathbb P^d\) given by the ordinary simplex coordinates, and for \(L_-\) use its composite with inversion on \(P_d\).
In each case the simplex bundle is \(\gamma^*\mathcal O_{\mathbb P^d}(1)\).
Then write each toric divisor of \(B_5\) as \(E_I=P_{d_1}\times P_{d_2}\) (\(d_1+d_2=4\)) with simplex bundles \(L_+,L_-\).
Adjunction and \(K_{P_d}=-L_+-L_-\) give, in the subset convention of Section~\ref{sec:L5.1}, which indexes the toric divisors by subsets of labels,

\begin{equation}\label{eq:Ld16}
\begin{gathered}
L_1|_{E_I}=\mathcal O\boxtimes L_+,
\quad L_2|_{E_I}=L_-\boxtimes\mathcal O,
\quad \mathcal O_{E_I}(E_I)=L_+^{-1}\boxtimes L_-^{-1}.
\end{gathered}
\end{equation}

Because \(R\gamma_*\mathcal O_{P_d}=\mathcal O_{\mathbb P^d}\), \(L_\pm^{-1}\) is acyclic whenever \(d>0\).
Hence K\"unneth makes \(\mathcal O_{E_I}(E_I)\) acyclic (as \(d_1+d_2=4\)) and gives \(h^0(\mathcal O(E_I))=1\), \(H^{>0}(\mathcal O(E_I))=0\), and acyclicity of \(\mathcal O(-E_I)\) and \(\mathcal O(K+E_I)\).
In the two-section Koszul resolution, the cross twists

\begin{equation}\label{eq:Ld17}
\begin{gathered}
\mathcal O_{E_I}(E_I-L_1)=L_+^{-1}\boxtimes K_{P_{d_2}},
\qquad
\mathcal O_{E_I}(E_I-L_2)=K_{P_{d_1}}\boxtimes L_-^{-1}
\end{gathered}
\end{equation}

vanish in all degrees whenever the \(L_\pm^{-1}\) factor has positive dimension, and have only \(H^4(K_{P_4})\) when that factor is a point.
That group enters total Koszul degree at least \(3\) without affecting degrees \(0\) and \(1\).
Pullback from \(\mathbb P^5\) makes \(\mathcal O(-L_j)\) and \(\mathcal O(-2L_j)\) acyclic on \(B_5\), and Serre duality with \(L_1-L_2=K+2L_1\) handles \(\mathcal O(L_1-L_2)\).
Together these yield \(H^1(\mathcal O_Z)=H^2(\mathcal O_Z)=0\), \(h^0(L_j|_Z)=5\), \(h^0(\mathcal O_Z(E_I))=1\), \(H^1(\mathcal O_Z(E_I))=0\).
The restricted toric Euler sequence gives \(h^0(T_{B_5}|_Z)=5\) and \(H^1(T_{B_5}|_Z)=0\).
In the normal sequence the five torus fields map injectively to the antidiagonal in \(k^5\oplus k^5\), giving \(h^1(T_Z)=5\).
The residue, permutation and weighted-inversion actions give \(G\)-invariant Hodge ranks \((1,1,1,1)\).

\subsection{Torsion-freeness, the unimodular cup product and the integral basis}\label{sec:L2.2}

Write \(M_i=H^i_{\mathrm{cris}}(Y_k/\mathbb Z_{31})\) over \(\mathbb Z_{31}\).
We want the cup product on \(M_3\) to be perfect over \(\mathbb Z_{31}\).
In Poincaré duality, \(31\)-torsion in \(M_4\) would obstruct this, and a dimension count rules it out, together with torsion in \(M_3\).
Once the pairing is perfect, the cup product~\eqref{eq:L4} shows that the derivatives of \(\omega_Y\) form a basis of \(M_3\), and Section~\ref{sec:L2.3} computes Frobenius in this basis.

Theorem~7.24, Corollary~7.25 and Summary~7.26 of Berthelot--Ogus~[\ref{bib:berthelot78}] apply to the smooth proper special fiber \(Y_k\), its finite locally free structural crystal and the complete unramified divided-power base \(\mathbb Z_{31}\).
Derived reduction with the smooth-lift comparison gives the universal-coefficient exact sequence

\begin{equation}\label{eq:L5}
\begin{gathered}
0\to M_3\otimes k\to H^3_{\rm dR}(Y_k/k)\to
{\rm Tor}_1^{\mathbb Z_{31}}(M_4,k)\to0,\qquad
4={\rm rank}\,M_3+t_3+t_4.
\end{gathered}
\end{equation}

Here \(t_3=\dim_k(M_{3,\mathrm{tors}}\otimes k)\) and \(t_4=\dim_k\operatorname{Tor}_1^{\mathbb Z_{31}}(M_4,k)\).
The compact calculation of Section~\ref{sec:L2.1} supplies both inputs to~\eqref{eq:L5}.
Its characteristic-zero Hodge ranks give the generic rank of \(M_3\), and its characteristic-\(31\) Hodge ranks and locally free de Rham bundles give the reduced dimension.
Since \(\operatorname{rank}_{\mathbb Z_{31}} M_3=4\) and \(\dim_k H^3_{\mathrm{dR}}(Y_k/k)=4\), we obtain \(t_3=t_4=0\).
Thus \(M_3\) is free of rank \(4\) over \(\mathbb Z_{31}\), and the adjacent term \(\operatorname{Tor}_1^{\mathbb Z_{31}}(M_4,k)\) in~\eqref{eq:L5} vanishes, so \(M_4[31]=0\) (and similarly \(12=12+t_3+t_4\) on \(X_k\)).

To prove that the cup product on \(M_3\) is a perfect alternating pairing over \(\mathbb Z_{31}\), we need the products and the trace integrally, and we construct them next.

Products and traces come from the log de Rham complex of a lift, first at each finite level \(W_n\) and then over \(\mathbb Z_{31}\).
We set this up for a pair with simple-normal-crossing boundary: for the proper fiber \(Y_k\) the boundary is empty, and Sections~\ref{sec:L2.3} and~\ref{sec:rw-precision} use the same integral residues on a boundary.
Over each \(W_n=\mathbb Z_{31}/31^n\), the fine saturated simple-normal-crossing (SNC) charts \(0\to\mathbb N^r\) give a log-smooth lift and a strict exact embedding of the special fiber.
The base is killed by \(31^n\), and the ideal of the embedding already has the canonical divided powers, as in Kato's setup~[\ref{bib:kato89}].
For the structural crystal the log divided-power envelope is the lift itself.
Kato's comparison~[\ref{bib:kato89}] uses its logarithmic connection to compute log-crystalline cohomology integrally by the log de Rham complex of the lift.
Choose local equations \(z_i=0\) for the boundary components \(D_i\) of the simple normal crossing pair.
For the ordered list \(I=(i_1,\ldots,i_r)\), write \(D_I=D_{i_1}\cap\cdots\cap D_{i_r}\), with residues taken in that order.
On that complex the product and ordered logarithmic residues use the wedge product, with

\begin{equation}\label{eq:Ld19}
\begin{gathered}
{\rm Res}_{i_1,\ldots,i_r}(d\log z_{i_1}\wedge\cdots\wedge
d\log z_{i_r}\wedge\alpha)=\alpha|_{D_I}
\end{gathered}
\end{equation}

(target shift \([-r]\), scaling under Frobenius by \(31^r\)).
Derived base change identifies the finite-level complexes with reductions of the proper perfect complex over \(\mathbb Z_{31}\).
The finite-length cohomology systems are Mittag--Leffler, and completeness gives the inverse limit complex over \(\mathbb Z_{31}\).
The freeness established by~\eqref{eq:L5} controls passage to cohomology.

Next comes the trace.
Here \(f\) in \(I_f\) denotes the structural log morphism.
For a reduced boundary \(D\) over the trivial-log base its compact-support ideal is \(I_f=\mathcal O(-D)\), locally generated by the product of the boundary coordinates, with empty product \(1\).
At each level \(W_n\), the log pairs above are smooth and universally saturated, so Tsuji's results~[\ref{bib:tsuji99}] identify the canonical crystalline and lifted de Rham traces through local support residues, for the compact-support ideal \(I_f\), the boundary ideal for nonempty log boundary and \(\mathcal O\) on the proper empty-boundary fiber.
See Tsuji's Theorem~2.21, Proposition~3.1, Theorem~3.4, Lemma~8.3, Proposition~8.4 and Theorem~8.19~[\ref{bib:tsuji99}]. Tsuji's Proposition~3.1 and Theorem~3.4 give the de Rham trace and its duality.
Compatibility in \(n\) gives the trace over \(\mathbb Z_{31}\), which matches \((2\pi i)^{-3}\int\) under complex comparison.
This is the trace used in~\eqref{eq:L3a}.
The universal-coefficient sequence for this duality has kernel \(\operatorname{Ext}^1_{\mathbb Z_{31}}(M_4,\mathbb Z_{31})\), which vanishes because \(M_4[31]=0\) by~\eqref{eq:L5}.
Hence the alternating cup pairing on \(M_3\) is unimodular over \(\mathbb Z_{31}\) and is preserved by tame self-adjoint projectors.
Transitivity of the finite étale trace gives \(Q_X(q^*\alpha,q^*\beta)=10 Q_Y(\alpha,\beta)\) over \(\mathbb Z_{31}\), the integral form of the cup-product formula in~\eqref{eq:Fd6}.

Now we produce the basis.
Filtering \(\Omega^\bullet_{X/\mathbb Z_{(31)}}\) by base degree defines the integral Gauss--Manin connection \(\nabla\).
This construction commutes with the group, base change, cup product and finite étale trace.
It involves no division, so \(v_i=\nabla_\theta^i\omega_Y\) (\(0\le i\le 3\)) lie in the integral \(\mathbb Z_{31}\)-lattice \(M_3\).
Hodge orthogonality and horizontality give \(Q(v_0,v_1)=Q(v_0,v_2)=0\) and \(Q(v_1,v_2)=-Q(v_0,v_3)\).
By Griffiths transversality and~\eqref{eq:L4}, their alternating Gram matrix has determinant \((12/\Delta(\varphi))^4\in \mathbb Z_{31}^\times\) on every good disc.
The cup pairing on \(M_3\) is unimodular, so an integral rank-four sublattice with unit Gram determinant has unit index.
Hence \(v_0,v_1,v_2,v_3\) form a \(\mathbb Z_{31}\)-basis of \(M_3\) on both \(Y\) and \(Z/G\), where \(Z\subset B_5\) is the complete intersection of Section~\ref{sec:L2.1}.

Finally we compare the two models, \(Y\) and \(Z/G\).
Beilinson's crystalline period comparison~[\ref{bib:beilinson13}] preserves Gysin maps and Poincaré duality rationally at primes of good reduction; integral lattice equality is established separately, via the unit Gram determinant above.
Transporting the characteristic-zero birational graph identity of Section~\ref{sec:L1} across Beilinson's Gysin- and duality-compatible crystalline period isomorphism~[\ref{bib:beilinson13}] gives a graph map that commutes with Frobenius.
This map has identity matrix in the two integral marked bases \((v_0,v_1,v_2,v_3)\), hence is an integral isomorphism, and no integral graph resolution is required.

\subsection{The open complement and the Cartier matrix \texorpdfstring{\(C=31^3\Phi^{-1}\)}{C}}\label{sec:L2.3}

Fix a good lift \(\varphi=a\in\mathbb Z_{31}\).
In the chart \(x_5=1\), the open to be compactified is \(U=\{f_a\ne0\}\subset\mathbb G_{m,\mathbb Z_{31}}^4\), where \(f_a=1-ag\).
This subsection connects rational forms on the open complement of the hypersurface with the lattice \(M_3\) and its Frobenius, and proves the formula~\eqref{eq:L6} that Section~\ref{sec:L3} applies.
The boundary strata of a compactification contribute nothing integrally to the component on which \(\mathfrak S_5\) acts by the sign and \(\iota\) trivially, and a constant-term functional separates the ambient torus class from strict-interior rational forms.
Comparison theorems then show that, after taking residues, the Monsky--Washnitzer trace becomes \(C=31^3\Phi^{-1}\).
The separation uses a bound on the digits lost in pole reduction, which we prove after treating the boundary strata.

The first simplex hyperplane \(H\) is the closure of \(P_1=0\) in \(B\).
The divisor denoted by \(B_{\{0\}}\) on the first simplex hyperplane is the restriction of \(E_{\{0\}}\) to that hyperplane.
We compactify the open hypersurface complement inside the first simplex hyperplane \(H\subset B_5\), retaining the disjoint singleton ray divisor \(B_{\{0\}}\), which maps to \(\sum x_i=0\) on the four-torus.
Ordered-block boundary strata put the two equations in opposite end blocks.
Nonzero coefficients and independent endpoint gradients then give relative simple-normal-crossing charts on the whole boundary, including intersections.
The forgetful toric map is an isomorphism over the four-torus, and \(B_{\{0\}}\) is disjoint from \(Z\).
This produces a relative simple-normal-crossing boundary over \(\mathbb Z_{31}\) whose positive-codimension strata contribute zero to the \(\mathfrak S_5\)-sign / \(\iota\)-even component integrally.

Recall from Section~\ref{sec:L1} that the auxiliary label is \(0\) and the ordinary labels are \(1,\ldots,5\).
A ray indexed by \(I\) gives two blocks \(I,I^c\).
The types \((2,4)\) and \((3,3)\) record their sizes up to reversal, and an ordinary transposition exchanges two ordinary labels.
The strata are as follows: \((2,4)\)-divisors are \(\operatorname{Bl}_6\mathbb P^2\), \((3,3)\)-divisors are \(\mathbb P^1\times\mathbb P^1\), and double and triple intersections are \(\mathbb P^1\)'s and points, all with torsion-free Tate crystalline cohomology.
Odd stabilizers acting trivially on the indicated classes make the sign projector kill their contribution.
On a stratum whose two-block is entirely ordinary, the transposition of that block is odd and fixes the stratum cohomology.
When a two-block contains the auxiliary label, the opposite \(\mathfrak S_4\) acts on the Picard group by a trivial line plus the six-pair permutation module.
An odd pair stabilizer rules out a sign summand there.
On a \((3,3)\)-surface an ordinary transposition fixes both rulings, and on each intersection an ordinary end block supplies an odd stabilizer.
Stabilizers preserve the distinct subset sizes and hence the incidence orientations.
Exactness of the tame projector gives the integral proper-to-logarithmic edge isomorphism on this summand.

In a boundary chart, pole excess at most \(n\) means that the coefficients in a basis of logarithmic forms have poles of order at most \(n\) along each boundary component.
Thus a logarithmic form with regular coefficients has excess zero.
Before separating the torus class we bound the digits lost in pole reduction; Section~\ref{sec:L3} uses the same bound for the Monsky--Washnitzer tail.

\begin{lemma}[pole reduction]\label{res:rw-pole-bound} For pole reduction along the simple-normal-crossing boundary, reducing a logarithmic four-form of pole excess \(n\ge 1\) loses at most \(5\lfloor\log_p n\rfloor\) \(p\)-adic digits (and \(0\) for \(n=0\)).\end{lemma}

\begin{proof} Work in a pointed strictly henselian SNC chart.
There, commuting coordinate-zero retractions isolate the finite negative principal parts \(y^{-j}\) (\(1\le j\le n\)), by successive subtraction and division by each coordinate.
On the summand of \(y\)-weight \(-j\), write \(h=-(p^b/j)\,\mathrm{i}_{y\partial_y}\), where \(b=\lfloor\log_p n\rfloor\) and \(\mathrm{i}\) denotes contraction.
Since \(v_p(j)\le b\), this homotopy is integral and satisfies \(dh+hd=p^b\mathrm{id}\) on that summand.
Hence the homotopy kills cohomology sheaves by \(p^b\) and five-step degree-four hypercohomology extensions by \(p^{5b}\).
The integral residue and projector comparison of Section~\ref{sec:L2} transfers this loss bound to the proper lattice.
\end{proof}

There remains the ambient torus four-form class, which also transforms by \(\operatorname{sign}_5\) and \(\iota=+1\).
Here \(f=f_\varphi=1-\varphi g\).
At a fixed good lift \(\varphi=a\in\mathbb Z_{31}\) put \(f_a=1-ag\), and write \(U\) for its complement in the four-torus \(x_5=1\).
Thus \(A\) below is the coordinate ring of \(U\), and \(F_U\) denotes the Frobenius lift on its weak completion.
We separate the ambient torus class from strict-interior rational forms \(\mathcal A\eta/f^m\) by taking the constant term of the Laurent expansion at a Newton vertex where a supporting linear functional attains its strict minimum.
Every monomial of a strict-interior numerator divided by \(f^m\) has strictly positive functional value.
The denominator's expansion cone preserves this positivity, so such a form has zero constant term, and so do exact logarithmic derivatives.
The ambient logarithmic four-form \(\eta\), by contrast, has constant term \(1\).
Continuity on finite-dimensional cohomology together with the \(31\)-adic pole bound of \resultref{res:rw-pole-bound}{Lemma} extends this separation to the weakly completed Monsky--Washnitzer module.

On the smooth affine \(\mathbb Z_{31}\)-algebra \(A=\mathbb Z_{31}[x_i^{\pm 1},1/f_a]\) and its weak completion \(A^\dagger\), the Frobenius lift \(F_U(x_i)=x_i^p\) (fixing \(a\in \mathbb Z_{31}\)) acts on \(1/f_a\) via \(F_U(f_a)^{-1}=f_a^{-p}\sum_{r\ge 0}(-p\delta/f_a^p)^r\), where \(F_U(f_a)=f_a^p+p\delta\).
This series is overconvergent on a sufficiently small strict neighborhood.
The finite torus trace \(p^4 F_U^{-1}\) of this lift extracts exponents divisible by \(p\).
On a monomial \(x^u\) it gives \(p^4x^{u/p}\) when every exponent of \(u\) is divisible by \(p\), and zero otherwise.
Pullback by \(F_U\) multiplies the ordered top logarithmic form by \(p^4\), so on top logarithmic forms the trace is coefficient extraction.

The comparison passes through Monsky--Washnitzer, rigid and log-crystalline cohomology in turn.
The smooth affine algebra \(A\) gives a flat weak lift of its special fiber, and the map above lifts its Frobenius.
Van der Put's Theorem~2.4.4 and Corollary~2.4.5~[\ref{bib:vanderput86}] give homotopy independence and functoriality, and his Definition and Theorem~3.2 gives \(p^4F_U^{-1}\) as the trace on rational cohomology.
Berthelot's Proposition~1.10~[\ref{bib:berthelot97}] identifies this weak-lift cohomology with the rigid cohomology of the original open.
The proper log-smooth compactification above has Zariski SNC charts and the coefficient is the trivial isocrystal.
Shiho's Theorem~2.4.4 and Corollary~2.4.13~[\ref{bib:shiho02}] compare the open rigid and log-convergent groups, and his Theorem~3.1.1 compares the latter with rational log-crystalline cohomology.
With the ordered residue relation \(\operatorname{Res} F_U=p\Phi\operatorname{Res}\), these give

\begin{equation}\label{eq:L6}
\begin{gathered}
\operatorname{Res}(p^4F_U^{-1})=p^3\Phi^{-1}\operatorname{Res},
\qquad C=p^3\Phi^{-1}
\end{gathered}
\end{equation}

at \(p=31\), where fixed \(a\in W(\mathbb F_{31})\) uses the identity Witt Frobenius on \(W(\mathbb F_{31})\) and varying \(\varphi=a+31z\) uses horizontal Taylor transport.

The last input is the divisibility of Frobenius along the Hodge filtration.
At any ordinary good fiber, the smooth proper formal \(\mathbb Z_{31}\)-threefold has \(\dim Y=3<31-2\), its Hodge spectral sequence degenerates with free graded pieces (Section~\ref{sec:L2.1}), and its middle cohomology is free over \(\mathbb Z_{31}\) (by~\eqref{eq:L5}).
In this setting, Fontaine--Laffaille theory gives \(\Phi(\operatorname{Fil}^i)\subset 31^i M_3\) and \(M_3=\sum_i 31^{-i}\Phi(\operatorname{Fil}^i)\).
We use the version in Remark~2.5, Proposition~2.7 and Remark~4.7 of Terentiuk--Vologodsky--Xu~[\ref{bib:terentiuk26}].
\section{Transport and precision on good discs}\label{sec:L3}

Using the compact comparison of Section~\ref{sec:L2}, this section determines how many \(31\)-adic digits of the computed quantities are correct on a good disc.
On an ordinary disc, \resultref{lem:L1}{Lemma} excludes the disc when the value of \(\mathcal G\) at the root of \(\mathcal F\) is nonzero modulo the precision to which it is known.
So we must know how far the computed values of \(\mathcal F\) and \(\mathcal G\) can be trusted.
Digits are lost in pole reduction and wherever spectral projection and obstruction normalization divide by powers of \(31\), and the omitted Monsky--Washnitzer and Taylor series tails must be bounded for all higher terms.

The Monsky--Washnitzer series is the series by which coefficient extraction on strict-interior rational forms computes the Cartier operator \(C=31^3\Phi^{-1}\).
Section~\ref{sec:L2.3} uses the Monsky--Washnitzer cohomology of the special fiber, computed by the continuous de Rham complex of the weak completion \(A^\dagger\) of its smooth affine lift after inverting \(31\).
The Taylor series is that of horizontal transport across the disc.
Tracking each valuation loss explicitly determines the effective modulus \(31^4\) at which a nonzero obstruction digit excludes an ordinary disc.
The census of Section~\ref{sec:L6} applies \resultref{lem:L1}{Lemma} on every ordinary disc with the precision found here.

\subsection{The Picard--Fuchs equation and computation C10s}\label{sec:rw-picard-fuchs}

We first establish the differential equation that the form \(\omega_Y\) satisfies in the parameter.
Computation \resref{comp:C10}{C10} takes it as an input, and horizontal transport across a disc uses its \(\theta\)-companion matrix (Appendix~\ref{sec:V}).
Recall from~\eqref{eq:L1} the logarithmic four-form \(\eta\), the three-form \(\omega_Y\) and \(\theta=\varphi\partial_\varphi\).
In this section \(f\) denotes \(1-\varphi g\), the Laurent polynomial \(f_\varphi\) of~\eqref{eq:L1}.

On \(Y_\varphi\), the three-form \(\omega_Y\) of~\eqref{eq:L1} satisfies the fourth-order Picard--Fuchs equation, a linear differential equation in \(\theta\) whose coefficients are polynomials in \(\varphi\):

\begin{equation}\label{eq:L7}
\begin{gathered}
\mathcal L\omega_Y=0,\\
\mathcal L=\theta^4-\varphi(35\theta^4+70\theta^3+63\theta^2+28\theta+5)\\
{}+\varphi^2(\theta+1)^2(259\theta^2+518\theta+285)\\
{}-225\varphi^3(\theta+1)^2(\theta+2)^2,
\end{gathered}
\end{equation}

(compare the operator AESZ34 of Part~I, Section~\resultnum{sec:G5.2}, with \(z=\varphi\)), with leading coefficient \(-\Delta(\varphi)\), where \(\Delta(\varphi)=(\varphi-1)(9\varphi-1)(25\varphi-1)\).

The proof starts with an identity of Laurent polynomials on the torus.
Direct differentiation gives \(\theta^k(1/f)\) for \(k=0,1,2,3\) with numerators \(1,h,h+h^2,h+4h^2+h^3\) over \(f,\ldots,f^4\) (\(h=\varphi g\)).
Write \(\mathcal L(\eta/f)=P\eta/f^5\).
We obtain~\eqref{eq:L7} by lifting an explicit identity for \(P\) through the compact comparison.
Computation \resref{comp:C10s}{C10s} supplies four Laurent polynomials \(A_1,\ldots,A_4\) over \(\mathbb Z[\varphi]\), normalized for the operator \(\mathcal L\) of~\eqref{eq:L7} and not for \(-\mathcal L\).
The polynomials \(A_i\) satisfy the following identity of Laurent polynomials:

\begin{equation}\label{eq:L7a}
\begin{gathered}
12P=\sum_{i=1}^4\bigl(fD_iA_i-4A_iD_if\bigr),\qquad D_i=x_i\partial_{x_i}.
\end{gathered}
\end{equation}

Appendix~\ref{sec:V} describes how computation \resref{comp:C10s}{C10s} checks this identity.

Identity~\eqref{eq:L7a} says that \(\mathcal L(\eta/f)\) is the exterior derivative of the rational three-form \(\frac{1}{12}\sum_{i=1}^4(-1)^{i-1}A_i\,d\log x_1\wedge\cdots\widehat{d\log x_i}\cdots\wedge d\log x_4/f^4\).
This three-form has spatial poles only along the coordinate hyperplanes and \(f=0\).
Hence the compact comparison of Section~\ref{sec:L2.3} (the proper-to-logarithmic edge isomorphism there) lifts~\eqref{eq:L7a} to~\eqref{eq:L7} in \(H^3_{\mathrm{dR}}(Y_\varphi)\).

\subsection{The Monsky--Washnitzer tail, the precision caps and Taylor transport}\label{sec:rw-precision}

We now follow the \(31\)-adic digits through the computation on a good disc.
Recall that \(p=31\).
We treat the sources of loss in turn: pole reduction and the omitted tail of the Monsky--Washnitzer series; the divisions by powers of \(31\) in spectral projection; and horizontal transport across the disc, with its omitted Taylor tail and the divisions that normalize the obstructions.
On each ordinary good disc, \(\mathcal F\) is known modulo \(31^5\) and \(\mathcal G\) modulo \(31^4\).

\paragraph{Pole reduction.}
Reducing the pole order of a rational form costs \(p\)-adic digits, and the bound on the Monsky--Washnitzer tail below needs a bound on this loss.
We use the bound of \resultref{res:rw-pole-bound}{Lemma}: reducing a logarithmic four-form of pole excess \(n\ge 1\) loses at most \(5\lfloor\log_p n\rfloor\) \(p\)-adic digits.

\paragraph{The Monsky--Washnitzer tail.}
We now bound the Monsky--Washnitzer tail.
The bound \(m\le 4\) below covers the forms \(\theta^k(\eta/f)\) with \(k\le 3\), whose poles have order at most \(4\) by the differentiation in Section~\ref{sec:rw-picard-fuchs}.
Write \(f_u(x)=1-u g(x)\), where \(u\) is the target coefficient of the Frobenius lift.
At the fixed fiber used to compute \(C\), \(\varphi=u=a\), since Witt Frobenius fixes \(\mathbb Z_{31}\).
Thus \(\delta=(f_a(x^p)-f_a(x)^p)/p\) is the \(\delta\) of Section~\ref{sec:L2.3}.
Applying~\eqref{eq:L6} to a form \(A\eta/f_\varphi^m\) (\(m\le 4\)) with \(p\delta=f_u(x^p)-f_\varphi(x)^p\) gives the expansion

\begin{equation}\label{eq:L8}
\begin{gathered}
C(A/f_\varphi^m)=\sum_{r\ge0}\frac{p^rC_p(Af_\varphi^{p-m}\delta^r)}{f_u^{r+1}},
\end{gathered}
\end{equation}

whose \(r\)-th numerator is strictly interior at pole \(r+1\).
Here \(C_p\) is coefficient extraction on exponents divisible by \(p\): it sends \(x^v\) to \(x^{v/p}\) when \(p\) divides every entry of \(v\), and to \(0\) otherwise.

The point is that the factor \(p^r\) in the \(r\)-th term outweighs the loss from pole reduction.
By the integral residue and sign projector of Section~\ref{sec:L2}, this numerator gives a class in \(31^{r-5\lfloor\log_{31}(r+1)\rfloor} M_3\), where \(M_3\) is the crystalline lattice of Section~\ref{sec:L2.2}.
For \(9\le r\le 29\) the exponent is \(r\ge 9\).
On \(31^j\le r+1<31^{j+1}\) (\(j\ge 1\)) its minimum \(31^j-1-5j\) starts at \(25\) and increases strictly with \(j\).
Hence the entire series tail \(r\ge 9\) lies in \(31^9 M_3\), while poles \(m\le 9\) are reduced explicitly in \resref{comp:C9}{C9} with \(31\)-adic unit denominators.

\paragraph{Precision caps.}
Recall from Section~\ref{sec:rw-split-ordinary} that a quantity has precision cap \(\kappa\) if it is known modulo \(31^\kappa\mathbb Z_{31}\).
Each division by \(31\) costs one digit of precision.
Computations \resref{comp:C9}{C9}--\resref{comp:C10}{C10} track a separate precision cap at each stage.
The Cartier matrix has cap \(9\).

For the eigenframe and the obstructions, fix one of the \(25\) ordinary discs.
From the Cartier matrix modulo \(31^9\), Appendix~\ref{sec:V} extracts the integer characteristic polynomial and lifts its four roots, which spectral projection uses.
For each root of the characteristic polynomial of \(C\), the three-factor spectral numerator is the product of the matrices \(C-\lambda I\) over the other three roots \(\lambda\).
The three-factor spectral numerators have \(31\)-adic valuations \((0,2,3,3)\).
Dividing out these powers of \(31\) leaves eigenvector caps \((9,7,6,6)\), placed at \(\Phi\)-slope \(w=3-i\), and the unimodular eigenframe \(E_R\) and \(E_R^{-1}\) at common cap \(6\).
Here \(i\) is the \(C\)-slope of the eigenvector (\(C\)-slopes reverse the \(\Phi\)-slopes), and \(E_R\) is the frame of these eigenvectors, ordered by \(\Phi\)-slope; the subscript refers to the right presentation of computation \resref{comp:C9}{C9} (Appendix~\ref{sec:V}).

\paragraph{Taylor transport.}
The last source of error is horizontal transport across the disc.
On \(\varphi=a+31z\), transport is a matrix power series in \(z\), computed degree by degree from the \(\theta\)-companion matrix of~\eqref{eq:L7} (Appendix~\ref{sec:V}); its coefficient of \(z^n\) is the \(n\)-th Taylor matrix.
On this disc, the covariant derivative \(\nabla_{\partial_\varphi}=\varphi^{-1}\nabla_\theta\) preserves the \(\mathbb Z_{31}\)-lattice \(M_3\).
Hence the \(n\)-th Taylor matrix \(H_n\) of horizontal transport has valuation at least \(n-v_{31}(n!)\), which is at least \(6\) for all \(n\ge 6\) (and at least \(10\) for \(n\ge 10\)).
Thus the Taylor terms of degree at most \(5\) suffice for transport at cap \(6\), the cap of the eigenframe; retaining more terms is harmless.

The coordinate ratios of the transported Hodge line in \resultref{lem:L1}{Lemma} divide by its last coordinate, a unit power series.
The coefficient bound is preserved by multiplication and inversion of the unit denominator.
After division by \(31^2\), the coefficients of degree \(n\ge 2\) are integral by this bound.
The constant and linear coefficients require separate divisibility checks before division by \(31^2\); Appendix~\ref{sec:V} makes them.
Dividing the transported coordinate ratios by \(31\) and \(31^2\) yields integral restricted power series \(\mathcal F\) (cap \(5\)) and \(\mathcal G\) (cap \(4\)) with integral divided differences; each division by \(31\) costs one digit of the cap \(6\).

The last evaluation has two sources of error: \(\mathcal G\) is known only to cap \(4\), and the unique zero \(z_*\) of \(\mathcal F\) given by \resultref{lem:L1}{Lemma} is known only approximately.
The integral divided differences control the second error.
Hence evaluating the \(1\)-Lipschitz series \(\mathcal G\) at a root \(z_4\) known modulo \(31^4\) determines \(\mathcal G(z_*)\bmod 31^4\).
A nonzero residue modulo \(31^4\) rules out the root, whereas \(\mathcal G(z_4)\equiv 0\pmod{31^4}\) implies only \(v_{31}(\mathcal G(z_*))\ge 4\).
So the test is one-sided.

This is the effective modulus \(31^4\) of the opening of this section.
Section~\ref{sec:L6} applies \resultref{lem:L1}{Lemma} on each ordinary disc with these caps: Cartier matrix cap \(9\), eigenframe cap \(6\), \(\mathcal F\) at cap \(5\), and the root \(z_4\) and \(\mathcal G\) at cap \(4\).
\section{The boundary discs}\label{sec:L5}

This section excludes the five punctured boundary discs, around \(\varphi\in\{0,1,1/9,1/25,\infty\}\).
Each boundary residue class contains smooth \(\mathbb Q_{31}\)-fibers arbitrarily close to a singular fiber, so the singularity of the central fiber alone excludes nothing on the punctured disc.
Excluding a punctured boundary disc therefore requires constructing an integral semistable or quadratic-node model and tracking its log-crystalline monodromy \(N\), Hodge filtration and \(\mathbb Q_{31}\)-Frobenius slopes across every contact order \(m=v_{31}(q)>0\) (including \(31\mid m\)), where \(q\) is the local parameter at the boundary point.
In this section \(q\) in a valuation or a local equation is the boundary parameter.
In a quotient pullback \(q^*\) or pushforward \(q_*\), \(q\) is the degree-ten map.
\resultref{lem:L4}{Lemma} gives one criterion for each kind of boundary point, and each exclusion below ends by checking it.
Section~\ref{sec:L6} uses the five exclusions in its census.

\subsection{The local parameter and base change at every contact order}\label{sec:rw-boundary-setup}

We first fix the parameter on each boundary disc and say what a comparison over \(\mathbb Q_{31}\) has to keep.
At \(c\in\{0,1,1/9,1/25\}\) set \(q=\varphi-c\), and at \(\varphi=\infty\) set \(q=1/\varphi\).
Write \(N_q\) for monodromy in the logarithmic parameter \(q\), and \(N_{\rm ar}\) for monodromy of the specialized semistable module in the normalization \(v_{31}(31)=1\).
This is the operator \(N\) tested in \resultref{lem:L4}{Lemma}.
At a conifold \(N_{\rm abs}\) denotes this same absolute normalization over the model field before descent, while \(N_\tau\) and \(N_{\pi_L}\) use the parameter \(\tau\) with \(\tau^2=q\) and a uniformizer \(\pi_L\) of the model field \(L\), respectively.
For a parameter value \(q_0=31^m u\) with \(u\in\mathbb Z_{31}^{\times}\), the logarithmic coordinate has the unit contribution \(\log u\) in addition to \(m\log31\).
Changing the unit origin by a factor \(a\) transports the comparison by \(\exp(\log(a)N_q)\) in the \(q\)-direction, with the inverse for reverse transport.
The filtration is transported through this comparison.
Over each punctured disc \(q\in 31\mathbb Z_{31}\setminus\{0\}\) of valuation \(m=v_{31}(q)>0\), comparison over \(\mathbb Q_{31}\) retains three things: the monodromy \(N_{\mathrm{ar}}=mN_q\), whose rational rank and kernel are unchanged for every \(m>0\), including \(31\mid m\); the unit-origin filtration shift; and the degree-ten quotient trace.
We call \(m\) the contact order.
We take the three things in turn.
Throughout we keep the original-field Frobenius, since the criteria of \resultref{lem:L4}{Lemma} also use its slopes.

The first is the monodromy.
We prove the rescaling once, for any proper semistable product-chart model.
It applies to the models of Section~\ref{sec:L5.1} at \(\varphi=0\) and \(\varphi=\infty\), whose charts are smooth over \(\mathbb Z_{31}\) with \(q\) equal to a unit times a product of distinct coordinates, and Section~\ref{sec:L5.2} uses it at \(\varphi=0\).
For a point of the punctured conifold disc write \(q_0\) for its parameter value and choose \(\tau_0\in\overline{\mathbb Q}_{31}\) with \(\tau_0^2=q_0\).
At a conifold the product charts use \(\tau\), where \(q=\tau^2\), and \(\tau_0\) need not belong to \(\mathbb Q_{31}\); there Section~\ref{sec:L5.1a} normalizes the monodromy and descends to \(\mathbb Q_{31}\).

\begin{proposition}[base change at every contact order]\label{res:rw-boundary-base-change} For any proper semistable product-chart model and any parameter \(q_0=31^m u\) (\(m>0\), \(u\in\mathbb Z_{31}^\times\)), log-crystalline base change gives \(N_{\mathrm{ar}}=mN_q\) at contact order \(m\), including \(31\mid m\), with the original-field Frobenius \(\Phi\).\end{proposition}

\begin{proof} Fix such a model and such a parameter.
Use additive notation for the log structures.
The \(\mathbf e_i\) are the generators of the component coordinates in a product chart, \(\mathbf e_q\) is the generator on the parameter log point, and \(\mathbf e_p\) is the generator for the uniformizer \(p=31\) on the arithmetic log point.
Write \(\bar u\) for the residue of \(u\), \([\bar u]\) for its Teichm\"uller lift, and \(\sigma\) for Witt Frobenius.
In the diagonal calculation \(s\in\{q,p\}\) indexes the two log generators.
The saturated special-fiber log pushout (\(\sum \mathbf e_i=m \mathbf e_p\), torsion-free relative log group \(\mathbb Z^r/\mathbb Z(1,\ldots,1)\) even when \(31\mid m\)) with log-point morphism

\begin{equation}\label{eq:Ld42}
\begin{gathered}
\mathbf e_q\longmapsto m \mathbf e_p+\bar u
\end{gathered}
\end{equation}

lifts to \(\mathbb Z_{31}/31^n\) via \(\mathbf e_q\mapsto m\mathbf e_p+[\bar u]\), compatibly with \(\sigma([\bar u])=[\bar u]^{31}\).

We check the hypotheses of the Hyodo--Kato comparison~[\ref{bib:hyodo94}].
In the pushout lattice \(\mathbb Z^r+\mathbb Z(1/m,\ldots,1/m)\), a nonnegative point has a common fractional part \(j/m\) with \(0\le j<m\).
Subtracting it leaves nonnegative integers, which proves saturation.
The product-chart morphism is integral and log smooth with the stated torsion-free relative group.
The upper log square is Cartesian, the vertical immersions are exact with canonical divided powers on \((31)\), and the underlying ring map is the identity and hence radicial.
The structural crystal is flat.
Proposition~2.23 of Hyodo--Kato~[\ref{bib:hyodo94}] therefore compares the finite-level complexes.
For \(s=q,p\), let \(z_s\) be the ratio of the two pullbacks of the log generator \(\mathbf e_s\) on the logarithmic diagonal, taken in the same order.
It equals \(1\) on the diagonal, so the linear term is measured in \(z_s-1\).
By Hyodo--Kato~[\ref{bib:hyodo94}], applied to the log diagonal, the first divided-power coefficient of \(z_q=z_p^m\) scales monodromy by

\begin{equation}\label{eq:Ld43}
\begin{gathered}
N_{\rm ar}=mN_q,
\end{gathered}
\end{equation}

with the original-field Frobenius \(\Phi\).
\end{proof}

The second is the unit-origin filtration shift.
Among the conditions of \resultref{lem:L4}{Lemma}, only the conifold condition \(N(F^3)\ne 0\) involves the filtration, so Section~\ref{sec:L5.1a} transports the filtration and descends it to \(\mathbb Q_{31}\) there.

For the third, the degree-ten quotient trace, we compute on the cover \(X_\varphi\) and pass to \(Y_\varphi\) as in the bridge~\eqref{eq:Fd6} (\resultref{lem:M1}{Lemma}): pullback identifies \(H^3(Y_\varphi)\) with the \(G\)-invariant part \(H^3(X_\varphi)^G=e_5H^3(X_\varphi)\), compatibly with the Galois action, so by functoriality the \(G\)-invariant pieces below are those of \(Y_\varphi\).

Next we pass to the Galois representation.
By Theorem~9.5 and Remark~9.6 of \v Cesnavi\v cius--Koshikawa~[\ref{bib:cesnavicius19}], over the field of the proper semistable chart model, at every contact order including \(31\mid m\), the \(B_{\mathrm{st}}\)-linear comparison is compatible with Galois action, Frobenius and monodromy.
Their theorem applies to a proper formal model with product equal to any nonzero nonunit, as here.
It identifies \(D_{\mathrm{st}}\) of the generic-fiber representation with the semistable module over that field.
Here \(B_{\mathrm{st}}\) is Fontaine's semistable period ring and \(D_{\mathrm{st}}\) his semistable functor.
Sections~\ref{sec:L5.2} and~\ref{sec:L5.3} use this comparison at \(\varphi=0\) and \(\varphi=\infty\), and Section~\ref{sec:L5.1a} uses it over the field of the conifold model.

\subsection{Integral models at zero and infinity}\label{sec:L5.1}

This subsection builds \(G\)-equivariant semistable models near \(\varphi=0\) and \(\varphi=\infty\) that keep the generic fiber and its marked form, by blowing up global ideals in two stages near \(\varphi=0\) and in one stage near \(\varphi=\infty\).
Sections~\ref{sec:L5.2} and~\ref{sec:L5.3} then describe the strata of their central fibers and feed them into the weight spectral sequence.
We construct all of this here: the global blowup ideals~\eqref{eq:L13a}--\eqref{eq:L13b} with their chartwise principalizations, strict transforms and \(G\)-equivariance.
Section~\ref{sec:L5.2} gives the complete list of strata at \(\varphi=0\) (with the blowup centers~\eqref{eq:Ld39} and~\eqref{eq:L13d}), and Section~\ref{sec:L5.3} the components at \(\varphi=\infty\) in~\eqref{eq:L13e}.

We define the blowup centers by global ideals, not chart by chart, so that their local equations agree on overlaps and every local chart below is a chart of one global model.
The group action is checked on the same ideals, so the resolved family still carries the action needed for the quotient.
The check on the generic fiber shows that the constructions keep the smooth fiber and its marked residue.

To construct global semistable models over \(\mathbb Z_{31}\), recall that \(P\) is the smooth permutohedral fourfold, the toric fourfold of the Weyl fan of \(A_4\).
For every nonempty proper subset \(I\) of \(\{1,\ldots,5\}\), let \(D_I\) be the toric divisor whose valuation increases the coordinates with labels in \(I\).
Thus the toric divisors are the \(D_I\) (\(\varnothing\subsetneq I\subsetneq\{1,\ldots,5\}\)), meeting along subset chains: divisors meet exactly when their subsets form a chain.
We call this indexing of the toric divisors the subset convention; Section~\ref{sec:L2.1} uses the same convention for the toric divisors \(E_I\) of \(B_5\), with \(I\) ranging over the nonempty proper subsets of \(\{0,\ldots,5\}\).
Here \(X_1,\ldots,X_5\) are the homogeneous torus coordinates of \(P\), written \(x_1,\ldots,x_5\) in Section~\ref{sec:F1}; the lower-case \(x_j\) below are chart coordinates.
We work in the permutation charts (\(\pi\in \mathfrak S_5\))

\begin{equation}\label{eq:Ld32}
\begin{gathered}
x_j=X_{\pi(j)}/X_{\pi(j+1)},\quad
D_{\{\pi(1),\ldots,\pi(j)\}}=(x_j=0),\quad 1\le j\le4.
\end{gathered}
\end{equation}

Writing \((x_1,x_2,x_3,x_4)=(x,y,z,w)\), let \(H_1\) and \(H_2\) be the proper transforms of \(\sum X_i^{-1}=0\) and \(\sum X_i=0\) (Cartier pullbacks of \(\mathcal O_{\mathbb P^4}(1)\) satisfying \(H_1+H_2\sim\sum_I D_I=-K_P\)), with chart equations (compare the two sections of~\eqref{eq:Ld13} with \(a_1=\cdots=a_5=1\))

\begin{equation}\label{eq:Ld33}
\begin{gathered}
u=1+x+xy+xyz+xyzw,\qquad
v=1+w+wz+wzy+wzyx,
\end{gathered}
\end{equation}

so the total pencil \(\mathcal X\) is \(xyzw=\varphi uv\) (near \(\varphi=0\)) and \(uv=qxyzw\) (near \(q=1/\varphi=0\)).

For two Cartier divisors \(A\) and \(B\), let \(\mathcal J(A,B)=\mathcal I_A+\mathcal I_B\) on \(\mathcal X\) be the ideal of their scheme-theoretic intersection.
We define the first-stage blowup by

\begin{equation}\label{eq:L13a}
\begin{gathered}
\mathcal I^{(1)}=
\prod_{|I|=2}\mathcal J(H_1,D_I)
\prod_{|I|=3}\mathcal J(H_2,D_I),\qquad
\mathcal X^{(1)}={\rm Bl}_{\mathcal I^{(1)}}\mathcal X.
\end{gathered}
\end{equation}

We call a factor active in a chart if it is not the unit ideal there.
In any permutation chart, factors whose ray is absent are the unit ideal, while the active factors are \((u,y)\) and \((v,z)\) up to units.
Rays of the same cardinality are disjoint.
The \(|I|=2\) factors restrict to the negative surfaces \((1+x,y)\) of Definitions~3.15 and~3.18 of Hulek--Verrill~[\ref{bib:hulek}], and the \(|I|=3\) factors are their \(\iota\)-images.

On the product blowup the product ideal is invertible.
In a domain, if \(\mathfrak a\mathfrak b=\mathfrak c\) is invertible, the fractional ideal \(\mathfrak b\mathfrak c^{-1}\) is an inverse for \(\mathfrak a\), so each factor becomes invertible.
Thus~\eqref{eq:L13a} agrees locally with successive factor blowups.

Near \(\varphi=0\) a second stage blows up the strict transforms of \(H_1\cap D_I\) with \(|I|=3\) and \(H_2\cap D_I\) with \(|I|=2\).
Let \(\mathcal E=\mathcal I^{(1)}\mathcal O_{\mathcal X^{(1)}}\) and define the strict-transform ideal of a center \(Z\) by

\begin{equation}\label{eq:Ld35}
\begin{gathered}
\mathcal J_Z^{\rm st}=\bigcup_{n\ge0}
 (\mathcal I_Z\mathcal O_{\mathcal X^{(1)}}:\mathcal E^n),
\end{gathered}
\end{equation}

which stabilizes by noetherianity, and set the second-stage blowup to be

\begin{equation}\label{eq:L13b}
\begin{gathered}
\mathcal I^{(2)}=
 \prod_{|I|=3}\mathcal J_{H_1\cap D_I}^{\rm st}
 \prod_{|I|=2}\mathcal J_{H_2\cap D_I}^{\rm st},\qquad
\mathcal X^{(2)}={\rm Bl}_{\mathcal I^{(2)}}\mathcal X^{(1)}.
\end{gathered}
\end{equation}

Over the generic fiber, \(\mathcal X^{(1)}\) coincides with the small resolution \(X_\varphi\) (all extra factors being Cartier) and \(\mathcal X^{(2)}\to\mathcal X^{(1)}\) is the identity.
So the blowups preserve the generic variety and marked form.
The group \(\mathfrak S_5\) permutes the \(D_I\) while fixing \(H_1,H_2\), and \(\iota\) sends \(D_I\mapsto D_{I^c}\) while swapping \(H_1\leftrightarrow H_2\).
Hence \(G\) acts on both \(\mathcal X^{(1)}\) and \(\mathcal X^{(2)}\).

We now determine, chart by chart, which factors are active, and check that the resulting charts are smooth.
On every toric stratum of \(P\), \(u\) and \(v\) restrict to independent endpoint blocks with unit derivatives wherever they vanish.
A singleton endpoint block makes the corresponding section a unit.
On the dense torus, at a common zero of \(u\) and \(v\), linear dependence of \(du\) and \(dv\) would force the \(X_i^2\) to be equal and a five-sign sum in \(\{\pm 1,\pm 3,\pm 5\}\) to vanish, which is impossible in characteristic \(31\).
Hence \(u\), \(v\) and the vanishing boundary coordinates are étale coordinates wherever they are used.
Across all \(120\) permutation charts, the active factors classify as follows:

{\def\LTcaptype{table} %
\begingroup\footnotesize
\begin{longtable}[]{@{}
  >{\raggedright\arraybackslash}p{(\linewidth - 6\tabcolsep) * \real{0.2500}}
  >{\raggedright\arraybackslash}p{(\linewidth - 6\tabcolsep) * \real{0.2500}}
  >{\raggedright\arraybackslash}p{(\linewidth - 6\tabcolsep) * \real{0.2500}}
  >{\raggedright\arraybackslash}p{(\linewidth - 6\tabcolsep) * \real{0.2500}}@{}}
\toprule\noalign{}
\begin{minipage}[b]{\linewidth}\raggedright
Vanishing endpoint sections
\end{minipage} & \begin{minipage}[b]{\linewidth}\raggedright
Vanishing boundary coordinates
\end{minipage} & \begin{minipage}[b]{\linewidth}\raggedright
Active first-stage factors
\end{minipage} & \begin{minipage}[b]{\linewidth}\raggedright
Active second-stage factors at \(\varphi=0\)
\end{minipage} \\
\midrule\noalign{}
\endhead
\bottomrule\noalign{}
\endlastfoot
neither & any subset of \(x,y,z,w\) & unit ideals & unit ideals \\
\(u\) only & any subset of \(y,z,w\) & \((u,y)\), if \(y\) vanishes & strict transform of \((u,z)\), if \(z\) vanishes \\
\(v\) only & any subset of \(x,y,z\) & \((v,z)\), if \(z\) vanishes & strict transform of \((v,y)\), if \(y\) vanishes \\
both & any subset of \(y,z\) & \((u,y),(v,z)\) for vanishing coordinates & both strict-transform ideals Cartier \\
\end{longtable}
\endgroup
}

(The empty boundary subset with \(u=v=0\) occurs only at \(\varphi=\infty\), where \(uv=q\).
At \(\varphi=\infty\) with only one of \(u,v\) vanishing, the active factors are Cartier on \(\mathcal X\).)

Next, at \(\varphi=\infty\), absorbing units reduces the most degenerate local equation to \(uv=qyz\), resolved in \(\mathcal X^{(1)}\) by three smooth charts of multiplicity one:

\begin{equation}\label{eq:L13c}
\begin{gathered}
y=ua,\ v=qaz;\qquad u=ya,\ z=vb,\ a=qb;
\qquad u=ya,\ v=zc,\ q=ac
\end{gathered}
\end{equation}

(inverting \(y\) or \(z\) recovers \(uv=qz\), \(uv=qy\) and \(uv=q\)).

At \(\varphi=0\), when \(u=v=0\), we have \(yz=quv\).
This equation is resolved by the charts \(u=ya,z=qav\); \(y=ua,v=zb,a=qb\); and \(y=ua,z=vb,q=ab\), on which both factors of~\eqref{eq:L13b} are principal.
When only \(u=0\) and the vanishing boundary coordinates among \(y,z,w\) (in that order) are \(z_1,\ldots,z_k\), the equation \(z_1\cdots z_k=qu\) is resolved by principalizing \((u,z_1)\) and successive strict transforms in \(z_2,\ldots,z_{k-1}\), giving smooth charts

\begin{equation}\label{eq:Ld38}
\begin{gathered}
u=(\prod_{i<j}z_i)u_{j-1},\quad z_j=u_{j-1}a_j,
 \quad q=a_j\prod_{i>j}z_i\quad(1\le j<k)
\end{gathered}
\end{equation}

together with \(u=(\prod_{i<k} z_i)u_{k-1},\ z_k=qu_{k-1}\) (and symmetrically for \(v=0\) in reversed order \(z,y,x\)).
For \(k=3\), saturation in~\eqref{eq:L13b} gives the later ideal \((a,z)\) after \((u,y)\).
For \(k=1\) no blowup is needed.
When neither \(u\) nor \(v\) vanishes, the boundary product equals \(q\) times a unit.

Every chart is smooth over \(\mathbb Z_{31}\) with \(q\) equal to a unit times a product of distinct coordinates.
The transition maps between the charts come from the global ideals~\eqref{eq:L13a}--\eqref{eq:L13b}, so the charts define semistable models \(\mathcal X^{(2)}\) near \(\varphi=0\) and \(\mathcal X^{(1)}\) near \(\varphi=\infty\).
These models are flat and proper, because the construction is projective over the proper pencil.
Section~\ref{sec:L5.2} describes the central fiber of \(\mathcal X^{(2)}\) at \(\varphi=0\), and Section~\ref{sec:L5.3} that of \(\mathcal X^{(1)}\) at \(\varphi=\infty\).

\subsection{The disc at zero}\label{sec:L5.2}

This subsection verifies the criterion of \resultref{lem:L4}{Lemma} at \(\varphi=0\), from the dual intersection complex of the semistable model of Section~\ref{sec:L5.1}.
The picture at \(\varphi=0\) is simple: the dual complex of the central fiber is a three-sphere, and its fundamental cycle makes \(N^3\) nonzero.
We first describe the strata of the central fiber and then compute the monodromy from them.

At \(\varphi=0\), each nonempty subset chain \(\sigma=(I_1\subset\cdots\subset I_r)\) defines a single smooth connected stratum \(C_\sigma\) over \(D_\sigma=\bigcap_{j=1}^r D_{I_j}\) (\(\dim D_\sigma=4-r\)), obtained from \(D_\sigma\) by blowing up the strict transforms of

\begin{equation}\label{eq:Ld39}
\begin{gathered}
H_1\cap D_J\cap D_\sigma\quad(J\subsetneq I_1,\ |J|=2\text{ then }3)
\end{gathered}
\end{equation}

and

\begin{equation}\label{eq:L13d}
\begin{gathered}
H_2\cap D_J\cap D_\sigma\quad(J\supsetneq I_r,\ |J|=3\text{ then }2).
\end{gathered}
\end{equation}

On a component intersection, the product charts retain only earlier \(u\)-centers below the smallest component rank and earlier \(v\)-centers above the largest.
The later centers are Cartier there.
The rational curve centers are endpoint hyperplane sections times a point or a projective line.
Where an earlier center meets a later curve, the intersection is a reduced point, so the strict transform stays smooth and rational.
The three point centers on a double surface are the distinct intersections of its endpoint hyperplane with the relevant toric boundary.

Concretely, the central fiber at \(\varphi=0\) has \(30\) smooth components, \(150\) double surfaces, \(240\) triple curves \(\mathbb P^1\), and \(120\) quadruple points.
For \(|I|=1,4\), a component is a permutohedral threefold blown up along \(6\) then \(4\) smooth rational curves.
For \(|I|=2,3\), it is \(\mathbb P^1\) times a permutohedral surface blown up along \(3\) disjoint smooth rational curves.
Of the double surfaces, the \(40\) with component rank pairs \((1,2)\) and \((3,4)\) are permutohedral surfaces blown up at \(3\) distinct points, the \(20\) with rank pair \((1,4)\) are unchanged permutohedral surfaces, and the \(90\) with rank pairs \((1,3)\), \((2,3)\) and \((2,4)\) are copies of \(\mathbb P^1\times\mathbb P^1\).

To compute the monodromy we apply Nakkajima's SNCL (simple normal crossing log) weight spectral sequence to the multiplicity-one model at \(\varphi=0\), using his Theorem~3.6, Theorem~10.1, Proposition~11.7 and Proposition~11.10~[\ref{bib:nakkajima05}].
Write \(\mathcal D^{(r)}\) for the disjoint union of the \(r\)-fold intersections of distinct central-fiber components.
Its first page is

\begin{equation}\label{eq:Ld44}
\begin{gathered}
E_1^{-k,i+k}=\bigoplus_{j\ge\max(-k,0)}
H_{\rm cris}^{\,i-2j-k}(\mathcal D^{(2j+k+1)})(-j-k),
\end{gathered}
\end{equation}

and the dual intersection complex of the strata \(C_\sigma\), whose blowup centers are~\eqref{eq:Ld39} and~\eqref{eq:L13d}, is the order complex of nonempty proper subsets of \(\{1,\ldots,5\}\), that is, the barycentric subdivision of \(\partial\Delta^4\cong S^3\) (\(30\) vertices, \(150\) edges, \(240\) connected \(\mathbb P^1\) triangles, \(120\) point tetrahedra).
Every triple curve is a connected \(\mathbb P^1\), so its point Gysin maps have degree one and its restrictions of constants have coefficient one.
Hence the extreme \(E_1\) differentials are the signed incidence maps of this complex.

On the fundamental \(3\)-cycle \(\mathfrak c\) with coefficients \(\pm 1\), \(N_q^3 \mathfrak c\) evaluates against \(\mathfrak c\) to \(\sum_\sigma \mathfrak c_\sigma^2=120\ne 0\).
The cycle \(\mathfrak c\) lies in the top kernel, so this nonvanishing holds on \(E_2\).
Since \((12345)\) and \(\iota=-\mathrm{id}\) both have determinant \(+1\) on \(\mathbb Z^5/\mathbb Z(1,\ldots,1)\), \(\mathfrak c\) is \(G\)-invariant.
By \resultref{res:rw-boundary-base-change}{Proposition}, passing to contact order \(m\) multiplies \(N_q\) by \(m\).
On the cover, the evaluation at contact order \(m\) is \(120m^3\ne0\).
So the nonvanishing descends to \(Y\) over \(\mathbb Q_{31}\) for every \(m>0\), and \resultref{lem:L4}{Lemma} excludes the punctured disc around \(\varphi=0\).

\subsection{The conifold discs}\label{sec:L5.1a}

This subsection verifies the criterion of \resultref{lem:L4}{Lemma} at the three conifolds \(c\in\{1,1/9,1/25\}\).
It builds the models there from a formal Morse normal form for the torus nodes and a quadratic base change.
We write \(\lambda=1/c\), so that \(\lambda\in\{1,9,25\}\).
The criterion asks that \(\operatorname{rank} N=1\), that \(N(F^3)\ne 0\), and that \(\ker N/\operatorname{im} N\) have \(\Phi\)-slopes \(0,3\).

We proceed in six steps: a rank computation at \(\lambda=25\); the models; the rank of \(N\); the comparison, the normalization of the monodromy and the descent to \(\mathbb Q_{31}\); the slopes of \(\ker N/\operatorname{im} N\); and a period calculation that gives \(N(F^3)\ne 0\) on the whole punctured disc.

\paragraph{The middle cohomology at \(\lambda=25\).}
We first determine the middle cohomology rank at the \(\lambda=25\) boundary (\(c=1/25\)), which the conifold case needs: the monodromy argument below uses the dimension of the \(G\)-invariant middle cohomology, supplied by Hulek--Verrill for \(\lambda=1,9\) and by the following calculation for \(\lambda=25\).
Resolving the thirty persistent boundary nodes by the negative surfaces and blowing up the single torus node yields \(W_{25}\).
Here the big model is the resolution of the central threefold obtained by blowing up its nodes.
At the thirty persistent nodes one passes from the small resolution to this model by blowing up its exceptional curves.
This identifies the model whose invariant middle cohomology is used below.
Blowing up the thirty rational exceptional curves in \(W_{25}\) adds only \(H^1(\mathbb P^1)(-1)=0\) to \(H^3\) and preserves the cup pairing under degree-one pull-push.

In Lemma~3.7 of Hulek--Verrill~[\ref{bib:hulek}], only the all-equal signed sums of five ones have square \(25\).
They cut out a single projective torus node on the stratum \(F_1\) of Hulek--Verrill's Table~1.
The tuple \((1,1,1,1,1,5)\) has all entries nonzero and avoids the exceptional patterns of Hulek--Verrill's Proposition~4.8.
Hence Proposition~4.8 gives \(h^{2,1}(W_{25})=4\), while Proposition~3.2(ii) gives \(h^{3,0}(W_{25})=1\).
So \(\dim H^3(W_{25})=10\), with an eight-dimensional \((2,1)+(1,2)\) subspace.

Cylinders over an elliptic curve give an eight-dimensional nondegenerate subspace of \(H^3(W_{25})\).
The hypothesis of Lemma~5.10 of Hulek--Verrill~[\ref{bib:hulek}] fails at \(\lambda=25\), since \(-1-1+\sqrt{25}=3\) is a value that this hypothesis excludes, so we compute the cylinder intersection matrix \(\mathcal C\) directly:

\begin{equation}\label{eq:L13}
\begin{gathered}
\mathcal C=(d^{\mathsf t}d-5\mathrm{Id}_{10})\otimes
\begin{pmatrix}0&1\\-1&0\end{pmatrix},
\end{gathered}
\end{equation}

where \(d\) is the oriented \(2\)-simplex boundary operator on five labels.
Let \(E^\circ\) be the complement of \(xyz=0\) in the smooth elliptic curve

\begin{equation}\label{eq:Ld30}
\begin{gathered}
E:\ (x+y+z)(xy+xz+yz)=25xyz,
\end{gathered}
\end{equation}

and choose compact transverse \(1\)-cycles \(\gamma_1,\gamma_2\subset E^\circ\) with \(\gamma_1\cdot\gamma_2=1\).
For each pair \(i<j\) with increasingly ordered complement \((k,\ell,\xi)\), the ruled-surface map of Definitions~5.5--5.7 of Hulek--Verrill~[\ref{bib:hulek}] is

\begin{equation}\label{eq:Ld31}
\begin{gathered}
(X_i,X_j,X_k,X_\ell,X_\xi)=(\mu z,-\mu z,\nu x,\nu y,\nu z).
\end{gathered}
\end{equation}

Here \(\xi\) is the largest of the three labels outside \(\{i,j\}\), and the letters \(x,y,z\) are the coordinates of the elliptic curve \(E\).

We check~\eqref{eq:L13} entry by entry.
First, at \(\mu=0\) (in Weyl order \((i,j,k,\ell,\xi)\)) and at \(\nu=0\) (in reversed order, using \(xy+xz+yz\ne 0\)), these maps embed \(E^\circ\times\mathbb P^1\) into the smooth locus away from all persistent boundary nodes and the all-equal torus node (where \(X_i+X_j\ne 0\)).
Indeed, at \(\mu=0\) the Weyl-order ratios are \((-1,-(\mu/\nu)z/x,x/y,y/z)\).
Exactly one of them vanishes, and the opposite sum is nonzero.
The reversed order at \(\nu=0\) gives the same conclusion.
The endpoint orbits of each map are the interiors of the pair ray and the complementary-triple ray.
Distinct pairs \(ij\) give distinct orbits, so the supports of different maps do not meet on the boundary.
By adjunction, the normal bundle has degree \(-2\) along \(\mathbb P^1\), and the canonical bundle of the elliptic factor is trivial.
This gives self-intersection \(-2B_0\) for \(B_0=\bigl(\begin{smallmatrix}0&1\\-1&0\end{smallmatrix}\bigr)\).

Second, disjoint pairs \(X_i+X_j=X_k+X_\ell=0\) force \((\sum X)(\sum X^{-1})=1\ne 25\) and so do not meet.

Finally, pairs \((ij)\) and \((ik)\) sharing one index meet transversely along \(X_j=X_k=-X_i\), which is isomorphic to \(E^\circ\) in \((-X_i,X_\ell,X_\xi)\).
Projection to \(E^\circ\) has degree one.
A permutation of the three elliptic coordinates acts by its sign on the elliptic residue one-form, and hence on each rational one-cycle.
If the extra coordinate occurs in positions \(a,b\) of the two ordered complementary triples, the identification sign is therefore \((-1)^{a+b}\), the product of the common-edge boundary signs.
This matches the off-diagonal entries of \(d^{\mathsf t}d\) (with diagonal \(3-5=-2\)) and proves~\eqref{eq:L13}.

To find the rank of~\eqref{eq:L13}, set \(\mathbf 1=(1,1,1,1,1)\) and \(U=\mathbf 1^\perp\).
Contraction by \(\mathbf 1^*\) and exterior product with \(\mathbf 1\) anticommute to \(5\mathrm{Id}\).
Hence \(d^{\mathsf t}d-5\mathrm{Id}\) vanishes on the six-dimensional space \(\mathbf 1\wedge\bigwedge^2 U\) and acts as \(-5\mathrm{Id}\) on the four-dimensional space \(\bigwedge^3 U\), which gives Gram rank \(8\).
Together with the upper bound \(2h^{2,1}(W_{25})=8\), the cylinder image has dimension \(8\) and is nondegenerate.
Its orthogonal complement is two-dimensional, of types \((3,0)+(0,3)\).
Nondegeneracy of the image identifies the radical of the formal cylinder pairing with the kernel of the cylinder map.
Since \(\bigwedge^3 U\cong\det(U)\otimes U^*\) with \(\det(U)=\operatorname{sign}_5\) trivial on \(C_5\) and \((U^*)^{C_5}=0\), the cylinder image \(\bigwedge^3 U\otimes H^1(E)(-1)\) has no \(G\)-invariants.
This leaves a two-dimensional \(G\)-invariant middle piece, which the rank count below uses.

\paragraph{The models.}
At each conifold \(c\in\{1,1/9,1/25\}\), the boundary nodes are already resolved, while the torus nodes have nondegenerate four-variable quadratic Hessians whose prime factors lie in \(\{2,3,5\}\subset\mathbb Z_{31}^\times\).
The aim of the next steps is to bring the completed equation at each torus node to a nondegenerate quadratic form equal to the parameter times a unit.
We work over the power-series ring \(R[[q]]\), whose coefficient ring \(R\) is a \(\mathbb Z_{31}\)-algebra.
Since these prime factors are units in \(\mathbb Z_{31}\), \(2\) and the Hessian determinant are invertible in \(R\).
First translate the critical section to the origin by Hensel's lemma.
Write \(w=(w_1,\ldots,w_4)\) for formal spatial coordinates centerd on this section and \(\mathcal Q\) for the quadratic part at \(q=0\).
Then eliminate the degree-\(n\) homogeneous terms (\(n\ge 3\)) iteratively, as follows.
Write each such term as \(H_n=\sum_i w_ih_i\) by assigning every monomial to a variable that divides it.
Multiplying the vector \((h_i)\) by the inverse quadratic-gradient matrix gives a coordinate correction of degree \(n-1\) that cancels \(H_n\) and introduces only higher degrees.
The elimination divides only by \(2\) and Hessian units, without dividing by \(n\), which may be divisible by \(31\).
The same degree-by-degree correction makes the nondegenerate quadratic form over \(R[[q]]\) congruent to its value at \(q=0\).
The coordinate change and its inverse converge on the maximal-ideal \(31\)-adic tube, and the change brings the completed equation to \(\mathcal Q(w)=q\epsilon(q)\) (\(\epsilon\in R[[q]]^\times\)).

After the quadratic base change \(q=\tau^2\), blowing up the canonical \(G\)-stable singular-point section of the algebraic total space produces the required semistable model.
In the \(w_i\)-chart put \(Z_j=w_j/w_i\) for \(j\ne i\) and \(T=\tau/w_i\), with \(1\) in the \(i\)-th slot of \(\mathcal Q(1,Z)\).
In the \(\tau\)-chart put \(Z_j=w_j/\tau\) for all \(j\).
In the completed spatial chart one has \(\mathcal Q(1,Z)=T^2\epsilon(w_i^2T^2)\), \(\tau=w_iT\), and in the parameter chart \(\mathcal Q(Z)=\epsilon(\tau^2)\).
Nondegeneracy of the projective quadric gives a unit transverse derivative at the central crossing.
The regular completed local rings and this Jacobian give étale product charts of the algebraic blowup itself.
The central fiber is the blowup of \(X_c\) at its torus nodes meeting one smooth quadric threefold per node along smooth quadric surfaces, with no triple intersections.

\paragraph{The rank of the monodromy.}
At each conifold \(c\in\{1,1/9,1/25\}\), hyperplane classes on the exceptional quadrics cancel in the weight complex.
The primitive ruling-difference classes on the double quadrics have self-intersection \(-2\), which gives a negative-definite rational form before extension to \(\mathbb Q_{31}\).
The restriction image is nondegenerate, and its orthogonal Gysin kernel identifies with the quotient by that image.
Hence \(N^2=0\), \(\operatorname{rank} N=1\), and \(\ker N/\operatorname{im} N\) is the \(G\)-invariant middle cohomology \(V_\lambda\) (\(\lambda=1/c\in\{1,9,25\}\)) of the big central resolution.
This space is two-dimensional, by Corollary~4.9 and Proposition~3.2 of Hulek--Verrill~[\ref{bib:hulek}] for \(\lambda=1,9\), and, for \(\lambda=25\), by the cylinder calculation for \(W_{25}\) above.
From Table~6 of Hulek--Verrill~[\ref{bib:hulek}], the \(p=31\) Frobenius traces on \(V_1,V_9,V_{25}\) are

\begin{equation}\label{eq:Ld45}
\begin{gathered}
{\rm tr}(V_1)=-88,\qquad {\rm tr}(V_9)=-88,\qquad
{\rm tr}(V_{25})=-232,
\end{gathered}
\end{equation}

all \(31\)-adic units.

\paragraph{Comparison, normalization and descent.}
The conifold model exists only after the base change \(q=\tau^2\), so \resultref{res:rw-boundary-base-change}{Proposition} does not apply directly in the original parameter \(q\), and we make the normalizations explicit here.
We pass to the Galois representation and descend to \(\mathbb Q_{31}\), matching two normalizations: the choice of logarithm and the ramification index of the model field.
We use the comparison of Section~\ref{sec:rw-boundary-setup} over the field of this model.
A choice of \(B_{\mathrm{st}}\to B_{\mathrm{dR}}\) transports the filtration, where \(B_{\mathrm{dR}}\) is Fontaine's de Rham period ring.
With \(v_{31}(31)=1\) and \(\Delta\log=\log'-\log\), Fontaine's change of filtration~[\ref{bib:fontaine94}] is \(\exp(-\Delta\log(31)N_{\mathrm{abs}})\), where \(N_{\mathrm{abs}}\) is the monodromy in this absolute normalization.
Thus changing the branch of the logarithm at a fixed \(q_0\) transports the filtration by this exponential.
For \(\kappa_L=\Delta\log(\pi_L)\) at a uniformizer \(\pi_L\) of a model field of ramification index \(e\), this is \(\exp(-\kappa_L N_{\pi_L})=\exp(-e\kappa_L N_{\mathrm{abs}})\), where \(N_{\pi_L}\) is the monodromy in the direction of the uniformizer.

At a conifold \(N_{\mathrm{abs}}^2=0\), as we have just seen, so applying \(N_{\mathrm{abs}}\) to the transported top form removes the logarithm change.
In the conifold case the model field is \(L=\mathbb Q_{31}(\sqrt{q_0})\), of degree at most two over \(\mathbb Q_{31}\) and of ramification index \(e\in\{1,2\}\); we have \(v_L(\tau_0)=em/2\), so the uniformizer-direction monodromy is \(N_{\pi_L}=(em/2)N_\tau\).
The absolute normalization \(v_{31}(31)=1\) divides this by \(e\), and \(q=\tau^2\) gives \(N_\tau=2N_q\), so the result is \((m/2)N_\tau=mN_q\).

It remains to descend from \(L\) to \(\mathbb Q_{31}\).
The deck involution fixes the strict central component and double quadrics pointwise and acts as the identity on the hyperplane-generated cohomology of each exceptional quadric threefold.
Hence its geometric action fixes the weight graded pieces.
In the ramified case the nontrivial inertia action is linear and is finite-order unipotent, hence trivial.
In the unramified case the residue-field extension acts semilinearly on the module over its maximal unramified coefficient field.
Taking semilinear invariants descends the original-field Frobenius, absolute-normalized monodromy and filtration to \(\mathbb Q_{31}\), by Fontaine~[\ref{bib:fontaine94}].

\paragraph{The slopes of the middle piece.}
The central resolutions have good reduction by the same unit-Hessian and boundary charts, and they carry the marked cylinder and top-form constituents above.
For \(\lambda=1,9,25\) the polynomials in question are \(X^2-t_\lambda X+31^3\), where \(t_\lambda\) is the trace on \(V_\lambda\) in~\eqref{eq:Ld45} and the constant term comes from the alternating pairing on that plane.
The cycle-compatible smooth proper comparison transports these polynomials to the original-field crystalline middle pieces, with determinant \(31^3\) from their own alternating cup product.
A two-dimensional piece with unit trace and determinant \(31^3\) has one slope \(0\) and one slope \(3\).
Thus \(\ker N/\operatorname{im} N\) has \(\Phi\)-slopes \(0,3\).

\paragraph{The monodromy of the top form.}
It remains to verify \(N_{\mathrm{ar}}(F^3)\ne 0\) on the whole punctured conifold disc.
We do this in three steps: each local period is \(q\) times a unit on the whole disc, the local periods add up to a nonzero multiple of one of them, and the resulting identity specializes at \(q_0\).
Write the residue form in the formal Morse chart \(\mathcal Q(w)=\rho=q\epsilon(q)\) with unit density \(\varrho(w,q)\in\mathbb Z_{31}[[w,q]]^\times\).
For \(\alpha=(\alpha_1,\ldots,\alpha_4)\in\mathbb Z_{\ge0}^4\), write \(w^{2\alpha}=\prod_i w_i^{2\alpha_i}\), \(r=\sum_i\alpha_i\), and \((s)_j=\prod_{h=0}^{j-1}(s+h)\), with \((s)_0=1\).
Odd monomials integrate to zero, while the normalized vanishing-sphere moment of \(w^{2\alpha}\) (\(r=|\alpha|\)) equals

\begin{equation}\label{eq:Ld46}
\begin{gathered}
\rho^{r+1}\frac{\prod_i(1/2)_{\alpha_i}}{(r+1)!},
\qquad \rho=q\epsilon(q).
\end{gathered}
\end{equation}

This formula follows from the rotation-vector-field relations modulo exact forms, or from the beta integral on the quadratic sphere.
First, relative to the \(r=0\) term \(\rho\), every \(r\ge 1\) term has strictly positive \(31\)-adic valuation \(\ge rm-v_{31}((r+1)!)>0\) on \(q\in 31\mathbb Z_{31}\setminus\{0\}\), and this bound tends to infinity with \(r\).
The density \(\varrho\) and \(\rho/q=\epsilon(q)\) are units throughout \(31\mathbb Z_{31}\).
Hence each local period is \(q\) times a unit on the whole disc.

Next we add up the local periods.
We use the same ruling difference in the local residue sequence, the restriction and Gysin complex of the quadratic blowup, and the log-crystalline realization.
The stabilizer preserves the residue orientation, including inversion of determinant \(+1\) in the four normal variables.
The periods in a \(G\)-orbit add with the same sign.
Across the orbits, the same marking gives equal local periods: even coordinate permutations carry any sign configuration of the given size to any other and preserve the residue form.
The global period is then a nonzero positive-integer multiple of the common local period.
Let \(b(q)\) denote the class of the marked top residue form in the common residue marking, and let \(\omega(q_0)\) denote its specialization in the de Rham fiber at \(q_0\), identified by the chosen comparison.
Taking \(\delta\ne0\) to be the coefficient of \(q\) in the global \(N_q\)-image gives \(N_q b(q)=q u(q)\delta\) with \(u(q)\in\mathbb Z_{31}\langle q/31\rangle^\times\).
This calculation does not require integral primitivity of \(\delta\).

The last step is the specialization at \(q_0\).
Write \(f(q)=q\,u(q)=\sum_{n\ge1}f_nq^n\) for the scalar coefficient of \(\delta\) in \(N_qb(q)\).
In~\eqref{eq:Ld46} a moment of order \(r\) starts in degree \(r+1\) with denominator \((r+1)!\), so the coefficient of \(q^n\) has valuation at least \(-v_{31}(n!)\).
Because \(v_{31}(f_n)\ge -v_{31}(n!)\) implies \(v_{31}((2n)!)+v_{31}(f_n)\to\infty\), \(f(\tau^2)\) lies in the completed divided-power parameter ring.
The flat \(\mathbb Z_{31}/31^n\)-tower has exact inclusions and zero-section ideal generated by divided powers of the log parameter, with compatible Frobenius \(\tau\mapsto\tau^{31}\).
Proposition~4.13 of Hyodo--Kato~[\ref{bib:hyodo94}] gives the rational zero-normalized comparison.
In the common residue marking, the horizontal identity follows by injective formal expansion and invertibility of \(n+\operatorname{ad}N\) for \(n>0\), using the connection of Hyodo--Kato~[\ref{bib:hyodo94}].
Specialization at \(q_0=31^m u_0\) gives

\begin{equation}\label{eq:Ld47}
\begin{gathered}
N_{\rm ar}\omega(q_0)=m q_0 u(q_0)\delta\ne0
\end{gathered}
\end{equation}

The logarithm change leaves the monodromy image unchanged, because \(N\exp(\kappa_L N)=N\) when \(N^2=0\).
The descent above puts this image over \(\mathbb Q_{31}\).
\resultref{lem:L4}{Lemma} therefore excludes all three punctured conifold discs.

\subsection{The disc at infinity}\label{sec:L5.3}

This subsection verifies the criterion of \resultref{lem:L4}{Lemma} at \(\varphi=\infty\), where the two components of the central fiber meet along a K3 surface \(\mathcal S\).
Forty explicit curves span the rational Néron--Severi space of \(\mathcal S\), whose orthogonal complement is a rank-two transcendental space \(T\) with Hodge endomorphism field \(\mathbb E=\mathbb Q(\sqrt{-15})\).
The weight spectral sequence then shows that the \(G\)-invariant lower and upper pieces are \(T\) and \(T(-1)\), which gives the rank of \(N\).
Finally, \(31\) splits in \(\mathbb E\), and algebraic correspondences acting on \(T\) give its slopes.

\paragraph{The central fiber.}
At \(\varphi=\infty\), the central fiber of \(\mathcal X^{(1)}\) has two smooth multiplicity-one components meeting along \(\mathcal S=H_1\cap H_2\subset P\) (\(H_1,H_2\) the proper transforms of Section~\ref{sec:L5.1}), with no triple intersections.
Write \(C_I=\mathcal S\cap D_I\); these are nonempty smooth rational curves for \(|I|\in\{2,3\}\), pairwise disjoint for fixed \(|I|\).
Restricting~\eqref{eq:L13c} gives

\begin{equation}\label{eq:L13e}
\begin{gathered}
\widetilde H_1={\rm Bl}_{\coprod_{|I|=3} C_I}H_1,
\qquad \widetilde H_2={\rm Bl}_{\coprod_{|I|=2} C_I}H_2,
\end{gathered}
\end{equation}

meeting transversely along the unchanged surface \(\mathcal S\).
On \(H_1\) its own \((u,y)\) factor is Cartier and the opposite \((v,z)\) factor blows up the listed curves, with the roles reversed on \(H_2\).
Each \(C_I\) is Cartier on \(\mathcal S\), so these blowups leave \(\mathcal S\) unchanged.

\paragraph{The double surface.}
At \(\varphi=\infty\), the double surface \(\mathcal S=H_1\cap H_2\subset P\) in~\eqref{eq:L13e} is the strict transform of the nodal quartic surface

\begin{equation}\label{eq:Ld48}
\begin{gathered}
\sum X_i=0,\qquad \sum_i\prod_{j\ne i}X_j=0
\end{gathered}
\end{equation}

in \(\mathbb P^4\).
Under the ambient blowup of the \(5\) coordinate points, \(10\) coordinate lines and \(10\) coordinate planes of \(\mathbb P^4\), \(H_2\) becomes \(\mathbb P^3\) blown up at \(10\) points and \(10\) disjoint strict-transform lines, and similarly for \(H_1\) via inversion.
Indeed, the hyperplane \(\sum X_i=0\) misses the coordinate points, meets each coordinate line in the single point where its two nonzero coordinates are opposite, and meets each coordinate plane in its sum-zero line.
These ten points are distinct.
After their blowups the ten line transforms are disjoint, since two original lines meet only at one of these points, with distinct tangent directions there.

The ambient blowup resolves the \(10\) ordinary double points of~\eqref{eq:Ld48} over \(\mathbb Z_{31}\), and the later line centers are Cartier on the resolved surface and leave it unchanged.
So \(\mathcal S\) is a smooth minimal K3 surface: adjunction gives \(K_{\mathcal S}=\mathcal O_{\mathcal S}\), and the Koszul sequence of the two defining sections gives \(H^1(\mathcal S,\mathcal O_{\mathcal S})=0\).

In~\eqref{eq:L13e}, the curves \(C_I\) with \(|I|=2\) are the \(10\) strict coordinate lines: such a \(C_I\) is the strict transform of the sum-zero line in the coordinate plane where the two coordinates in \(I\) vanish.
The curves \(C_I\) with \(|I|=3\) are the \(10\) nodal exceptional conics: such a \(C_I\) lies over the node supported on the two coordinates outside \(I\).
Hence \(\widetilde H_1\) and \(\widetilde H_2\) have vanishing odd cohomology, with \(H^2\) generated by the hyperplane class and exceptional divisors.

\paragraph{Forty curves and the transcendental plane.}
We now show that curves on \(\mathcal S\) span a space of rank \(20\), the Hodge bound for the Picard rank of a K3 surface, and we compute the discriminant of that span.
Denote by \(A_I,B_I\) the \(10\) lines and \(10\) nodal conics indexed by two-subsets: for a two-subset \(I\), put \(A_I=C_I\) and \(B_I=C_{I^c}\).
In the rational permutation space on unordered pairs, \(\mathbf 1\) is the constant line, \(U_4=\{(c_i+c_j)_{i<j}:\sum_i c_i=0\}\), and \(U_5=(\mathbf 1\oplus U_4)^\perp\) for the coordinate dot product.
Here \(J\) is the \(10\times10\) all-ones matrix.
The intersection matrix of the \(A_I,B_I\) on \(\mathcal S\) is \(\bigl(\begin{smallmatrix}-2\mathrm{Id}&\operatorname{Adj}\\\operatorname{Adj}&-2\mathrm{Id}\end{smallmatrix}\bigr)\), where the disjointness adjacency matrix \(\operatorname{Adj}\) acts on \(\mathbf 1\oplus U_4\oplus U_5\) with eigenvalues \(3,-2,1\) (\(\operatorname{Adj}^2=2\mathrm{Id}+J-\operatorname{Adj}\)).
Setting \(\Lambda_+=A+B\) and \(\Lambda_-=A-B\) gives \(2(\operatorname{Adj}-2\mathrm{Id})\) and \(-2(\operatorname{Adj}+2\mathrm{Id})\).
Hence \(O=\operatorname{span}_{\mathbb Q}(A_I,B_I)\) is nondegenerate of rank \(16\) and signature \((1,15)\).

The twenty curves so far span only the rank-\(16\) space \(O\), so we adjoin twenty more lines, one for each oriented triple \((a,b,c)\): \((X_a,X_b,X_c,X_i,X_j)=(z,\zeta z,\zeta^2 z,w,-w)\) with \(\zeta^2+\zeta+1=0\).
These lines, with their equations and incidences, are in Dardanelli--van Geemen~[\ref{bib:dardanelli07}]; the ranks, discriminants and restrictions below are derived here.
For a triple \(a<b<c\) and its complementary pair \(I\), denote the two lines by \(L_{abc}\) and \(L_{acb}\).
Put \(S_I=[L_{abc}]+[L_{acb}]\) and \(R_{abc}=[L_{abc}]-[L_{acb}]\), using the increasing orientation also for the simplex boundary \(d\).
Their orientation sums \(S_I\) and differences \(R_{abc}\) satisfy \(A\cdot S=B\cdot S=2\mathrm{Id}\), \(R\perp A,B,S\), and

\begin{equation}\label{eq:Ld49}
\begin{gathered}
S\cdot S=-4\mathrm{Id}+2(J-\mathrm{Id}-\operatorname{Adj}),\qquad R\cdot R=2d^{\mathsf t}d-10\mathrm{Id},
\end{gathered}
\end{equation}

with \(d\) the boundary operator of~\eqref{eq:L13}, from which we read off the rank of all forty curves.

The twenty old curves give the rank-\(16\) space \(O\).
The \(\Lambda_+,S\) two-by-two block has rank one on each of the three pair-space eigenspaces, so the sums \(S_I\) add no rank.
On the constant, \(U_4\) and \(U_5\) pair summands, the dot-form discriminants have square classes \(10,5,2\).
The \(\Lambda_+\) and nondegenerate \(\Lambda_-\) forms then have square classes \(-1,3\), giving \(\operatorname{disc} O=-3\).
The difference classes \(R_{abc}\) give four further negative directions on \(\bigwedge^3U_4\), with discriminant square class \(5\).
The forty curves therefore have Gram rank \(20\).

Since the Hodge bound for the Picard rank of a K3 surface is \(20\), all forty curves on the resolution span \(\operatorname{NS}(\mathcal S)_{\mathbb Q}\) of rank \(20\), with discriminant square class \(-15\), and every formal radical maps to zero.
Thus the rank-two transcendental space \(T=\operatorname{NS}(\mathcal S)_{\mathbb Q}^{\perp}\) has square class \(15\).
For the binary form with entries \(a,b,c\), the matrix \(\left(\begin{smallmatrix}-b&-c\\a&b\end{smallmatrix}\right)\) squares to \(-(ac-b^2)\) and preserves the two Hodge lines, giving the Hodge endomorphism field \(\mathbb E=\mathbb Q(\sqrt{-15})\).

\paragraph{The monodromy.}
We now compute the restriction from the two components to \(\mathcal S\).
The monodromy needs the exact image of these divisor restrictions, so we show both that every divisor generator restricts into the span \(O\) and that every generator of \(O\) occurs as a restriction.
On \(H_2\) (and symmetrically \(H_1\)), the ten ambient coordinate-line blowups give the ten nodal conics and the coordinate-plane blowups give the ten old lines, each with multiplicity \(1\).
The multiplicity is one because at an ordinary double point the exceptional ideal restricts to the reduced exceptional conic, while along a Cartier curve on \(\mathcal S\) the pulled-back ideal is its invertible ideal.
The final component blowups restrict to Cartier centers on \(\mathcal S\) and contribute those same classes once.
For any fixed label \(i\), the hyperplane class restricts to

\begin{equation}\label{eq:L13f}
\begin{gathered}
h|_{\mathcal S}=\sum_{\substack{|I|=2\\i\in I}} C_I
     +\sum_{\substack{|I|=3\\i\in I}} C_I.
\end{gathered}
\end{equation}

For the hyperplane formula~\eqref{eq:L13f}, setting \(X_i=0\) leaves the product of the four other coordinates, so the four lines occur once.
The hyperplane has order one at each of their six nodes.
The inverse hyperplane class on \(H_1\) satisfies the complementary formula.
Together with the exceptional restrictions this gives exactly the twenty old classes.

Consequently, the difference-restriction image from \(H^2(\widetilde H_1)\oplus H^2(\widetilde H_2)\) into \(H^2(\mathcal S)\) is precisely \(O\), and its Gysin kernel is \(O^\perp(-1)\).
Nondegeneracy of \(O\) makes \(O^\perp\hookrightarrow H^2(\mathcal S)/O\) an isomorphism.
In Nakkajima's weight spectral sequence~[\ref{bib:nakkajima05}], applied to the multiplicity-one model at \(\varphi=\infty\) through the same results as at \(\varphi=0\) in Section~\ref{sec:L5.2}, the monodromy is this inclusion followed by the quotient map.

We now take \(G\)-invariants.
The space \(\bigwedge^3 U_4\) has no \(C_5\)-invariants.
The involution \(\iota\) acts by \(-1\) on \(T\), because it exchanges the ordered double-residue equations.
It also acts by \(-1\) on the dual-graph edge joining the two components, which it reverses.
These two signs cancel in the weight spectral sequence.
Hence the \(G\)-invariant lower and upper pieces are \(T\) and \(T(-1)\).
Both components are defined over \(\mathbb Q\), so the edge orientation supplies no arithmetic character.
This gives \(N^2=0\) and \(\operatorname{rank} N=2\).

\paragraph{The slopes.}
To compute the slopes on \(T\), we first realize the action of \(\mathbb E\) by algebraic correspondences.
Choose \(\alpha=\sqrt{-15}\).
The norm-one element \((1+\alpha)/(1-\alpha)\) acts as a rational Hodge isometry on \(T\), extended by the identity on \(\operatorname{NS}(\mathcal S)_{\mathbb Q}\).
Buskin's Theorem~1.1~[\ref{bib:buskin19}] gives an algebraic correspondence for this isometry.
The projector onto \(T\) is algebraic by the inverse divisor Gram matrix.
Spreading the cycles on Hilbert-scheme components and choosing algebraic points preserves their cohomology classes, so the resulting correspondences over a number field \(K\) have the required action on \(T\).

Since \(4^2+15=31\) and \(2\cdot4\) is a \(31\)-adic unit, \(\mathbb E\otimes\mathbb Q_{31}\cong\mathbb Q_{31}\times\mathbb Q_{31}\).
For the \(31\)-adic realization \(T_{31}\) of the transcendental plane, put \(D=D_{\rm cris,\mathbb Q_{31}}(T_{31})\).
For a completion \(L\) above \(31\), let \(L_0\) be its maximal unramified subfield, \(f=[L_0:\mathbb Q_{31}]\), and \(D_L=D_{\rm cris,L}(T_{31}\vert_{G_L})\) with its semilinear Frobenius \(\Phi_L\).
Over a completion \(L\) of \(K\) above \(31\), the cohomological action of the spread cycles realizes the two idempotents of \(\mathbb E\otimes\mathbb Q_{31}\) on \(D_L\) by crystalline comparison, giving two rank-one factors whose Hodge jumps \(2,0\) are distinguished by the marked line \(F^2T_{\mathrm{dR}}\).
Weak admissibility gives normalized slopes \(2,0\).
The representation is crystalline over \(\mathbb Q_{31}\), so crystalline base change gives \(D_L=L_0\otimes D\) and \(\Phi_L^f=1\otimes\Phi^f\) for residue degree \(f\).
Dividing the iterated valuations by \(f\) recovers slopes \(0,2\) over \(\mathbb Q_{31}\).
The upper quotient \(T(-1)\) has slopes \(1,3\), so \resultref{lem:L4}{Lemma} excludes the punctured infinity disc, completing the five boundary exclusions.
\section{The census of the 32 residue classes}\label{sec:L6}

This section proves the local bound by a census of residue discs: \(S_{\mathrm{loc}}(31)\) has at most one element, and any element satisfies \(\varphi\equiv -1/7\pmod{31^4}\).
This is part~(i) of \resultref{thm:B}{Theorem}, and the census follows the plan of Section~\ref{sec:rw-discs}.
Section~\ref{sec:L5} excludes the five boundary discs.
The two nonordinary discs are excluded here, with the candidate-plane and annihilator lemmas of Section~\ref{sec:L4}.
On the ordinary discs we apply \resultref{lem:L1}{Lemma}: twenty-four have \(v_{31}(\mathcal G_Q)<4\) at their unique root of \(\mathcal F\), where \(\mathcal G_Q\) is \(\mathcal G\) in the normalization of the compact cup product \(Q\) (Section~\ref{sec:rw-census-proof}), leaving only residue class \(22\) with \(v_{31}(\mathcal G_Q)\ge 4\) and \(\varphi\equiv -1/7\pmod{31^4}\).
Besides these lemmas, the census uses the precision caps of Section~\ref{sec:L3} and the exact computations of Appendix~\ref{sec:V}, applied under the geometric identifications of Sections~\ref{sec:L4}--\ref{sec:L5}.
Section~\ref{sec:L7} combines this bound with global membership.

\subsection{The local bound}\label{sec:rw-census-bound}

Recall from \resultref{thm:B}{Theorem} that \(S_{\mathrm{loc}}(31)\) is the set of smooth parameters \(\varphi\in\mathbb Q_{31}\) for which \(H^3_{\mathrm{\acute et}}(Y_{\varphi,\overline{\mathbb Q}_{31}},\mathbb Q_{31})\) admits a \(G_{\mathbb Q_{31}}\)-stable cup-orthogonal decomposition into nondegenerate planes of Hodge--Tate weights \(\{0,3\}\) and \(\{1,2\}\).
The following proposition states what the census leaves.

\begin{proposition}[local bound]\label{res:rw-local-bound} Combining the \(24\) ordinary exclusions, \(2\) nonordinary exclusions and \(5\) boundary exclusions leaves by \resultref{lem:L1}{Lemma} at most one point in \(S_{\mathrm{loc}}(31)\), lying in residue class \(22\) and satisfying

\begin{equation}\label{eq:L14}
\begin{gathered}
\varphi\equiv22+31\cdot395794\equiv263863\pmod{31^4},
\qquad7\cdot263863=2\cdot31^4-1,
\end{gathered}
\end{equation}

independently of global membership.\end{proposition} The congruence \(\varphi\equiv -1/7\pmod{31^4}\) is a necessary condition; the argument does not prove existence.
Section~\ref{sec:L7} shows that \(-1/7\) lies in \(S_{\mathrm{loc}}(31)\), using the global splitting imported from Part~I.

\subsection{The census}\label{sec:rw-census-proof}

\begin{proof}[Proof of \resultref{res:rw-local-bound}{Proposition}] We first describe Table~\ref{tab:full32}, which lists the whole census, and say why its entries are exact.
Then we treat the three kinds of disc in turn: the five boundary discs, the two nonordinary classes \(20\) and \(28\), and the twenty-five ordinary classes.

Table~\ref{tab:full32} lists all \(32\) projective residue classes of \(\varphi\in\mathbb P^1(\mathbb Q_{31})\).
On each ordinary disc \(\varphi=a+31z\), \resultref{lem:L1}{Lemma} applies with Cartier matrix cap \(9\), eigenframe cap \(6\), first obstruction \(\mathcal F\) at cap \(5\), and root \(z_4\bmod 31^4\) (\(31^4=923{,}521\)) and second obstruction \(\mathcal G\) at cap \(4\).
A cap \(\kappa\) means congruence modulo \(31^\kappa\mathbb Z_{31}\), as in Section~\ref{sec:L3}, where these caps are derived.
The column \(\varphi_4\) gives the least nonnegative residue of \(a+31z_4\) modulo \(31^4\).
The columns \(A\) and \(B\) are the Weil-quartic coefficients in~\eqref{eq:L10}.
The reduction \(\mathcal F\bmod 31\) is strictly affine (all degree-\(\ge 2\) terms vanish modulo \(31\)), with unit linear coefficient.
The table lists both the \(J\)-normalized value \(\mathcal G_J\) and the compact \(Q=12J\)-normalized value \(\mathcal G_Q\equiv 12\mathcal G_J\pmod{31^4}\).
Here \(Q=12J\) is the compact cup matrix of~\eqref{eq:Vd11}, and Section~\ref{sec:L6.1} writes out both normalizations at one disc.
Only the second obstruction depends on this normalization; the first obstruction \(\mathcal F\) is independent of it.
The last column names the test applied to each class.

\begin{landscape}
\begingroup\footnotesize\setlength{\tabcolsep}{3.5pt}\renewcommand{\arraystretch}{1.06}
\begingroup\footnotesize
\begin{longtable}{@{}rlrrlrrrrp{46mm}@{}}
\caption{Complete projective residue-class census over \(\mathbb P^1(\mathbb F_{31})\). All degree-\(\ge 2\) coefficients of \(\mathcal F\) vanish modulo \(31\).}\label{tab:full32}\\
\toprule
Class & Type & \(A\) & \(B\) & \(\mathcal F\bmod31\) & \(z_4\) & \(\varphi_4\) & \(\mathcal G_J\) & \(\mathcal G_Q\) & Applicable test\\\midrule
\endfirsthead
\multicolumn{10}{l}{\small Complete projective residue-class census (continued)}\\\toprule
Class & Type & \(A\) & \(B\) & \(\mathcal F\bmod31\) & \(z_4\) & \(\varphi_4\) & \(\mathcal G_J\) & \(\mathcal G_Q\) & Applicable test\\\midrule
\endhead
\bottomrule\endfoot
0 & boundary & -- & -- & -- & -- & -- & -- & -- & \(N^3\ne0\)\\
1 & boundary & -- & -- & -- & -- & -- & -- & -- & conifold \(c=1\)\\
2 & ordinary & 288 & 75454 & \(21+4z\) & 763548 & 581965 & 866932 & 244453 & \(v_{31}(\mathcal G_Q)=0<4\)\\
3 & ordinary & -256 & 34286 & \(13+4z\) & 97639 & 256249 & 394048 & 110971 & \(v_{31}(\mathcal G_Q)=0<4\)\\
4 & ordinary & -352 & 65534 & \(8+2z\) & 918247 & 760031 & 423006 & 458467 & \(v_{31}(\mathcal G_Q)=0<4\)\\
5 & boundary & -- & -- & -- & -- & -- & -- & -- & conifold \(c=1/25\)\\
6 & ordinary & -258 & 65782 & \(3+27z\) & 13850 & 429356 & 426336 & 498427 & \(v_{31}(\mathcal G_Q)=0<4\)\\
7 & boundary & -- & -- & -- & -- & -- & -- & -- & conifold \(c=1/9\)\\
8 & ordinary & -20 & -6882 & \(28+22z\) & 883789 & 615358 & 391160 & 76315 & \(v_{31}(\mathcal G_Q)=0<4\)\\
9 & ordinary & 80 & 17918 & \(12+10z\) & 392093 & 149119 & 539661 & 11285 & \(v_{31}(\mathcal G_Q)=0<4\)\\
10 & ordinary & -52 & -8866 & \(8+22z\) & 102945 & 420742 & 532901 & 853686 & \(v_{31}(\mathcal G_Q)=0<4\)\\
11 & ordinary & 98 & 46934 & \(29+4z\) & 870434 & 201356 & 761564 & 827079 & \(v_{31}(\mathcal G_Q)=0<4\)\\
12 & ordinary & 264 & 59086 & \(27+1z\) & 2670 & 82782 & 644022 & 340096 & \(v_{31}(\mathcal G_Q)=0<4\)\\
13 & ordinary & 98 & 20894 & \(9+25z\) & 903729 & 309982 & 692354 & 920080 & \(v_{31}(\mathcal G_Q)=1<4\)\\
14 & ordinary & 8 & 35774 & \(6+5z\) & 228661 & 623858 & 528411 & 799806 & \(v_{31}(\mathcal G_Q)=0<4\)\\
15 & ordinary & 200 & 32798 & \(24+25z\) & 157391 & 261531 & 136261 & 711611 & \(v_{31}(\mathcal G_Q)=0<4\)\\
16 & ordinary & 68 & 35774 & \(19+28z\) & 731286 & 505378 & 233893 & 36153 & \(v_{31}(\mathcal G_Q)=0<4\)\\
17 & ordinary & 90 & -13082 & \(19+2z\) & 186936 & 253907 & 859628 & 156805 & \(v_{31}(\mathcal G_Q)=0<4\)\\
18 & ordinary & 120 & 27838 & \(27+30z\) & 620213 & 756201 & 438991 & 650287 & \(v_{31}(\mathcal G_Q)=1<4\)\\
19 & ordinary & 148 & 55614 & \(27+20z\) & 709150 & 742686 & 445660 & 730315 & \(v_{31}(\mathcal G_Q)=0<4\)\\
20 & nonordinary & 0 & -1922 & -- & -- & -- & -- & -- & both planes excluded\\
21 & ordinary & -12 & 23374 & \(23+5z\) & 293925 & 800007 & 99816 & 274271 & \(v_{31}(\mathcal G_Q)=0<4\)\\
22 & ordinary & -52 & 50654 & \(24+15z\) & 395794 & 263863 & 0 & 0 & \(v_{31}(\mathcal G_Q)\ge4\); at most one\\
23 & ordinary & 4 & 39246 & \(22+20z\) & 436854 & 613203 & 146887 & 839123 & \(v_{31}(\mathcal G_Q)=0<4\)\\
24 & ordinary & -82 & 43214 & \(11+18z\) & 895846 & 65620 & 59281 & 711372 & \(v_{31}(\mathcal G_Q)=0<4\)\\
25 & ordinary & -72 & -13826 & \(22+8z\) & 726335 & 351906 & 62661 & 751932 & \(v_{31}(\mathcal G_Q)=0<4\)\\
26 & ordinary & 78 & 34534 & \(23+10z\) & 535873 & 912232 & 110911 & 407411 & \(v_{31}(\mathcal G_Q)=0<4\)\\
27 & ordinary & -198 & 17422 & \(1+1z\) & 214209 & 175859 & 302687 & 861681 & \(v_{31}(\mathcal G_Q)=0<4\)\\
28 & nonordinary & 0 & 57598 & -- & -- & -- & -- & -- & \(v_{31}(7936)=1\); no plane\\
29 & ordinary & -196 & 41726 & \(26+17z\) & 902496 & 271775 & 336700 & 346316 & \(v_{31}(\mathcal G_Q)=0<4\)\\
30 & ordinary & 318 & 60574 & \(9+5z\) & 920940 & 843540 & 314307 & 77600 & \(v_{31}(\mathcal G_Q)=0<4\)\\
\(\infty\) & boundary & -- & -- & -- & -- & -- & -- & -- & \(\operatorname{rank}N=2\), upper \(1,3\)\\
\end{longtable}
\endgroup\endgroup\end{landscape}

As in Section~\ref{sec:rw-discs}, the \(5\) boundary discs and \(27\) good discs (\(25\) ordinary and \(2\) nonordinary) exhaust \(\mathbb P^1(\mathbb F_{31})\).

The entries \(A\) and \(B\) are integers of bounded size, so the Cartier matrix, although known only modulo \(31^9\), determines them exactly.
The crystalline and étale characteristic polynomials of the smooth projective special fiber \(Y_{\mathbb F_{31}}\) coincide, by Remark~2.2(4) of Nakkajima~[\ref{bib:nakkajima05}].
By Theorem~1.6 of Deligne~[\ref{bib:deligne74}], they have integer coefficients satisfying the weight-three Weil bounds \(|A|\le 4\cdot 31^{3/2}<691\) (i.e.\ \(|A|\le 690\)) and \(|B|\le 6\cdot 31^3=178{,}746\) (\(q=31^3=29{,}791\)).
Since already \(31^4=923{,}521\) exceeds twice both bounds, the Cartier matrix modulo \(31^9\) determines the unique integer characteristic polynomial \((A,B)\) on every good disc.
Thus a residue modulo \(31^4\) has at most one integral lift within these bounds, and geometric Frobenius supplies one.
Ordinarity is read from the exact Newton polygon.

\paragraph{Exact finite computations.} The numerical entries for the \(27\) good discs in Table~\ref{tab:full32} come from computation \resref{comp:C10}{C10} and the computations it uses, specified in Appendix~\ref{sec:V}: \resref{comp:C8}{C8} and \resref{comp:C9}{C9} for the Cartier matrices, \resref{comp:C10s}{C10s} for the scalar primitive identity~\eqref{eq:L7a} behind the Picard--Fuchs equation, and \resref{comp:C11}{C11} for the evaluation~\eqref{eq:L3b} behind the cup normalization.

\paragraph{The boundary discs.} The five boundary classes are \(0\), \(1\), \(5\), \(7\) and \(\infty\).
Section~\ref{sec:L5} excludes all smooth \(\mathbb Q_{31}\)-parameters on these five punctured discs, for every contact order, by the criteria of \resultref{lem:L4}{Lemma}.
The last column of Table~\ref{tab:full32} names the criterion used at each.

\paragraph{The nonordinary classes \texorpdfstring{\(20\)}{20} and \texorpdfstring{\(28\)}{28}.} \resultref{lem:L1}{Lemma} needs an ordinary disc.
The coefficients \(A\) and \(B\) of the two nonordinary classes are in rows \(20\) and \(28\) of Table~\ref{tab:full32}.

We now apply Lemmas~\resultnum{lem:L2} and~\resultnum{lem:L3} to the two nonordinary classes.
On nonordinary class \(20\), the two factors are \(X^2\mp 248X+29791\), and both candidate planes must be checked.
Witnesses of valuation \(-2\) give saturated annihilators computed at cap \(7\).
Here a witness is the rational multiplier of \resultref{lem:L3}{Lemma}, and its valuation \(-2\) costs two of the nine digits, as that lemma explains.
Their divided pairings with the transported Hodge line (after one division by \(31\), at cap \(6\)) reduce modulo \(31\) to \((30,1)\) and \((7,1)\), constant across \(z\in\mathbb Z_{31}\).
The two pairs above are the divided evaluations of the two saturated row bases, one for each quadratic factor.
Each pair already excludes its factor kernel.
A separate reduction for this disc gives

\begin{equation}\label{eq:L12}
\begin{gathered}
(7+29z+11z^2,\ 6+29z+11z^2,\ 0,\ 0),
\end{gathered}
\end{equation}

whose first two entries differ by \(1\) modulo \(31\).
Put \(x=\varphi-a=31z\) and write \(T\omega(a+x)\) for horizontal transport of \(\omega_Y\) from the fiber at \(a+x\) back to the fiber at \(a\).
This \(T\) is transport, not the operator \(T\) of Lemmas~\resultnum{lem:L2} and~\resultnum{lem:L3}.
Here \(v_i=(\nabla_\theta^i\omega_Y)(a)\), and \(R_3\) is the sum of the Taylor terms of degree at least three in this lattice.
We use the short Taylor expansion

\begin{equation}\label{eq:Ld28}
\begin{gathered}
T\omega(a+x)=v_0+xv_1/a+x^2(v_2-v_1)/(2a^2)+R_3,\quad v_{31}(R_3)\ge3
\end{gathered}
\end{equation}

for \(x\in 31\mathbb Z_{31}\).
After the specified division the omitted part remains divisible by \(31\).
\resultref{lem:L3}{Lemma} therefore excludes both candidate planes on class~\(20\).
On nonordinary class \(28\), the discriminant of~\eqref{eq:L11} is \(7936=256\cdot 31\), of odd valuation \(1\).
It is therefore not a square in \(\mathbb Q_{31}\), and \resultref{lem:L2}{Lemma} rules out any \(\mathbb Q_{31}\)-rational nondegenerate plane directly.
So both nonordinary discs are excluded.
Computation \resref{comp:C10}{C10} carries out both tests (Appendix~\ref{sec:V}).

\paragraph{The ordinary classes.} On the twenty-five ordinary classes we apply \resultref{lem:L1}{Lemma} at the caps above.
As shown in Section~\ref{sec:L3}, a nonzero residue of \(\mathcal G\) modulo \(31^4\) at the root rules out the disc.
On twenty-four classes the last column of Table~\ref{tab:full32} gives \(v_{31}(\mathcal G_Q)<4\), so these discs are excluded.
On class \(22\), the unique root \(z_*\) of \(\mathcal F\) gives the necessary congruence \(\varphi=22+31z_*\equiv -1/7\pmod{31^4}\), and by \resultref{lem:L1}{Lemma} every splitting parameter on this disc equals \(22+31z_*\).
The computed value at that root gives \(v_{31}(\mathcal G_Q(z_*))\ge 4\), so the second equation does not exclude this disc.

Combining the exclusions of the three kinds gives \resultref{res:rw-local-bound}{Proposition}.
\end{proof}

\subsection{One ordinary disc in detail}\label{sec:L6.1}

This subsection follows one ordinary disc, \(a=2\) (class \(2\) of Table~\ref{tab:full32}), through the whole computation to its exclusion.
The finite objects that computations \resref{comp:C8}{C8} and \resref{comp:C9}{C9} evaluate are defined in Appendix~\ref{sec:V}: \resref{comp:C8}{C8} computes Laurent coefficients modulo \(31^9\), and \resref{comp:C9}{C9} uses them to obtain the Cartier matrix modulo \(31^9\) by explicit pole reduction.
We take three steps in turn: the Cartier matrix and its characteristic polynomial, the eigenframe and its normalizations, and the transport across the disc.

We begin with the Cartier matrix.
Computation \resref{comp:C9}{C9} works in the pole-nine space of dimension \(187\) of Appendix~\ref{sec:V}, whose coordinates are single monomial coefficients, not multiplied by the orbit size, with its four cyclic columns and \(1{,}294\) relation columns.
It computes the resulting \(187\times 187\) unimodular matrix over \(\mathbb Z/31^9\mathbb Z\) together with its two-sided inverse and all Cartier reductions.\par Appendix~\ref{sec:V} also checks, with a second presentation, the native-left presentation, that the cyclic coordinates are unique.
Here native-left refers to the separate pole-nine presentation with \(610\) relation columns in Appendix~\ref{sec:V}.
Its scalar coordinates use its own normalization, and~\eqref{eq:Ld58} gives the change from its eigenframe \(E_L\) to \(E_R\) at \(a=2\).
The explicit four-row functional of Appendix~\ref{sec:V}, which annihilates every relation of the \(610\)-relation native-left presentation there, gives coordinate uniqueness over \(\mathbb Z/31^9\mathbb Z\), rather than a rank statement over the residue field.

We now specialize to the disc \(a=2\).
For \(i=0,1,2,3\) and pole \(m\le 9\), take the balanced exponent vectors \(u\) of radius \(\rho(u)\le m-1\) and the degrees \(n\le 31m-1\), as in Appendix~\ref{sec:V}.
Expand \(d_i(y)(1-y)^{31m-i-1}\) (\(d_0=1,d_1=y,d_2=y+y^2,d_3=y+4y^2+y^3\)) against \(\varphi^n[x^{31u}]g^n\), and sum with weights \((-1)^{m-1}\binom{9}{m}\) after raising to pole \(9\).
The polynomials \(d_0,\ldots,d_3\) are the numerators of the cyclic forms~\eqref{eq:Vd5} written in \(y\), which stands for \(h=\varphi g\), so that \(1-y=f\).
Here \([x^{31u}]g^n\) is the coefficient of \(x^{31u}\) in \(g^n\), which \resref{comp:C8}{C8} computes modulo \(31^9\) (formula~\eqref{eq:Vd2}).
Reducing via the \(187\times 187\) inverse then yields at \(a=2\) the Cartier matrix modulo \(31^9\):

\begin{equation}\label{eq:Ld55}
\begin{gathered}
\begin{pmatrix}
22241323631508&21211534452154&8201512774619&6690679484134\\
19441747147800&4267210149052&24536165739710&16804548142588\\
5839648836427&3446845296636&19072682420992&6767487350918\\
7409193266369&5385571638098&18810210187800&7298028120078
\end{pmatrix},
\end{gathered}
\end{equation}

with integer reciprocal characteristic polynomial

\begin{equation}\label{eq:Ld56}
\begin{gathered}
X^4-288X^3+75454X^2-8579808X+887503681.
\end{gathered}
\end{equation}

Next comes the eigenframe.
We start from the Hensel roots lifted to cap \(12\) in Appendix~\ref{sec:V} and the cap-\(9\) three-factor spectral products of \(31\)-adic contents \((0,2,3,3)\) (selected columns \((0,1,2,3)\), pivots \(0\), placed at \(\Phi\)-slope \(w=3-i\) where \(\Phi=31^3 C^{-1}=Q^{-1}C^{\mathsf t}Q\)).
Here \(i\) is the Cartier slope, as in Section~\ref{sec:L3}.
Division gives eigenvector caps \((9,7,6,6)\) and the unimodular eigenframe \(E_R\) of Section~\ref{sec:L3} at cap \(6\), ordered by \(\Phi\)-slope.

Table~\ref{tab:full32} reports \(\mathcal G\) in two normalizations of this frame, so we write them out.
Below, the subscript of \(\mathcal F\) or \(\mathcal G\) names the frame in which it is computed, and \(e_0,\dots,e_3\) are the frame vectors, ordered by \(\Phi\)-slope as in \resultref{lem:L1}{Lemma}.
With \(j_{03}=J(e_0,e_3)\) and \(j_{12}=J(e_1,e_2)\) in \(\mathbb Z_{31}^\times\), the normalized frames are

\begin{equation}\label{eq:Ld57}
\begin{gathered}
E_J=E_R\operatorname{diag}(j_{03}^{-1},j_{12}^{-1},1,1),\qquad
E_Q=E_J\operatorname{diag}(12^{-1},12^{-1},1,1),
\end{gathered}
\end{equation}

so \(\mathcal F_Q=\mathcal F_J=\mathcal F_R\), \(\mathcal G_J=j_{12}\mathcal G_R\) and \(\mathcal G_Q=12\mathcal G_J\).
Thus the first obstruction does not depend on the normalization, and the second changes only by the unit factors \(j_{12}\) and \(12\).
At \(a=2\) modulo \(31^6=887{,}503{,}681\), we have \((j_{03},j_{12})=(264080008,101015)\), the \(J\)-diagonal is \((529020626,385031543,1,1)\), the \(Q\)-diagonal is \((783671453,106044602,1,1)\), and the native-left eigenframe satisfies

\begin{equation}\label{eq:Ld58}
\begin{gathered}
E_L=E_R D,\qquad D=\operatorname{diag}(1,1,502472138,529020626)
\pmod{31^6},
\end{gathered}
\end{equation}

giving \(h_R=Dh_L\), first native primitive \(h_{L,2}/31=(h_{R,3}/D_{22})\mathcal F_R\) and second ratio \((D_{33}/D_{11})\mathcal G_R\).
Each change of frame rescales each \(\Phi\)-slope line by a unit.
The factor \(h_{R,3}/D_{22}\) is a unit on the whole disc.

Finally, we transport horizontally across the disc.
With \(B(z)=\frac{31}{a+31z}M_\theta\), where \(M_\theta\) is the \(\theta\)-companion matrix of~\eqref{eq:L7}, the Taylor matrices \(H_n\) of horizontal transport satisfy

\begin{equation}\label{eq:Ld59}
\begin{gathered}
(n+1)H_{n+1}=\sum_{j=0}^n H_j B_{n-j},
\end{gathered}
\end{equation}

and we carry this recursion through degree \(9\), with omitted tail of valuation \(\ge 10\) before division.
The tail bound is the valuation bound \(n-v_{31}(n!)\) of Section~\ref{sec:L3}, which is at least \(10\) for \(n\ge 10\).
The result is \(\mathcal F\equiv 21+4z\pmod{31}\), whose root has Hensel lifts \(18\bmod 31\), \(514\bmod 31^2\), \(18773\bmod 31^3\) and \(763548\bmod 31^4\).
This root gives \(\varphi\equiv 581965\bmod 31^4\); the derivative is \(\mathcal F'\equiv 4\pmod{31}\).
The second obstruction values are

\begin{equation}\label{eq:Ld60}
\begin{gathered}
\mathcal G_R=619846,\quad \mathcal G_J=866932,\quad \mathcal G_Q=244453,
\quad \mathcal G_L=590751\pmod{31^4},
\end{gathered}
\end{equation}

all \(31\)-adic units.
These are the values of \(\mathcal G\) in the four frames, which are related by the unit factors above; the four numbers are not equal.
This excludes the disc \(a=2\), by \resultref{lem:L1}{Lemma}.
The other twenty-three ordinary exclusions in Table~\ref{tab:full32} follow the same steps.
\section{Membership and irreducibility}\label{sec:rw-membership}

This section completes the proof of \resultref{thm:B}{Theorem}.
Its part~(i), the local bound, was proved in Section~\ref{sec:L6}.
Section~\ref{sec:L7} now adds the global \(G_{\mathbb Q}\)-stable \(31\)-adic splitting at \(\varphi=-1/7\) from Part~I and proves part~(ii).
Section~\ref{sec:L8} deduces part~(iii) from part~(ii) and the classification of geometric rank-one characters.

\subsection{The only point is \texorpdfstring{\(-1/7\)}{-1/7}}\label{sec:L7}

This subsection proves part~(ii) of \resultref{thm:B}{Theorem}.
The local bound of Section~\ref{sec:L6} shows that \(S_{\mathrm{loc}}(31)\) has cardinality at most \(1\).

\begin{proposition}[membership after the local bound]\label{prop:L5} Assume the local bound together with a \(G_{\mathbb Q}\)-stable cup-orthogonal splitting of \(H^3_{\mathrm{\acute et}}(Y_{-1/7,\overline{\mathbb Q}},\mathbb Q_{31})\) into nondegenerate planes of Hodge--Tate weights \(\{0,3\}\) and \(\{1,2\}\).
Then \(S_{\mathrm{loc}}(31)=\{-1/7\}\), and any smooth \(\varphi\in\mathbb Q\) admitting such a global \(G_{\mathbb Q}\)-stable splitting equals \(-1/7\).\end{proposition}

\resultref{prop:L5}{Proposition} needs one hypothesis that the local bound does not supply.
Its membership hypothesis holds by \resultref{thm:A}{Theorem} at \(\ell=31\): at \(\varphi=-1/7\), the representation \(H^3_{\mathrm{\acute et}}(Y_{-1/7,\overline{\mathbb Q}},\mathbb Q_{31})\) decomposes orthogonally under the cup product into two nondegenerate \(G_{\mathbb Q}\)-stable planes of Hodge--Tate weights \(\{0,3\}\) and \(\{1,2\}\).
These planes and their weights are constructed \ImportPreComparisonReference.

\begin{proof} Restricting to \(G_{\mathbb Q_{31}}\) shows \(-1/7\in S_{\mathrm{loc}}(31)\), so \(|S_{\mathrm{loc}}(31)|\le 1\) gives \(S_{\mathrm{loc}}(31)=\{-1/7\}\).
Any smooth \(\varphi\in\mathbb Q\) admitting such a global \(G_{\mathbb Q}\)-stable splitting restricts to \(S_{\mathrm{loc}}(31)\) and therefore equals \(-1/7\), establishing part~(ii) of \resultref{thm:B}{Theorem} at every height.
\end{proof}

\subsection{Absolute irreducibility at the other smooth rational parameters}\label{sec:L8}

This subsection proves part~(iii) of \resultref{thm:B}{Theorem}: at every smooth rational parameter \(\varphi\ne -1/7\), the \(G_{\mathbb Q}\)-representation \(H^3_{\mathrm{\acute et}}(Y_{\varphi,\overline{\mathbb Q}},\mathbb Q_{31})\) is absolutely irreducible, that is, irreducible over \(\overline{\mathbb Q}_{31}\).
Absolute irreducibility requires checking every finite extension of the coefficients and every possible dimension of a stable subspace.
We deduce it from a criterion for an abstract four-dimensional representation \(\mathcal V\), \resultref{prop:L6}{Proposition} below.
We first state and prove that criterion, and then check its hypotheses for the marked fibers.

\begin{proposition}[a criterion for absolute irreducibility]\label{prop:L6} Let \(\mathcal V\) be a four-dimensional, finitely ramified, de Rham \(\mathbb Q_{31}\)-representation of \(G_{\mathbb Q}\), pure of weight \(3\), with Hodge--Tate weights \(\{0,1,2,3\}\) each of multiplicity \(1\) and a nondegenerate alternating \(G_{\mathbb Q}\)-equivariant pairing \(\mathcal V\times \mathcal V\to\mathbb Q_{31}(-3)\).
Suppose that over every finite extension \(\mathbb E/\mathbb Q_{31}\), de Rham subquotients have strict induced filtrations with tensor compatibility and every finitely ramified de Rham character \(G_{\mathbb Q}\to \mathbb E^\times\) has the form \(\epsilon\chi_{31}^{-h}\) with \(h\in\mathbb Z\) and \(\epsilon\) of finite order.
If \(\mathcal V\) admits no orthogonal \(G_{\mathbb Q}\)-stable decomposition into nondegenerate planes of Hodge--Tate weights \(\{0,3\}\) and \(\{1,2\}\) over \(\mathbb Q_{31}\), then \(\mathcal V\) is absolutely irreducible.\end{proposition}

\begin{proof} Any proper \(G_{\mathbb Q}\)-stable subspace over \(\overline{\mathbb Q}_{31}\) has a basis whose coordinates lie in a finite Galois extension \(\mathbb E/\mathbb Q_{31}\), defining an \(\mathbb E[G_{\mathbb Q}]\)-subspace of \(\mathcal V_{\mathbb E}=\mathcal V\otimes_{\mathbb Q_{31}} \mathbb E\).
So it suffices to work over finite Galois extensions \(\mathbb E\).
Only the coefficients change; the group that acts is still \(G_{\mathbb Q}\).

We first exclude odd ranks.
For any rank-\(r\) \(\mathbb E[G_{\mathbb Q}]\)-subquotient, its Frobenius eigenvalues at good primes form a subset of those of \(\mathcal V\) (by block triangularization, without assuming semisimplicity), so its determinant is pure of weight \(3r\).
By the rank-one hypothesis, that determinant equals \(\epsilon\chi_{31}^{-h}\) (\(h\in\mathbb Z\)) of weight \(2h\), giving \(2h=3r\).
Hence \(r\) cannot be odd.
This rules out subrepresentations of dimension \(1\) or \(3\) over every finite \(\mathbb E/\mathbb Q_{31}\).

It remains to treat planes.
For a two-dimensional \(\mathbb E[G_{\mathbb Q}]\)-subrepresentation \(W\subset \mathcal V_{\mathbb E}\), we have \(h=3\), and tensor compatibility adds the two weights in the determinant.
Strict exactness of Fontaine's de Rham functor \(\mathbf D_{\mathrm{dR}}\) forces the Hodge--Tate weights \(\operatorname{HT}_{\mathbb E}(W)\) of \(W\) to be a two-element subset of \(\{0,1,2,3\}\) summing to \(3\), namely \(A=\{0,3\}\) or \(B=\{1,2\}\).
We call this set the label of \(W\).

The plane \(W\) is either isotropic or nondegenerate, since an alternating form on a plane that is degenerate is zero.
We exclude the isotropic case first.
If the alternating pairing restricts trivially to \(W\), then \(W\) is Lagrangian and induces the exact sequence

\begin{equation}\label{eq:L15}
\begin{gathered}
0\longrightarrow W\longrightarrow \mathcal V_{\mathbb E}\longrightarrow W^\vee(-3)\longrightarrow0.
\end{gathered}
\end{equation}

Since \(a\mapsto 3-a\) preserves both \(A\) and \(B\), we have \(\operatorname{HT}_{\mathbb E}(W^\vee(-3))=\operatorname{HT}_{\mathbb E}(W)\).
So strict exactness of \(\mathbf D_{\mathrm{dR}}\) on~\eqref{eq:L15} would duplicate those two weights in \(\mathcal V_{\mathbb E}\), contradicting multiplicity \(1\) (including for nonsplit extensions).

Consequently \(W\) is nondegenerate, so \(\mathcal V_{\mathbb E}=W\perp W^\perp\) with one summand of weights \(A=\{0,3\}\) and the other of weights \(B=\{1,2\}\).
Neither contains a stable line, and each weight label occurs on a unique plane: two distinct planes of the same label cannot meet in a line, nor can their direct sum embed in \(\mathcal V_{\mathbb E}\) without repeating weights.

It remains to descend this splitting to \(\mathbb Q_{31}\), because extending the coefficients can reveal a stable plane that is not visibly defined over \(\mathbb Q_{31}\).
Every \(\sigma\in\operatorname{Gal}(\mathbb E/\mathbb Q_{31})\) commutes with \(G_{\mathbb Q}\) and preserves \(\operatorname{Fil}^\bullet B_{\mathrm{dR}}\), hence preserves \(\operatorname{HT}_{\mathbb E}\) and fixes both unique planes and the projector onto the \(A\)-plane along the \(B\)-plane.
That projector therefore has matrix entries in \(\mathbb Q_{31}\).
It descends the nondegenerate \(\{0,3\}\perp\{1,2\}\) splitting to \(\mathbb Q_{31}\), contrary to hypothesis.
\end{proof}

To apply \resultref{prop:L6}{Proposition} to the marked fibers, we first verify the rank-one hypothesis over any finite extension \(\mathbb E/\mathbb Q_{31}\): every finitely ramified de Rham character of \(G_{\mathbb Q}\) with values in \(\mathbb E^\times\) is a character of finite order times a power of the cyclotomic character \(\chi_{31}\).
This is \resultref{lem:Ar2}{Lemma} for \(\ell=31\); its \(\varepsilon\) and \(k\) are the \(\epsilon\) and \(-h\) of \resultref{prop:L6}{Proposition}.

We now check the other hypotheses of \resultref{prop:L6}{Proposition} for the marked fibers.
Fix a smooth rational parameter \(\varphi\ne-1/7\) and let \(\mathcal V=H^3_{\mathrm{\acute et}}(Y_{\varphi,\overline{\mathbb Q}},\mathbb Q_{31})\).
The marked fiber \(Y_\varphi\) is smooth proper over \(\mathbb Q\).
Its finite ramification follows by spreading to a smooth proper model away from finitely many primes and applying smooth proper base change.
At good Frobenius primes distinct from \(31\), Deligne's Theorem~1.6~[\ref{bib:deligne74}] gives purity of weight three.
At the coefficient place \(31\), Beilinson's filtered \(B_{\mathrm{dR}}\)-comparison for smooth proper characteristic-zero varieties~[\ref{bib:beilinson12}] identifies the de Rham realization, including at bad reduction.
The characteristic-zero Hodge ranks of the marked smooth family in Section~\ref{sec:L2.1} give the four weights \(\{0,1,2,3\}\).
Poincaré duality gives the alternating pairing into \(\mathbb Q_{31}(-3)\).
Fontaine's strict subquotient and tensor formalism~[\ref{bib:fontaine94}] applies after finite coefficient extension, and the preceding rank-one argument gives the character hypothesis of \resultref{prop:L6}{Proposition}.

Finally, part~(ii) of \resultref{thm:B}{Theorem}, proved in Section~\ref{sec:L7}, rules out the indicated split over \(\mathbb Q_{31}\): \(\mathcal V\) admits no orthogonal \(G_{\mathbb Q}\)-stable decomposition into nondegenerate planes of Hodge--Tate weights \(\{0,3\}\) and \(\{1,2\}\) over \(\mathbb Q_{31}\).

With the hypotheses checked above, \resultref{prop:L6}{Proposition} implies part~(iii) of \resultref{thm:B}{Theorem}.
With parts~(i) and~(ii), this completes the proof of \resultref{thm:B}{Theorem}.
\section{Conclusion}\label{sec:rw-conclusion}

We have shown that at \(\varphi=-1/7\) the middle cohomology splits over \(\mathbb Q\) into two orthogonal Hodge planes, and that their Galois representations are those of the level-\(14\) newforms of weights $4$ and $2$, the second with a Tate twist (\resultref{thm:A}{Theorem}).
The splitting has a geometric origin: the proof transports a Hodge subvariation between distinct fibers and uses a transverse crossing of two curves in a two-parameter family of Hulek--Verrill threefolds (\resultref{prop:C}{Proposition}).
The splitting at \(-1/7\) is isolated at the prime \(31\) (\resultref{thm:B}{Theorem}).
At most one smooth \(31\)-adic parameter admits a \(G_{\mathbb Q_{31}}\)-stable cup-orthogonal splitting into nondegenerate planes of Hodge--Tate weights \(\{0,3\}\) and \(\{1,2\}\), so \(-1/7\) is the only one, and at every other smooth rational parameter the \(31\)-adic cohomology is absolutely irreducible under the absolute Galois group of \(\mathbb Q\).

\label{sec:rw-other}%
\ifDummiganIdentification \resultref{thm:A}{Theorem} proves Dummigan's Conjecture~1.1~[\ref{bib:dummigan}] for the model studied here.\fi{} \ifFuApplication It also removes the conjectural modularity hypothesis in Fu's Theorem~1.2~[\ref{bib:fu}], whose remaining hypotheses \(p>5\), \(p\ne 7\) and 2-Dwork ordinarity at \(-1/7\) stay in force.\fi{}
Appendix~\ref{sec:rw-comparison} discusses the choice of model.
Fu~[\ref{bib:fu}] also proves local \(p\)-adic results at unit parameters, under Hasse--Witt conditions and further hypotheses, while the census of Part~II covers every smooth \(\mathbb Q_{31}\)-parameter, including the nonordinary and punctured boundary discs.
Yang~[\ref{bib:yang}] examines algebraic de Rham and Deligne-period aspects of rank-two attractors.

We end with prospects beyond \(-1/7\) and the questions they leave open.

\resultref{thm:B}{Theorem} gives absolute irreducibility of the \(31\)-adic cohomology under \(G_{\mathbb Q}\) at every smooth rational parameter other than \(-1/7\).
Assuming the Hodge conjecture in codimension three for the squares of the smooth rational fibers, it follows that \(-1/7\) is the only smooth rational parameter at which \(H^3(Y_\varphi(\mathbb C),\mathbb Q)\) splits into Hodge planes of types \((3,0)+(0,3)\) and \((2,1)+(1,2)\).
To see this, suppose that another smooth rational fiber \(Y\) had such a splitting.
The Hodge conjecture, with spreading out and specialization, gives a cycle with rational coefficients over a finite Galois extension of \(\mathbb Q\) that represents the projector onto the \((3,0)+(0,3)\) plane.
Each Galois conjugate of this cycle acts on \(H^3_{\mathrm{dR}}(Y)\) with trace \(2\) and fixes the \(\mathbb Q\)-rational line \(F^3=H^0(Y,\Omega_Y^3)\) pointwise.
The average of the conjugates is therefore a correspondence over \(\mathbb Q\) that is not scalar on \(H^3\), since a scalar of trace \(2\) on a four-dimensional space would act on \(F^3\) by \(1/2\).
Its \(31\)-adic realization would contradict the absolute irreducibility in \resultref{thm:B}{Theorem}(iii).
Parts~(i) and~(ii) of \resultref{thm:B}{Theorem} also reach beyond \(\mathbb Q\).
If a number field has a completion equal to \(\mathbb Q_{31}\), they exclude the local splitting at every smooth parameter in that field other than \(-1/7\).
Candelas et al.~[\ref{bib:candelas1912}] suggested that a one-parameter family of this kind has only finitely many rank-two attractor points, and we do not know how to prove this for all algebraic parameters of the Hulek--Verrill family.

The splitting at \(-1/7\) is proved by Hodge theory, and we do not know an algebraic cycle that realizes it.
The Hodge conjecture predicts that the projector onto \(U_B\) is the class of an algebraic cycle on \(Y_{-1/7}\times Y_{-1/7}\), and the Tate conjecture makes the same prediction for the \(G_{\mathbb Q}\)-stable splitting.
The proof suggests where to look.
The plane comes from the rank-four subvariation \(W\) over the curve \(\Gamma\).
The graph correspondence \(J_b\) of \(\tau\) carries the fiber \(W_{\tau b}\) to the fiber at \(b\), where its intersection with \(e_5H^3(X_b)\) gives the plane that descends to \(U_B\).
We do not know whether \(W\) is cut out by an algebraic correspondence on the family over \(\Gamma\).
Nor do we know an algebraic correspondence relating the two planes to the motive of \(f_4\) and the \((-1)\)-twist of the motive of \(f_2\), which would explain the modularity geometrically.

The curve \(\Gamma\) meets the symmetric line at \(\varphi=33\pm8\sqrt{17}\), and there \(H^3(Y_\varphi(\mathbb C),\mathbb Q)\) splits into Hodge planes, relative to the three computations.
These fibers are defined over \(\mathbb Q(\sqrt{17})\).
Do the \(\ell\)-adic realizations of these planes arise from automorphic forms over \(\mathbb Q(\sqrt{17})\)?

Both proofs may apply beyond this family.
The splitting at \(-1/7\) comes from a rational subvariation along the special curve \(\Gamma\), which the coordinate swap carries to a curve that crosses the symmetric line at \(b\).
We do not know whether other rank-two attractor points arise in this way.
The local bound in \resultref{thm:B}{Theorem}(i) comes from a census of the residue discs at the single prime \(31\).
We do not know whether such a census at one prime gives the same bound for other one-parameter families of Calabi--Yau threefolds, or how the prime should be chosen.

Finally, physical uses of the splitting, such as the supersymmetric flux vacua for which Kachru et al.~[\ref{bib:kachru}] formulate modularity expectations, need an integral lattice and a physical compactification, which this paper does not treat.

{\bf \emph{Acknowledgments}} The authors acknowledge the use of Claude (Anthropic) and Codex and GPT (OpenAI) for some of the computations and for help with the preparation of the manuscript.
\appendix
\section{The cup product as a toric residue}\label{sec:rw-appA-cup}

In this appendix we prove \resultref{res:rw-cup-residue}{Proposition}, the compact cup formula.
Let \(D\) be an ordinary parameter derivation that differentiates at fixed spatial coordinates \((X_1,\ldots,X_5,U,V)\).
The formula says that the cup product on \(X\) of the marked three-form \(\Omega\) with its third covariant derivative is \(Q_X(\Omega,\nabla_D^3\Omega)=-r_F(h(DF)^3)\).
Here \(F=UP_1+VP_2\) is the Cayley polynomial of Section~\ref{sec:G4.1}, \(h=UV\) is the interior monomial, and \(r_F\) is the residue functional, whose scale is fixed in Section~\ref{sec:G4.2} below.

For the application to the special curve \(\Gamma\), pull back along the parametrization \(\gamma(m)\) of~\eqref{eq:Gd58} and take \(D=d/dm\) at fixed spatial coordinates.
Section~\ref{sec:G5.3} computes the residue value on the right along \(\Gamma\) in computation \resref{comp:C2}{C2}, and the formula turns it into the compact Gram pairing.

The whole trace calculation takes place on the smooth projective Cayley sixfold \(A\) of Section~\ref{sec:G4.1}, which contains the Cayley hypersurface \(\mathcal W=\{F=0\}\); working on a smooth sixfold avoids relying on singular toric compactifications.
From Section~\ref{sec:G4.1} we use that \(\mathcal W\) is regular in Mavlyutov's sense, and that the class \(\beta=\mathcal O_A(1)\) is semiample with top intersection number \(\beta^6=32\).
From Section~\ref{sec:G2} we use the description of \(\mathcal W\) as the blowup of the toric fivefold \(B\) along the complete intersection \(Z\), and the comparison of \(Z\) with \(X\).
The main inputs from the literature are Mavlyutov's residue theory for semiample hypersurfaces~[\ref{bib:mavlyutov00}] and Cox's trace normalization~[\ref{bib:cox96}].

The proof has four stages, one in each of the next four subsections.
Along the way we track every scalar and sign that arises from the primitive lattice, the ambient toric volume, Čech--de Rham totalization, the residue connecting map and the exceptional divisor of the Cayley blowup.
Section~\ref{sec:G4.2} proves a Serre-trace identity on \(A\), in which the lattice and the toric volume fix the scale of \(r_F\).
Section~\ref{sec:G4.3} fixes the sign conventions and proves a trace identity that relates the de Rham trace in dimension five to the Serre trace on \(A\).
Section~\ref{sec:G4.4} combines the two into a pairing identity on the fivefold \(\mathcal W\).
Section~\ref{sec:G4.5} returns from \(\mathcal W\) to \(X\), and there the exceptional divisor contributes the sign \(-1\).

The
\subsection{Cox monomials, the full lattice, and the trace generator}\label{sec:G4.2}

This subsection proves the Serre-trace identity~\eqref{eq:G11} on \(A\), which computes the Serre trace of an explicit Čech cocycle by the residue functional \(r_F\).
We work in the full primitive character lattice, because a smaller lattice could preserve the shape of the polynomial while changing the scale of the residue.
The full lattice fixes the ordered Cox volume form and the scale of the interior monomial \(h=UV\).
Mavlyutov's toric Jacobian theorem~[\ref{bib:mavlyutov00}] then normalizes the residue, using the value \(32\) from Section~\ref{sec:G4.1}.
Section~\ref{sec:G4.4} combines~\eqref{eq:G11} with the trace and sign calculations of Section~\ref{sec:G4.3}, and Section~\ref{sec:G4.5} transfers the result to \(X\).

The argument has eight steps.
Step~1 writes \(h\) in Cox coordinates, and Step~2 expresses the Cox form in the torus coordinates.
Step~3 describes the section ring and its interior.
Steps~4 and~5 compare the residues taken with respect to two sets of seven generators.
Steps~6 and~7 evaluate the residue on the Jacobian, which fixes \(r_F\), and Step~8 proves the identity.

\emph{Step~1: the interior monomial.} Let \(u_0,v_0\) denote the two fiber Cox variables and \(z_I\) the ray variables of \(B\).
Write \(\Sigma_A(1)\) for the rays of the fan of \(A\) and \(w_\rho\) for the Cox variable of the ray \(\rho\), also written \(w_i\) when the rays are indexed by \(i\).
As in Section~\ref{sec:G3}, \(n_\rho\) denotes the primitive cocharacter of the ray \(\rho\).
In the homogeneous coordinate ring of \(A\), the sections \(U\) and \(V\) take the form

\begin{equation}\label{eq:Gd26}
\begin{gathered}
U=u_0\prod_{0\in I}z_I,\qquad V=v_0\prod_{0\notin I}z_I,
\end{gathered}
\end{equation}

and the constant monomials of the two simplex sections have coefficient one, with complementary ray factors (Section~\ref{sec:G4.1}).
Thus the interior monomial \(h=UV\) is exactly the product of all Cox variables of \(A\), with coefficient one:

\begin{equation}\label{eq:G3}
\begin{gathered}
h=u_0v_0\prod_Iz_I=\prod_{\rho\in\Sigma_A(1)}w_\rho.
\end{gathered}
\end{equation}

This is an identity of monomials, which is stronger than an equality of divisor classes.

\emph{Step~2: the Cox form.} Next we express Mavlyutov's Cox form in the torus coordinates.
With the ordered character basis \(X_1,\ldots,X_5,t=V/U\) of the torus of \(A\) and \(\eta_A=\mathrm d\log X_1\wedge\cdots\wedge\mathrm d\log X_5\wedge\mathrm d\log t\), the Cox six-form of Mavlyutov's Definition~3.2~[\ref{bib:mavlyutov00}] satisfies

\begin{equation}\label{eq:G4}
\begin{gathered}
\Omega_{\mathrm{Cox}}=h\eta_A,
\end{gathered}
\end{equation}

since sending \(\mathrm d\log\chi^\nu\) to \(\sum_\rho\langle \nu,n_\rho\rangle\mathrm d\log w_\rho\) and taking the sixth exterior power produces the determinant sum in Definition~3.2 divided by \(\prod_\rho w_\rho\).

\emph{Step~3: the section ring and its interior.} Step~7 below identifies two Jacobian quotients by dividing by \(h\), and for this we describe the section ring and its interior in the full lattice.
After dehomogenizing via \(U\), the graded \(\beta\)-section ring is spanned by the integral cone monomials \(X^e U^a V^b\) in the full lattice \(\mathbb Z^5\oplus\mathbb Z^2\) satisfying

\begin{equation}\label{eq:Gd29}
\begin{gathered}
a,b\ge0,\qquad\sum_i\max(e_i,0)\le a,\qquad\sum_i\max(-e_i,0)\le b,
\end{gathered}
\end{equation}

and its strict-interior submodule is cut out by

\begin{equation}\label{eq:G5}
\begin{gathered}
a,b\ge1,\qquad\sum_i\max(e_i,0)\le a-1,\qquad\sum_i\max(-e_i,0)\le b-1,
\end{gathered}
\end{equation}

which is \(h\) times the section ring.
The inequalities~\eqref{eq:Gd29} are the facet inequalities of the slice \((1-y)\Delta_0-y\Delta_0\) of the Cayley polytope \(C\) of~\eqref{eq:Gd21}, in the exponent coordinates \((x,y)\) of Section~\ref{sec:G4.1}.
These facets are integral, so on lattice points the strict inequalities amount to shifting by \((0,1,1)\), which gives~\eqref{eq:G5}.
The toric divisor inequalities on the fan identify this ring with the \(\beta\)-section ring.
Refining the normal fan adds redundant support inequalities without altering the section ring or lattice.

\emph{Step~4: two sets of generators.} The residues below are taken with respect to seven logarithmic derivatives of \(F\): either the derivatives \(G_0,\ldots,G_6\) defined next, or an ordered seven-tuple of Cox logarithmic derivatives \(w_\rho\partial_\rho F\) whose transition determinant is nonzero.
This step relates the two and shows when they have no common zero on \(A\).
For a coordinate \(y\) we write \(\theta_y=y\partial_y\), with the other coordinates of the chart fixed.
Set

\begin{equation}\label{eq:Gd31}
\begin{gathered}
G_0=F,\quad G_i=\theta_{X_i}F\ (1\le i\le5),\quad G_6=\theta_tF=\theta_VF.
\end{gathered}
\end{equation}

In cone coordinates \((X_1,\ldots,X_5,U,V)\), \(\theta_U F=G_0-G_6\) and \(\theta_V F=G_6\), so the seven logarithmic derivatives span the same ideal.
Let \(\nu_1,\ldots,\nu_6\) be the characters represented, in order, by \(X_1,\ldots,X_5,t\).
Write \(d_\rho\) for the exponent of \(w_\rho\) in \(U\).
Then each Cox logarithmic derivative satisfies

\begin{equation}\label{eq:G6}
\begin{gathered}
w_\rho\partial_\rho F=d_\rho G_0+\sum_{j=1}^6\langle \nu_j,n_\rho\rangle G_j.
\end{gathered}
\end{equation}

For any ordered \(7\)-tuple \(I\) of Cox variables (a different use of \(I\) from the subsets indexing \(z_I\)), the determinant of the transition matrix in~\eqref{eq:G6} equals the scalar \(c_I^\beta\) of Mavlyutov's Definition~3.4~[\ref{bib:mavlyutov00}].
There is a nonzero transition minor.
Because \(\mathcal W\) is regular, the Cox logarithmic derivatives have no common zero on \(A\): on each torus orbit they are the face equation and its tangent derivatives.
Hence \(G_0,\ldots,G_6\) have no common zero on \(A\), and neither do the seven selected derivatives whenever \(c_I^\beta\ne 0\).
This verifies Mavlyutov's Lemma~4.10~[\ref{bib:mavlyutov00}] in this setting.

\emph{Step~5: changing the generators.} We now compare the residue functionals of the two sets of generators.
The argument \(H\) in~\eqref{eq:G7} is a homogeneous numerator of degree \(5\beta\).
When two ordered regular sequences of seven sections are related by an invertible constant matrix \(T\), exactness of the Koszul complex away from their empty common zero locus shows that the induced top Čech residue functionals differ by \(\det(T)^{-1}\): the top exterior generator of the Koszul complex changes by \(\det(T)\), and the induced top Čech class changes by the inverse determinant.
Applied to~\eqref{eq:G6}, with \(F_i=\partial_iF\), this gives

\begin{equation}\label{eq:G7}
\begin{gathered}
c_I^\beta\operatorname{Res}_{(w_iF_i:i\in I)}(H)=\operatorname{Res}_G(H)
\end{gathered}
\end{equation}

with respect to the same ordered form \(\Omega_{\mathrm{Cox}}\).
This accounts for the factor \(c_I^\beta\) in the diagram accompanying Mavlyutov's Definition~4.6~[\ref{bib:mavlyutov00}].

\emph{Step~6: the toric Jacobian.} The residue theorem of Step~7 evaluates \(\operatorname{Res}_G\) on a Jacobian, so we express this Jacobian through the Hessian of \(F\).
Let \(H_F\) denote the determinant of the \(7\times 7\) logarithmic Hessian of \(F\) in \((X_1,\ldots,X_5,U,V)\).
Pass to the derivation basis \((\theta_U+\theta_V,\theta_{X_1},\ldots,\theta_{X_5},\theta_V)\).
Its transition determinant is \(-1\) on both rows and columns, so the Hessian determinant is unchanged.
Since \(F\) has \(\beta\)-degree \(1\), the first row becomes \((F,G_1,\ldots,G_6)\).
On the chart \(U\ne 0\), the Jacobian \(J_G\) defined by

\begin{equation}\label{eq:Gd34}
\begin{gathered}
\sum_{j=0}^6(-1)^jG_j\,dG_0\wedge\cdots\wedge\widehat{dG_j}\wedge\cdots\wedge dG_6
=J_G\Omega_{\mathrm{Cox}}
\end{gathered}
\end{equation}

therefore satisfies, via~\eqref{eq:G4},

\begin{equation}\label{eq:G8}
\begin{gathered}
J_G=H_F/h,
\end{gathered}
\end{equation}

matching Proposition~4.7 of Mavlyutov~[\ref{bib:mavlyutov00}].

\emph{Step~7: the normalization of \(r_F\).} Mavlyutov's Theorem~4.8~[\ref{bib:mavlyutov00}] applies on \(A\), since \(\beta\) is semiample with \(\beta^6>0\) (Section~\ref{sec:G4.1}) and the seven sections \(G_0,\ldots,G_6\) have no common zero (Step~4).
This theorem extends Cox's Theorem~5.1~[\ref{bib:cox96}] from ample to semiample classes via the unchanged section ring.
By it, the critical-degree Jacobian quotient is one-dimensional and

\begin{equation}\label{eq:G9}
\begin{gathered}
\operatorname{Res}_G(J_G)=6!\operatorname{vol}(C)=32.
\end{gathered}
\end{equation}

By~\eqref{eq:G5}, division by \(h\) identifies the degree-seven interior quotient with the degree-five quotient.
So the functional \(r_F=R_F(h\cdot-)\), normalized by \(R_F(H_F)=32\), coincides with \(\operatorname{Res}_G\).
This fixes \(r_F\) completely, including its scale.

\emph{Step~8: the Serre-trace identity.} Finally we compute the Serre trace of an explicit Čech cocycle.
For this cocycle take a new numerator \(H\), homogeneous of degree \(3\beta\), and for any tuple \(I\) of distinct ray indices put \(\widehat w_I=\prod_{\rho\notin I}w_\rho\).
Consider the Čech cocycle

\begin{equation}\label{eq:G10}
\begin{gathered}
\lambda(H)=\left\{\frac{Hc_I^\beta\widehat w_I\Omega_{\mathrm{Cox}}}{F_{i_0}\cdots F_{i_6}}\right\}_I,
\qquad F_i=\partial_iF,
\end{gathered}
\end{equation}

and restrict it to the logarithmic-derivative cover.
We multiply numerator and denominator by \(\prod_{i\in I} w_i\).
Applying~\eqref{eq:G3}, \eqref{eq:G7} and Mavlyutov's Definition~4.6 with its accompanying diagram~[\ref{bib:mavlyutov00}] then gives the Serre-trace identity

\begin{equation}\label{eq:G11}
\begin{gathered}
\operatorname{Tr}_A(\lambda(H))=r_F(hH)
\end{gathered}
\end{equation}

directly on the smooth sixfold \(A\).

\subsection{The Čech--de Rham signs and the boundary trace}\label{sec:G4.3}

This subsection proves the trace identity~\eqref{eq:G16}.
Passing from~\eqref{eq:G11} to the topological cup product on \(\mathcal W\) involves several degree-shifting maps, whose signs depend on explicit totalization, residue and normal-circle conventions.
These signs cannot be recovered from the final rational function alone.
So we fix the conventions first, and then track every sign factor through to dimension five.
Step~1 fixes the conventions, Step~2 represents residues by Čech cochains, Step~3 compares the resulting coefficients with Mavlyutov's, Step~4 proves two trace identities, and Step~5 combines them in dimension six.

\emph{Step~1: conventions.} Let \(C^{q,p}\) denote the space of Čech \(q\)-cochains of \(p\)-forms.
We fix the total differential and product

\begin{equation}\label{eq:Gd39}
\begin{gathered}
\mathcal D=\mathrm d+(-1)^p\delta,\qquad\alpha*\xi=(-1)^{qp'}\alpha\wedge\xi,
\end{gathered}
\end{equation}

where \(\mathrm d\) is the exterior derivative, \(\delta\) is the Čech coboundary and \(\xi\in C^{q',p'}\), together with the left logarithmic residue

\begin{equation}\label{eq:Gd40}
\begin{gathered}
\operatorname{res}_L(\mathrm df/f\wedge\eta)=\eta,
\end{gathered}
\end{equation}

which anticommutes with \(\mathcal D\) and defines a map of degree \(-1\) on de Rham complexes, compatible with the Tate twist.
For the short exact sequence of holomorphic top forms, we separately write \(\operatorname{res}_R(\eta\wedge \mathrm df/f)=\eta\) for the right residue and \(\delta_R\) for its Čech connecting homomorphism.

\emph{Step~2: pole reduction.} Next we represent the residue of a form with a pole along \(\mathcal W\) by a Čech cochain, lowering the pole order one Čech step at a time.
To reduce poles in the Čech--de Rham complex, set \(K_i=\mathrm{i}_{\partial/\partial w_i}\), the interior contraction with \(\partial/\partial w_i\), and

\begin{equation}\label{eq:Gd41}
\begin{gathered}
C_{i_0\ldots i_q}=\frac{K_{i_q}\cdots K_{i_0}\Omega_{\mathrm{Cox}}}{F_{i_0}\cdots F_{i_q}}.
\end{gathered}
\end{equation}

Write \(C_q=(C_{i_0\ldots i_q})\) for the Čech \(q\)-cochain with the components in~\eqref{eq:Gd41}.
In the Cox grading, \(\beta_0=\sum_\rho\deg(w_\rho)=[-K_A]=2\beta\) is the degree of \(\Omega_{\mathrm{Cox}}\).
For any homogeneous polynomial \(\mathcal A\) of degree \((a+1)\beta-\beta_0\), the cochains

\begin{equation}\label{eq:Gd42}
\begin{gathered}
\mathcal AC_{i_0\ldots i_q}/F^{a-q}
\end{gathered}
\end{equation}

have torus weight zero, and they are horizontal for the Picard-torus action because \(\Omega_{\mathrm{Cox}}\) is basic and interior contractions anticommute.
Hence they descend to differential forms on the open cover of \(A\).
Contracting the Euler identity \(\mathrm dF\wedge\Omega_{\mathrm{Cox}}\equiv 0\pmod F\) (see the proof of Mavlyutov's Theorem~3.3~[\ref{bib:mavlyutov00}]) yields

\begin{equation}\label{eq:G12}
\begin{gathered}
\delta C_{q-1}=(-1)^q\,\mathrm dF\wedge C_q\pmod F.
\end{gathered}
\end{equation}

Interior contraction does not differentiate the scalar \(F\), so the error terms remain multiples of \(F\).
Let \(d=\dim A\).
We start from \(\mathcal A\Omega_{\mathrm{Cox}}/F^{a+1}\) and add \(\mathcal D\) of the successive cochains with leading terms

\begin{equation}\label{eq:Gd44}
\begin{gathered}
\frac{\mathcal AC_0}{aF^a},\qquad\frac{(-1)^d\mathcal AC_1}{a(a-1)F^{a-1}},\quad\ldots,
\end{gathered}
\end{equation}

and each added total coboundary cancels the leading pole.
At each Čech step, \eqref{eq:G12} contributes a sign \((-1)^d\).
Lower-pole error terms reach Čech degree at most \(a-1\), and after taking residues they lie one step higher in the Hodge filtration.
Consequently, the associated graded Hodge component of \(\operatorname{res}_L(\mathcal A\Omega_{\mathrm{Cox}}/F^{a+1})\) is represented in the total complex by

\begin{equation}\label{eq:G13}
\begin{gathered}
b_a\mathcal AC_a,\qquad b_a=(-1)^{ad}/a!.
\end{gathered}
\end{equation}

\emph{Step~3: comparison with Mavlyutov's coefficients.} Next we relate the coefficient \(b_a\) to the coefficients in Mavlyutov's theorems.
Under~\eqref{eq:Gd39}, converting a class of form degree \(p\) and Čech degree \(q\) to Dolbeault cohomology via a partition-of-unity homotopy multiplies the standard iterated connecting-map isomorphism by

\begin{equation}\label{eq:Gd46}
\begin{gathered}
\epsilon_{p,q}=(-1)^{pq+q(q+1)/2},
\end{gathered}
\end{equation}

since each homotopy step contributes \((-1)^{p+1}\) and increments \(p\) by \(1\).
Thus \(b_a\epsilon_{d-1-a,a}=(-1)^{a(a+1)/2}/a!\).
This differs from the coefficient \(c_a\) in Mavlyutov's Theorem~3.3~[\ref{bib:mavlyutov00}] only by the left/right residue sign \((-1)^{d-1}\).
Below we combine~\eqref{eq:G13} directly with the contraction identity from the proof of Mavlyutov's Theorem~3.5, under our fixed totalization~\eqref{eq:Gd39}.

\emph{Step~4: two trace identities.} Two trace identities complete this sign calculation.
Here \(\mathcal M\) is a smooth proper complex \(n\)-fold and \(\eta\) is a smooth \((n,n)\)-form representing a class \(c\in H^n(\mathcal M,\Omega_{\mathcal M}^n)\) under Cox's Čech--Dolbeault connecting-map convention.
First, for a top Čech class \(c\in H^n(\mathcal M,\Omega_{\mathcal M}^n)\), its image in the total de Rham complex satisfies

\begin{equation}\label{eq:G14}
\begin{gathered}
\operatorname{tr}_{\mathrm{dR},n}(c)=(-1)^{n(n+1)/2}\operatorname{Tr}_{\mathcal M}(c).
\end{gathered}
\end{equation}

Indeed, the homotopy elimination above contributes \((-1)^{n(n-1)/2}\) relative to the iterated Dolbeault connecting map.
On the other hand, Cox~[\ref{bib:cox96}] proves, with his Proposition~A.1, that under that connecting-map convention \(\operatorname{Tr}_{\mathcal M}(c)=(-1/(2\pi i))^n\int_{\mathcal M}\eta\).
Multiplying the two signs yields~\eqref{eq:G14}.
As a check at \(n=1\), the projective cocycle \(\Omega_{\mathbb P^n}/(w_0\cdots w_n)\) has Serre trace \(1\), and its total-complex representative integrates to \(-2\pi i\) on \(\mathbb P^1\).

Second, the right-residue connecting homomorphism \(\delta_R\) satisfies

\begin{equation}\label{eq:G15}
\begin{gathered}
\operatorname{tr}_{\mathrm{dR},d}(\delta_Rc)=\operatorname{tr}_{\mathrm{dR},d-1}(c).
\end{gathered}
\end{equation}

To prove~\eqref{eq:G15}, work locally in a normal coordinate \(z\), with a smooth cutoff \(\chi_0\) equal to \(1\) near \(z=0\) and \(0\) outside a small disc.
The normal-disc boundary class is represented by \(-\mathrm d\chi_0\wedge \mathrm dz/z\), which integrates to \(+2\pi i\).
Taking its product with the even-degree top class on \(\mathcal W\) introduces no extra Koszul sign.
Dividing by \((2\pi i)^d\) and \((2\pi i)^{d-1}\) gives~\eqref{eq:G15}.
This computation is invariant under holomorphic coordinate changes, so the identity holds globally along \(\mathcal W\).

The same sign also follows algebraically.
Take a hyperplane \(\mathbb P^{d-1}\subset\mathbb P^d\).
The right-residue lift of the ordered top cocycle has Čech coboundary \((-1)^d\) times the ordered top cocycle of \(\mathbb P^d\), and combined with~\eqref{eq:G14}, which uses Proposition~A.1 of Cox~[\ref{bib:cox96}], this gives the same sign.

\emph{Step~5: dimension six.} At \(d=6\), combining~\eqref{eq:G14} and~\eqref{eq:G15} yields

\begin{equation}\label{eq:G16}
\begin{gathered}
\operatorname{tr}_{\mathrm{dR},5}(c)=-\operatorname{Tr}_A(\delta_Rc),
\end{gathered}
\end{equation}

where the dimension-changing factor \(2\pi i\) comes from the trace calculation on the smooth ambient \(A\).
Thus the de Rham trace of a top class in dimension five is minus the Serre trace on \(A\) of its right-residue coboundary.

\subsection{The compact fivefold calculation}\label{sec:G4.4}

This subsection proves the compact fivefold pairing identity~\eqref{eq:G17} on \(\mathcal W\) by combining~\eqref{eq:G11} with~\eqref{eq:G16}.
In the third covariant derivative of \(\chi=\Omega_{\mathrm{Cox}}/F^2\), only the pole-order-five term pairs nontrivially with \(\operatorname{res}_L\chi\).
Step~1 isolates the pole-order-five term, Step~2 computes its coefficient, Step~3 computes the right-residue coboundary of the cup product, and Step~4 concludes.

\emph{Step~1: only the highest pole contributes.} Since \(\beta_0=2\beta\), the form \(\chi=\Omega_{\mathrm{Cox}}/F^2\) has constant numerator \(1\).
For any ordinary parameter derivation \(D\) holding \((X_1,\ldots,X_5,U,V)\) fixed, write \(\dot F=DF\).
The highest-pole term of \(D^3\chi\) is

\begin{equation}\label{eq:Gd50}
\begin{gathered}
-24\dot F^3\Omega_{\mathrm{Cox}}/F^5.
\end{gathered}
\end{equation}

All remaining terms have pole order at most \(4\), so their residues lie in \(\operatorname{Fil}^2 H^5(\mathcal W)\), whereas \(\operatorname{res}_L(\chi)\in \operatorname{Fil}^4 H^5(\mathcal W)\).
Their cup product therefore lies in \(\operatorname{Fil}^6 H^{10}(\mathcal W)=0\) and vanishes.

\emph{Step~2: the coefficient.} Taking \(d=6\) in~\eqref{eq:G13}, with \(a=1\) for \(\operatorname{res}_L\chi\) and \(a=4\) for the pole-order-five term, gives \(b_1=1\) and \(b_4=1/24\).
Multiply by the numerator \(-24\dot F^3\) and by the total-product sign \((-1)^{1\cdot 1}=-1\) from~\eqref{eq:Gd39}.
The contraction cocycle then carries coefficient \(+\dot F^3\).

\emph{Step~3: the right-residue coboundary.} In the Čech product \(a\) is the Čech degree of the first factor, here \(a=1\).
On an overlap indexed in Čech order by \(I_0=(i_0,\ldots,i_5)\), the factors \(C_{i_0i_1}\) and \(C_{i_1\ldots i_5}\) share the index \(i_a=i_1\).
Write \(\det(n_{I_0})\) for the determinant of these six ray generators in that order, in the basis dual to \((X_1,\ldots,X_5,t)\).
By the contraction identity in the proof of Mavlyutov's Theorem~3.5~[\ref{bib:mavlyutov00}], wedging the two contraction cochains with \(\mathrm dF/F\) gives a right-residue lift whose numerator modulo \(F\) is

\begin{equation}\label{eq:Gd51}
\begin{gathered}
(-1)^{d-1}\det(n_{I_0})\widehat w_{I_0}F_{i_a}\Omega_{\mathrm{Cox}}\pmod F.
\end{gathered}
\end{equation}

Applying the alternating Čech coboundary together with the Euler determinant relation

\begin{equation}\label{eq:Gd52}
\begin{gathered}
c_I^\beta F=\sum_k(-1)^k\det(n_{I\setminus\{i_k\}})w_{i_k}F_{i_k}
\end{gathered}
\end{equation}

produces \(-\lambda(\dot F^3)\) at \(d=6\), where \(\lambda\) is defined in~\eqref{eq:G10}:

\begin{equation}\label{eq:Gd53}
\begin{gathered}
\delta_R(\operatorname{res}_L\chi\cup\nabla_D^3\operatorname{res}_L\chi)=-\lambda(\dot F^3).
\end{gathered}
\end{equation}

\emph{Step~4: the fivefold identity.} Combining~\eqref{eq:G11}, \eqref{eq:G16} and~\eqref{eq:Gd53} gives the compact fivefold pairing identity on \(\mathcal W\subset A\):

\begin{equation}\label{eq:G17}
\begin{gathered}
Q_{\mathcal W}(\operatorname{res}_L\chi,\nabla_D^3\operatorname{res}_L\chi)=r_F(h(DF)^3)
\end{gathered}
\end{equation}

The dimension-changing trace in this identity comes from~\eqref{eq:G16} on the smooth ambient \(A\).
Thus on the fivefold \(\mathcal W\) the cup product of \(\operatorname{res}_L\chi\) with its third derivative is the single value \(r_F(h(DF)^3)\), with a plus sign.

\subsection{Cayley transfer, refinements, and the chosen threefold}\label{sec:G4.5}

The residue calculation needs the smooth auxiliary fivefold \(\mathcal W\), but the formula concerns the threefold \(X\).
We now pass from the fivefold \(\mathcal W\) back to the small resolution \(X\) and prove the compact cup formula~\eqref{eq:G18}.
The exceptional-divisor map \(\psi=j_*r^*\) relates the pairing on \(\mathcal W\) to that on the complete intersection \(Z\), with sign \(-1\).
A common smooth resolution of the dense-torus birational map then transfers the cyclic pairing from \(Z\) to \(X\), as in Section~\ref{sec:G2}.
Steps~1 and~2 pass from \(\mathcal W\) to \(Z\), Step~3 says in what sense a change of toric model is harmless, Step~4 passes from \(Z\) to \(X\), and Step~5 concludes.

\emph{Step~1: the exceptional-divisor map.} Recall from Section~\ref{sec:G2} that \(\mathcal W=\operatorname{Bl}_Z B\), with exceptional divisor \(j:E\to \mathcal W\) and projection \(r:E\to Z\).
Because \(B\) has no odd cohomology, \(\psi=j_*r^*:H^3(Z)(-1)\to H^5(\mathcal W)\) is an isomorphism satisfying

\begin{equation}\label{eq:Gd55}
\begin{gathered}
j^*j_*r^*\zeta'=c_1(\mathcal O_E(-1))r^*\zeta',\qquad Q_{\mathcal W}(\psi(\zeta),\psi(\zeta'))=-Q_Z(\zeta,\zeta').
\end{gathered}
\end{equation}

\emph{Step~2: the residue of \(\chi\).} Next we compare the residue of \(\chi\) on \(\mathcal W\) with \(\psi(\Omega_Z)\), where \(\Omega_Z\) is the marked three-form on \(Z\), the ordered double residue of Section~\ref{sec:G2}.
In the chart \(U=1\) with \(t=V/U\) and \(\eta_5=\mathrm d\log X_1\wedge\cdots\wedge\mathrm d\log X_5\), equations~\eqref{eq:G3}--\eqref{eq:G4} give \(\chi=\eta_5\wedge \mathrm dt/(P_1+tP_2)^2\).
On \(P_1\ne 0\) and \(P_2\ne 0\), local primitives of \(\chi\) are

\begin{equation}\label{eq:Gd56}
\begin{gathered}
-\frac{t\eta_5}{P_1(P_1+tP_2)},\qquad\frac{\eta_5}{P_2(P_1+tP_2)},
\end{gathered}
\end{equation}

whose difference is \(\eta_5/(P_1P_2)\) with unit coefficient.
In the localization diagram for \(B\setminus Z\) and \(A\setminus \mathcal W\), the regular parameters \(P_1,P_2\) give an exceptional \(\mathbb P^1\) fiber whose positive tautological divisor has degree one.
Thus the ordered Čech double residue maps to \(\pm \psi(\Omega_Z)\).
The sign is fixed by the residue order, and it cancels in \(Q_{\mathcal W}\).
The two Tate steps of the double residue agree with the hypersurface residue and exceptional Gysin steps taken together.

\emph{Step~3: refinements.} We proved~\eqref{eq:G17} directly on the smooth variety \(A\), not on the normal-fan toric variety of \(C\).
Step~4 keeps \(A\) fixed and resolves the graph of \(Z\dashrightarrow X\).
The following observation specifies the meaning of \(h\) if one chooses a finer smooth toric model of \(A\).
Under any further smooth toric refinement of \(A\), \(h=UV\) denotes the pullback of the interior monomial~\eqref{eq:G3}.
It does not denote the product of all refined ray variables, which may acquire higher exceptional multiplicities.
Pullback preserves \(\eta_A\), the \(\beta\)-section ring, regularity of the strict transform and Poincaré residues.
Since \(f_*f^*=\mathrm{id}\) for degree-one proper morphisms, it also preserves the cup product on pulled-back classes.

\emph{Step~4: from \(Z\) to \(X\).} By the double-residue computation of Section~\ref{sec:G2}, which compares \(Z\) with the small resolution \(X\) in the coordinates \(X_i=\mu x_i\) (\(1\le i\le 4\)), \(X_5=\mu\), the forms \(\Omega_Z\) and \(\Omega_X\) agree on the shared dense torus.
Pulling back to a smooth resolution of the birational graph with degree-one projections identifies their global holomorphic three-forms and all covariant derivatives.
By the projection formula, it also identifies their compact cup pairings on the cyclic span.

\emph{Step~5: conclusion.} Combining this transfer with~\eqref{eq:G17} and~\eqref{eq:Gd55} yields

\begin{equation}\label{eq:G18}
\begin{gathered}
Q_X(\Omega,\nabla_D^3\Omega)=-r_F(h(DF)^3),
\end{gathered}
\end{equation}

where \(D\) differentiates at fixed spatial coordinates \((X_1,\ldots,X_5,U,V)\), \(\Omega\) satisfies \(\Omega=-\varphi\omega_X\) with \(\varphi=-1/s\), and passage to the degree-ten quotient \(Y_\varphi\) retains \(Q_X(q^*\zeta,q^*\zeta')=10 Q_Y(\zeta,\zeta')\).
The sign \(-1\) is the one that the exceptional divisor contributes through~\eqref{eq:Gd55}.
In this way the cup product on \(X\) of \(\Omega\) with its third derivative becomes minus a single value of the residue functional \(r_F\).
This completes the proof of \resultref{res:rw-cup-residue}{Proposition}.
\section{Exact computations of Part~I}\label{sec:rw-appC}

This appendix gives the details of five exact computations of Part~I, in the order in which the text uses them: the data of computation \resref{comp:C1}{C1} of Section~\ref{sec:G5.1}, the computations \resref{comp:C0}{C0} and \resref{comp:C3}{C3} of the point counts in Section~\ref{sec:Mcounts-and-the-fixed-compact-trace}, the three steps of computation \resref{comp:C4}{C4} in Section~\ref{sec:A7}, and the enumeration of computation \resref{comp:C5a}{C5a} in Section~\ref{sec:A8}.
Each of those sections states what the computation establishes and where it is used.
Here we say how the computation is carried out, in the notation of that section.

\emph{The data of computation C1.} For the coefficient check in \resref{comp:C1}{C1}, the nonmonic operator is \(\mathcal L_\Gamma\) in~\eqref{eq:Gd60}.
Its monic form is obtained by dividing every coefficient by the coefficient of \(D_m^4\).
Translating the supplied homogeneous primitive to the chart \(U=1,V=t\) and multiplying its coefficients by the leading coefficient of the nonmonic operator gives the \(8{,}170\) terms of \(\beta\).
Each term of \(\beta\) is specified by a coordinate index in \(\{1,\ldots,6\}\), a pole order in \(\{1,\ldots,5\}\), a six-tuple of exponents ordered as \((t,X_1,\ldots,X_5)\), and an exact coefficient in \(\mathbb Q(m)\).
Here \(\mathrm{vol}\) uses the exterior order \((X_1,\ldots,X_5,t)\), and the resulting contraction signs are included.
In \resref{comp:C1}{C1}, setting \(\bar F=(m-1)^2 f\) and clearing the degree-\(20\) common parameter denominator together with \(\bar F^6\) gives \(985\) Laurent monomials with identically zero coefficients in \(\mathbb Q[m]\).
Computation \resref{comp:C1}{C1} also compares every coefficient of the monic and nonmonic operators.

\emph{The computations C0 and C3.} We now describe the two computations that evaluate the point counts of Section~\ref{sec:Mcounts-and-the-fixed-compact-trace}.
On the torus at \(a_6=-7\), the counting equations are \(\sum_{i=1}^5 x_i=1\) and \(\sum_{i=1}^5 1/x_i=-7\), with \(\iota(x_i)=-1/(7x_i)\).
\phantomsection\label{comp:C0}Computation C0 evaluates the counts \(N_h(q)\) of~\eqref{eq:Md10} on the small resolution \(X\) for all ten \(G\)-sectors, one for each element of \(G\), directly at \(q=11\) and \(q=13\), with the boundary included through the ordered-partition boundary counts.
\phantomsection\label{comp:C3}Computation C3 covers all \(42\) prime-power keys (the \(33\) primes of the set \(\Sigma_{\mathrm{Liv}}^+\) of Section~\ref{sec:rw-modular} and \(9\) prime squares), with counts for all ten \(G\)-sectors from the \(84\) convolution-histogram tables, and with lifting bounds.
The original counts use finite convolutions with integer lifting bounds.
The check on the resulting tables verifies histogram dimensions and total masses, the split and norm-one lifting identities, and the assembly of the compact trace.
At the \(40\) keys other than \(11\) and \(13\), these counts are precomputed tables checked for internal consistency, not recomputed from the definitions.
The split and norm-one tables have the required total masses \((q-1)^2\) and \((q+1)^2\) of ordered pairs.
Given the recorded convolution counts, the lifting identities determine the four cyclic and four mixed counts, and adding the small-resolution boundary in the identity sector gives the ten \(N_h(q)\) used in~\eqref{eq:Md10}.
Computation \resref{comp:C3}{C3} assembles \(t(q)\) via~\eqref{eq:Md10}--\eqref{eq:Md12}, independently of the modular forms compared in Section~\ref{sec:A9}.

\emph{Computation C4.} We test the population \(\mathcal M(\Sigma)\) of Section~\ref{sec:A7} against the Frobenius traces of \(Y_{-1/7}\), described there, in three separate steps, so that completeness, trace filtering and isogeny equivalence can each be verified on its own.
First, the Weierstrass invariants \((c_4,c_6)\) are checked bijectively against the published curve list.
Second, all \(71{,}520\) models are tested individually against the degree-four Frobenius polynomials, before any grouping into their \(50{,}704\) reference isogeny classes.
Third, explicit \(\mathbb Q\)-isogenies are exhibited among the six survivors.
\phantomsection\label{comp:C4}Computation C4 checks the published list against the \(71{,}520\) normalized Weierstrass models.
For each model the trace sieve tests the primes of \(\Sigma_{\mathrm{ell}}\) of Section~\ref{sec:rw-modular} in order until the first failure or the end of the list.
The isogeny check uses the six survivors.

\emph{The enumeration in computation C5a.} A primitive irreducible binary cubic form satisfies \(\mathcal U_p\) when its associated cubic order is maximal at \(p\).
For the discriminant \(\Delta\) of the form, \(\mathcal V_2\) means \(\Delta\equiv1\pmod4\) or \(\Delta\equiv8,12\pmod{16}\), and \(\mathcal V_3\) means \(9\nmid\Delta\).
At \(p=2,3\), if \(\mathcal V_p\) fails, the test requires that the form reduce to a nonzero scalar times a cube of a linear form modulo \(p\) and represent a nonzero multiple of \(p\) modulo \(p^2\).
From Belabas~[\ref{bib:belabas97}], computation \resref{comp:C5a}{C5a} uses Theorem~1.1 for the Davenport--Heilbronn correspondence, and the condition \(\mathcal U_p\), Lemma~1.2 and Algorithm~1.3 for local maximality.
The maximal-order basis comes from Proposition~2.1.
For positive discriminants it uses Definition~3.2, Corollary~3.3, Lemma~3.5, Proposition~3.9 and Appendix~A, and for negative discriminants Lemmas~4.2--4.4.
The enumeration follows Algorithms~5.4 and~5.7, and for irreducibility it uses Lemma~1.2(5), Corollary~3.3(2) and Lemma~4.3(1).
For \(\mathcal U_3\), \resref{comp:C5a}{C5a} implements Belabas's defining local maximality predicate directly, rather than through the congruence branches of his Lemma~1.2(4)~[\ref{bib:belabas97}]: when \(F(X,Y)=aX^3+bX^2Y+cXY^2+dY^3\) reduces modulo \(3\) to a nonzero scalar times a cube, we have \(3\mid b,c\).
When \(3\nmid ad\) and \(3\mid(a-d)\), the triple root modulo \(3\) is \((1:-1)\).
Since both partial derivatives vanish modulo \(3\), all lifts take the same value modulo \(9\), so maximality requires \(a-b+c-d\not\equiv 0\pmod 9\) (with \(3\mid(a-b+c-d)\) already satisfied).
Similarly, when \(3\mid(a+d)\), the root \((1:1)\) requires \(a+b+c+d\not\equiv 0\pmod 9\).

The enumeration bounds are as follows.
Write a binary cubic form as \((a,b,c,d)\), with discriminant \(\Delta=b^2c^2-27a^2d^2+18abcd-4ac^3-4b^3d\) and Hessian coefficients \(P=b^2-3ac\), \(Q=bc-9ad\), \(R=c^2-3bd\).
Set \(B=2{,}381{,}400\), \(R_0=\lceil B^{1/4}\rceil\), \(S_0'=\lfloor\sqrt B\rfloor\), and let \(C_a\) be the least integer with \(4aC_a^3\ge B\).

For \(\Delta>0\), \resref{comp:C5a}{C5a} loops over \(a\ge 1\) with \(729a^4\le 16B\), \(0\le b\le 2a+R_0\), and \(1\le P\le S_0'\) with \(P\equiv b^2\pmod{3a}\), sets \(c=(b^2-P)/(3a)\), and loops over \(\lceil(bc-P)/(9a)\rceil\le d\le\lfloor(bc+P)/(9a)\rfloor\).
It retains forms with \(0<\Delta\le B\), \(|Q|\le P\le R\), and the reduction boundary rules (\(d<0\) when \(b=0\) or \(Q=0\); \(b<|3a-b|\) when \(P=Q\); \(a\le |d|\), and \(b<|c|\) if \(a=|d|\), when \(P=R\)).
Belabas's bounds for positive discriminants~[\ref{bib:belabas97}] imply that these widened loops contain every reduced form with \(0<\Delta\le B\).

For \(\Delta<0\), \resref{comp:C5a}{C5a} loops over \(a\ge 1\) with \(27a^4\le 16B\), \(0\le b\le 2a+R_0\), \(1-b\le c\le\lfloor \lambda\rfloor+C_a\) (where \(\lambda=b^2/(3a)\) if \(3a\ge 2b\) and \(\lambda=b-3a/4\) otherwise), and \(\lfloor(bc-(a-b)^2-ac)/a\rfloor+1\le d\le\lceil(bc+(a+b)^2+ac)/a\rceil-1\).
It retains forms with \(-B\le\Delta<0\), \(d^2-a^2+ac-db>0\), \(-(a-b)^2-ac<ad-bc<(a+b)^2+ac\), and \(d>0\) if \(b=0\) (matching Lemmas~4.2 and~4.4).

In both passes, \resref{comp:C5a}{C5a} imposes \(\gcd(a,b,c,d)=1\) and \(\mathcal U_p\) at every prime \(p\mid\Delta\) (using the defining residue test modulo \(p^2\) at \(p=2,3\), including the cube and nonzero multiple-of-\(p\) witness modulo \(p^2\) when \(\mathcal V_p\) fails,
and at \(p\ge 5\) requiring either \(p^2\nmid\Delta\), or \(p^2\mid\Delta\), \(p\mid\gcd(P,Q,R)\) and \(p^3\nmid\Delta\)).
For each retained form take \(K=\mathbb Q[T]/(F(T,1))\) and let \(\theta\) be the class of \(T\).
The maximal order \(\mathcal O_K\) has \(\mathbb Z\)-basis \([1,u,v]=[1,a\theta,a\theta^2+b\theta]\) with multiplication table

\begin{equation}\label{eq:A18}
\begin{gathered}
u^2=av-bu,\qquad uv=-cu-ad,\qquad v^2=-du-cv-bd
\end{gathered}
\end{equation}

and discriminant \(\Delta\), valid at every prime including primes dividing the index of an integral generator order.
\section{Exact local algorithms}\label{sec:V}

This appendix specifies the five finite exact algorithms of Part~II.
For each one we say what it computes, from which inputs and over which range.
\resref{comp:C11}{C11} is the symmetric torus-localization evaluation~\eqref{eq:L3b}, distinct from the special-curve computations \resref{comp:C1}{C1}, \resref{comp:C1b}{C1b} and \resref{comp:C2}{C2} of Part~I.
Section~\ref{sec:L1} uses~\eqref{eq:L3b} to normalize the compact cup product.
\resref{comp:C10s}{C10s} is the fourth-order scalar primitive check~\eqref{eq:L7a}.
\resref{comp:C8}{C8} computes Laurent coefficients modulo \(31^9\), and \resref{comp:C9}{C9} uses them to obtain the Cartier matrix modulo \(31^9\) by explicit pole reduction; \resref{comp:C9}{C9} also takes part in the transport and cup-matrix checks described with \resref{comp:C10}{C10}.
\resref{comp:C10}{C10} is the \(32\)-class projective census.
Sections~\ref{sec:L3} and~\ref{sec:L6} use these computations.

We take \resref{comp:C11}{C11} and \resref{comp:C10s}{C10s} first, since the text uses them first, in Sections~\ref{sec:L1} and~\ref{sec:L3}.
Then come \resref{comp:C8}{C8}, \resref{comp:C9}{C9} and \resref{comp:C10}{C10}, in this order, because \resref{comp:C9}{C9} uses the values of \resref{comp:C8}{C8} and \resref{comp:C10}{C10} starts from the Cartier matrices of \resref{comp:C9}{C9}.

We first fix the notation that the computations share.
We use the Laurent polynomial \(g\) of~\eqref{eq:Ld1} and the function \(f_\varphi\) of~\eqref{eq:L1}.
For

\begin{equation}\label{eq:Vd1}
\begin{gathered}
f_\varphi=1-\varphi g,\qquad g=\left(\sum_{i=1}^5x_i\right)\left(\sum_{i=1}^5x_i^{-1}\right),
\end{gathered}
\end{equation}

we write \(\mathbb Z^5_0=\{v\in\mathbb Z^5:\sum_{i=1}^5 v_i=0\}\) for the balanced exponent lattice, identified with \(\mathbb Z^4\) on \(x_5=1\) via \(v_5=-\sum_{i=1}^4 v_i\).
A balanced monomial is a monomial \(x^v\) with \(v\in \mathbb Z^5_0\).
The radius of \(v\in \mathbb Z^5_0\) is the sum of its positive entries, \(\rho(v)=\sum_i\max(v_i,0)\).
Throughout, the prime is \(31\), \(\theta=\varphi\,d/d\varphi\), and the geometric quotient \(Y_\varphi\) of \(X_\varphi\) by \(C_5\times C_2\) has degree \(10\).
We use \(\mathfrak S_5\times\langle\iota\rangle\)-orbit averaging only as a symmetry of \(g\) during coordinate reduction, where \(\iota\) is simultaneous inversion of the coordinates.

The computations for the census also use objects defined earlier in Part~II.
A quantity has precision cap \(\kappa\) if it is known modulo \(31^\kappa\mathbb Z_{31}\), and each division by \(31\) costs one digit (Section~\ref{sec:L3}).
The \(32\) residue classes of \(\mathbb P^1(\mathbb F_{31})\) are the five boundary classes \(0,1,5,7,\infty\), which Section~\ref{sec:L5} excludes, and \(27\) good classes, of which \(25\) are ordinary and two, \(20\) and \(28\), are nonordinary.
At \(\varphi=a\), for a good residue class \(a\), \(C\) is the Cartier matrix \(C=31^3\Phi^{-1}\) of Section~\ref{sec:L2}, in the basis of the four \(\theta\)-derivatives of \(\omega_Y\).
The power series \(\mathcal F\) and \(\mathcal G\) are the two obstructions of \resultref{lem:L1}{Lemma}.
The values \(\mathcal G_J\) and \(\mathcal G_Q\) of the second obstruction, in the normalizations given by the matrix \(J\) of~\eqref{eq:Vd11} below and by \(Q=12J\), are listed in the census of Section~\ref{sec:L6}.

\subsection{C11: the torus-localization sum}\label{sec:Vc11-independent-symmetric-identity-from-the-literal-polynomial}

Section~\ref{sec:L1} evaluates the compact cup pairing by torus localization, which turns the toric residue~\eqref{eq:L3a} into a finite sum over the critical points of the Cayley polynomial on the double cover \(uv=1\).
The result is~\eqref{eq:L3b}.

\phantomsection\label{comp:C11}Computation C11 checks the torus-localization evaluation~\eqref{eq:L3b} of Section~\ref{sec:L1} in exact arithmetic over \(\mathbb Q(r)\), \(r^2=\varphi\).
It works directly from the twelve-monomial Cayley polynomial

\begin{equation}\label{eq:Vd15}
\begin{gathered}
F_\varphi=u\left(1+\sum_iX_i\right)+v\left(1+r^2\sum_iX_i^{-1}\right),\qquad uv=1,
\end{gathered}
\end{equation}

in the coordinates \(X_i\) of~\eqref{eq:Ld3}.
\resref{comp:C11}{C11} enumerates all \(64\) critical points \(u=v=\delta\in\{\pm 1\}\), \(X_i=\varepsilon_i r/\delta\) (\(\varepsilon_i\in\{\pm 1\}\)).
It verifies \(\det H_6=64\delta r^5\prod\varepsilon_i\) in \((\theta_{X_1},\ldots,\theta_{X_5},\theta_u-\theta_v)\) and \(\det H_7=F_\varphi\det H_6/4\).
Here \(H_6\) is the logarithmic Hessian of \(F_\varphi\) in these six tangent directions, and \(H_7\) is the full seven-dimensional logarithmic Hessian, in \(\theta_{X_1},\ldots,\theta_{X_5},\theta_u,\theta_v\), at the same point.
Section~\ref{sec:L1} writes \(H_6\) for the determinant of the six-dimensional Hessian.
Finally, it sums over \(\mathbb Q(r)\):

\begin{equation}\label{eq:Vd16}
\begin{gathered}
2\sum\frac{u^2v^5}{F_\varphi\det H_6}=\frac{120}{\Delta(r^2)},\qquad
2\sum\frac{\det H_7}{F_\varphi\det H_6}=32,
\end{gathered}
\end{equation}

where both sums are taken over the \(64\) critical points.
The first identity is the evaluation~\eqref{eq:L3b}, and the second is the check on the lattice factor that follows~\eqref{eq:L3b}.

It remains to relate these sums to the residue formula~\eqref{eq:L3a}.
Let \(F=UP_1+VP_2\) be the polynomial of~\eqref{eq:Ld3}, and let \(D=-s\partial_s\).
Then \(DF=sV\).
With \(U=u\), \(V=-v/s\) and \(\varphi=r^2=-1/s\), one has \((UV)^2(DF)^3=-u^2v^5/s^2\).
These are the identities checked in \resref{comp:C11}{C11}.
Under the same substitution \(UP_1+VP_2\) becomes the Cayley polynomial~\eqref{eq:Vd15}, as in Section~\ref{sec:L1}.

\subsection{C10s: the scalar primitive identity and its sign}\label{sec:Vc10s-actual-scalar-rational-primitive-and-its-global-sign}

\phantomsection\label{comp:C10s}Computation C10s checks the scalar primitive identity~\eqref{eq:L7a}, from which Section~\ref{sec:L3} derives the Picard--Fuchs equation~\eqref{eq:L7} through the compact comparison.
For the Picard--Fuchs operator of~\eqref{eq:L7},

\begin{equation}\label{eq:Vd13}
\begin{gathered}
\mathcal L=\theta^4-\varphi(35\theta^4+70\theta^3+63\theta^2+28\theta+5)\\
{}+\varphi^2(\theta+1)^2(259\theta^2+518\theta+285)-225\varphi^3(\theta+1)^2(\theta+2)^2,
\end{gathered}
\end{equation}

\resref{comp:C10s}{C10s} forms \(\mathcal L(\eta/f)=P\eta/f^5\) by exact differentiation, where \(\eta\) is the four-form of~\eqref{eq:L1}.
With the four \(4{,}022\)-term Laurent polynomials \(A_i\), normalized for the operator \(\mathcal L\) of~\eqref{eq:Vd13} (not for \(-\mathcal L\)), it verifies identically across all \(22{,}008\) balanced monomials (\(\rho\le 5\), \(0\le\deg_\varphi\le 7\); no term of either side lies outside this range):

\begin{equation}\label{eq:Vd14}
\begin{gathered}
12P=\sum_{i=1}^4(fD_iA_i-4A_iD_if).
\end{gathered}
\end{equation}

With \(D_i=x_i\partial_{x_i}\), this is the identity~\eqref{eq:L7a}.

\subsection{C8: the coefficients of the powers of \texorpdfstring{\(g\)}{g}}\label{sec:Vc8-integer-coefficients-and-complete-domain}

\phantomsection\label{comp:C8}Computation C8 evaluates \(c_{31u}(n)\bmod 31^9\) by the recursion~\eqref{eq:Vd3}, from the Laurent polynomial \(g\) of~\eqref{eq:Vd1} alone, across \(\rho(u)=\sum\max(u_i,0)\le 8\) and \(0\le n\le 278\).
Computation \resref{comp:C9}{C9} uses these values.
Here \(c_v(n)\) is the coefficient of \(x^v\) in \(g^n\); in this subsection and the next, \(u\), \(v\) and \(B\) denote balanced exponent vectors.
We first give a formula for it, then a recursion that evaluates the formula without dividing, and then the orbit representatives that organize the domain.

For \(v\in \mathbb Z^5_0\), set \(a_i=\max(v_i,0)\), \(b_i=\max(-v_i,0)\) and \(H=\sum a_i=\sum b_i\).
Write the two multinomial exponent tuples in \(g^n\) uniquely as \(a+t\) and \(b+t\) (\(t_i\ge 0\)).
Then \(c_v(n)=[x^v]g^n\) vanishes for \(n<H\), and for \(n\ge H\) it equals

\begin{equation}\label{eq:Vd2}
\begin{gathered}
c_v(n)=\sum_{\substack{t_i\ge0\\\sum_it_i=n-H}}\binom n{a+t}\binom n{b+t}.
\end{gathered}
\end{equation}

We evaluate~\eqref{eq:Vd2} by a recursion over the five coordinates.
Set \(P_j=\sum_{i\le j} a_i\) and \(Q_j=\sum_{i\le j} b_i\), initialize \(D_0(0)=1\) (other entries \(0\)) and update for \(j=0,\ldots,4\):

\begin{equation}\label{eq:Vd3}
\begin{gathered}
D_{j+1}(K+k)\mathrel{+}=D_j(K)\\
{}\times\binom{P_j+K+a_{j+1}+k}{a_{j+1}+k}\binom{Q_j+K+b_{j+1}+k}{b_{j+1}+k}
\end{gathered}
\end{equation}

over \(0\le K+k\le 278-H\).
Induction on \(j\), splitting off the last coordinate of each multinomial coefficient, shows that this recursion computes~\eqref{eq:Vd2}.
Each tuple \(t\) enters through exactly one split \(K+k\).
Only \(K+k\le 278-H\) is needed, since \(n\le 278\), and no update decreases \(K+k\).
So the truncation loses no term.
We form the binomial coefficients by Pascal-triangle addition before reducing modulo \(31^9\), so no factorial divisible by \(31\) is inverted.

The domain is organized by orbits.
Canonical orbit representatives are formed from partition pairs \((\lambda,\mu)\) of \(h=1,\ldots,8\) of total length at most \(5\) (plus \(h=0\)) modulo \(\mathfrak S_5\) and \(\iota\), where \(\iota\) swaps \(\lambda\leftrightarrow\mu\).
Every balanced exponent vector has a partition pair obtained from its positive and negative entries, with total length at most five.
Permutations identify exactly equal pairs, and inversion exchanges the two partitions, so the rule covers every orbit.
The \(\mathfrak S_5\)-orbit size is

\begin{equation}\label{eq:Vd4}
\begin{gathered}
\frac{5!}{z!\prod\operatorname{multiplicities}(\lambda)!\prod\operatorname{multiplicities}(\mu)!},
\end{gathered}
\end{equation}

where \(z\) is the number of zero entries.
This size is doubled for distinct partition pairs exchanged by \(\iota\) when \(\lambda\ne\mu\).
The rule agrees with a direct enumeration of \([-8,8]^4\).
There are \(131\) orbits and \(36{,}549\) entries, including \(25{,}854\) support-forced zeros for \(n<31\rho(u)\).
In the pole reduction of \resref{comp:C9}{C9}, pole \(m=1,\ldots,9\) uses \(\rho(u)\le m-1\) and \(n\le 31m-1\).

\subsection{C9: the Cartier matrix by pole reduction}\label{sec:Vc9-complete-finite-reduction-and-frame-precision-k1}

\phantomsection\label{comp:C9}Computation C9 obtains the \(4\times4\) Cartier matrix \(C\bmod31^9\) at a good residue class \(a\) by explicit pole reduction, from the coefficients computed in \resref{comp:C8}{C8}.
It writes pole-nine forms in a basis of the four cyclic columns and selected relation columns, and reads off \(C\) from the cyclic coordinates.
We describe the ambient space and the four cyclic forms, then the relation columns, then the change of basis and its inverse, and finally the common-pole vectors whose cyclic coordinates give \(C\).
A separate check with a second presentation shows that these coordinates are unique.

At common pole \(9\), canonical balanced representatives of radius \(\rho\le 9\) ordered lexicographically by \(\min(\operatorname{sort} v,\operatorname{sort}(-v))\) form an ambient space of dimension \(187\), whose coordinates are individual monomial coefficients.
Multiplication by \(g\) raises \(\rho\) by at most one.
This gives the support bounds that the common-pole vectors and the relation columns below require.
The four cyclic basis forms are the \(\theta\)-derivatives of \(1/f\):

\begin{equation}\label{eq:Vd5}
\begin{gathered}
\frac1f;\qquad\frac h{f^2};\qquad\frac{h+h^2}{f^3};\qquad\frac{h+4h^2+h^3}{f^4};\qquad h=\varphi g,
\end{gathered}
\end{equation}

raised to pole \(9\) by powers of \(f\).

The relation columns are of two kinds: the column \(f^9\), which has zero residue, and exact derivative columns.
For the second kind, we take, for \(m=2,\ldots,9\), \(\rho(B)\le m-1\) and the first index \(j\) of each distinct coordinate value of \(B\), the form

\begin{equation}\label{eq:Vd6}
\begin{gathered}
-\frac{201600}{m-1}\operatorname{average}D_j\left(\frac{x^B}{f^{m-1}}\right)
\end{gathered}
\end{equation}

raised to pole \(9\).
Here \(D_j\) is one of the five coordinate derivations, and the average is over the \(\mathfrak S_5\times\langle\iota\rangle\)-orbit.
The factor \(201600\) clears the denominators of this averaging and the factor \(m-1\).
Using \(D_j f=-\varphi D_j g\) and \(201600=240\operatorname{lcm}(1,\ldots,8)\in\mathbb Z_{31}^\times\), we find that the expression

\begin{equation}\label{eq:Vd7}
\begin{gathered}
-\frac{201600B_j}{m-1}\operatorname{average}(x^B)f-201600\varphi\operatorname{average}(x^BD_jg)
\end{gathered}
\end{equation}

is the pole-\(m\) numerator of this form.
These forms give the exact derivative columns.
Together with the ambient zero-residue column \(f^9\), there are \(1{,}294\) relation columns.

Next we invert the change of basis.
Scan the four cyclic columns and then all relation columns modulo \(31\), clearing each previous pivot entry by subtracting its current value times the corresponding normalized pivot column and choosing the first nonzero residual row whenever a column is independent.
Computation \resref{comp:C9}{C9} verifies the complete selected-column and pivot lists for the resulting \(187\times187\) matrix whose determinant is a unit, so the selected columns form a basis of the ambient space.
Unit Gaussian elimination gives the inverse of this matrix, and both products of the matrix with this inverse are the identity modulo \(31^9\).
Every relation, written in the full list of cyclic and auxiliary coordinates, has vanishing cyclic coordinates.

Finally we form the common-pole vectors.
For \(i=0,1,2,3\) and \(m=1,\ldots,9\), we expand

\begin{equation}\label{eq:Vd8}
\begin{gathered}
d_i(y)(1-y)^{31m-i-1},\\
d_0=1,\quad d_1=y,\quad d_2=y+y^2,\quad d_3=y+4y^2+y^3,
\end{gathered}
\end{equation}

with \(y\) standing for \(h=\varphi g\) of~\eqref{eq:Vd5}, so that \(1-y=f\), against \(\varphi^n c_{31u}(n)\) (\(\rho(u)\le m-1\), \(n\le 31m-1\)), raise to pole \(9\) and weight by \((-1)^{m-1}\binom{9}{m}\).
This gives the common-pole vectors.
The inverse gives their full coordinates, which reconstruct the vectors.
The auxiliary coordinates vanish, leaving the \(4\times4\) Cartier matrix \(C\bmod31^9\).
We call this presentation, with its \(1{,}294\) relation columns, the right presentation.

Separately, we verify the \(610\)-column native-left presentation.
It uses \(\rho(B)\le 8\), all five coordinate derivations, the pole-nine numerator \(f D_j(x^B)-8x^B D_j f\) averaged over \(\mathfrak S_5\times\langle\iota\rangle\), and the cyclic combinations \((1),(-1,1),(1,-3,2),(-1,7,-12,6)\) applied to

\begin{equation}\label{eq:Vd9}
\begin{gathered}
A_{\ell,j}(u)=\sum_{k=0}^{31(j+1)-\ell}\binom{31(j+1)-\ell}{k}(-\varphi)^kc_{31u}(k),\qquad\rho(u)\le j
\end{gathered}
\end{equation}

for \(\ell=1,\ldots,4\) and \(j=0,\ldots,8\).
Here~\eqref{eq:Vd9} is the Cartier numerator at source pole \(\ell\).
The argument uses the explicit four-row annihilating functional extracted from the right inverse, and unit elementary row operations, which select the first unit entry modulo \(31\) even when multiples of \(31\) precede it.
The purpose of these reductions is to determine the four cyclic coordinates of each Cartier image modulo \(31^9\).
The reductions pass through all triangular numerator stages \(r=0,\ldots,8\), which are divisible by \(31^r\) with quotient caps \(9-r\), and through both the assembled and the telescoped pole-nine numerators.
The functional annihilates all native-left relations and sends the four native cyclic columns to the identity.
It also sends the four Cartier numerators assembled from~\eqref{eq:Vd9} to the complete \(4\times4\) matrix.
This shows that the cyclic coordinates are unique over the ring \(\mathbb Z/31^9\mathbb Z\), not only over the residue field.
Using the full solution coordinates, the native-left check verifies all \(187\) reconstruction equations, including the remaining ambient coordinate.

\subsection{C10: Weil quartics, eigenframes and the cup matrix}\label{sec:Vquartics-branches-spectral-products-and-cap-accounting}

\phantomsection\label{comp:C10}Computation C10 is the census of all \(32\) residue classes in Table~\ref{tab:full32}.
From the Cartier matrices \(C\bmod31^9\) of \resref{comp:C9}{C9} and the Picard--Fuchs operator~\eqref{eq:L7}, it determines the integer Weil quartic on each of the \(27\) good classes.
On the \(25\) ordinary classes, together with \resref{comp:C9}{C9}, it transports the Hodge line across the disc by~\eqref{eq:Vd12}, lifts the root of \(\mathcal F\) to \(z_4\bmod 31^4\) and evaluates \(\mathcal G\) there.
On the two nonordinary classes it carries out the tests of Lemmas~\resultnum{lem:L2} and~\resultnum{lem:L3}.
The five boundary classes are excluded in Section~\ref{sec:L5}.
This subsection and the next describe \resref{comp:C10}{C10}: this one the quartics, the eigenframes and the cup matrix, and the next one the transport, the roots and the census.

From \(C\bmod31^9\) we extract the integer characteristic polynomial on each good disc, a unimodular eigenframe on each ordinary disc, and the cup-product relations.
We take them in this order.

We expand \(\det(XI-C)\bmod 31^9\) and search all integer reciprocal quartics

\begin{equation}\label{eq:Vd10}
\begin{gathered}
X^4-AX^3+BX^2-31^3AX+31^6
\end{gathered}
\end{equation}

that match \(\det(XI-C)\) in every coefficient modulo \(31^9\), within \(|A|\le\lfloor\sqrt{16\cdot 31^3}\rfloor=690\) and \(|B|\le 6\cdot 31^3=178{,}746\).
These are the weight-three Weil bounds of Section~\ref{sec:L6}.
The search tests the Weil root inequalities \(D=A^2-4(B-2q)\ge 0\) and \(|A|+\sqrt D\le 4\sqrt q\), \(q=31^3\), in exact integer arithmetic.
It also tests Newton polygons and any \(\mathbb Z\)-factorizations or \(\mathbb Q_{31}\) determinant-\(q\) quadratic factors \(u^2-Au+B-2q=0\); as in~\eqref{eq:L11}, \(u\) is the trace of such a factor.
This gives uniqueness on the \(27\) good discs, and geometric purity and integrality supply existence.
To enumerate rational factors over \(\mathbb Q\), we use Gauss’s lemma, which gives monic integral factors.
We test all signed divisors of \(31^6\) for linear roots and all signed pairs of constant terms with product \(31^6\) for quadratic factors, solving the coefficient equations and checking each product.

Let \(\chi(X)\) be the exact characteristic polynomial of \(C\) just recovered.
On an ordinary disc, for each slope \(i\in\{0,1,2,3\}\) of \(C\), write \(X=31^iT\), with \(T\) an indeterminate, and let \(m_i\) be the minimum valuation of the coefficients of \(\chi(31^iT)\).
Removing this common power of \(31\) exposes the unit root to be lifted.
To build the eigenframe on the \(25\) ordinary discs, we scale \(\chi(31^i T)\) by \(31^{-m_i}\) with \(m_i=(0,3,5,6)\) and lift the unit Hensel roots to cap \(12\).
We then form, from \(C\) and the other roots, the cap-\(9\) three-factor spectral products, whose \(31\)-adic valuations are \((0,2,3,3)\), and divide out those powers of \(31\) at the first minimal-valuation column and unit pivot.
Finally, we place each eigenvector at \(\Phi\)-slope \(w=3-i\).
This yields eigenvector caps \((9,7,6,6)\) and the unimodular eigenframe \(E_R\) and \(E_R^{-1}\) at cap \(6\), the caps used in Section~\ref{sec:L3}.
The subscript refers to the right presentation of \resref{comp:C9}{C9}.

With the compact cup matrix \(Q=12J\) defined by skew-symmetry and

\begin{equation}\label{eq:Vd11}
\begin{gathered}
\Delta=(\varphi-1)(9\varphi-1)(25\varphi-1),\quad J_{03}=1/\Delta,\quad J_{12}=-1/\Delta,\\
J_{13}=\frac{\varphi(675\varphi^2-518\varphi+35)}{\Delta^2},\qquad J_{23}=\frac{-900\varphi^3+544\varphi^2-28\varphi}{\Delta^2},
\end{gathered}
\end{equation}

\resref{comp:C9}{C9} verifies \(C^{\mathsf t}QC\equiv qQ\pmod{31^9}\), \(\Phi=31^3 C^{-1}=Q^{-1}C^{\mathsf t}Q\), the diagonal unit gauge relation between \(E_R\) and \(E_L\), and \(\mathcal G_Q\equiv 12\mathcal G_J\pmod{31^4}\).
Here \(E_L\) is the native-left eigenframe of Section~\ref{sec:L6.1}.

\subsection{C10: transport, roots and the census}\label{sec:Vactual-functions-tails-roots-and-the-full-census}

With Section~\ref{sec:L5}, this subsection accounts for all \(32\) residue classes.
We transport the Hodge line across each ordinary disc, find the root of the first obstruction and test the second, and then treat the two nonordinary classes.

On \(\varphi=a+31z\), set \(B(z)=\frac{31}{a+31z}M_\theta\) for the \(\theta\)-companion matrix \(M_\theta\) of~\eqref{eq:L7}.
Starting from \(H_0=I\) or from the verified inverse eigenframe, computations \resref{comp:C9}{C9}--\resref{comp:C10}{C10} iterate

\begin{equation}\label{eq:Vd12}
\begin{gathered}
(n+1)H_{n+1}=\sum_{j=0}^nH_jB_{n-j}
\end{gathered}
\end{equation}

through degree \(9\) (and degree \(12\) in native scalar coordinates).
The matrices \(H_n\) are the Taylor matrices of horizontal transport, whose valuations Section~\ref{sec:L3} bounds.
Let \((h_0,h_1,h_2,h_3)\) be the transported top Hodge line in the \(\Phi\)-slope-ordered frame, as in \resultref{lem:L1}{Lemma}.
The computations form \(\tau_{23}=h_2/h_3\) and \(\tau_{13}=h_1/h_3\) by division by \(h_3\in\mathbb Z_{31}\langle z\rangle^\times\), whose constant term is a unit and whose other coefficients are divisible by \(31\).
A coefficient known modulo \(31^\kappa\) has error cap \(\kappa\).
Once all coefficients are divisible by \(31^d\), a coefficient of valuation exactly \(d<\kappa\) witnesses exact content \(31^d\).
They verify exact whole-function contents \(31\) and \(31^2\) for \(\tau_{23}\) and \(\tau_{13}\), respectively, with coefficient witnesses below the error caps.
So \(\tau_{23}/31\) and \(\tau_{13}/31^2\) are integral power series, each with a unit coefficient.
Finally, they bound the \(n\ge 10\) tail (and its \(z\)-derivative) in \(31^{10}\mathbb Z_{31}\), using \(n-v_{31}(n!)\ge 10\) for \(n\ge 10\).

We lift the unique mod-\(31\) root of the affine reduction \(\mathcal F=\tau_{23}/31\bmod 31\) to \(z_4\bmod 31^4\) and evaluate \(\mathcal G=\tau_{13}/31^2\) at cap \(4\).
By \resultref{lem:L1}{Lemma}, this excludes \(24\) of the \(25\) ordinary discs and leaves \(v_{31}(\mathcal G_Q)\ge 4\) with \(7\varphi+1\equiv 0\pmod{31^4}\) on class \(22\).

The two nonordinary classes are tested with Lemmas~\resultnum{lem:L2} and~\resultnum{lem:L3}.
On the nonordinary class \(20\), both determinant-\(q\) factors have valuation-\(-2\) witnesses, that is, rational multipliers as in \resultref{lem:L3}{Lemma} of minimum valuation \(-2\).
These give cap-\(7\) saturated two-row annihilators.
After one division by \(31\) (cap \(6\)), their primitive pairings with the transported Hodge vector are nonzero constants modulo \(31\) across \(\mathbb Z_{31}\).
On class \(28\) computation \resref{comp:C10}{C10} computes the discriminant \(7936=256\cdot 31\) of~\eqref{eq:L11}, which Section~\ref{sec:rw-census-proof} uses.
\section{The models of Dummigan and Fu}\label{sec:rw-comparison}

\ifDummiganIdentification
Both Dummigan's conjecture~[\ref{bib:dummigan}] and Fu's results~[\ref{bib:fu}] are stated for models defined in their own papers, so to say what \resultref{thm:A}{Theorem} proves about them we must compare those models with ours.
\resultref{thm:A}{Theorem} is stated for the marked quotient \(Y_{-1/7}\) of Section~\ref{sec:F2}.
On the symmetric smooth open locus of Section~\ref{sec:F1}, Dummigan's \(X_\varphi\) coincides over \(\mathbb Q\) with \(Y_\varphi\) by construction.
Both constructions begin with the closure of
\[
\left(\sum_{i=1}^5 x_i\right)\left(\sum_{i=1}^5 x_i^{-1}\right)=\varphi^{-1}
\]
in the permutohedral fourfold \(P\) of the \(A_4\) Weyl fan.
Both then take the Hulek--Verrill small resolution along the ten negative surfaces \(\mathcal S^-_{a,ij}\) and pass to the quotient by the group generated by the five-cycle \(x_i\mapsto x_{i+1}\) (indices modulo \(5\)) and simultaneous inversion.
In the following description of the blowup we use our construction of Section~\ref{sec:F1}.
Here the resolution is defined as the blowup of the product \(I\) of the ten surface ideals.
Inversion lifts to this blowup, and adjoining the inverted ideal \(J=\iota(I)\) gives the isomorphic presentation \(\operatorname{Bl}_{IJ}Z_{a}\) (Section~\ref{sec:M}).

The parameters match as well.
Along \(M=1\), the affine \(s\)-open locus excludes \(0,-1,-9,-25\).
In terms of \(\varphi=-1/s\), this locus is \(\mathbb P^1\setminus\mathcal B\) with \(\mathcal B=\{0,1,1/9,1/25,\infty\}\).
The fiber \(-1/7\) corresponds to \(s=7\) and \(a=(1:1:1:1:1:-7)\).
Dummigan's Remark~4.10 introduces another toric compactification, which is separate from the identification just made (see Dummigan~[\ref{bib:dummigan}] and Definitions~3.15 and~3.18 of Hulek--Verrill~[\ref{bib:hulek}]).

\ifFuApplication
Fu~[\ref{bib:fu}] works with two quotients, a smooth one and a toric one.
Following Fu, we set \(t=\varphi=-1/s\) (a parameter, not the Frobenius trace \(t(p)\) of Section~\ref{sec:rw-modular}) and write \(X_t^{\mathrm{tor}}\) for Fu's toric quotient \(X_t\).
Fu identifies her small-resolution cover with Dummigan's~[\ref{bib:dummigan}], which uses Hulek--Verrill's Definition~3.18~[\ref{bib:hulek}].
Hence her smooth quotient \(X_t^{\mathrm{sm}}\) is \(Y_\varphi\).
It remains to compare the toric quotient with \(Y_\varphi\).
We show first that the two quotients are birational over \(\mathbb Q\), and then that at \(-1/7\) they have the same degree-three cohomology up to semisimplification.

On the dense torus of the cover, Fu's equations~[\ref{bib:fu}] read, in her projective coordinates \([X_0:X_1:\cdots:X_5]\),
\[
\sum_{\mu=0}^{5}X_\mu=0,\qquad X_0^{-1}+\varphi\sum_{i=1}^{5}X_i^{-1}=0.
\]
Eliminating \(X_0=-\sum_{i=1}^{5}X_i\) identifies this open subvariety with \(\varphi(\sum_{i=1}^5 X_i)(\sum_{i=1}^5 X_i^{-1})=1\) in five projective coordinates.
The five-cycle fixes \(X_0\).
The involution sends \([X_0:X_1:\cdots:X_5]\) to \([X_0^{-1}:\varphi X_1^{-1}:\cdots:\varphi X_5^{-1}]\).
In the chart \(X_0=1\) it maps \(X_i\) to \(-1/(sX_i)\), which induces simultaneous inversion on \([X_1:\cdots:X_5]\).
The open identification is therefore \(G\)-equivariant over \(\mathbb Q\).
Taking \(G\)-invariant function fields gives a \(\mathbb Q\)-birational equivalence between the quotients.

At \(-1/7\) both quotients are smooth and projective with trivial canonical bundle.
On the small-resolution cover, freeness of the \(G\)-action and descent of the volume form were established in Section~\ref{sec:M}.
On the toric cover, Fu's Lemma~6.6~[\ref{bib:fu}] gives smoothness and extension of \(G\).
Freeness is stated by Candelas, de la Ossa, Kuusela and McGovern~[\ref{bib:candelas2111}], and invariance of the volume form in the proof of Fu's Proposition~6.2.
Fu spreads both quotients out over a localization of \(\mathbb Z\) and applies to them the change-of-variables argument in Batyrev's proof of Theorem~1.1 and Remark~4.5~[\ref{bib:batyrev971}].
This shows that their local zeta functions coincide away from finitely many primes.
For every prime \(\ell\), purity isolates the degree-three Frobenius polynomials at good primes \(p\ne\ell\).
Chebotarev density and the Brauer--Nesbitt theorem then give
\[
H^3_{\mathrm{\acute et}}(X^{\mathrm{tor}}_{-1/7,\overline{\mathbb Q}},\mathbb Q_\ell)^{\mathrm{ss}}
\simeq
H^3_{\mathrm{\acute et}}(Y_{-1/7,\overline{\mathbb Q}},\mathbb Q_\ell)^{\mathrm{ss}}
\quad\text{as }G_{\mathbb Q}\text{-representations}
\]
(Fu's Proposition~6.2~[\ref{bib:fu}]; the proof of Proposition~1.2 of Ito~[\ref{bib:ito}]).

Three consequences follow.
First, \resultref{thm:A}{Theorem} establishes Dummigan's Conjecture~1.1~[\ref{bib:dummigan}] on \(Y_{-1/7}\). Second, through Fu's Proposition~6.2, it supplies Fu's semisimplified isomorphism~[\ref{bib:fu}], from which her Proposition~6.3 deduces a direct-sum decomposition by polarization for every \(\ell\).
Third, it removes the conjectural modularity hypothesis in her Theorem~1.2.
The remaining hypotheses of that theorem stay in force: \(p>5\), \(p\ne 7\) and two-Dwork-ordinarity at \(-1/7\).
\else
\resultref{thm:A}{Theorem} is proved for the marked small-resolution quotient \(Y_{-1/7}\); its transfer to Fu's toric quotient~[\ref{bib:fu}] is not treated here.
\fi
\else
\resultref{thm:A}{Theorem} is proved for the marked small-resolution quotient \(Y_{-1/7}\); its transfer to Fu's toric quotient~[\ref{bib:fu}] is not treated here.
\fi

We leave open the identification of the compact model used for the period calculations of Candelas et al.~[\ref{bib:candelas1912}].
\section*{References}\phantomsection\addcontentsline{toc}{section}{References}\label{sec:bibliography}\label{primary-bibliography-and-cited-editions}

\begingroup\sloppy
\begin{enumerate}
\BibEntry{beilinson13}
\item\label{bib:beilinson13}
A.~Beilinson, \emph{On the crystalline period map}, Camb.\ J.\ Math.\ \textbf{1} (2013) 1 [\href{https://arxiv.org/abs/1111.3316}{arXiv:1111.3316}].
\EndBibEntry

\BibEntry{beilinson12}
\item\label{bib:beilinson12}
A.~Beilinson, \emph{$p$-adic periods and derived de Rham cohomology}, J.\ Amer.\ Math.\ Soc.\ \textbf{25} (2012) 715 [\href{https://arxiv.org/abs/1102.1294}{arXiv:1102.1294}].
\EndBibEntry

\BibEntry{belabas97}
\item\label{bib:belabas97}
K.~Belabas, \emph{A fast algorithm to compute cubic fields}, Math.\ Comp.\ \textbf{66} (1997) 1213.
\EndBibEntry

\BibEntry{bennett19}
\item\label{bib:bennett19}
M.A.~Bennett, A.~Gherga and A.~Rechnitzer, \emph{Computing elliptic curves over $\mathbb Q$}, Math.\ Comp.\ \textbf{88} (2019) 1341.
\EndBibEntry

\BibEntry{berger02}
\item\label{bib:berger02}
L.~Berger, \emph{Représentations $p$-adiques et équations différentielles}, Invent.\ Math.\ \textbf{148} (2002) 219 [\href{https://arxiv.org/abs/math/0102179}{math/0102179}].
\EndBibEntry

\BibEntry{berthelot97}
\item\label{bib:berthelot97}
P.~Berthelot, \emph{Finitude et pureté cohomologique en cohomologie rigide}, with an appendix by A.J.~de~Jong, Invent.\ Math.\ \textbf{128} (1997) 329.
\EndBibEntry

\BibEntry{berthelot78}
\item\label{bib:berthelot78}
P.~Berthelot and A.~Ogus, \emph{Notes on crystalline cohomology}, Mathematical Notes \textbf{21}, Princeton University Press (1978).
\EndBibEntry

\BibEntry{buskin19}
\item\label{bib:buskin19}
N.~Buskin, \emph{Every rational Hodge isometry between two K3 surfaces is algebraic}, J.\ Reine Angew.\ Math.\ \textbf{755} (2019) 127 [\href{https://arxiv.org/abs/1510.02852}{arXiv:1510.02852}].
\EndBibEntry

\BibEntry{cesnavicius19}
\item\label{bib:cesnavicius19}
K.~Česnavičius and T.~Koshikawa, \emph{The $A_{\mathrm{inf}}$-cohomology in the semistable case}, Compositio Math.\ \textbf{155} (2019) 2039 [\href{https://arxiv.org/abs/1710.06145}{arXiv:1710.06145}].
\EndBibEntry

\BibEntry{cox96}
\item\label{bib:cox96}
D.A.~Cox, \emph{Toric residues}, Ark.\ Mat.\ \textbf{34} (1996) 73 [\href{https://arxiv.org/abs/alg-geom/9410017}{alg-geom/9410017}].
\EndBibEntry

\BibEntry{dardanelli07}
\item\label{bib:dardanelli07}
E.~Dardanelli and B.~van~Geemen, \emph{Hessians and the moduli space of cubic surfaces}, in \emph{Algebraic Geometry}, J.-H.~Keum and S.~Kond\=o eds., Contemp.\ Math.\ \textbf{422}, Amer.\ Math.\ Soc.\ (2007), pp.~17--36 [\href{https://arxiv.org/abs/math/0409322}{math/0409322}].
\EndBibEntry

\BibEntry{deligne71}
\item\label{bib:deligne71}
P.~Deligne, \emph{Théorie de Hodge~: II}, Publ.\ Math.\ IHÉS \textbf{40} (1971) 5.
\EndBibEntry

\BibEntry{deligne87}
\item\label{bib:deligne87}
P.~Deligne and L.~Illusie, \emph{Relèvements modulo $p^2$ et décomposition du complexe de de Rham}, Invent.\ Math.\ \textbf{89} (1987) 247.
\EndBibEntry

\BibEntry{deligne74}
\item\label{bib:deligne74}
P.~Deligne, \emph{La conjecture de Weil~: I}, Publ.\ Math.\ IHÉS \textbf{43} (1974) 273.
\EndBibEntry

\BibEntry{diao23}
\item\label{bib:diao23}
H.~Diao, K.-W.~Lan, R.~Liu and X.~Zhu, \emph{Logarithmic Riemann--Hilbert correspondences for rigid varieties}, J.\ Amer.\ Math.\ Soc.\ \textbf{36} (2023) 483 [\href{https://arxiv.org/abs/1803.05786}{arXiv:1803.05786}].
\EndBibEntry

\BibEntry{fontaine94}
\item\label{bib:fontaine94}
J.-M.~Fontaine, \emph{Représentations $p$-adiques semi-stables}, Astérisque \textbf{223} (1994) 113.
\EndBibEntry

\BibEntry{hulek}
\item\label{bib:hulek}
K.~Hulek and H.~Verrill, \emph{On modularity of rigid and nonrigid Calabi--Yau varieties associated to the root lattice $A_4$}, Nagoya Math.\ J.\ \textbf{179} (2005) 103 [\href{https://arxiv.org/abs/math/0304169}{math/0304169}].
\EndBibEntry

\BibEntry{hyodo94}
\item\label{bib:hyodo94}
O.~Hyodo and K.~Kato, \emph{Semi-stable reduction and crystalline cohomology with logarithmic poles}, Astérisque \textbf{223} (1994) 221.
\EndBibEntry

\BibEntry{kato89}
\item\label{bib:kato89}
K.~Kato, \emph{Logarithmic structures of Fontaine--Illusie}, in \emph{Algebraic Analysis, Geometry, and Number Theory}, J.-I.~Igusa ed., Johns Hopkins University Press (1989), pp.~191--224.
\EndBibEntry

\BibEntry{lin03}
\item\label{bib:lin03}
H.-W.~Lin, \emph{Combinatorial method in adjoint linear systems on toric varieties}, Michigan Math.\ J.\ \textbf{51} (2003) 491.
\EndBibEntry

\BibEntry{livne87}
\item\label{bib:livne87}
R.~Livné, \emph{Cubic exponential sums and Galois representations}, in \emph{Current Trends in Arithmetical Algebraic Geometry}, K.A.~Ribet ed., Contemp.\ Math.\ \textbf{67}, Amer.\ Math.\ Soc.\ (1987), pp.~247--261.
\EndBibEntry

\BibEntry{mavlyutov00}
\item\label{bib:mavlyutov00}
A.R.~Mavlyutov, \emph{Semiample hypersurfaces in toric varieties}, Duke Math.\ J.\ \textbf{101} (2000) 85 [\href{https://arxiv.org/abs/math/9812163}{math/9812163}].
\EndBibEntry

\BibEntry{nakkajima05}
\item\label{bib:nakkajima05}
Y.~Nakkajima, \emph{$p$-adic weight spectral sequences of log varieties}, J.\ Math.\ Sci.\ Univ.\ Tokyo \textbf{12} (2005) 513.
\EndBibEntry

\BibEntry{pan22}
\item\label{bib:pan22}
L.~Pan, \emph{The Fontaine--Mazur conjecture in the residually reducible case}, J.\ Amer.\ Math.\ Soc.\ \textbf{35} (2022) 1031 [\href{https://arxiv.org/abs/1901.07166}{arXiv:1901.07166}].
\EndBibEntry

\BibEntry{rouse15}
\item\label{bib:rouse15}
J.~Rouse and J.J.~Webb, \emph{On spaces of modular forms spanned by eta-quotients}, Adv.\ Math.\ \textbf{272} (2015) 200 [\href{https://arxiv.org/abs/1311.1460}{arXiv:1311.1460}].
\EndBibEntry

\BibEntry{serre89}
\item\label{bib:serre89}
J.-P.~Serre, \emph{Abelian $\ell$-adic representations and elliptic curves}, Advanced Book Classics, Addison-Wesley (1989).
\EndBibEntry

\BibEntry{serre68}
\item\label{bib:serre68}
J.-P.~Serre and J.~Tate, \emph{Good reduction of abelian varieties}, Ann.\ of Math.\ \textbf{88} (1968) 492.
\EndBibEntry

\BibEntry{grothendieck71}
\item\label{bib:grothendieck71}
A.~Grothendieck and M.~Raynaud, \emph{Revêtements étales et groupe fondamental (SGA~1)}, Lecture Notes in Math.\ \textbf{224}, Springer (1971) [\href{https://arxiv.org/abs/math/0206203}{math/0206203}].
\EndBibEntry

\BibEntry{shemanske93}
\item\label{bib:shemanske93}
T.R.~Shemanske and L.H.~Walling, \emph{Twists of Hilbert modular forms}, Trans.\ Amer.\ Math.\ Soc.\ \textbf{338} (1993) 375.
\EndBibEntry

\BibEntry{shiho02}
\item\label{bib:shiho02}
A.~Shiho, \emph{Crystalline fundamental groups II --- log convergent cohomology and rigid cohomology}, J.\ Math.\ Sci.\ Univ.\ Tokyo \textbf{9} (2002) 1.
\EndBibEntry

\BibEntry{stacks}
\item\label{bib:stacks}
The Stacks Project Authors, \emph{The Stacks Project}, \url{https://stacks.math.columbia.edu}.
\EndBibEntry

\BibEntry{stein07}
\item\label{bib:stein07}
W.A.~Stein, \emph{Modular forms, a computational approach}, Graduate Studies in Math.\ \textbf{79}, Amer.\ Math.\ Soc.\ (2007).
\EndBibEntry

\BibEntry{szenes06}
\item\label{bib:szenes06}
A.~Szenes and M.~Vergne, \emph{Mixed toric residues and tropical degenerations}, Topology \textbf{45} (2006) 567 [\href{https://arxiv.org/abs/math/0410064}{math/0410064}].
\EndBibEntry

\BibEntry{terentiuk26}
\item\label{bib:terentiuk26}
G.~Terentiuk, V.~Vologodsky and Y.~Xu, \emph{Prismatic $F$-gauges and Fontaine--Laffaille modules}, Compositio Math.\ \textbf{162} (2026) 277 [\href{https://arxiv.org/abs/2402.17755}{arXiv:2402.17755}].
\EndBibEntry

\BibEntry{tsuji99}
\item\label{bib:tsuji99}
T.~Tsuji, \emph{Poincaré duality for logarithmic crystalline cohomology}, Compositio Math.\ \textbf{118} (1999) 11.
\EndBibEntry

\BibEntry{vanderput86}
\item\label{bib:vanderput86}
M.~van~der~Put, \emph{The cohomology of Monsky and Washnitzer}, Mém.\ Soc.\ Math.\ France (N.S.) \textbf{23} (1986) 33.
\EndBibEntry

\BibEntry{vonkanel23}
\item\label{bib:vonkanel23}
R.~von~Känel and B.~Matschke, \emph{Solving $S$-unit, Mordell, Thue, Thue--Mahler and generalized Ramanujan--Nagell equations via the Shimura--Taniyama conjecture}, Mem.\ Amer.\ Math.\ Soc.\ \textbf{286} (2023) no.~1419 [\href{https://arxiv.org/abs/1605.06079}{arXiv:1605.06079}].
\EndBibEntry

\BibEntry{wlodarczyk05}
\item\label{bib:wlodarczyk05}
J.~Włodarczyk, \emph{Simple Hironaka resolution in characteristic zero}, J.\ Amer.\ Math.\ Soc.\ \textbf{18} (2005) 779 [\href{https://arxiv.org/abs/math/0401401}{math/0401401}].
\EndBibEntry

\BibEntry{coleman98}
\item\label{bib:coleman98}
R.F.~Coleman and B.~Edixhoven, \emph{On the semi-simplicity of the $U_p$-operator on modular forms}, Math.\ Ann.\ \textbf{310} (1998) 119.
\EndBibEntry

\BibEntry{deligne70}
\item\label{bib:deligne70}
P.~Deligne, \emph{Équations différentielles à points singuliers réguliers}, Lecture Notes in Math.\ \textbf{163}, Springer (1970).
\EndBibEntry

\BibEntry{scholl90}
\item\label{bib:scholl90}
A.J.~Scholl, \emph{Motives for modular forms}, Invent.\ Math.\ \textbf{100} (1990) 419.
\EndBibEntry

\BibEntry{batyrev94}
\item\label{bib:batyrev94}
V.V.~Batyrev, \emph{Dual polyhedra and mirror symmetry for Calabi--Yau hypersurfaces in toric varieties}, J.\ Algebraic Geom.\ \textbf{3} (1994) 493 [\href{https://arxiv.org/abs/alg-geom/9310003}{alg-geom/9310003}].
\EndBibEntry

\BibEntry{dummigan}
\item\label{bib:dummigan}
N.~Dummigan, \emph{Modularity of a certain ``rank-2 attractor'' Calabi--Yau threefold}, \href{https://arxiv.org/abs/2602.20188}{arXiv:2602.20188}.
\EndBibEntry

\BibEntry{grothendieck66}
\item\label{bib:grothendieck66}
A.~Grothendieck, \emph{On the de Rham cohomology of algebraic varieties}, Publ.\ Math.\ IHÉS \textbf{29} (1966) 95.
\EndBibEntry

\BibEntry{lmfdb}
\item\label{bib:lmfdb}
The LMFDB Collaboration, \emph{The L-functions and modular forms database}, \url{https://www.lmfdb.org}.
\EndBibEntry

\BibEntry{milne13}
\item\label{bib:milne13}
J.S.~Milne, \emph{Lectures on étale cohomology}, version 2.21 (2013), \url{https://www.jmilne.org/math/CourseNotes/LEC.pdf}.
\EndBibEntry

\BibEntry{artin73}
\item\label{bib:artin73}
M.~Artin, A.~Grothendieck and J.-L.~Verdier, \emph{Théorie des topos et cohomologie étale des schémas, Tome~3 (SGA~4)}, Lecture Notes in Math.\ \textbf{305}, Springer (1973); TeX re-edition (2015), \url{https://www.cmls.polytechnique.fr/perso/orgogozo/SGA4/tomes/tome3.pdf}.
\EndBibEntry

\BibEntry{moore1998}
\item\label{bib:moore1998}
G.W.~Moore, \emph{Arithmetic and attractors}, \href{https://arxiv.org/abs/hep-th/9807087}{hep-th/9807087}.
\EndBibEntry

\BibEntry{moore2004}
\item\label{bib:moore2004}
G.W.~Moore, \emph{Strings and arithmetic}, in \emph{Frontiers in Number Theory, Physics, and Geometry~II}, P.~Cartier, B.~Julia, P.~Moussa and P.~Vanhove eds., Springer (2007), pp.~303--359 [\href{https://arxiv.org/abs/hep-th/0401049}{hep-th/0401049}].
\EndBibEntry

\BibEntry{meyerthesis}
\item\label{bib:meyerthesis}
C.~Meyer, \emph{A dictionary of modular threefolds}, Ph.D.\ thesis, Johannes Gutenberg-Universit\"at Mainz (2005).
\EndBibEntry

\BibEntry{candelas1912}
\item\label{bib:candelas1912}
P.~Candelas, X.~de~la~Ossa, M.~Elmi and D.~van~Straten, \emph{A one parameter family of Calabi--Yau manifolds with attractor points of rank two}, JHEP \textbf{10} (2020) 202 [\href{https://arxiv.org/abs/1912.06146}{arXiv:1912.06146}].
\EndBibEntry

\BibEntry{candelas2104a}
\item\label{bib:candelas2104a}
P.~Candelas, P.~Kuusela and J.~McGovern, \emph{Attractors with large complex structure for one-parameter families of Calabi--Yau manifolds}, JHEP \textbf{11} (2021) 032 [\href{https://arxiv.org/abs/2104.02718}{arXiv:2104.02718}].
\EndBibEntry

\BibEntry{candelas2104b}
\item\label{bib:candelas2104b}
P.~Candelas, X.~de~la~Ossa and D.~van~Straten, \emph{Local zeta functions from Calabi--Yau differential equations}, \href{https://arxiv.org/abs/2104.07816}{arXiv:2104.07816}.
\EndBibEntry

\BibEntry{fu}
\item\label{bib:fu}
Y.~Fu, \emph{$p$-adic rigidity and supercongruences at rank two attractors}, \href{https://arxiv.org/abs/2609.36045}{arXiv:2609.36045}.
\EndBibEntry

\BibEntry{blesse}
\item\label{bib:blesse}
P.~Blesse, J.~Dücker, A.~Klemm and J.F.~Piribauer, \emph{Geometry and arithmetic of special loci in the moduli spaces of Type II string theory}, JHEP \textbf{06} (2026) 106 [\href{https://arxiv.org/abs/2512.20444}{arXiv:2512.20444}].
\EndBibEntry

\BibEntry{mcgovern}
\item\label{bib:mcgovern}
J.~McGovern, \emph{How to get an attractive model}, \href{https://arxiv.org/abs/2610.35798}{arXiv:2610.35798}.
\EndBibEntry

\BibEntry{yang}
\item\label{bib:yang}
W.~Yang, \emph{Rank-2 attractors and Deligne's conjecture}, JHEP \textbf{03} (2021) 150 [\href{https://arxiv.org/abs/2001.07211}{arXiv:2001.07211}].
\EndBibEntry

\BibEntry{kachru}
\item\label{bib:kachru}
S.~Kachru, R.~Nally and W.~Yang, \emph{Supersymmetric flux compactifications and Calabi--Yau modularity}, Commun.\ Num.\ Theor.\ Phys.\ \textbf{18} (2024) 653 [\href{https://arxiv.org/abs/2001.06022}{arXiv:2001.06022}].
\EndBibEntry

\BibEntry{candelas2111}
\item\label{bib:candelas2111}
P.~Candelas, X.~de~la~Ossa, P.~Kuusela and J.~McGovern, \emph{Mirror symmetry for five-parameter Hulek--Verrill manifolds}, SciPost Phys.\ \textbf{15} (2023) 144 [\href{https://arxiv.org/abs/2111.02440}{arXiv:2111.02440}].
\EndBibEntry

\BibEntry{candelas2302}
\item\label{bib:candelas2302}
P.~Candelas, X.~de~la~Ossa, P.~Kuusela and J.~McGovern, \emph{Flux vacua and modularity for $\mathbb Z_2$ symmetric Calabi--Yau manifolds}, SciPost Phys.\ \textbf{15} (2023) 146 [\href{https://arxiv.org/abs/2302.03047}{arXiv:2302.03047}].
\EndBibEntry

\BibEntry{candelas2405}
\item\label{bib:candelas2405}
P.~Candelas, X.~de~la~Ossa and P.~Kuusela, \emph{Local zeta functions of multiparameter Calabi--Yau threefolds from the Picard--Fuchs equations}, SciPost Phys.\ \textbf{20} (2026) 028 [\href{https://arxiv.org/abs/2405.08067}{arXiv:2405.08067}].
\EndBibEntry

\BibEntry{candelas2410}
\item\label{bib:candelas2410}
P.~Candelas, X.~de~la~Ossa and J.~McGovern, \emph{Classical weight-four $L$-value ratios as sums of Calabi--Yau invariants}, SciPost Phys.\ \textbf{18} (2025) 181 [\href{https://arxiv.org/abs/2410.07107}{arXiv:2410.07107}].
\EndBibEntry

\BibEntry{batyrev971}
\item\label{bib:batyrev971}
V.V.~Batyrev, \emph{Birational Calabi--Yau $n$-folds have equal Betti numbers}, in \emph{New Trends in Algebraic Geometry}, K.~Hulek, F.~Catanese, C.~Peters and M.~Reid eds., London Math.\ Soc.\ Lecture Note Ser.\ \textbf{264}, Cambridge University Press (1999), pp.~1--11 [\href{https://arxiv.org/abs/alg-geom/9710020}{alg-geom/9710020}].
\EndBibEntry

\BibEntry{ito}
\item\label{bib:ito}
T.~Ito, \emph{Birational smooth minimal models have equal Hodge numbers in all dimensions}, in \emph{Calabi--Yau Varieties and Mirror Symmetry}, N.~Yui and J.D.~Lewis eds., Fields Inst.\ Commun.\ \textbf{38}, Amer.\ Math.\ Soc.\ (2003), pp.~183--194 [\href{https://arxiv.org/abs/math/0209269}{math/0209269}].
\EndBibEntry
\end{enumerate}
\endgroup
\end{document}